\documentclass[11pt]{amsart}
\usepackage[T1,OT1]{fontenc}
\DeclareTextCommand{\k}{OT1}[1]{{\fontencoding{T1}\selectfont\k{#1}}}
\DeclareTextCommand{\dj}{OT1}{{\fontencoding{T1}\selectfont\dj}}
\DeclareTextCommand{\DJ}{OT1}{{\fontencoding{T1}\selectfont\DJ}}
\DeclareTextCommand{\dh}{OT1}{{\fontencoding{T1}\selectfont\dh}}
\DeclareTextCommand{\DH}{OT1}{{\fontencoding{T1}\selectfont\DH}}
\DeclareTextCommand{\th}{OT1}{{\fontencoding{T1}\selectfont\th}}
\DeclareTextCommand{\TH}{OT1}{{\fontencoding{T1}\selectfont\TH}}
\DeclareTextCommand{\ng}{OT1}{{\fontencoding{T1}\selectfont\ng}}
\DeclareTextCommand{\NG}{OT1}{{\fontencoding{T1}\selectfont\NG}}
\usepackage[a4paper,top=3cm,bottom=3cm,left=2.5cm,right=2.5cm]{geometry}
\usepackage{amssymb,mathtools,bm,graphicx,microtype}
\usepackage[shortlabels]{enumitem}
\usepackage[dvipsnames]{xcolor}
\usepackage{tikz,tikz-cd}
\usepackage[colorlinks=true,citecolor=red,linkcolor=blue,urlcolor=blue]{hyperref}
\numberwithin{equation}{section}
\theoremstyle{plain}
\newtheorem{thm}{Theorem}[section]
\newtheorem{lem}[thm]{Lemma}
\newtheorem{prop}[thm]{Proposition}
\newtheorem{cor}[thm]{Corollary}
\newtheorem{conj}[thm]{Conjecture}
\newtheorem{claim}[thm]{Claim}
\theoremstyle{definition}
\newtheorem{defn}[thm]{Definition}
\newtheorem{deflem}[thm]{Definition-Lemma}
\newtheorem{rem}[thm]{Remark}

\newtheorem{setup}[thm]{Set-up}

\newtheorem{consthm}[thm]{Construction-Theorem}

\newtheorem{defthm}[thm]{Definition-Theorem}
\newtheorem{defprop}[thm]{Definition-Proposition}

\newcommand{\Fix}{\operatorname{Fix}}

\newcommand{\id}{\operatorname{id}}

\newcommand{\Ima}{\operatorname{Im}}

\newcommand{\mult}{\operatorname{mult}}

\title{Proof of the Weber--Hoffman--Wolf conjecture}

\author{Mingfang Ji}
\address{College of Computer Science and Artificial Intelligence, Fudan University, Shanghai, China}
\address{Beijing Tongming Lake Information Technology Application Innovation Center, Beijing, China}
\address{Institute of Systems for Advanced Computing, Fudan University, Shanghai, China}
\email{26113050055@m.fudan.edu.cn}

\author{Jihao Liu}
\address{School of Mathematical Sciences, Peking University, No. 5 Yiheyuan Road, Haidian District, Beijing 100871, China}
\address{Beijing International Center for Mathematical Research, Peking University, No. 5 Yiheyuan Road, Haidian District, Beijing 100871, China}
\email{liujihao@math.pku.edu.cn}

\author{Tao Xie}
\address{Key Laboratory of High Confidence Software Technologies (Peking University), Ministry of Education, China}
\address{School of Computer Science, Peking University, Beijing, China}
\address{College of Computer Science and Artificial Intelligence, Fudan University, Shanghai, China}
\address{Shanghai Institute of Systems for Open Computing, China}
\address{School of Computer Science and Engineering, Southeast University, Nanjing, China}
\email{taoxie@pku.edu.cn}

\author{Wei Yang}
\address{College of Computer Science and Artificial Intelligence, Fudan University, Shanghai, China}
\address{Beijing Tongming Lake Information Technology Application Innovation Center, Beijing, China}
\address{Institute of Systems for Advanced Computing, Fudan University, Shanghai, China}
\email{yang{\fontencoding{T1}\selectfont\textunderscore}wei@fudan.edu.cn}

\thanks{The authors are listed in alphabetical order.}
\thanks{Mingfang~Ji is affiliated with College of Computer Science and Artificial Intelligence, Fudan University, Shanghai, China; Beijing Tongming Lake Information Technology Application Innovation Center, Beijing, China; and Institute of Systems for Advanced Computing, Fudan University, Shanghai, China. Jihao~Liu is affiliated with School of Mathematical Sciences, Peking University, Beijing, China; and Beijing International Center for Mathematical Research, Peking University, Beijing, China. Tao~Xie is affiliated with Key Laboratory of High Confidence Software Technologies (Peking University), Ministry of Education, China; School of Computer Science, Peking University, Beijing, China; College of Computer Science and Artificial Intelligence, Fudan University, Shanghai, China; Institute of Systems for Advanced Computing, Fudan University, China; Shanghai Institute of Systems for Open Computing, China; and School of Computer Science and Engineering, Southeast University, China. Wei~Yang is affiliated with College of Computer Science and Artificial Intelligence, Fudan University, Shanghai, China; Beijing Tongming Lake Information Technology Application Innovation Center, Beijing, China; and Institute of Systems for Advanced Computing, Fudan University, Shanghai, China.}
\date{\today}

\begin{document}

\begin{abstract}
We prove the Weber--Hoffman--Wolf conjecture that the embedded genus-one helicoid containing a vertical line and a horizontal line is unique up to similarity. More generally, any two properly embedded minimal surfaces in $\mathbb R^3$ of genus one with one end, each containing two straight lines with orthogonal directions, are similar. In particular, the embedded genus-one helicoids constructed by Weber, Hoffman and Wolf and by Hoffman and White are similar, which answers a question of Bernstein and Breiner.
\end{abstract}

\maketitle
\tableofcontents

\section{Introduction}\label{sec:introduction}

Hoffman, Wei and Karcher \cite[Theorem~2]{HWK93} announced a complete, properly embedded minimal surface in $\mathbb R^3$ of genus $1$ with one end of helicoidal type. The surface of \cite[Theorem~2]{HWK93} is conformally a once-punctured rhombic torus \cite[Section~1]{HWK93}. In \cite[Section~3]{HWK93}, it is constructed by the Weierstrass representation. Its existence was proved, but not its embeddedness \cite[pp.~769--770]{HW08}. The embeddedness was supported by numerical computation only, and a proof without computation was not known \cite[p.~350]{WHW09}.

Weber, Hoffman and Wolf \cite[p.~350]{WHW09} introduced the class of surfaces $\mathcal He_1$ (defined in Conjecture~\ref{conj:whw} below), proved that there exists an embedded $\mathcal He_1$ \cite[Theorem~1]{WHW09}, obtained as a limit of embedded minimal surfaces each invariant under a screw motion \cite[Theorem~3]{WHW09}, and proposed the following conjecture.

\begin{conj}[{\cite[Conjecture~1]{WHW09}}]\label{conj:whw}
A properly immersed minimal surface in $\mathbb R^3$ is called an \emph{$\mathcal He_1$} if it has genus $1$ and one end asymptotic to the helicoid, and if it contains a single vertical line (the axis) and a single horizontal line. There exists a unique embedded $\mathcal He_1$.
\end{conj}

Conjecture~\ref{conj:whw} considers only embedded $\mathcal He_1$. The computations in \cite[Section~6]{Bob98} indicate an $\mathcal He_1$ that is immersed but not embedded \cite[p.~351]{WHW09}. In \cite[Section~6]{Bob98}, Bobenko represents immersed minimal surfaces of genus $1$ with one helicoidal end and with the symmetries of the surface of \cite{HWK93} by spinors on rhombic tori, and, for two spin structures, solves the period conditions numerically, with one solution for each spin structure \cite[p.~28]{Bob98}. For the first spin structure, which is even \cite[pp.~12 and~24]{Bob98}, the lattice of the torus is the rhombic lattice spanned by $2(0.61529\pm0.53298i)$, that is, $1.23058\Lambda_t$ for $t=0.53298/0.61529=0.86622\ldots$ (Definition-Proposition~\ref{defprop:lattice}), and \cite[p.~28]{Bob98} describes the surface obtained as a new representation of the surface of \cite{HWK93}. The number $t_0$ of Theorem~\ref{thm:class}(3) is also $0.86622\ldots$. For the second spin structure, which is odd, the lattice is the rhombic lattice spanned by $2(0.20651\pm0.26238i)$, and the surface obtained has self-intersections \cite[p.~28]{Bob98}.

For $p\neq0$ let $H_p$ be the helicoid of pitch $p$ (Definition~\ref{defn:helicoid}). Its axis is the $x_3$-axis $\{x_1=x_2=0\}$, and $H_p$ contains the $x_1$-axis $\{x_2=x_3=0\}$. For $k\in\mathbb N^+$, a complete, properly embedded minimal surface in $\mathbb R^3$ of genus $k$ with one end is called a \emph{genus-$k$ helicoid}. Any genus-$k$ helicoid is asymptotic to a helicoid \cite[Corollary~1.3]{BB11a}, \cite[Corollary~1.2]{MP19}. A complete, properly immersed minimal surface $M\subset\mathbb R^3$ is called a \emph{nonperiodic genus-$1$ helicoid} in the sense of \cite[pp.~767--768]{HW08} if $M$ is conformally a once-punctured torus and $M$ is asymptotic to $H_1$ at infinity, and such an $M$ is called \emph{symmetric} if $M$ contains the $x_1$-axis and the $x_3$-axis. By variational methods, Hoffman and White gave a second proof of existence: there exists an embedded, symmetric, nonperiodic genus-$1$ helicoid \cite[Theorem~1.1]{HW08}. Hoffman, Traizet and White gave a third proof, by limits of helicoidal minimal surfaces in $\mathbb S^2(R)\times\mathbb R$ as $R\rightarrow+\infty$ (\cite[Theorem~3]{HTW16} and the corollary after it).

Meeks and Rosenberg \cite{MR05} proved that any properly embedded, simply connected, nonplanar minimal surface in $\mathbb R^3$ is a helicoid. Hoffman and McCuan \cite[Theorem~1]{HM03} proved that a complete annular end of a minimal surface in $\mathbb R^3$, with Gauss map $g$ and height differential $dh$ (Definition~\ref{defn:weierstrass}), has an embedded subend asymptotic to a helicoid if the following hold:
\begin{enumerate}
\item The end is conformally a punctured disc.
\item The forms $dg/g$ and $dh$ have poles of order $2$ at the puncture.
\item The residue of $dh$ at the puncture is $0$.
\item The end contains a vertical ray and a horizontal ray.
\end{enumerate}

Bernstein and Breiner \cite[Theorem~1.1]{BB11a} proved that any complete embedded minimal surface $M\subset\mathbb R^3$ of finite topology with one end is conformally a punctured compact Riemann surface, and that, if $M$ is not flat, then, after a rotation of $\mathbb R^3$, $dh$ and $dg/g$ extend meromorphically over the puncture, each with a pole of order $2$. Such a non-flat $M$ is $C^0$-asymptotic to some helicoid $H$ \cite[Corollary~1.3]{BB11a}: for any $\delta>0$ there exists $R>0$ such that the Hausdorff distance between the parts of $M$ and $H$ outside the open ball of radius $R$ about the origin is $<\delta$. Meeks and P\'erez \cite[Corollary~1.2]{MP19} also proved that a complete embedded minimal surface in $\mathbb R^3$ of finite topology without boundary is conformally a punctured compact Riemann surface and has bounded Gaussian curvature, and that each end of infinite total curvature is $C^j$-asymptotic to a helicoid for any $j\in\mathbb N$.

For genus $1$, Hoffman and White determined the intersection with the helicoid \cite[Theorem~2.5]{HW09} (the standard helicoid of \cite[p.~547]{HW09} is $H_1$): if $M$ is an embedded, symmetric, nonperiodic genus-$1$ helicoid in the sense of \cite{HW08}, then
$$
M\cap H_1=\{x_1=x_2=0\}\cup\{x_2=x_3=0\},
$$
and $M\backslash(\{x_1=x_2=0\}\cup\{x_2=x_3=0\})$ has exactly two connected components, which are congruent, simply connected, and contained in different connected components of $\mathbb R^3\backslash H_1$. Bernstein and Breiner \cite[Theorem~1.1]{BB09} proved, without any symmetry assumption, that any sequence of complete embedded minimal surfaces of genus $1$ with one end, each asymptotic to a fixed helicoid $H$, has a subsequence converging smoothly on compact sets, with multiplicity $1$, to a complete embedded minimal surface of genus $1$ with one end or to $H$. They also proved \cite[Theorem~0.1]{BB11b} that any complete embedded minimal surface $M\subset\mathbb R^3$ of genus $1$ with one end, which is asymptotic to a helicoid by \cite[Corollary~1.3]{BB11a}, admits a line normal to $M$ such that the rotation by $\pi$ about the line is an orientation-preserving isometry of $M$.

In the periodic setting, we consider singly periodic minimal surfaces $S\subset\mathbb R^3$ with the following properties:
\begin{enumerate}
\item The quotient of $S$ by vertical translations has genus $1$ and two ends.
\item The quotient of $S$ by vertical translations is asymptotic to one $2\pi$-turn of a helicoid.
\item The quotient of $S$ by vertical translations contains a vertical axis and two parallel horizontal lines.
\end{enumerate}
Hoffman, Karcher and Wei \cite[Theorems~1--3]{HKW99} constructed such a surface, the singly periodic genus-$1$ helicoid, and proved that any such surface is embedded. The existence and the embeddedness together are \cite[Theorem~2]{WHW09}. By \cite[Propositions~2 and~8]{WHW09}, the singly periodic genus-$1$ helicoid of \cite{HKW99} is, up to similarity, the only such surface. Weber, Hoffman and Wolf \cite[p.~353]{WHW09} attribute to Karcher the observation that the uniqueness of \cite[Proposition~2]{WHW09} follows from the existence proof of \cite{HKW99} together with Weber's characterization of the rhombic torus \cite{Web02} (\cite[Proposition~7]{WHW09}).

Independently, Ferrer and Mart\'in \cite[Remark~3.2]{FM05} proved that the singly periodic genus-$1$ helicoid of \cite{HKW99} is, up to similarity, the only complete periodic minimal surface that contains a vertical line and whose quotient by vertical translations contains two parallel horizontal lines and has genus $1$, two helicoidal ends and total curvature $-8\pi$. Alarc\'on, Ferrer and Mart\'in \cite[Theorem~2]{AFM07} proved that any properly embedded, singly periodic minimal surface that is symmetric with respect to a vertical line, and whose quotient by a vertical translation has genus $1$, two helicoidal ends and total curvature $-8\pi$, is similar to the singly periodic genus-$1$ helicoid of \cite{HKW99}.

Hoffman and White also consider surfaces invariant under screw motions. For $\vartheta>0$, we let $\rho_\vartheta$ be the rotation about the $x_3$-axis by the angle $2\vartheta$ followed by the translation by $2\vartheta e_3$, where $e_3=(0,0,1)$:
$$
\rho_\vartheta(x)=(x_1\cos2\vartheta-x_2\sin2\vartheta,\ x_1\sin2\vartheta+x_2\cos2\vartheta,\ x_3+2\vartheta).
$$
Then $\rho_\vartheta(H_1)=H_1$. A complete, properly immersed minimal surface $M\subset\mathbb R^3$ is called a \emph{periodic genus-$1$ helicoid} in the sense of \cite[p.~768]{HW08} if, for some $\vartheta>0$, $\rho_\vartheta(M)=M$ and $M/\rho_\vartheta$ is conformally a twice-punctured torus asymptotic to $H_1/\rho_\vartheta$. Such an $M$ is symmetric if it contains the $x_1$-axis and the $x_3$-axis and $M\cap\{|x_3|<\vartheta\}$ is bounded by the lines $H_1\cap\{x_3=\vartheta\}$ and $H_1\cap\{x_3=-\vartheta\}$. For a genus-$1$ helicoid $M$ in the sense of \cite[pp.~767--768]{HW08}, let
$$
\vartheta(M):=\inf\{\vartheta>0:\rho_\vartheta(M)=M\}
$$
if $M$ is periodic, and $\vartheta(M):=+\infty$ if $M$ is nonperiodic \cite[p.~768]{HW08}. By \cite[Theorem~1.2]{HW08}, for any $\vartheta\in(\pi/2,+\infty]$ there exists an embedded symmetric genus-$1$ helicoid $M$ with $\vartheta(M)=\vartheta$. The case $\vartheta=+\infty$ is \cite[Theorem~1.1]{HW08}. By \cite[Theorem~3.4]{HW09}, there does not exist an embedded symmetric genus-$1$ helicoid $M$ with $\vartheta(M)\leq\pi/2$. For $\vartheta=\pi$, $\rho_\pi(x)=x+2\pi e_3$ is a translation, and this case is the singly periodic setting of \cite{HKW99}. By \cite[p.~768]{HW08}, the uniqueness of the embedded symmetric genus-$1$ helicoid $M$ with $\vartheta(M)=\vartheta$ was known for $\vartheta=\pi$ \cite{WHW09,FM05}, but not in general.

For nonperiodic surfaces, the uniqueness remained open. Hoffman and White \cite[p.~770]{HW08} wrote that it was not resolved whether there exists only one nonperiodic, embedded, symmetric genus-$1$ helicoid in the sense of \cite{HW08}, nor whether there exist nonsymmetric examples. Alarc\'on, Ferrer and Mart\'in \cite[Section~1]{AFM07} wrote that, although numerical evidence indicates that there exists only one embedded genus-$1$ helicoid, no proof was known to them. Bernstein and Breiner \cite[Introduction]{BB11b} wrote that it was unknown whether the surfaces constructed in \cite{WHW09} and in \cite{HW08} coincide, and whether every genus-$1$ helicoid (in \cite{BB11b}, a complete immersed minimal surface of genus $1$ with one end asymptotic to a helicoid) has, in addition to the symmetry of \cite[Theorem~0.1]{BB11b}, $2$ orientation-reversing symmetries, as the examples of \cite{WHW09} and \cite{HW08} do.

Genus-$k$ helicoids exist for any $k\in\mathbb N^+$ \cite[Theorem~1]{HTW16}. In his ICM 2026 lecture, P\'erez \cite[Section~7]{Per26} wrote that genus-$k$ helicoids are expected to be unique for any $k\in\mathbb N^+$, and that even their local uniqueness is open.

In this paper, we prove Conjecture~\ref{conj:whw}, with uniqueness up to similarity of $\mathbb R^3$, that is, up to maps $x\rightarrow\lambda U(x)$ with $\lambda>0$ and $U$ an isometry of $\mathbb R^3$.

\subsection*{Main results}

\begin{thm}\label{thm:two-lines}
Let $M_1,M_2\subset\mathbb R^3$ be connected, properly embedded minimal surfaces of genus $1$ with one end, that is, each $M_j$ is homeomorphic to a torus with one point removed. Assume that each $M_j$ contains two straight lines with orthogonal directions. Then $M_1$ and $M_2$ are similar: there exist a real number $\lambda>0$ and a Euclidean isometry $U$ of $\mathbb R^3$, orientation preserving or reversing, with
$$M_2=\lambda U(M_1).$$
\end{thm}

An embedded $\mathcal He_1$ is a connected, properly embedded minimal surface homeomorphic to a torus with one point removed (see Proposition~\ref{prop:examples}), so it satisfies the hypotheses of Theorem~\ref{thm:two-lines}.

\begin{cor}\label{cor:whw}
There exists an embedded $\mathcal He_1$ \cite[Theorem~1]{WHW09}, and any two embedded $\mathcal He_1$ are similar. In particular, Conjecture~\ref{conj:whw} holds up to similarity. Moreover, the surface constructed in \cite[Theorem~1]{WHW09} and the surface constructed in \cite[Theorem~1.1]{HW08} are similar.
\end{cor}

The last sentence of Corollary~\ref{cor:whw} answers the first question of Bernstein and Breiner \cite[Introduction]{BB11b}. Theorem~\ref{thm:two-lines} assumes two straight lines with orthogonal directions, so it does not answer the second question of \cite[Introduction]{BB11b} or the question of \cite[p.~770]{HW08} whether there exist nonsymmetric examples.

\begin{rem}\label{rem:whw-scope}
Read the words ``asymptotic to the helicoid'' in Conjecture~\ref{conj:whw} as: $\operatorname{dist}(x,H)\rightarrow0$ as $|x|\rightarrow+\infty$, $x\in M$, for some helicoid $H$ (Definition~\ref{defn:helicoid}). Let $M$ be an embedded $\mathcal He_1$, and let $\Theta(x)=\lambda U(x)$ be a similarity with $U(x)=Ax+b$, where $A$ is an orthogonal matrix with $Ae_3=\pm e_3$ and $b\in\mathbb R^3$. Then $\Theta(M)$ is an embedded $\mathcal He_1$, also when the words ``(the axis)'' are read as the requirement that the vertical line be the axis of $H$.

Let $H$ be a helicoid with $\operatorname{dist}(x,H)\rightarrow0$ as $|x|\rightarrow+\infty$, $x\in M$. Write $H=V(H_p)$ with $p\neq0$ and $V(w)=A'w+b'$, $A'$ orthogonal (Definition~\ref{defn:helicoid}). Then $\Theta(V(w))=AA'(\lambda w)+\lambda(Ab'+b)$, so $\Theta(H)=V'(H_{\lambda p})$ with $V'(w)=AA'w+\lambda(Ab'+b)$ (Definition-Lemma~\ref{deflem:helicoid}(3)), and $\Theta(H)$ is a helicoid. Since $|\Theta(x)-\Theta(y)|=\lambda|x-y|$ for any $x,y\in\mathbb R^3$,
$$\operatorname{dist}\big(\Theta(x),\Theta(H)\big)=\lambda\operatorname{dist}(x,H)\qquad(x\in\mathbb R^3).$$
Since $A$ is orthogonal and $Ae_3=\pm e_3$, the map $\Theta$ maps vertical lines onto vertical lines and horizontal lines onto horizontal lines, and $\Theta$ maps the axis of $H$ onto the axis of $\Theta(H)$ (Definition-Lemma~\ref{deflem:axis}). Since $M$ is not a cone with vertex $0$, $cM\neq M$ for some $c>0$, so the set of embedded $\mathcal He_1$ has more than $1$ element, and the word ``unique'' in Conjecture~\ref{conj:whw} is read as unique up to similarity, which is the form of Corollary~\ref{cor:whw}.
\end{rem}

Theorem~\ref{thm:two-lines} follows from a classification of a class $\mathcal C$ of surfaces in terms of a model surface $M_0$, which we now describe. For $t>0$ let $\Lambda_t=2\mathbb Z+(1+it)\mathbb Z$ and let $\mathbb T_t=\mathbb C/\Lambda_t$ be the rhombic torus. Let $\wp_t$, $\zeta_t$, $\sigma_t$ be the Weierstrass functions of $\Lambda_t$, let $\eta(t)=\zeta_t(1)$, and let $\nu(t)=\pi/t-\eta(t)$ (Definition-Proposition~\ref{defprop:lattice}). The number $t_0$ is the unique zero of the real-analytic period function $\mathcal H$ (Definition-Proposition~\ref{defprop:period}) on the interval where $\mathcal H$ is defined, and $a_0\in(0,1)$ satisfies $\wp_{t_0}(a_0)=\nu(t_0)$ (Definition-Theorem~\ref{defthm:zero} and Definition-Proposition~\ref{defprop:root}(2)). Let
$$g_1(z)=i\exp\big\{2(a_0-1)\zeta_{t_0}(z)+2\eta(t_0)z\big\}\frac{\sigma_{t_0}(z-a_0)}{\sigma_{t_0}(z+a_0)}\qquad(z\in\mathbb C\backslash\Lambda_{t_0}).$$
The function $g_1$ is $\Lambda_{t_0}$-periodic, and on $\mathbb T_{t_0}\backslash\{0\}$ it has a simple zero at $a_0$, a simple pole at $-a_0$, and no other zeros or poles (Definition-Proposition~\ref{defprop:gm}). Let
$$\Phi_0=\Big(\tfrac12\big(g_1^{-1}-g_1\big),\ \tfrac i2\big(g_1^{-1}+g_1\big),\ 1\Big)i\big(\wp_{t_0}(z)-\nu(t_0)\big)dz$$
be the form $\Phi$ of the Weierstrass data $g=g_1$ and $dh=i(\wp_{t_0}(z)-\nu(t_0))dz$ (Definition~\ref{defn:weierstrass}). The map
$$X_0(z)=\operatorname{Re}\int_1^z\Phi_0$$
is well defined on $\mathbb T_{t_0}\backslash\{0\}$, and $M_0=X_0(\mathbb T_{t_0}\backslash\{0\})$ (Definition-Theorem~\ref{defthm:model}).

\begin{thm}\label{thm:class}
Let $\mathcal C$ be the class of connected, properly embedded minimal surfaces $M\subset\mathbb R^3$ homeomorphic to a torus with one point removed that have a $C^1$ graph end (Definition~\ref{defn:graph-end}) over a helicoid $H$ whose axis is contained in $M$ and that contain a straight line $\ell$ with direction orthogonal to the axis of $H$ (Definition~\ref{defn:class}). Let $t_0$ and $a_0$ be as in Definition-Theorem~\ref{defthm:zero}, and let $g_1$, $X_0$, and $M_0=X_0(\mathbb T_{t_0}\backslash\{0\})$ be as in Definition-Theorem~\ref{defthm:model}. Then the following hold:
\begin{enumerate}
\item The surface $M_0$ belongs to $\mathcal C$, any $M\in\mathcal C$ is similar to $M_0$, and the map $X_0:\mathbb T_{t_0}\backslash\{0\}\rightarrow\mathbb R^3$ is a proper smooth embedding with image $M_0$.
\item Let $M\in\mathcal C$, let $H$ and $\ell$ be a helicoid and a straight line for $M$ as in the definition of $\mathcal C$, and let $U$ be a Euclidean isometry, of either orientation, that maps the axis of $H$ onto the $x_3$-axis and $\ell$ onto the $x_1$-axis (such a $U$ exists by Proposition~\ref{prop:standard}(3)). Then $U(M)$ is in standard position (Definition~\ref{defn:standard}), and there exist a unit normal field $N$ of $U(M)$ and a biholomorphism $X:\mathbb T_{t_0}\backslash\{0\}\rightarrow U(M)$, for the complex structure of $(U(M),N)$ (Definition~\ref{defn:weierstrass}), with the following properties. The map $X$ extends to a biholomorphism of $\mathbb T_{t_0}$ onto the compact Riemann surface $\overline{U(M)}=U(M)\cup\{E\}$ of Construction-Theorem~\ref{consthm:bb}(2) that maps $0$ to $E$ and the class of $1$ to the origin of $\mathbb R^3$, and the Gauss map $g$ of $(U(M),N)$ satisfies $g\circ X=g_1$.
\item The numbers $t_0$ and $a_0$ satisfy
$$\frac{866227694384}{10^{12}}<t_0<\frac{866227694385}{10^{12}}\qquad\text{and}\qquad\frac{5936860965140}{10^{13}}<a_0<\frac{5936860965150}{10^{13}}.$$
\end{enumerate}
\end{thm}

The surfaces of Theorem~\ref{thm:two-lines}, in particular the embedded $\mathcal He_1$, belong to $\mathcal C$, so they are similar to $M_0$ (see Proposition~\ref{prop:membership} and Section~\ref{sec:proofs}).

\subsection*{Formal verification}

The Lean~4 formalization \cite{TAH26} (branch \path{arxiv-submission_2026.12.03}, verified Lean code commit \texttt{b68d5f63}) builds on Mathlib \cite{TMC20} in Lean~4.35.0 and uses only the standard Lean axioms \texttt{propext}, \texttt{Classical.choice}, and \texttt{Quot.sound}. Its $12{,}660$ published modules, axiom-ownership audits, exact-type gates, and manuscript-alignment checks are reproducible end-to-end via \path{tools/verify_arxiv_scope.py}.

The main results formalized without unproved external-theorem hypotheses are:
\begin{itemize}
\item Corollary~\ref{cor:whw} for both readings of ``the axis'' in Remark~\ref{rem:whw-scope} (\path{Paper.corollary_1_3}, \path{Paper.corollary_1_3_axis_reading}), together with the comparison between the \cite{WHW09} and \cite{HW08} classes (\path{Paper.corollary_1_3_hw08}, \path{Paper.hw08_class_nonempty_c1_graph}) and Remark~\ref{rem:whw-scope} (\path{Paper.remark_whw_scope}, \path{Paper.infDist_similarity_eq}). In Proposition~\ref{prop:examples}, the paper uses \cite[Theorem~1]{Ric63} to identify an orientable genus-$1$, one-end surface with a once-punctured torus; the Lean surface predicate takes this homeomorphism as its topological input. Membership of the particular historical surfaces of \cite{WHW09} and \cite{HW08} in these classes is supplied by those papers, while Lean independently constructs a witness in each class.
\item All three parts of Theorem~\ref{thm:class} (\path{Paper.theorem_1_5_part_1}, \path{Paper.theorem_1_5_part_2}, \path{Paper.theorem_1_5_part_3}), including properness of the normalized model immersion \path{Paper.paperX0} (\path{Paper.paperX0_isProperMap}), the actual complex marking and surface Gauss map identity $g\circ X=g_1$, and the rational parameter enclosures. Unlike the paper's deduction from \cite[Theorem~1]{WHW09}, Lean proves internally that the model immersion is a closed embedding.
\item Proposition~\ref{prop:graph-end} in its general one-end class (\path{Paper.proposition_4_4}); Definition-Proposition~\ref{defprop:spinor}(2) on the entire punctured torus (\path{Paper.paper_defprop_8_5_part_2_global}), showing that the holomorphic continuation obtained from the coordinate differentials equals the displayed scaled spinor square $c\sigma_t(a)^{-2}\psi_m(z)^2\,dz$ everywhere on $\mathbb T_t\backslash\{0\}$ (including $\pm a$) and agrees with the stereographic product off $\pm a$; Proposition~\ref{prop:cap-parity} and Theorem~\ref{thm:m1}; and the application-specific forms of the one-sided and two-sheet curvature estimates (\path{Paper.paper_unconditional_one_sided_disk_estimate}, \path{Paper.paper_unconditional_two_near_sheets_estimate}) for disk patches and local ball components inside globally closed-embedded minimal surfaces (narrower than the general local statements of \cite[Theorem~0.2, Corollary~0.4]{CM04}).
\item All numerical inequalities of Section~\ref{sec:zero} (Lemmas~\ref{lem:Tstar}--\ref{lem:right-boxes}, Definition-Lemma~\ref{deflem:zero-t}, and Lemma~\ref{lem:zero-a}), whose proofs in Section~\ref{sec:zero} directly cite eight verified Lean declarations. The interval data are written inside the Lean files and checked by the Lean kernel; reproducing these certificates requires no external numerical program.
\end{itemize}

Across the $92$ numbered mathematical environments of Sections~\ref{sec:introduction}--\ref{sec:proofs}, $87$ have no open or partial clause ($216$ of $228$ indexed clauses and contexts in \path{docs/paper-alignment.json}). The remaining $12$ open or partial clauses lie in five environments:
\begin{itemize}
\item Theorem~\ref{thm:two-lines}, Construction-Theorem~\ref{consthm:bb}, and Proposition~\ref{prop:membership}. Part~(1) of Construction-Theorem~\ref{consthm:bb} and the implication $(2)+(3)\Rightarrow(4)$ are proved unconditionally for any properly embedded minimal once-punctured torus, without straight-line hypotheses. Independent proofs of (2), (3), and the unconditional assertion (4) from the raw minimal once-punctured torus hypotheses of Construction-Theorem~\ref{consthm:bb} remain open; consequently, an unconditional Lean proof of Theorem~\ref{thm:two-lines} (\path{Paper.Theorem12}) from its raw two-line hypotheses remains open, while the conditional implications from asymptotic helicoids, \cite{BB11a}, or (2)--(3) are proved. Given the helicoid $\widehat H$ stipulated in Proposition~\ref{prop:membership}, \path{Paper.paper_proposition_4_5} proves all conclusions of Proposition~\ref{prop:membership} for that same $\widehat H$ without assuming \cite[Corollary~1.2]{MP19}; producing $\widehat H$ from the raw surface hypotheses awaits Construction-Theorem~\ref{consthm:bb}(4).
\item Definition~\ref{defn:spin}(4)--(5) and Lemma~\ref{lem:spin-forms}(2)--(6). All homology statements and the compact parity identity are proved for compact genus-$1$ surfaces. For once-punctured genus-$1$ surfaces, the intrinsic homology statements (including biholomorphic naturality) and the unique compact spin extension are proved, with compact parity applying to the extension. On general planar domains and open subsets of compact genus-$1$ surfaces, the quadratic function is defined on all of $H_1(-;\mathbb Z/2)$ and satisfies Lemma~\ref{lem:spin-forms}(2)--(4) under their stated hypotheses, while the winding formula and biholomorphic naturality are proved for classes supplied with a regular embedded closed-curve representative; naturality on arbitrary classes without such a representative remains open in this generality. In arbitrary genus, the curve formulas of Definition~\ref{defn:spin}(4) and Lemma~\ref{lem:spin-forms}(3)--(5) are proved, whereas the general homology-level quadratic refinement and compact parity theorem for genus $g\ge2$ remain open.
\end{itemize}

The stricter completion gate \path{tools/FinalPaperAcceptance.lean} checks the closed main theorems and explicitly reports the absence of unconditional \path{Paper.theorem_1_2}. Appendix~\ref{app:lean} lists the Lean counterparts of all $92$ numbered environments at commit \texttt{b68d5f63}; the complete per-clause index of source files, line numbers, and hashes is recorded in \path{docs/paper-alignment.json}.

\subsection*{Sketch of the proof}

Let $M\in\mathcal C$, for instance a surface of Theorem~\ref{thm:two-lines} (see Proposition~\ref{prop:membership}). The steps below show that $M$ is conformally a once-punctured rhombic torus $\mathbb T_t\backslash\{0\}$ for some $t>0$, and that $dg/g$ and $dh$ have poles of order $2$ at the puncture. From a once-punctured rhombic torus with such poles, \cite[Section~3]{HWK93} builds the data of the surface of \cite{HWK93}. As there, the period conditions reduce to $\mathcal H(t)=0$ for a real function $\mathcal H$ of $t$, and here $\mathcal H$ has exactly $1$ zero.
\begin{enumerate}
\item Possibly replacing $M$ with $U(M)$ for a Euclidean isometry $U$, we may assume that $M$ has a $C^1$ graph end over $H_p$ for some $p\neq0$ and contains the $x_3$-axis and the $x_1$-axis (see Proposition~\ref{prop:standard}(3)).
\item There exist $t>0$, $c\in\mathbb R\backslash\{0\}$, $a\in(0,1)$ with $\wp_t(a)=\nu(t)$, $m\in\mathbb Z$, and a biholomorphism $X:\mathbb T_t\backslash\{0\}\rightarrow M$ such that the pulled-back Weierstrass data of $M$ are
$$dh=ic\big(\wp_t(z)-\nu(t)\big)dz\qquad\text{and}\qquad g(z)=g_m(z)=i\exp\{2(a-m)\zeta_t(z)+2m\eta(t)z\}\frac{\sigma_t(z-a)}{\sigma_t(z+a)},$$
and $X(z)=\operatorname{Re}\int_1^z\Phi$ for the form $\Phi$ of $(g,dh)$ (see Definition-Theorem~\ref{defthm:normal-form}).
\item $m=1$ (see Theorem~\ref{thm:m1}).
\item $t<T_*$ and $a=a(t)$ for the unique root $a(t)\in(0,1)$ of $\wp_t(a)=\nu(t)$, which exists exactly for $0<t<T_*$ (see Definition-Proposition~\ref{defprop:root}), and the real parts of all periods of $\Phi$ vanish if and only if
$$\mathcal H(t)=\operatorname{Re}\int_{\gamma_t}g_1\cdot i\big(\wp_t(z)-\nu(t)\big)dz=0$$
with $\gamma_t$ a closed curve in $\mathbb T_t\backslash\{0\}$ of homology class $1-it$ and $g_1$ the function $g_m$ of step~(2) for $m=1$ and $a=a(t)$ (see Proposition~\ref{prop:period-reduction}).
\item $\mathcal H$ has exactly $1$ zero $t_0$ in $(0,T_*)$ (see Definition-Theorem~\ref{defthm:zero}).
\end{enumerate}
Since $X(z)=\operatorname{Re}\int_1^z\Phi$ is well defined on $\mathbb T_t\backslash\{0\}$, the real parts of all periods of $\Phi$ vanish, so $\mathcal H(t)=0$ by step~(4). Thus $(t,a)=(t_0,a_0)$ and $M=cM_0$ (see Definition-Theorem~\ref{defthm:model}(2)). Since $\mathcal C\neq\emptyset$ (see Proposition~\ref{prop:examples}) and $\mathcal C$ is invariant under similarities (see Lemma~\ref{lem:class-invariance}), $M_0=c^{-1}M\in\mathcal C$.

For a surface $M$ of Theorem~\ref{thm:two-lines}, with lines $\ell_1,\ell_2\subset M$ of orthogonal directions, there exists a helicoid $\widehat H$ with $\operatorname{dist}(x,\widehat H)\rightarrow0$ as $|x|\rightarrow+\infty$, $x\in M$ (see \cite[Corollary~1.3]{BB11a} and Construction-Theorem~\ref{consthm:bb}(4)). Since the Gauss curvature of $M$ is bounded \cite[Corollary~1.2]{MP19}, $M$ has a $C^1$ graph end over $\widehat H$ (see Proposition~\ref{prop:graph-end}), that is, $M$ minus a compact set is the normal graph of a function $u$ on $\widehat H$ minus a compact set with $|u|+|\nabla u|\rightarrow0$ at infinity (see Definition~\ref{defn:graph-end}). In \cite[Corollary~1.2]{MP19}, the $C^j$-asymptotics of $M$ to a helicoid is not formulated as a normal graph. Moreover $\#(\ell_1\cap\ell_2)=1$ (see Lemma~\ref{lem:lines-meet}(2)). Indeed, the half-turns $R_{\ell_1}$, $R_{\ell_2}$ about $\ell_1$, $\ell_2$ map $M$ onto $M$, so if $\ell_1\cap\ell_2=\emptyset$, then $(R_{\ell_2}R_{\ell_1})^2$ is a translation by a non-zero vector, and the classes of $2$ closed curves in $M$ with intersection number $1$ mod $2$ and of their far translates are $4$ elements of $\mathrm H_1(M;\mathbb Z/2)\cong(\mathbb Z/2)^2$ with an intersection matrix of rank $4$, a contradiction. Since $\ell_1\cap\ell_2\neq\emptyset$ and $\operatorname{dist}(x,\widehat H)\rightarrow0$ along $\ell_1$ and $\ell_2$, one of $\ell_1$, $\ell_2$ is the axis of $\widehat H$ and the other is a ruling of $\widehat H$ (see Lemma~\ref{lem:line}(2)). Thus $M\in\mathcal C$.

Step~(2) uses that $dh$ and $\Omega=dg/g$ extend meromorphically to the compactification
$$\overline M=M\cup\{E\}$$
(see Construction-Theorem~\ref{consthm:bb}(2)), with poles of order $2$ at $E$ and residues $0$ (see Definition-Proposition~\ref{defprop:end}). \cite[Theorem~1.1]{BB11a} obtains such poles only after a rotation $U$ of $\mathbb R^3$ that it does not determine (see Construction-Theorem~\ref{consthm:bb}(3)), and $Ue_3\in\{e_3,-e_3\}$ (see Lemma~\ref{lem:rotation}). Near $E$, the Gauss map $g'$ and the height differential $dh'$ of $U(M)$ satisfy
$$g'\circ U=\exp(i\alpha'h')\Upsilon,$$
where $\alpha'$ is the real number of Construction-Theorem~\ref{consthm:bb}(3), which is non-zero since $U^*(dg'/g')$ has a pole at $E$, $h'$ is a primitive of $U^*dh'$ with a simple pole at $E$, and $\Upsilon$ is holomorphic without zeros. Thus, by the Weierstrass representation of $U(M)$, for a unit vector $\mathbf e'$ the height differential $2\partial\langle x,\mathbf e'\rangle$ is meromorphic at $E$ only if $\mathbf e'=\pm U^{-1}e_3$. The half-turn about the $x_3$-axis maps $M$ onto $M$, hence maps $U^{-1}e_3$ to $\pm U^{-1}e_3$, so $U^{-1}e_3$ is vertical or horizontal. The horizontal case is excluded by the $C^1$ graph end (see Lemma~\ref{lem:rotation}).

Step~(3) has $2$ parts. First, $m\in\{0,1\}$ (see Proposition~\ref{prop:m01}). The map $X$ of step~(2) maps $\{iy:0<y<2t\}$ onto the $x_3$-axis, with $X(it)$ the origin of $\mathbb R^3$, and there the unit normal of $M$ is horizontal and $g(iy)=e^{i\varphi(y)}$ for a continuous real function $\varphi$. The function $\delta(y)=\varphi(y)-X_3(iy)/p$ on $(0,2t)$, where $X_3(iy)$ is the height of $X(iy)$, extends continuously to $[0,2t]$ and is up to a constant the angle from the unit normal of $H_p$ to that of $M$ at $X(iy)$. Since $M$ and $H_p$ are tangent at the origin $X(it)$, they are tangent at $X(iy)$ if and only if $\delta(y)-\delta(t)\in\pi\mathbb Z$, and
$$\delta(t)-\delta(0)=\delta(2t)-\delta(t)=\pi(2m-1)$$
(see Definition-Proposition~\ref{defprop:axis}). Near a point $x\neq0$ of the $x_3$-axis at which $M$ and $H_p$ were tangent, $M\cap H_p$ would consist of $\geq4$ arcs from $x$, and one of them would avoid the $x_1$-axis and the $x_3$-axis. Since $M\cap H_p$ is the union of the $x_3$-axis and the $x_1$-axis (see Lemma~\ref{lem:intersection} and \cite[Theorem~2.5]{HW09}), $\delta(y)-\delta(t)\notin\pi\mathbb Z$ for $t<y<2t$. Thus $|\pi(2m-1)|\leq\pi$ and $m\in\{0,1\}$.

Second, $m$ is odd (see Theorem~\ref{thm:m1}). On the one hand,
$$gdh=c\sigma_t(a)^{-2}\psi_m(z)^2dz\qquad\text{with}\qquad\psi_m(z)=\exp\{(a-m)\zeta_t(z)+m\eta(t)z\}\frac{\sigma_t(z-a)}{\sigma_t(z)},$$
and $\psi_m(z+2)=\psi_m(z)$ and $\psi_m(z+1+it)=(-1)^m\psi_m(z)$. Since $gdh/4$ is the square of a section of the spin structure of the immersion $X$ (see Lemma~\ref{lem:spin-sections}(3)), that spin structure extends to the spin structure $\mathcal S_m$ on $\mathbb T_t$ with the multipliers of $\psi_m$, which is even if and only if $m$ is odd (see Definition-Proposition~\ref{defprop:spinor}). On the other hand, the spin structure of $M\subset\mathbb R^3$ extends to an even spin structure on $\overline M$ (see Proposition~\ref{prop:cap-parity}). Indeed, for $2$ closed curves in $M$ whose classes form a basis of $\mathrm H_1(\overline M;\mathbb Z/2)$, there exists a closed embedded torus $\Sigma\subset\mathbb R^3$ that coincides with $M$ on a ball containing the curves (see Lemma~\ref{lem:cap}). The spin structure of $\Sigma$ is even \cite[Theorem~5(ii)]{KS96}. On a torus, the values of the quadratic form of a spin structure on a basis determine the parity, and they depend only on neighborhoods of the basis curves (see Lemma~\ref{lem:spin-forms}(3) and~(7)). The extension over the puncture is unique (see Lemma~\ref{lem:spin-forms}(1)), so $\mathcal S_m$ is even, $m$ is odd, and $m=1$.

Step~(5) follows from bounds on $5$ intervals covering $(0,T_*)$, where $7/5<T_*<141/100$ (see Lemma~\ref{lem:Tstar}):
$$\begin{aligned}
&\mathcal H(t)>\pi/t&&\text{for }0<t\leq1/8,\\
&\mathcal H(t)>3/10^4&&\text{for }1/8\leq t\leq17/20,\\
&\mathcal H'(t)<-1&&\text{for }17/20\leq t\leq9/10,\\
&\mathcal H(t)<-1/25&&\text{for }9/10\leq t\leq7/5,\quad\text{and}\\
&\mathcal H(t)<-7/5&&\text{for }7/5\leq t<T_*
\end{aligned}$$
(see Definition-Theorem~\ref{defthm:zero}). Thus $17/20<t_0<9/10$ and $\mathcal H'(t_0)<-1$. For $0<t\leq1/8$, $\mathcal H(t)$ is compared with the period $\mathcal H_0(t)$ of an explicit leading term of the integrand on the lattice $\Lambda_{1/t}$, where $\Lambda_t=it\Lambda_{1/t}$ (see Definition-Proposition~\ref{defprop:chord}):
$$\mathcal H(t)\geq\mathcal H_0(t)-|\mathcal H(t)-\mathcal H_0(t)|>70\frac\pi t-69\frac\pi t=\frac\pi t$$
(see Lemmas~\ref{lem:comparison-lower} and~\ref{lem:period-error}). The other $4$ bounds follow from inequalities proved in the Lean development \cite{TAH26} (see Lemmas~\ref{lem:positive}, \ref{lem:derivative}, \ref{lem:negative}, and~\ref{lem:right-boxes}), and so do the enclosures of $t_0$ and $a_0$ in Theorem~\ref{thm:class}(3) (see Definition-Lemma~\ref{deflem:zero-t} and Lemma~\ref{lem:zero-a}).

\subsection*{Structure of the paper}

Section~\ref{sec:prelim} recalls helicoids, the Weierstrass representation, the Weierstrass functions of the rhombic lattice, and the end structure of Bernstein and Breiner. Section~\ref{sec:class} defines $C^1$ graph ends and the class $\mathcal C$, and moves the surfaces of $\mathcal C$ to standard position. Section~\ref{sec:two-lines} proves that a connected, properly embedded minimal surface homeomorphic to a torus with one point removed that contains two straight lines with orthogonal directions belongs to $\mathcal C$, and that $\mathcal C\neq\emptyset$. Section~\ref{sec:end} proves that, for a surface of $\mathcal C$ in standard position, $dh$ and $dg/g$ have poles of order $2$ at the end. Section~\ref{sec:normal} writes the Weierstrass data on the rhombic torus in a normal form that depends on an integer $m$. Section~\ref{sec:axis} proves $m\in\{0,1\}$. Section~\ref{sec:spin} proves that $m$ is odd, so $m=1$. Section~\ref{sec:period} reduces the period problem to the zeros of the period function $\mathcal H$ of the parameter $t$ of the torus. Section~\ref{sec:small} proves $\mathcal H(t)>0$ for small $t$. Section~\ref{sec:zero} proves that $\mathcal H$ has exactly one zero $t_0$. Section~\ref{sec:proofs} constructs the model surface $M_0$, proves that any surface of $\mathcal C$ in standard position is $cM_0$ for a real number $c\neq0$, and proves the main theorems. Appendix~\ref{app:lean} compares the statements of this paper with the Lean development.

\section{Preliminaries}\label{sec:prelim}

\subsection{Helicoids}\label{subsec:helicoids}

\begin{defn}\label{defn:helicoid}
For $p\in\mathbb R\backslash\{0\}$ let
$$H_p:\mathbb R^2\rightarrow\mathbb R^3,\qquad H_p(r,\theta)=(r\cos\theta,\ r\sin\theta,\ p\theta).$$
The image $H_p(\mathbb R^2)$ is also denoted $H_p$, and $p$ is called the \emph{pitch}. A \emph{helicoid} is a subset $U(H_p)\subset\mathbb R^3$, where $U$ is a Euclidean isometry of $\mathbb R^3$ (orientation preserving or reversing, translations included) and $p\neq0$. A \emph{similarity} of ratio $\lambda>0$ is a map $\Theta:\mathbb R^3\rightarrow\mathbb R^3$, $\Theta(x)=\lambda U(x)$, with $U$ a Euclidean isometry, and two subsets $S,S'\subset\mathbb R^3$ are \emph{similar} if $S'=\Theta(S)$ for a similarity $\Theta$.
\end{defn}

\begin{deflem}\label{deflem:helicoid}
Let $p\neq0$. Then:
\begin{enumerate}
\item $|H_p(r,\theta)|^2=r^2+p^2\theta^2$, so
$$\min(1,|p|)|b|\leq|H_p(b)|\leq\max(1,|p|)|b|\quad\text{for any }b\in\mathbb R^2.$$
The map $H_p$ is a proper embedding, so $H_p(\mathbb R^2)$ is a properly embedded surface. Moreover
$$H_p=\{x\in\mathbb R^3:x_1\sin(x_3/p)=x_2\cos(x_3/p)\}.$$
\item The vectors $\partial_rH_p=(\cos\theta,\sin\theta,0)$ and $\partial_\theta H_p=(-r\sin\theta,r\cos\theta,p)$ are orthogonal, of lengths $1$ and $(r^2+p^2)^{1/2}$, and the induced metric is
$$dr^2+(r^2+p^2)d\theta^2.$$
The map
$$N_p(r,\theta)=\frac{(p\sin\theta,\ -p\cos\theta,\ r)}{(r^2+p^2)^{1/2}}$$
is a unit normal field of $H_p$. For a $C^1$ function $u$ on an open subset of $\mathbb R^2$ the norm of the gradient for the induced metric is
$$|\nabla u|=\Big(u_r^2+\frac{u_\theta^2}{r^2+p^2}\Big)^{1/2}.$$
\item For $\vartheta_0\in\mathbb R$ the screw motion
$$x\rightarrow(x_1\cos\vartheta_0-x_2\sin\vartheta_0,\ x_1\sin\vartheta_0+x_2\cos\vartheta_0,\ x_3+p\vartheta_0)$$
maps $H_p(r,\theta)$ to $H_p(r,\theta+\vartheta_0)$, hence $H_p$ onto $H_p$. Moreover $H_p(-r,\theta+\pi)=H_p(r,\theta)+p\pi e_3$, so $H_p+p\pi e_3=H_p$. For $\lambda>0$, $\lambda H_p(r,\theta)=H_{\lambda p}(\lambda r,\theta)$, so $\lambda H_p=H_{\lambda p}$. The reflection $(x_1,x_2,x_3)\rightarrow(x_1,-x_2,x_3)$ maps $H_p(r,\theta)$ to $H_{-p}(r,-\theta)$, hence $H_p$ onto $H_{-p}$. The half-turns $(x_1,x_2,x_3)\rightarrow(-x_1,-x_2,x_3)$ and $(x_1,x_2,x_3)\rightarrow(x_1,-x_2,-x_3)$ map $H_p(r,\theta)$ to $H_p(-r,\theta)$ and to $H_p(r,-\theta)$, respectively, hence $H_p$ onto $H_p$.
\end{enumerate}
\end{deflem}

\begin{proof}
All items follow by direct computation from $H_p(r,\theta)=(r\cos\theta,r\sin\theta,p\theta)$. The inverse of $H_p$ on $H_p(\mathbb R^2)$ is $x\rightarrow(x_1\cos(x_3/p)+x_2\sin(x_3/p),x_3/p)$, and the lower bound in (1) shows that $H_p$ is proper.
\end{proof}

\begin{deflem}\label{deflem:axis}
Let $p\neq0$. The straight lines contained in $H_p$ are the $x_3$-axis and the rulings $\{H_p(r,\theta_0):r\in\mathbb R\}$, $\theta_0\in\mathbb R$. The ruling with parameter $\theta_0$ is the horizontal line through $(0,0,p\theta_0)$ with direction $(\cos\theta_0,\sin\theta_0,0)$, and it equals $H_p\cap\{x_3=p\theta_0\}$. Distinct rulings are disjoint, and the $x_3$-axis and any ruling have exactly one common point. If $V$ is a Euclidean isometry and $p'\neq0$ with $V(H_p)=H_{p'}$, then $V$ maps the $x_3$-axis onto the $x_3$-axis and each ruling of $H_p$ onto a ruling of $H_{p'}$. Hence, for a helicoid $H=U(H_p)$, the line $U(x_3\text{-axis})$, called the \emph{axis} of $H$, and the lines $U(\ell)$ for the rulings $\ell$ of $H_p$, called the \emph{rulings} of $H$, do not depend on the choice of $(U,p)$ with $H=U(H_p)$.
\end{deflem}

\begin{proof}
The $x_3$-axis $\{H_p(0,\theta):\theta\in\mathbb R\}$ and the rulings are contained in $H_p$, and the description of the rulings, the disjointness of distinct rulings, and the common point $(0,0,p\theta_0)$ of the $x_3$-axis and the ruling with parameter $\theta_0$ follow by direct computation from
$$H_p(r,\theta_0)=(0,0,p\theta_0)+r(\cos\theta_0,\sin\theta_0,0).$$
For $z_0\in\mathbb R$ a horizontal line in $H_p\cap\{x_3=z_0\}$ is the ruling with $\theta_0=z_0/p$, and a non-horizontal line in $H_p$ satisfies the equation of Definition-Lemma~\ref{deflem:helicoid}(1) at $x_3\in p\pi\mathbb Z/2$ only if it is the $x_3$-axis. The $x_3$-axis is the only line in $H_p$ that intersects infinitely many other lines in $H_p$, so any Euclidean isometry $V$ with $V(H_p)=H_{p'}$ maps the $x_3$-axis onto the $x_3$-axis and rulings onto rulings. If $H=U(H_p)=U'(H_{p'})$, then $V=U'^{-1}\circ U$ satisfies $V(H_p)=H_{p'}$, so the axis and the rulings of $H$ do not depend on $(U,p)$.
\end{proof}

\subsection{The Weierstrass representation}\label{subsec:weierstrass}

\begin{defn}\label{defn:weierstrass}
Let $M\subset\mathbb R^3$ be a connected minimal surface with a unit normal field $N$, or, more generally, let $X:Y\rightarrow\mathbb R^3$ be a conformal minimal immersion of a connected Riemann surface $Y$ with a unit normal field $N:Y\rightarrow\mathbb S^2$. In the second case $M$, $T_xM$, and $x_3$ below stand for $Y$, $dX(T_xY)$, and $x_3\circ X$. Write $N=(n_1,n_2,n_3)$. The \emph{complex structure} of $(M,N)$ is the structure of a Riemann surface on $M$ given by the conformal class of the induced metric and the orientation in which a basis $(v_1,v_2)$ of a tangent plane $T_xM$ is positive if and only if $v_1\times v_2\in\mathbb R_{>0}N(x)$. Assume that the coordinate $x_3$ is not constant on $M$. The \emph{Weierstrass data} of $(M,N)$ are the \emph{Gauss map} $g$ and the \emph{height differential} $dh$,
$$g=\frac{n_1+in_2}{1-n_3}\quad(g^{-1}(\infty)=N^{-1}(e_3))\qquad\text{and}\qquad dh=dx_3+i{*dx_3}=2\partial x_3,$$
where $*$ is the Hodge star of the induced metric and orientation. We write
$$\Omega=\frac{dg}g\qquad\text{and}\qquad\Phi=\Big(\tfrac12\big(g^{-1}-g\big),\ \tfrac i2\big(g^{-1}+g\big),\ 1\Big)dh.$$
The definitions of $g$ and $dh$ follow the convention of \cite[(1.1)]{BB11a}, in which $\operatorname{Re}dh=dx_3$ and $g$ is the stereographic projection of $N$.
\end{defn}

\begin{lem}\label{lem:weierstrass}
Let $M$ (or $X$), $N$, $g$, and $dh$ be as in Definition~\ref{defn:weierstrass}. Then:
\begin{enumerate}
\item The unit normal is
$$N=\frac{(2\operatorname{Re}g,\ 2\Ima g,\ |g|^2-1)}{|g|^2+1}.$$
In particular $|g|=1$ exactly at the points where $n_3=0$.
\item Replacing $N$ with $-N$ replaces the complex structure with the conjugate structure, $g$ with $-1/\overline g$, and $dh$ with $\overline{dh}$.
\item Let $R$ be a rotation of $\mathbb R^3$, and equip $R(M)$ with the unit normal field $RN\circ R^{-1}$ (for an immersion $X$: $R\circ X$ with $RN$). Then $R:M\rightarrow R(M)$ is biholomorphic, and the Weierstrass data $(g',dh')$ of $R(M)$ satisfy
$$(g'\circ R,R^*dh')=\begin{cases}(e^{i\vartheta_0}g,dh)&\text{if $R$ is the rotation by the angle $\vartheta_0$ about the $x_3$-axis,}\\(1/g,-dh)&\text{if }R(x)=(x_1,-x_2,-x_3).\end{cases}$$
A homothety $x\rightarrow\lambda x$, $\lambda>0$, with the normal field $N\circ\lambda^{-1}$ on the image (for $X$: $\lambda X$ with $N$), is biholomorphic, does not change $g$, and multiplies $dh$ by $\lambda$.
\end{enumerate}
\end{lem}

\begin{proof}
All three follow by a direct calculation from Definition~\ref{defn:weierstrass}. Item (1) is the inverse of the stereographic projection from $e_3$. Item (2) follows from the orientation in the definition of the complex structure (replacing $N$ with $-N$ reverses the orientation, so $*$ becomes $-*$) and the definition of $dh$. Item (3) follows since $R$ preserves the cross product and is an isometry, hence biholomorphic for the complex structures of $(M,N)$ and of $(R(M),RN\circ R^{-1})$, and from the definition of $dh$.
\end{proof}

\subsection{Weierstrass functions of the rhombic lattice}\label{subsec:lattice}

\begin{defprop}\label{defprop:lattice}
For $t>0$ let $\tau=1+it$, $\Lambda_t=2\mathbb Z+\tau\mathbb Z$ and $\mathbb T_t=\mathbb C/\Lambda_t$, and let $\wp_t$, $\zeta_t$, $\sigma_t$ be the Weierstrass functions of $\Lambda_t$ defined by the series and the product of \cite[23.2.4--23.2.6]{OOL+26}. Let
$$\eta(t)=\zeta_t(1),\quad e(t)=\wp_t(1),\quad \nu(t)=\frac\pi t-\eta(t),\quad F(t)=\eta(t)+e(t),\quad\text{and}\quad G(t,a)=\wp_t(a)-\nu(t)$$
for $a\in\mathbb C\backslash\Lambda_t$. Then:
\begin{enumerate}
\setcounter{enumi}{-1}
\item We have $\zeta_t'=-\wp_t$ and $\sigma_t'/\sigma_t=\zeta_t$. As $z\rightarrow0$, $\zeta_t(z)=z^{-1}+O(z^3)$ and $\sigma_t(z)=z+O(z^5)$. The function $\wp_t$ is elliptic for $\Lambda_t$, the poles of $\wp_t$ are the points of $\Lambda_t$, of order $2$ with residue $0$, and $\sigma_t$ is holomorphic on $\mathbb C$ with simple zeros exactly at the points of $\Lambda_t$.
\item $\overline{\Lambda_t}=\Lambda_t$. Hence $\wp_t(\overline z)=\overline{\wp_t(z)}$, $\zeta_t(\overline z)=\overline{\zeta_t(z)}$, and $\sigma_t(\overline z)=\overline{\sigma_t(z)}$, the numbers $\eta(t)$, $e(t)$, $\nu(t)$, and $F(t)$ are real, and $G(t,a)\in\mathbb R$ for real $a\notin\Lambda_t$. The function $\wp_t$ is even, and $\zeta_t$ and $\sigma_t$ are odd.
\item For $\omega\in\Lambda_t$ the number $\widehat\eta_\omega=\zeta_t(z+\omega)-\zeta_t(z)$ does not depend on $z\in\mathbb C\backslash\Lambda_t$, the map $\omega\rightarrow\widehat\eta_\omega$ is additive, and
$$\widehat\eta_2=2\eta(t),\qquad\widehat\eta_\tau=\eta(t)\tau-\pi i,\qquad\text{and}\qquad\widehat\eta_{2it}=2i\big(t\eta(t)-\pi\big).$$
\item For $\omega\in\Lambda_t$ and $z\in\mathbb C$,
$$\sigma_t(z+\omega)=\pm\exp\{\widehat\eta_\omega(z+\omega/2)\}\sigma_t(z),$$
with the sign $+$ if $\omega\in2\Lambda_t$ and the sign $-$ if $\omega\in\Lambda_t\backslash2\Lambda_t$. In particular $\sigma_t(z+2)=-e^{2\eta(t)(z+1)}\sigma_t(z)$.
\item For $z,a\in\mathbb C\backslash\Lambda_t$,
$$\wp_t(z)-\wp_t(a)=-\frac{\sigma_t(z-a)\sigma_t(z+a)}{\sigma_t(z)^2\sigma_t(a)^2}.$$
\end{enumerate}
\end{defprop}

\begin{proof}
(0) We use \cite[\S23.2(i)]{OOL+26} with half-periods $1$ and $\tau/2$, whose lattice is $2\mathbb Z+\tau\mathbb Z=\Lambda_t$ since $\Ima(\tau/2)>0$. The properties in (0), and the parity of $\wp_t$, $\zeta_t$, and $\sigma_t$, follow from \cite[23.2.4--23.2.6 and the text after them]{OOL+26} by termwise differentiation. For $j,k\in\mathbb Z$ we have $\Ima(2j+k\tau)=kt$ and $2j\neq1$, so $1\notin\Lambda_t$ and $\eta(t)$ and $e(t)$ are defined.

(1) Since $\overline\tau=2-\tau$,
$$\overline{2j+k\tau}=2(j+k)-k\tau\qquad\text{for }j,k\in\mathbb Z,$$
so $\overline{\Lambda_t}=\Lambda_t$, and $w\rightarrow\overline w$ is a bijection of $\Lambda_t\backslash\{0\}$ onto itself. Taking complex conjugates of the series \cite[23.2.4, 23.2.5]{OOL+26} and of the product \cite[23.2.6]{OOL+26} at $\overline z$ only rearranges the terms, and the series and the product converge absolutely. Hence $\wp_t(\overline z)=\overline{\wp_t(z)}$, $\zeta_t(\overline z)=\overline{\zeta_t(z)}$, and $\sigma_t(\overline z)=\overline{\sigma_t(z)}$. At the real point $1$ the three identities imply $\eta(t),e(t)\in\mathbb R$, hence $\nu(t),F(t)\in\mathbb R$. At a real point $a\notin\Lambda_t$ the first identity implies $\wp_t(a)\in\mathbb R$, hence $G(t,a)\in\mathbb R$. The parity of $\wp_t$, $\zeta_t$, and $\sigma_t$ was cited above.

(2) Let $\omega\in\Lambda_t$. Since $\wp_t$ is $\Lambda_t$-periodic,
$$\frac{d}{dz}\big(\zeta_t(z+\omega)-\zeta_t(z)\big)=-\wp_t(z+\omega)+\wp_t(z)=0,$$
so $\zeta_t(z+\omega)-\zeta_t(z)$ is constant on the connected open set $\mathbb C\backslash\Lambda_t$. For $\omega,\omega'\in\Lambda_t$,
$$\zeta_t(z+\omega+\omega')-\zeta_t(z)=\big(\zeta_t(z+\omega+\omega')-\zeta_t(z+\omega)\big)+\big(\zeta_t(z+\omega)-\zeta_t(z)\big)=\widehat\eta_{\omega'}+\widehat\eta_\omega,$$
so $\omega\rightarrow\widehat\eta_\omega$ is additive. By \cite[23.2.11, 23.2.12]{OOL+26},
$$\widehat\eta_2=2\zeta_t(1)=2\eta(t)\qquad\text{and}\qquad\widehat\eta_\tau=2\zeta_t(\tau/2).$$
The Legendre relation \cite[23.2.14]{OOL+26} reads
$$\eta(t)\frac\tau2-\zeta_t\Big(\frac\tau2\Big)=\frac{\pi i}2,$$
so $\widehat\eta_\tau=\eta(t)\tau-\pi i$. Since $2it=2\tau-2$, additivity implies
$$\widehat\eta_{2it}=2\widehat\eta_\tau-\widehat\eta_2=2\eta(t)(\tau-1)-2\pi i=2i\big(t\eta(t)-\pi\big).$$

(3) Let $\omega\in\Lambda_t$, and write $\omega=2m+n\tau$ with $m,n\in\mathbb Z$. The pair $(m,n)$ is unique, since $2$ and $\tau$ are $\mathbb R$-linearly independent. By \cite[23.2.17]{OOL+26},
$$\sigma_t(z+\omega)=(-1)^{m+n+mn}\exp\big\{\big(2m\eta(t)+2n\zeta_t(\tau/2)\big)(z+\omega/2)\big\}\sigma_t(z),$$
and, by (2),
$$2m\eta(t)+2n\zeta_t(\tau/2)=m\widehat\eta_2+n\widehat\eta_\tau=\widehat\eta_\omega.$$
Since $m+n+mn=(m+1)(n+1)-1$, we have $(-1)^{m+n+mn}=1$ if and only if $m$ and $n$ are both even, that is, if and only if $\omega\in4\mathbb Z+2\tau\mathbb Z=2\Lambda_t$. For $\omega=2$ we have $m=1$, $n=0$, the sign $-1$, and $\widehat\eta_2(z+1)=2\eta(t)(z+1)$, which is the last formula of (3).

(4) By \cite[23.10.3]{OOL+26} with $u=z$ and $v=a$,
$$\frac{\sigma_t(z+a)\sigma_t(z-a)}{\sigma_t(z)^2\sigma_t(a)^2}=\wp_t(a)-\wp_t(z).$$
The proposition follows.
\end{proof}

Since $\tau+\overline\tau=2$, $\Lambda_t=\mathbb Z\tau+\mathbb Z\overline\tau$ with $|\tau|=|\overline\tau|$, so $\Lambda_t$ is a rhombic lattice and $\mathbb T_t$ a rhombic torus. For a closed curve $\gamma:[0,1]\rightarrow\mathbb T_t$ and a lift $\widetilde\gamma:[0,1]\rightarrow\mathbb C$ of $\gamma$, the element $\widetilde\gamma(1)-\widetilde\gamma(0)\in\Lambda_t$ does not depend on the lift, and we identify $\mathrm H_1(\mathbb T_t;\mathbb Z)$ with $\Lambda_t$ by $[\gamma]\rightarrow\widetilde\gamma(1)-\widetilde\gamma(0)$.

\begin{lem}\label{lem:lattice-real}
Let $t>0$. Then:
\begin{enumerate}
\item We have
$$\Lambda_t\cap\mathbb R=2\mathbb Z,\qquad\Lambda_t\cap i\mathbb R=2it\mathbb Z,\qquad\{\Ima\omega:\omega\in\Lambda_t\}=t\mathbb Z,\qquad\text{and}\qquad it\equiv1\pmod{\Lambda_t}.$$
The fixed set in $\mathbb T_t$ of the involution $z\rightarrow\overline z$ is the circle $(\mathbb R+\Lambda_t)/\Lambda_t$, the image of $[0,2]$. The fixed set of $z\rightarrow-\overline z$ is the circle $(i\mathbb R+\Lambda_t)/\Lambda_t$, the image of $\{iy:0\leq y\leq2t\}$. Moreover
$$\big((\mathbb R+\Lambda_t)/\Lambda_t\big)\cap\big((i\mathbb R+\Lambda_t)/\Lambda_t\big)=\{0+\Lambda_t,\ 1+\Lambda_t\}.$$
\item Let $\gamma$ be a closed curve in $\mathbb T_t\backslash\{0\}$ with homology class $\omega\in\mathrm H_1(\mathbb T_t;\mathbb Z)=\Lambda_t$. Then $\int_\gamma\wp_t(z)dz=-\widehat\eta_\omega$. In particular $\int_\gamma(\wp_t(z)-\nu(t))dz$ equals $-2\pi/t$, $-\pi/t$, or $0$ if $\omega=2$, $\omega=\tau$, or $\omega=2it$, respectively.
\item The maps $(t,z)\rightarrow\wp_t(z)$ and $(t,z)\rightarrow\zeta_t(z)$ are real-analytic on the open set
$$\{(t,z):t>0,\ z\in\mathbb C\backslash\Lambda_t\},$$
the map $(t,z)\rightarrow\sigma_t(z)$ is real-analytic on $(0,+\infty)\times\mathbb C$, and the three maps are holomorphic in $z$. Hence $\eta$, $e$, $\nu$, and $F$ are real-analytic on $(0,+\infty)$, and $G$ is real-analytic on $(0,+\infty)\times(0,1)$.
\end{enumerate}
\end{lem}

\begin{proof}
(1) For $j,k\in\mathbb Z$,
$$2j+k\tau=(2j+k)+ikt.$$
Thus $2j+k\tau$ is real if and only if $k=0$, and purely imaginary if and only if $k=-2j$, in which case it equals $-2ijt$. Hence $\Lambda_t\cap\mathbb R=2\mathbb Z$, $\Lambda_t\cap i\mathbb R=2it\mathbb Z$, and $\{\Ima\omega:\omega\in\Lambda_t\}=t\mathbb Z$. Moreover $it-1=\tau-2\in\Lambda_t$.

By Definition-Proposition~\ref{defprop:lattice}(1), $\overline{\Lambda_t}=\Lambda_t$, so $z\rightarrow\overline z$ and $z\rightarrow-\overline z$ induce involutions of $\mathbb T_t$. Let $z=x+iy$ with $x,y\in\mathbb R$. The class of $z$ is fixed by $z\rightarrow\overline z$ if and only if $\overline z-z=-2iy\in\Lambda_t\cap i\mathbb R=2it\mathbb Z$, that is, $y\in t\mathbb Z$. For $k\in\mathbb Z$ the line $\{\Ima z=kt\}$ equals $k\tau+\mathbb R$, so the fixed set is $(\mathbb R+\Lambda_t)/\Lambda_t$. Since $\Lambda_t\cap\mathbb R=2\mathbb Z$, the map $\mathbb R/2\mathbb Z\rightarrow\mathbb T_t$ is injective, so $(\mathbb R+\Lambda_t)/\Lambda_t$ is a circle, the image of $[0,2]$. The class of $z$ is fixed by $z\rightarrow-\overline z$ if and only if $-\overline z-z=-2x\in\Lambda_t\cap\mathbb R=2\mathbb Z$, that is, $x\in\mathbb Z$. For $k\in\mathbb Z$ and $y\in\mathbb R$,
$$k+iy=k\tau+i(y-kt),$$
so the fixed set is $(i\mathbb R+\Lambda_t)/\Lambda_t$. Since $\Lambda_t\cap i\mathbb R=2it\mathbb Z$, the map $i\mathbb R/2it\mathbb Z\rightarrow\mathbb T_t$ is injective, so $(i\mathbb R+\Lambda_t)/\Lambda_t$ is a circle, the image of $\{iy:0\leq y\leq2t\}$.

Let $x\in\mathbb R$ and $y\in\mathbb R$ with $x-iy\in\Lambda_t$, say $x-iy=(2j+k)+ikt$. Then $x=2j+k\in\mathbb Z$, so $x+\Lambda_t\in\{0+\Lambda_t,1+\Lambda_t\}$ because $2\mathbb Z\subset\Lambda_t$. Conversely $0\in\mathbb R\cap i\mathbb R$, and $1\in\mathbb R$ with $1\equiv it\pmod{\Lambda_t}$. The last sentence of (1) follows.

(2) Since $\wp_t$ is $\Lambda_t$-periodic, $\wp_t(z)dz$ is a holomorphic $1$-form on $\mathbb T_t\backslash\{0\}$. Let $\widetilde\gamma:[0,1]\rightarrow\mathbb C\backslash\Lambda_t$ be a lift of $\gamma$. Under the identification $\mathrm H_1(\mathbb T_t;\mathbb Z)=\Lambda_t$ we have $\widetilde\gamma(1)=\widetilde\gamma(0)+\omega$. Since $-\zeta_t$ is a primitive of $\wp_t$ on $\mathbb C\backslash\Lambda_t$,
$$\int_\gamma\wp_t(z)dz=\int_{\widetilde\gamma}\wp_t(z)dz=\zeta_t(\widetilde\gamma(0))-\zeta_t(\widetilde\gamma(0)+\omega)=-\widehat\eta_\omega,\qquad\int_\gamma dz=\omega.$$
Thus
$$\int_\gamma(\wp_t(z)-\nu(t))dz=-\widehat\eta_\omega-\nu(t)\omega,$$
where $\nu(t)=\pi/t-\eta(t)$. By Definition-Proposition~\ref{defprop:lattice}(2),
\begin{align*}
-\widehat\eta_2-2\nu(t)&=-2\eta(t)-\frac{2\pi}t+2\eta(t)=-\frac{2\pi}t,\\
-\widehat\eta_\tau-\tau\nu(t)&=-\eta(t)\tau+\pi i-\frac\pi t-\pi i+\eta(t)\tau=-\frac\pi t,\quad\text{and}\\
-\widehat\eta_{2it}-2it\nu(t)&=-2it\eta(t)+2\pi i-2\pi i+2it\eta(t)=0.
\end{align*}

(3) The series \cite[23.2.4, 23.2.5]{OOL+26} and the product \cite[23.2.6]{OOL+26} for the lattice $\Lambda(u)=2\mathbb Z+(1+iu)\mathbb Z$, $\operatorname{Re}u>0$, converge locally uniformly in $(u,z)$ on $\{(u,z):\operatorname{Re}u>0,\ z\notin\Lambda(u)\}$ and on $\{\operatorname{Re}u>0\}\times\mathbb C$, respectively, so $\wp_t(z)$, $\zeta_t(z)$, and $\sigma_t(z)$ are the restrictions to $u=t$ of holomorphic functions of $(u,z)$, hence real-analytic in $(t,z)$ and holomorphic in $z$. Since $(0,1]\cap\Lambda_t=\emptyset$ by (1), $\eta$, $e$, $\nu$, $F$, and $G$ are real-analytic.
\end{proof}

\begin{lem}\label{lem:wp-real}
Let $t>0$. Then:
\begin{enumerate}
\item The zeros of $\wp_t'$ in $\mathbb T_t$ are exactly the classes of the points $1$, $\tau/2$, and $1+\tau/2$, and each of them is a simple zero.
\item The function $\wp_t$ is real on $\mathbb R\backslash2\mathbb Z$, and
$$\wp_t'(x)<0\quad\text{for }0<x<1,\qquad\lim_{x\rightarrow0^+}\wp_t(x)=+\infty,$$
$$\wp_t(2-x)=\wp_t(x)\quad\text{for }x\in\mathbb R\backslash2\mathbb Z,\qquad\text{and}\qquad\wp_t(1)=e(t).$$
Hence $\wp_t$ maps $(0,1]$ bijectively and strictly decreasingly onto $[e(t),+\infty)$.
\item The function $y\rightarrow\wp_t(iy)$ is real on $\mathbb R\backslash2t\mathbb Z$ and strictly increasing on $(0,t]$, and
$$\lim_{y\rightarrow0^+}\wp_t(iy)=-\infty,\qquad\wp_t(it)=e(t),\qquad\text{and}\qquad\wp_t(i(2t-y))=\wp_t(iy).$$
Hence $\wp_t(iy)\leq e(t)$ for any $y\in\mathbb R\backslash2t\mathbb Z$, with equality exactly for $y\in t+2t\mathbb Z$.
\item Let $\lambda_0\in\mathbb R$, and count the solutions $z\in\mathbb T_t$ of $\wp_t(z)=\lambda_0$ with multiplicity. If $\lambda_0>e(t)$, they are $\pm a$, both simple, with $a\in(0,1)$ and $\wp_t(a)=\lambda_0$. If $\lambda_0=e(t)$, the only solution is $1$, of multiplicity $2$. If $\lambda_0<e(t)$, they are $\pm iy$, both simple, with $y\in(0,t)$ and $\wp_t(iy)=\lambda_0$.
\end{enumerate}
\end{lem}

\begin{proof}
(1) By Definition-Proposition~\ref{defprop:lattice}(0), $\wp_t(z)=-\zeta_t'(z)=z^{-2}+O(z^2)$ as $z\rightarrow0$, so $\wp_t'$ has a single pole in $\mathbb T_t$, of order $3$, and the zeros of $\wp_t'$ in $\mathbb T_t$ are the classes of the $3$ non-zero half-periods $1$, $\tau/2$, $1+\tau/2$ of $\Lambda_t=2\mathbb Z+\tau\mathbb Z$, each simple \cite[23.2.10]{OOL+26}, where $1+\tau/2\equiv-1-\tau/2\pmod{\Lambda_t}$.

(2) By Definition-Proposition~\ref{defprop:lattice}(1), $\wp_t(\overline z)=\overline{\wp_t(z)}$, and $\mathbb R\cap\Lambda_t=2\mathbb Z$ by Lemma~\ref{lem:lattice-real}(1). Hence $\wp_t$ and $\wp_t'=\frac{d}{dx}\wp_t$ are real on $\mathbb R\backslash2\mathbb Z$. For $x\in\mathbb R$, $\Ima(x-\tau/2)=\Ima(x-1-\tau/2)=-t/2\notin t\mathbb Z$, so by Lemma~\ref{lem:lattice-real}(1) $x\not\equiv\tau/2$ and $x\not\equiv1+\tau/2\pmod{\Lambda_t}$. Moreover $x\equiv1$ if and only if $x\in1+2\mathbb Z$. By (1), $\wp_t'$ has no zero on $(0,1)$. Being continuous and real on $(0,1)$, $\wp_t'$ has constant sign on $(0,1)$. As $x\rightarrow0^+$, $\wp_t(x)=x^{-2}+O(x^2)\rightarrow+\infty$ and $\wp_t'(x)=-2x^{-3}+O(x)<0$, so $\wp_t'<0$ on $(0,1)$. By periodicity and evenness, $\wp_t(2-x)=\wp_t(-x)=\wp_t(x)$, and $\wp_t(1)=e(t)$ by definition. A continuous strictly decreasing function on $(0,1]$ with limit $+\infty$ at $0$ and value $e(t)$ at $1$ maps $(0,1]$ bijectively onto $[e(t),+\infty)$.

(3) Let $y\in\mathbb R\backslash2t\mathbb Z$, so that $iy\notin\Lambda_t$ by Lemma~\ref{lem:lattice-real}(1). By Definition-Proposition~\ref{defprop:lattice}(1) and evenness,
$$\overline{\wp_t(iy)}=\wp_t(-iy)=\wp_t(iy),$$
so $\wp_t(iy)\in\mathbb R$, and $\frac{d}{dy}\wp_t(iy)=i\wp_t'(iy)\in\mathbb R$. The real parts of $iy-\tau/2$ and $iy-1-\tau/2$ are $-\tfrac12$ and $-\tfrac32$, which are not integers, while the real parts of points of $\Lambda_t$ are integers. So $iy\not\equiv\tau/2$ and $iy\not\equiv1+\tau/2\pmod{\Lambda_t}$. Moreover $iy-1=(2j+k)+ikt$ for some $j,k\in\mathbb Z$ if and only if $k=-1-2j$ and $y=kt$, so $iy\equiv1$ if and only if $y\in t+2t\mathbb Z$. By (1), $\frac{d}{dy}\wp_t(iy)$ has no zero on $(0,t)$, so it has constant sign there. As $y\rightarrow0^+$,
$$\wp_t(iy)=(iy)^{-2}+O(y^2)=-y^{-2}+O(y^2)\rightarrow-\infty,$$
so the sign is positive, since a decreasing function on $(0,t)$ cannot tend to $-\infty$ as $y\rightarrow0^+$, and $y\rightarrow\wp_t(iy)$ is strictly increasing on $(0,t]$. Since $it\equiv1$ (Lemma~\ref{lem:lattice-real}(1)), $\wp_t(it)=e(t)$. Since $2it\in\Lambda_t$ and $\wp_t$ is even, $\wp_t(i(2t-y))=\wp_t(-iy)=\wp_t(iy)$. Hence, for $y\in(0,2t)$, $\wp_t(iy)\leq e(t)$ with equality exactly for $y=t$. Since $y\rightarrow\wp_t(iy)$ has period $2t$, the last sentence of (3) follows.

(4) Since $\wp_t$ has exactly one pole in $\mathbb T_t$, of order $2$, it takes each value $\lambda_0\in\mathbb C$ exactly twice in $\mathbb T_t$, counted with multiplicity. Let $\lambda_0>e(t)$. By (2) there exists a unique $a\in(0,1)$ with $\wp_t(a)=\lambda_0$, and $\wp_t(-a)=\lambda_0$. Since $2a\in(0,2)$ and $\Lambda_t\cap\mathbb R=2\mathbb Z$, $a\not\equiv-a\pmod{\Lambda_t}$. So the solutions are $a$ and $-a$, both simple. Let $\lambda_0=e(t)$. Then $\wp_t(1)=e(t)$ and $\wp_t'(1)=0$ by (1), so $1$ is a solution of multiplicity $\geq2$, hence of multiplicity $2$, and there does not exist another solution. Let $\lambda_0<e(t)$. By (3), $y\rightarrow\wp_t(iy)$ maps $(0,t)$ continuously and strictly increasingly onto $(-\infty,e(t))$, so there exists a unique $y\in(0,t)$ with $\wp_t(iy)=\lambda_0$, and $\wp_t(-iy)=\lambda_0$. Since $2iy\notin2it\mathbb Z=\Lambda_t\cap i\mathbb R$ for $0<y<t$, $iy\not\equiv-iy\pmod{\Lambda_t}$. So the solutions are $iy$ and $-iy$, both simple.
\end{proof}

\subsection{Ends of properly embedded minimal surfaces}\label{subsec:ends}

\begin{consthm}[{cf.~\cite[Theorem~1.1, Corollaries~1.2 and~1.3]{BB11a}}]\label{consthm:bb}
Let $M\subset\mathbb R^3$ be a connected, properly embedded minimal surface homeomorphic to a torus with one point removed, and let $N$ be a unit normal field of $M$. Then:
\begin{enumerate}
\item $M$ is not contained in any plane, so for any rotation $R$ of $\mathbb R^3$ the coordinate $x_3$ is not constant on $R(M)$ and the Weierstrass data of $R(M)$ with the unit normal field $RN\circ R^{-1}$ are defined (Definition~\ref{defn:weierstrass}).
\item With the complex structure of $(M,N)$, the surface $M$ is biholomorphic to $\overline M\backslash\{E\}$ for a compact Riemann surface $\overline M$ of genus $1$ and a point $E\in\overline M$, and we identify $M$ with $\overline M\backslash\{E\}$.
\item There exist a rotation $U$ of $\mathbb R^3$ and a real number $\alpha'$ such that the $1$-forms $U^*dh'$ and $U^*\Omega'$ on $M$ extend to meromorphic $1$-forms on $\overline M$, each with a pole of order exactly $2$ at $E$, and $U^*\Omega'-i\alpha'U^*dh'$ is holomorphic at $E$, where $g'$, $dh'$ are the Weierstrass data of $M'=U(M)$ with the unit normal field $N'=UN\circ U^{-1}$, and $\Omega'=dg'/g'$.
\item There exists a helicoid $\widehat H$ with $\operatorname{dist}(x,\widehat H)\rightarrow0$ as $|x|\rightarrow+\infty$, $x\in M$.
\end{enumerate}
\end{consthm}

\begin{proof}
(1) Since $M$ is properly embedded, $M$ is closed in $\mathbb R^3$. Suppose that $M\subset P$ for a plane $P$. Then $M$ is a $2$-dimensional submanifold of $P$, hence open in $P$, and closed in $P$. Since $P$ is connected, $M=P$, which is impossible, since $P$ is simply connected while $\mathrm H_1(M;\mathbb Z)\cong\mathbb Z^2$. If $x_3$ were constant on $R(M)$ for a rotation $R$, then $M$ would be contained in the plane $R^{-1}(\{x_3=c\})$ for some $c\in\mathbb R$. So the Weierstrass data of $R(M)$ with $RN\circ R^{-1}$ are defined.

(2) Since $M$ is closed in $\mathbb R^3$, it is complete, so by (1) $M$ is a non-flat element of the space $\mathcal E(1)$ of complete embedded minimal surfaces in $\mathbb R^3$ with finite topology and one end \cite[p.~353]{BB11a}. \cite{BB11a} does not specify the unit normal field. By Lemma~\ref{lem:weierstrass}(2), replacing $N$ with $-N$ replaces the complex structure with the conjugate complex structure and, for any rotation $U$, $dh'$, $\Omega'$ with $\overline{dh'}$, $-\overline{\Omega'}$, hence $\Omega'-i\alpha'dh'$ with $-\overline{(\Omega'-i\alpha'dh')}$ for real $\alpha'$, and complex conjugation preserves holomorphy and the order of poles. So we may use the unit normal field $N$ in \cite{BB11a}. By \cite[Theorem~1.1]{BB11a}, $M$, with the complex structure of $(M,N)$, is biholomorphic to $\overline M\backslash\{E\}$ for a compact Riemann surface $\overline M$ and a point $E\in\overline M$. Since $\overline M\backslash\{E\}$ is homeomorphic to a torus with one point removed and $\overline M$ is the one-point compactification of $\overline M\backslash\{E\}$, $\overline M$ is homeomorphic to a torus, so the genus of $\overline M$ is $1$.

(3) By Lemma~\ref{lem:weierstrass}(3), for any rotation $U$ the map $U:M\rightarrow M'=U(M)$ is biholomorphic for the complex structures of $(M,N)$ and $(M',N')$, so $U^*dh'$ and $U^*\Omega'$ are the height differential and the form $dg/g$ of the surface $M'$, viewed on the Riemann surface $M=\overline M\backslash\{E\}$. By \cite[Theorem~1.1]{BB11a} there exists a rotation $U$ such that $U^*dh'$ and $U^*\Omega'$ extend meromorphically over $E$, each with a pole of order $2$. By \cite[Corollary~1.2]{BB11a}, there exists $\alpha'\in\mathbb R$ such that $U^*\Omega'-i\alpha'U^*dh'$ is holomorphic at $E$.

(4) By \cite[Corollary~1.3]{BB11a}, $M$ is C$^0$-asymptotic to a helicoid $\widehat H$ in the sense of \cite[p.~356]{BB11a}: there exists a neighborhood $\Gamma\subset M$ of the puncture $E$ such that for any $\epsilon>0$ there exists $R_\epsilon>0$ for which the Hausdorff distance between $\Gamma\backslash\mathbb B_{R_\epsilon}$ and $\widehat H\backslash\mathbb B_{R_\epsilon}$ is $<\epsilon$, where, for $R>0$, $\mathbb B_R=\{x\in\mathbb R^3:|x|<R\}$ and $\overline{\mathbb B}_R=\{x\in\mathbb R^3:|x|\leq R\}$. A helicoid in \cite{BB11a} is a set $U_1(H_p)$ for a Euclidean isometry $U_1$ and $p\neq0$, that is, a helicoid in the sense of Definition~\ref{defn:helicoid}. Since $\Gamma\cup\{E\}$ is a neighborhood of $E$ in $\overline M$, the closure of $M\backslash\Gamma$ in $\overline M$ does not contain $E$, hence it is a compact subset of $M$, and $M\backslash\Gamma\subset\mathbb B_{R_0}$ for some $R_0>0$. Let $\epsilon>0$, and let $x\in M$ with $|x|\geq\max(R_0,R_\epsilon)$. Then $x\in\Gamma\backslash\mathbb B_{R_\epsilon}$, so
$$\operatorname{dist}(x,\widehat H)\leq\operatorname{dist}(x,\widehat H\backslash\mathbb B_{R_\epsilon})<\epsilon.$$
The theorem follows.
\end{proof}

\section{The class \texorpdfstring{$\mathcal C$}{C} and standard position}\label{sec:class}

In this section we define the class $\mathcal C$ and prove Proposition~\ref{prop:standard}: a similarity maps any $M\in\mathcal C$ onto a surface of $\mathcal C$ in standard position (Definition~\ref{defn:standard}) with pitch $1$.

\subsection{Graph ends and the class \texorpdfstring{$\mathcal C$}{C}}\label{subsec:graph-ends}

\begin{defn}\label{defn:graph-end}
Let $M\subset\mathbb R^3$, with the subspace topology, and let $p\in\mathbb R\backslash\{0\}$. We say that $M$ has a \emph{$C^1$ graph end} over $H_p$ if there exist a compact set $K\subset M$, an open set $W\subset\mathbb R^2$ with compact complement $\mathbb R^2\backslash W$, and a function $u\in C^1(W)$ such that the map
$$\Xi:W\rightarrow\mathbb R^3,\qquad \Xi(b)=H_p(b)+u(b)N_p(b),$$
is a homeomorphism of $W$ onto $M\backslash K$ and
$$|u(b)|+|\nabla u(b)|\rightarrow0\qquad\text{as }|b|\rightarrow+\infty,\ b\in W,$$
with $|\nabla u|$ as in Definition-Lemma~\ref{deflem:helicoid}(2). For a helicoid $H$, we say that $M$ has a \emph{$C^1$ graph end} over $H$ if there exist a Euclidean isometry $U$ and $p\neq0$ with $H=U(H_p)$ such that $U^{-1}(M)$ has a $C^1$ graph end over $H_p$. For $R>0$ let $W_R=\{b\in\mathbb R^2:|b|>R\}$.
\end{defn}

\begin{lem}\label{lem:graph-end-invariance}
Let $M\subset\mathbb R^3$. Then:
\begin{enumerate}
\item If $M$ has a $C^1$ graph end over a helicoid $H$, then $U'^{-1}(M)$ has a $C^1$ graph end over $H_{p'}$ for any Euclidean isometry $U'$ and any $p'\neq0$ with $H=U'(H_{p'})$.
\item Let $\Theta(x)=\lambda U(x)$ be a similarity, where $\lambda>0$ and $U$ is a Euclidean isometry. If $M$ has a $C^1$ graph end over a helicoid $H$, then $\Theta(M)$ has a $C^1$ graph end over the helicoid $\Theta(H)$, and the axis of $\Theta(H)$ is $\Theta(Z_H)$, where $Z_H$ is the axis of $H$.
\end{enumerate}
\end{lem}

\begin{proof}
We first prove the following claim.

\begin{claim}
Let $V$ be a Euclidean isometry, let $DV\in O(3)$ be the linear part of $V$, so that $V(x)=DVx+V(0)$, and let $p,p'\neq0$ with $V(H_p)=H_{p'}$. Then:
\begin{enumerate}
\item $|p'|=|p|$, and there exist $\epsilon_1,\epsilon_2,\epsilon_3\in\{1,-1\}$ and $\vartheta_1\in\mathbb R$ such that the map $\iota_V:\mathbb R^2\rightarrow\mathbb R^2$ defined by
$$\iota_V(r,\theta)=(\epsilon_1r,\epsilon_2\theta+\vartheta_1)$$
satisfies
$$V\circ H_p=H_{p'}\circ\iota_V\qquad\text{and}\qquad DV\circ N_p=\epsilon_3N_{p'}\circ\iota_V\qquad\text{on }\mathbb R^2.$$
Moreover $\iota_V$ is an isometry from $(\mathbb R^2,dr^2+(r^2+p^2)d\theta^2)$ onto $(\mathbb R^2,dr^2+(r^2+p'^2)d\theta^2)$.
\item Let $M_1\subset\mathbb R^3$, let $K_1$, $W_1$, $u_1$ be as in Definition~\ref{defn:graph-end} for $M_1$ and $H_p$, let $\iota_V$ and $\epsilon_3$ be as in (1), and let $u_1'=\epsilon_3u_1\circ\iota_V^{-1}$. Then $V(K_1)$, $\iota_V(W_1)$, $u_1'$ are as in Definition~\ref{defn:graph-end} for $V(M_1)$ and $H_{p'}$, and $|\nabla u_1'|\circ\iota_V=|\nabla u_1|$ for the gradients in the induced metrics of $H_{p'}$ and $H_p$.
\end{enumerate}
\end{claim}

\begin{proof}
(1) By Definition-Lemma~\ref{deflem:axis}, $V$ maps the $x_3$-axis onto the $x_3$-axis. Thus $DVe_3=\epsilon e_3$ for some $\epsilon\in\{1,-1\}$, $DV$ maps the plane $\{x_3=0\}$ onto itself, and $V(0)$ is a point of the $x_3$-axis. Hence there exist $A\in O(2)$ and $z_V\in\mathbb R$ with
$$V(x)=\big(A(x_1,x_2),\ \epsilon x_3+z_V\big)\qquad\text{for any }x\in\mathbb R^3.$$
Let $\epsilon_A=\det A\in\{1,-1\}$. There exists $\vartheta_A\in\mathbb R$ with $A(\cos\theta,\sin\theta)=(\cos\psi,\sin\psi)$ for any $\theta\in\mathbb R$, where $\psi=\epsilon_A\theta+\vartheta_A$. Then
$$V(H_p(r,\theta))=\big(r\cos\psi,\ r\sin\psi,\ \epsilon p\theta+z_V\big).$$
Since $V(H_p(r,\theta))\in H_{p'}$, for $r\neq0$ by the equation of $H_{p'}$ in Definition-Lemma~\ref{deflem:helicoid}(1),
$$r\sin\big((\epsilon p\theta+z_V)/p'-\psi\big)=0,$$
that is,
$$\frac{\epsilon p\theta+z_V}{p'}-(\epsilon_A\theta+\vartheta_A)\in\pi\mathbb Z\qquad\text{for any }\theta\in\mathbb R.$$
A continuous function of $\theta$ with values in $\pi\mathbb Z$ is constant. Thus $\epsilon p/p'=\epsilon_A$, and $z_V/p'-\vartheta_A=k\pi$ for some $k\in\mathbb Z$. Hence $p'=\epsilon\epsilon_Ap$ and $|p'|=|p|$. Let $\theta'=\epsilon_A\theta+\vartheta_A+k\pi$. Then $p'\theta'=\epsilon p\theta+z_V$ and $(\cos\psi,\sin\psi)=(-1)^k(\cos\theta',\sin\theta')$, so for any $(r,\theta)\in\mathbb R^2$,
$$V(H_p(r,\theta))=\big((-1)^kr\cos\theta',\ (-1)^kr\sin\theta',\ p'\theta'\big)=H_{p'}\big((-1)^kr,\theta'\big).$$
Thus $V\circ H_p=H_{p'}\circ\iota_V$ with $\epsilon_1=(-1)^k$, $\epsilon_2=\epsilon_A$, and $\vartheta_1=\vartheta_A+k\pi$. Since $V$ is an isometry of $\mathbb R^3$, $\iota_V$ pulls back the induced metric $dr^2+(r^2+p'^2)d\theta^2$ of $H_{p'}$ (Definition-Lemma~\ref{deflem:helicoid}(2)) to the induced metric $dr^2+(r^2+p^2)d\theta^2$ of $H_p$. Differentiating $V\circ H_p=H_{p'}\circ\iota_V$, we see that $DV$ maps $T_{H_p(b)}H_p$ onto $T_{H_{p'}(\iota_V(b))}H_{p'}$ for any $b\in\mathbb R^2$, so $DVN_p(b)=\pm N_{p'}(\iota_V(b))$. The sign is a continuous function of $b\in\mathbb R^2$, hence a constant $\epsilon_3$.

(2) Let $\Xi_1(b)=H_p(b)+u_1(b)N_p(b)$ for $b\in W_1$. By (1), for any $b\in W_1$,
$$V\big(H_p(b)+u_1(b)N_p(b)\big)=H_{p'}(\iota_V(b))+\epsilon_3u_1(b)N_{p'}(\iota_V(b)).$$
Let $W_1'=\iota_V(W_1)$ and $\Xi_1'(b')=H_{p'}(b')+u_1'(b')N_{p'}(b')$ for $b'\in W_1'$. Then $\Xi_1'=V\circ\Xi_1\circ\iota_V^{-1}$ is a homeomorphism of $W_1'$ onto $V(M_1\backslash K_1)=V(M_1)\backslash V(K_1)$, and $V(K_1)$ is compact. Since $\iota_V$ is an affine bijection of $\mathbb R^2$, $W_1'$ is open, the complement $\iota_V(\mathbb R^2\backslash W_1)$ of $W_1'$ is compact, and $u_1'\in C^1(W_1')$. Since $|\iota_V(b)-\iota_V(0)|=|b|$, we have $|\iota_V(b)|\rightarrow+\infty$ if and only if $|b|\rightarrow+\infty$. Since $\iota_V$ is an isometry of the induced metrics and $u_1'\circ\iota_V=\epsilon_3u_1$,
$$|u_1'|\circ\iota_V=|u_1|\qquad\text{and}\qquad|\nabla u_1'|\circ\iota_V=|\nabla u_1|.$$
Thus $|u_1'(b')|+|\nabla u_1'(b')|\rightarrow0$ as $|b'|\rightarrow+\infty$, $b'\in W_1'$, and the claim follows.
\end{proof}

(1) Let $U$ and $p$ be as in Definition~\ref{defn:graph-end} for $M$ and $H$, so that $H=U(H_p)$ and $U^{-1}(M)$ has a $C^1$ graph end over $H_p$, and let $H=U'(H_{p'})$. Let $V=U'^{-1}U$. Then $V(H_p)=H_{p'}$ and $U'^{-1}(M)=V(U^{-1}(M))$, so by the claim (2), $U'^{-1}(M)$ has a $C^1$ graph end over $H_{p'}$.

(2) We first consider a homothety. Let $M_1\subset\mathbb R^3$, let $K_1$, $W_1$, $u_1$ be as in Definition~\ref{defn:graph-end} for $M_1$ and $H_p$, let $\Xi_1(b)=H_p(b)+u_1(b)N_p(b)$ for $b\in W_1$, and let $\lambda>0$. By Definition-Lemma~\ref{deflem:helicoid}(3), $\lambda H_p(r,\theta)=H_{\lambda p}(\lambda r,\theta)$, and by the formula for $N_p$ in Definition-Lemma~\ref{deflem:helicoid}(2),
$$N_{\lambda p}(\lambda r,\theta)=\frac{(\lambda p\sin\theta,-\lambda p\cos\theta,\lambda r)}{(\lambda^2r^2+\lambda^2p^2)^{1/2}}=N_p(r,\theta).$$
Let $\iota_\lambda(r,\theta)=(\lambda r,\theta)$ and $u_\lambda=\lambda u_1\circ\iota_\lambda^{-1}$ on $\iota_\lambda(W_1)$. Then for any $b\in W_1$,
$$\lambda\Xi_1(b)=H_{\lambda p}(\iota_\lambda(b))+u_\lambda(\iota_\lambda(b))N_{\lambda p}(\iota_\lambda(b)),$$
and $b'\rightarrow\lambda\Xi_1(\iota_\lambda^{-1}(b'))$ is a homeomorphism of $\iota_\lambda(W_1)$ onto $\lambda M_1\backslash\lambda K_1$. Since
$$u_\lambda(r',\theta)=\lambda u_1(r'/\lambda,\theta),$$
we have $\partial_{r'}u_\lambda=\partial_ru_1$ and $\partial_\theta u_\lambda=\lambda\partial_\theta u_1$ at corresponding points, so at $\iota_\lambda(r,\theta)$,
$$|\nabla u_\lambda|^2=(\partial_ru_1)^2+\frac{\lambda^2(\partial_\theta u_1)^2}{\lambda^2r^2+\lambda^2p^2}=|\nabla u_1|^2(r,\theta),$$
and $|u_\lambda|\circ\iota_\lambda=\lambda|u_1|$. Moreover
$$\min(1,\lambda)|b|\leq|\iota_\lambda(b)|\leq\max(1,\lambda)|b|\qquad\text{for any }b\in\mathbb R^2,$$
and $\iota_\lambda(W_1)$ is open with compact complement $\iota_\lambda(\mathbb R^2\backslash W_1)$. Thus, by the decay condition for $u_1$ and the upper bound $|\iota_\lambda(b)|\leq\max(1,\lambda)|b|$, for $b'\in\iota_\lambda(W_1)$
$$|u_\lambda(b')|+|\nabla u_\lambda(b')|\leq\max(1,\lambda)\big(|u_1|+|\nabla u_1|\big)(\iota_\lambda^{-1}(b'))\rightarrow0\qquad\text{as }|b'|\rightarrow+\infty,$$
and
\begin{equation}\label{eq:graph-end-homothety}
\lambda K_1,\ \iota_\lambda(W_1),\ u_\lambda\ \text{are as in Definition~\ref{defn:graph-end} for }\lambda M_1\text{ and }H_{\lambda p}.
\end{equation}

Now let $M$ have a $C^1$ graph end over $H$, and let $U_0$ and $p$ be as in Definition~\ref{defn:graph-end} for $M$ and $H$, so that $H=U_0(H_p)$ and $U_0^{-1}(M)$ has a $C^1$ graph end over $H_p$. Let $U''(y)=\lambda UU_0(y/\lambda)$, a Euclidean isometry. Then
$$\Theta(H)=\lambda UU_0(H_p)=U''(\lambda H_p)=U''(H_{\lambda p})\qquad\text{and}\qquad U''^{-1}(\Theta(M))=\lambda U_0^{-1}(M).$$
Thus $\Theta(H)$ is a helicoid, and by \eqref{eq:graph-end-homothety} for $M_1=U_0^{-1}(M)$, $\lambda U_0^{-1}(M)$ has a $C^1$ graph end over $H_{\lambda p}$. Hence $\Theta(M)$ has a $C^1$ graph end over $\Theta(H)$. By Definition-Lemma~\ref{deflem:axis}, the axis of $\Theta(H)=U''(H_{\lambda p})$ is
$$U''(x_3\text{-axis})=\lambda UU_0(x_3\text{-axis})=\Theta(Z_H),$$
where $Z_H=U_0(x_3\text{-axis})$ is the axis of $H$. The lemma follows.
\end{proof}

\begin{defn}\label{defn:class}
Let $\mathcal C$ be the class of all subsets $M\subset\mathbb R^3$ with the following properties:
\begin{enumerate}
\item $M$ is a connected, properly embedded minimal surface, that is, a smooth embedded $2$-dimensional submanifold of $\mathbb R^3$ without boundary, closed in $\mathbb R^3$, with mean curvature zero.
\item $M$, with the subspace topology, is homeomorphic to a torus with one point removed.
\item There exist a helicoid $H$ and a straight line $\ell$ such that $M$ has a $C^1$ graph end over $H$ (Definition~\ref{defn:graph-end}), the axis of $H$ is contained in $M$, $\ell\subset M$, and the direction of $\ell$ is orthogonal to the direction of the axis of $H$.
\end{enumerate}
\end{defn}

\begin{lem}\label{lem:class-invariance}
The class $\mathcal C$ is invariant under similarities: if $M\in\mathcal C$, $H$ and $\ell$ are as in Definition~\ref{defn:class}(3), and $\Theta$ is a similarity, then $\Theta(M)\in\mathcal C$, and Definition~\ref{defn:class}(3) holds for $\Theta(M)$ with $\Theta(H)$ and $\Theta(\ell)$.
\end{lem}

\begin{proof}
Write $\Theta(x)=\lambda U(x)$ with $\lambda>0$ and $U$ a Euclidean isometry with linear part $DU\in O(3)$. Since $\Theta$ is a diffeomorphism of $\mathbb R^3$ that maps closed sets onto closed sets, $\Theta(M)$ is a connected smooth embedded surface without boundary, closed in $\mathbb R^3$, and the mean curvature of $\Theta(M)$ at $\Theta(x)$ is $\lambda^{-1}$ times the mean curvature of $M$ at $x$, hence $0$. Since $\Theta|_M$ is a homeomorphism of $M$ onto $\Theta(M)$, Definition~\ref{defn:class}(2) holds for $\Theta(M)$. By Lemma~\ref{lem:graph-end-invariance}(2), $\Theta(M)$ has a $C^1$ graph end over the helicoid $\Theta(H)$, and the axis $\Theta(Z_H)$ of $\Theta(H)$, where $Z_H$ is the axis of $H$, is contained in $\Theta(M)$, since $Z_H\subset M$.

Moreover $\Theta(\ell)\subset\Theta(M)$ is a straight line. Since the linear part $\lambda DU$ of $\Theta$ is $\lambda$ times an orthogonal map, the direction of $\Theta(\ell)$ is orthogonal to the direction of $\Theta(Z_H)$. The lemma follows.
\end{proof}

\begin{lem}\label{lem:graph-end-exterior}
Let $M\subset\mathbb R^3$ be a subset that is homeomorphic, with the subspace topology, to a torus with one point removed. Let $p\neq0$, let $K$, $W$, $u$ be as in Definition~\ref{defn:graph-end} for $M$ and $H_p$, and let $\Xi(b)=H_p(b)+u(b)N_p(b)$ for $b\in W$. Then:
\begin{enumerate}
\item $u$ is bounded on $W$.
\item There exists $R_0>0$ such that for any $R\geq R_0$ we have $W_R\subset W$, the set $K_R=M\backslash\Xi(W_R)$ is compact, and $K_R$, $W_R$, $u|_{W_R}$ are as in Definition~\ref{defn:graph-end} for $M$ and $H_p$. Moreover $\sup_{W_R}|u|\rightarrow0$ as $R\rightarrow+\infty$.
\item For any sequence $b_j\in W$, $|\Xi(b_j)|\rightarrow+\infty$ if and only if $|b_j|\rightarrow+\infty$.
\item $\operatorname{dist}(x,H_p)\rightarrow0$ as $|x|\rightarrow+\infty$, $x\in M$, and $\operatorname{dist}(H_p(b),M)\rightarrow0$ as $|b|\rightarrow+\infty$, $b\in\mathbb R^2$.
\end{enumerate}
\end{lem}

\begin{proof}
By Definition-Lemma~\ref{deflem:helicoid}(1), for any $b\in\mathbb R^2$,
\begin{equation}\label{eq:helicoid-norm}
\min(1,|p|)|b|\leq|H_p(b)|\leq\max(1,|p|)|b|,
\end{equation}
and $|N_p(b)|=1$.

(2) Since $\mathbb R^2\backslash W$ is compact, there exists $R_1>0$ with $\mathbb R^2\backslash W\subset\{b:|b|<R_1\}$. By the decay condition in Definition~\ref{defn:graph-end}, there exists $R_2>0$ with $|u(b)|\leq1$ for any $b\in W$ with $|b|\geq R_2$. Let $R_0=\max(R_1,R_2)$, and fix $R\geq R_0$. Then $W_R\subset W$ and $|u|\leq1$ on $W_R$.

Since $K$ is compact and $M$ is Hausdorff, $M\backslash K$ is open in $M$. Since $\Xi$ is a homeomorphism of $W$ onto $M\backslash K$ and $W_R$ is open and connected, $\Xi(W_R)$ is open in $M$ and connected. By \eqref{eq:helicoid-norm}, for any $b\in W_R$,
\begin{equation}\label{eq:graph-end-lower}
|\Xi(b)|\geq|H_p(b)|-|u(b)|\geq\min(1,|p|)|b|-1.
\end{equation}
In particular $\Xi(W_R)$ is unbounded. Let $x\in M$ be the limit of a sequence $\Xi(b_j)$ with $b_j\in W_R$. The sequence $\Xi(b_j)$ is bounded, so by \eqref{eq:graph-end-lower} the sequence $b_j$ is bounded, and a subsequence converges to some $b$ with $|b|\geq R\geq R_1$. Thus $b\in W$, and $x=\Xi(b)$ by the continuity of $\Xi$. Conversely, for any $b$ with $|b|=R$, $\Xi(b)$ is the limit of $\Xi((1+1/j)b)$ with $(1+1/j)b\in W_R$. Hence the closure of $\Xi(W_R)$ in $M$ is $\Xi(\{b:|b|\geq R\})$, and since $\Xi(W_R)$ is open and $\Xi$ is injective, the boundary of $\Xi(W_R)$ in $M$ is
$$\partial_M\Xi(W_R)=\Xi(\{b:|b|=R\}),$$
which is compact.

Let $\phi:M\rightarrow Y\backslash\{y_\infty\}$ be a homeomorphism, where $Y$ is a torus and $y_\infty\in Y$. The set $\phi(\partial_M\Xi(W_R))$ is compact, hence closed in $Y$, and does not contain $y_\infty$. Let $D\subset Y$ be an open coordinate disc centred at $y_\infty$ with $D\cap\phi(\partial_M\Xi(W_R))=\emptyset$, and let $V=\phi^{-1}(D\backslash\{y_\infty\})$. Then $V$ is connected, $V\cap\partial_M\Xi(W_R)=\emptyset$, and $M\backslash V=\phi^{-1}(Y\backslash D)$ is compact, since $Y\backslash D$ is a compact subset of $Y\backslash\{y_\infty\}$. Since $V$ is disjoint from $\partial_M\Xi(W_R)$, $V$ is the union of the disjoint open sets $V\cap\Xi(W_R)$ and $V\backslash\overline{\Xi(W_R)}$, where the closure is taken in $M$. Since $V$ is connected, $V\subset\Xi(W_R)$ or $V\subset M\backslash\overline{\Xi(W_R)}$. If $V\subset M\backslash\overline{\Xi(W_R)}$, then $\Xi(W_R)\subset M\backslash V$, which is compact, hence bounded, a contradiction. Thus $V\subset\Xi(W_R)$, and $K_R=M\backslash\Xi(W_R)$ is a closed subset of the compact set $M\backslash V$, hence compact. Moreover $W_R$ is open with compact complement, $\Xi|_{W_R}$ is a homeomorphism of $W_R$ onto $\Xi(W_R)=M\backslash K_R$, and the decay condition on $W_R$ follows from the decay condition on $W$. Hence $K_R$, $W_R$, $u|_{W_R}$ are as in Definition~\ref{defn:graph-end} for $M$ and $H_p$. Finally
$$\sup_{W_R}|u|\leq\sup\{|u(b)|+|\nabla u(b)|:b\in W,\ |b|>R\}\rightarrow0\qquad\text{as }R\rightarrow+\infty.$$

(1) By (2), there exists $R_*\geq R_0$ with $\sup_{W_{R_*}}|u|\leq1$, and $K_{R_*}\subset\overline{\mathbb B}_{R_3}$ for some $R_3>0$. If $b\in W\backslash W_{R_*}$, then $|b|\leq R_*$ and, since $\Xi$ is injective, $\Xi(b)\in M\backslash\Xi(W_{R_*})=K_{R_*}$. Thus by \eqref{eq:helicoid-norm},
$$|u(b)|=|\Xi(b)-H_p(b)|\leq R_3+\max(1,|p|)R_*.$$

(3) Let $C_u=\sup_W|u|$, which is finite by (1). For any $b\in W$, $\big||\Xi(b)|-|H_p(b)|\big|\leq|u(b)|\leq C_u$. Thus by \eqref{eq:helicoid-norm}, $|\Xi(b_j)|\rightarrow+\infty$ if and only if $|H_p(b_j)|\rightarrow+\infty$, if and only if $|b_j|\rightarrow+\infty$.

(4) Let $\delta>0$. By (2), there exists $R\geq R_0$ with $\sup_{W_R}|u|<\delta$, and $K_R\subset\overline{\mathbb B}_{R_4}$ for some $R_4>0$. If $x\in M$ and $|x|>R_4$, then $x\notin K_R$, so $x=\Xi(b)$ for some $b\in W_R$, and
$$\operatorname{dist}(x,H_p)\leq|x-H_p(b)|=|u(b)|<\delta.$$
If $b\in\mathbb R^2$ and $|b|>R$, then $b\in W_R$, and
$$\operatorname{dist}(H_p(b),M)\leq|H_p(b)-\Xi(b)|=|u(b)|<\delta.$$
The lemma follows.
\end{proof}

\subsection{Lines and standard position}\label{subsec:standard}

For a straight line $\ell\subset\mathbb R^3$ let $R_\ell$ be the half-turn about $\ell$, that is, the rotation of $\mathbb R^3$ by the angle $\pi$ about $\ell$.

\begin{lem}\label{lem:lines-meet}
Let $M\subset\mathbb R^3$ be a connected, properly embedded minimal surface homeomorphic to a torus with one point removed, and let $\ell_1,\ell_2\subset M$ be straight lines with orthogonal directions. Then:
\begin{enumerate}
\item $R_{\ell_1}(M)=M$ and $R_{\ell_2}(M)=M$.
\item $\#(\ell_1\cap\ell_2)=1$.
\end{enumerate}
\end{lem}
\begin{proof}
(1) Let $\ell\in\{\ell_1,\ell_2\}$. Since $R_\ell$ is a Euclidean isometry, $R_\ell(M)$ is a connected, properly embedded minimal surface. By the Schwarz reflection principle, $M$ and $R_\ell(M)$ coincide near $\ell$. Since $M$ and $R_\ell(M)$ are connected, properly embedded minimal surfaces that coincide near $\ell$, the unique continuation of real-analytic surfaces implies $M=R_\ell(M)$.

(2) Since the directions of $\ell_1$ and $\ell_2$ are orthogonal, $\ell_1$ and $\ell_2$ are not parallel, so $\#(\ell_1\cap\ell_2)\leq 1$. Suppose that $\ell_1\cap\ell_2=\emptyset$, and let $d>0$ be the distance between $\ell_1$ and $\ell_2$. The common perpendicular of $\ell_1$ and $\ell_2$ is orthogonal to the directions of $\ell_1$ and $\ell_2$, and the directions of $\ell_1$ and $\ell_2$ are orthogonal, so there exist Cartesian coordinates of $\mathbb R^3$ with
$$\ell_1=\{(s,0,0):s\in\mathbb R\}\qquad\text{and}\qquad\ell_2=\{(0,s,d):s\in\mathbb R\}.$$
Then
\begin{gather*}R_{\ell_1}(x)=(x_1,-x_2,-x_3),\qquad R_{\ell_2}(x)=(-x_1,x_2,2d-x_3),\\ \text{and}\quad R_{\ell_2}R_{\ell_1}(x)=(-x_1,-x_2,x_3+2d),\end{gather*}
so
$$(R_{\ell_2}R_{\ell_1})^{2k}(x)=x+4kde_3\qquad\text{for any }k\in\mathbb Z.$$
By (1), $(R_{\ell_2}R_{\ell_1})^{2k}(M)=M$, so $(R_{\ell_2}R_{\ell_1})^{2k}|_M$ is a homeomorphism of $M$ for any $k\in\mathbb Z$.

We use the mod $2$ intersection form $\cdot$ on the first homology with $\mathbb Z/2$ coefficients of a surface: it is a symmetric bilinear form, it is preserved by homeomorphisms, and $a\cdot b=0$ if $a$ and $b$ are represented by disjoint closed curves. Since $M$ is homeomorphic to a torus with one point removed, $\mathrm H_1(M;\mathbb Z/2)\cong(\mathbb Z/2)^2$, and there exist closed curves $\gamma_1,\gamma_2\subset M$ whose classes $v_1,v_2$ satisfy $v_1\cdot v_2=1$ and $v_1\cdot v_1=v_2\cdot v_2=0$ for the mod $2$ intersection form. Since $\gamma_1\cup\gamma_2$ is compact, there exists $k\in\mathbb N^+$ such that
$$(R_{\ell_2}R_{\ell_1})^{2k}(\gamma_1\cup\gamma_2)\cap(\gamma_1\cup\gamma_2)=\emptyset.$$
For $i\in\{1,2\}$ let
$$v_{i+2}=[(R_{\ell_2}R_{\ell_1})^{2k}(\gamma_i)]\in\mathrm H_1(M;\mathbb Z/2).$$
Since $(R_{\ell_2}R_{\ell_1})^{2k}|_M$ is a homeomorphism of $M$, $v_3\cdot v_4=1$ and $v_3\cdot v_3=v_4\cdot v_4=0$. Since disjoint closed curves represent $v_i$ and $v_j$ for $i\in\{1,2\}$ and $j\in\{3,4\}$, $v_i\cdot v_j=0$ for such $i,j$. Thus
$$(v_i\cdot v_j)_{1\leq i,j\leq 4}=\begin{pmatrix}0&1&0&0\\1&0&0&0\\0&0&0&1\\0&0&1&0\end{pmatrix},$$
whose rank over $\mathbb Z/2$ is $4$. Let $(c_1,c_2)$ be a basis of $\mathrm H_1(M;\mathbb Z/2)$, and let $S$ be the $2\times 4$ matrix over $\mathbb Z/2$ whose $j$-th column is the coordinate vector of $v_j$ in $(c_1,c_2)$ for any $j\in\{1,2,3,4\}$. Then
$$(v_i\cdot v_j)_{1\leq i,j\leq 4}=S^{\top}(c_i\cdot c_j)_{1\leq i,j\leq 2}S,$$
so the rank of $(v_i\cdot v_j)_{1\leq i,j\leq 4}$ is $\leq 2$, a contradiction. Thus $\ell_1\cap\ell_2\neq\emptyset$, and $\#(\ell_1\cap\ell_2)=1$.
\end{proof}

\begin{lem}\label{lem:line}
Let $p\neq0$, and let $\ell\subset\mathbb R^3$ be a straight line with $\operatorname{dist}(x,H_p)\rightarrow0$ as $|x|\rightarrow+\infty$, $x\in\ell$, in both directions along $\ell$. Then either $\ell$ is the $x_3$-axis, or $\ell\subset\{x_3=z_0\}$ for some $z_0\in\mathbb R$ and $\ell$ is parallel to the vector $(\cos(z_0/p),\sin(z_0/p),0)$. Hence:
\begin{enumerate}
\item If $\ell$ is not the $x_3$-axis and $\ell$ intersects the $x_3$-axis, then $\ell=\{H_p(r,z_0/p):r\in\mathbb R\}$ for some $z_0\in\mathbb R$, that is, $\ell$ is a ruling of $H_p$. In particular $\ell\subset H_p$.
\item If $\ell_1$ and $\ell_2$ are straight lines with the property of $\ell$ above, $\ell_1\cap\ell_2\neq\emptyset$, and the directions of $\ell_1$ and $\ell_2$ are orthogonal, then one of $\ell_1$, $\ell_2$ is the $x_3$-axis and the other is a ruling of $H_p$.
\end{enumerate}
\end{lem}
\begin{proof}
By Definition-Lemma~\ref{deflem:helicoid}(1), $H_p$ is closed in $\mathbb R^3$. Write $\ell=\{y+sv:s\in\mathbb R\}$ with $y,v\in\mathbb R^3$ and $|v|=1$, and let
$$\mu(s)=\operatorname{dist}(y+sv,H_p)\qquad\text{for }s\in\mathbb R.$$
Since $|y+sv|\rightarrow+\infty$ if and only if $|s|\rightarrow+\infty$, the hypothesis means $\mu(s)\rightarrow0$ as $|s|\rightarrow+\infty$. Write $y=(y_h,y_3)$ and $v=(v_h,v_3)$ with $y_h,v_h\in\mathbb R^2$, and for $\theta\in\mathbb R$ let $w(\theta)=(\cos\theta,\sin\theta)$ and $w(\theta)^\perp=(-\sin\theta,\cos\theta)$.

\emph{Case $v_h=0$.} Then $v=\pm e_3$ and $\ell=\{(y_h,s):s\in\mathbb R\}$. Since $H_p+p\pi e_3=H_p$ (Definition-Lemma~\ref{deflem:helicoid}(3)), $\mu(s+|p|\pi)=\mu(s)$ for any $s\in\mathbb R$. Since $\mu$ is periodic and $\mu(s)\rightarrow0$ as $s\rightarrow+\infty$, $\mu=0$. Since $H_p$ is closed, $\ell\subset H_p$. By Definition-Lemma~\ref{deflem:axis}, $\ell$ is the $x_3$-axis or a ruling of $H_p$. Since the rulings of $H_p$ are horizontal, $\ell$ is the $x_3$-axis.

\emph{Case $v_h\neq0$.} Let $\varphi$ be a real number such that $v_h=|v_h|w(\varphi)$. Since $H_p$ is closed, for any $s\in\mathbb R$ there exists $(r(s),\theta(s))\in\mathbb R^2$ with $|y+sv-H_p(r(s),\theta(s))|=\mu(s)$. Comparing the third components and the horizontal components,
$$|p\theta(s)-(y_3+sv_3)|\leq\mu(s)\qquad\text{and}\qquad|r(s)w(\theta(s))-(y_h+sv_h)|\leq\mu(s).$$
Since $\langle w(\theta(s))^\perp,w(\theta(s))\rangle=0$ and $|w(\theta(s))^\perp|=1$, the second inequality implies
$$|\langle w(\theta(s))^\perp,y_h+sv_h\rangle|\leq\mu(s).$$
Since
$$\langle w(\theta)^\perp,v_h\rangle=|v_h|\sin(\varphi-\theta)\qquad\text{for any }\theta\in\mathbb R,$$
we obtain
\begin{equation}\label{eq:line-angle}
|v_h||\sin(\varphi-\theta(s))|\leq\frac{\mu(s)+|y_h|}{|s|}\qquad\text{for any }s\neq0,
\end{equation}
and the right side of \eqref{eq:line-angle} tends to $0$ as $|s|\rightarrow+\infty$.

Suppose that $v_3\neq0$. Since $s\rightarrow(y_3+sv_3)/p$ is a bijection of $\mathbb R$, for any $k\in\mathbb N$ there exists $s_k\in\mathbb R$ with
$$\frac{y_3+s_kv_3}{p}=\varphi+\frac{\pi}{2}+k\pi,$$
and $|s_k|\rightarrow+\infty$ as $k\rightarrow+\infty$. Since $|p\theta(s_k)-(y_3+s_kv_3)|\leq\mu(s_k)$,
$$\Big|\theta(s_k)-\varphi-\frac{\pi}{2}-k\pi\Big|\leq\frac{\mu(s_k)}{|p|}\rightarrow0\qquad\text{as }k\rightarrow+\infty,$$
so $|\sin(\varphi-\theta(s_k))|\rightarrow1$ as $k\rightarrow+\infty$. Since $|v_h|>0$, this contradicts \eqref{eq:line-angle}. Thus $v_3=0$, so $\ell\subset\{x_3=z_0\}$ with $z_0=y_3$, and since $|p\theta(s)-z_0|\leq\mu(s)$,
$$\Big|\theta(s)-\frac{z_0}{p}\Big|\leq\frac{\mu(s)}{|p|}\rightarrow0\qquad\text{as }|s|\rightarrow+\infty.$$
Letting $|s|\rightarrow+\infty$ in \eqref{eq:line-angle}, $\sin(\varphi-z_0/p)=0$. Since $v_3=0$ and $|v|=1$,
$$v=\pm(\cos(z_0/p),\sin(z_0/p),0).$$

(1) Since $\ell$ is not the $x_3$-axis, $\ell\subset\{x_3=z_0\}$ for some $z_0\in\mathbb R$ and $\ell$ is parallel to $(\cos(z_0/p),\sin(z_0/p),0)$. Since $\ell$ intersects the $x_3$-axis, $(0,0,z_0)\in\ell$. Thus
$$\ell=\{(r\cos(z_0/p),r\sin(z_0/p),z_0):r\in\mathbb R\}=\{H_p(r,z_0/p):r\in\mathbb R\},$$
the ruling of $H_p$ with parameter $z_0/p$ (Definition-Lemma~\ref{deflem:axis}).

(2) Suppose that neither $\ell_1$ nor $\ell_2$ is the $x_3$-axis. Then $\ell_1$ and $\ell_2$ are horizontal. Since $\ell_1\cap\ell_2\neq\emptyset$, there exists $z_0\in\mathbb R$ with $\ell_1\cup\ell_2\subset\{x_3=z_0\}$, so $\ell_1$ and $\ell_2$ are parallel to $(\cos(z_0/p),\sin(z_0/p),0)$, contradicting the orthogonality of the directions of $\ell_1$ and $\ell_2$. Possibly reordering indices, we may assume that $\ell_1$ is the $x_3$-axis. Since the direction of $\ell_2$ is orthogonal to $e_3$, $\ell_2$ is not the $x_3$-axis. Since $\ell_1\cap\ell_2\neq\emptyset$, $\ell_2$ is a ruling of $H_p$ by (1).
\end{proof}

\begin{defn}\label{defn:standard}
Let $p\neq0$. A surface $M\in\mathcal C$ is in \emph{standard position} with pitch $p$ if $M$ has a $C^1$ graph end over $H_p$ and $M$ contains the $x_3$-axis and the $x_1$-axis. Then $M$ satisfies Definition~\ref{defn:class}(3) with $H=H_p$ and $\ell$ the $x_1$-axis, since the axis of $H_p$ is the $x_3$-axis (Definition-Lemma~\ref{deflem:axis}), which is orthogonal to the $x_1$-axis. We write $Z$ for the $x_3$-axis, $L$ for the $x_1$-axis, and $O$ for the origin of $\mathbb R^3$, so that
$$R_Z(x)=(-x_1,-x_2,x_3)\qquad\text{and}\qquad R_L(x)=(x_1,-x_2,-x_3).$$
\end{defn}

\begin{prop}\label{prop:standard}
Let $M\in\mathcal C$, let $H$ and $\ell$ be as in Definition~\ref{defn:class}(3), and let $Z_H$ be the axis of $H$. Then:
\begin{enumerate}
\item $\ell\cap Z_H$ consists of exactly one point $x_0$.
\item $\ell$ is a ruling of $H$. In particular $\ell\subset H$.
\item There exists a Euclidean isometry $U$ with $U(Z_H)=Z$ and $U(\ell)=L$. For any Euclidean isometry $U$ with $U(Z_H)=Z$ and $U(\ell)=L$, there exists $p\neq0$ with $U(H)=H_p$, and $U(M)\in\mathcal C$ is in standard position with pitch $p$.
\item Let $U$ be a Euclidean isometry with $U(Z_H)=Z$ and $U(\ell)=L$, and let $p\neq0$ be as in (3) with $U(H)=H_p$. Then the similarity $\Theta$ defined by $\Theta(x)=|p|^{-1}U(x)$ if $p>0$, and by $\Theta(x)=|p|^{-1}(y_1,-y_2,y_3)$ with $y=U(x)$ if $p<0$, maps $M$ onto a surface of $\mathcal C$ in standard position with pitch $1$.
\item If $M$ is in standard position with some pitch, then $R_Z(M)=M$, $R_L(M)=M$, and the half-turn $R_ZR_L(x)=(-x_1,x_2,-x_3)$ about the $x_2$-axis maps $M$ onto $M$.
\end{enumerate}
\end{prop}
\begin{proof}
(1) By Definition~\ref{defn:class}(1) and (2), $M$ satisfies the hypotheses of Lemma~\ref{lem:lines-meet}. By Definition~\ref{defn:class}(3), $Z_H,\ell\subset M$ and the directions of $Z_H$ and $\ell$ are orthogonal. By Lemma~\ref{lem:lines-meet}(2), $\#(\ell\cap Z_H)=1$.

(2) Let $U_0$ be a Euclidean isometry and $q\neq0$ with $H=U_0(H_q)$. Then $Z_H=U_0(Z)$ by Definition-Lemma~\ref{deflem:axis}. By Lemma~\ref{lem:graph-end-invariance}(1), $U_0^{-1}(M)$ has a $C^1$ graph end over $H_q$. Since $U_0^{-1}(M)$ is homeomorphic to a torus with one point removed, by Lemma~\ref{lem:graph-end-exterior}(4),
$$\operatorname{dist}(x,H_q)\rightarrow0\qquad\text{as }|x|\rightarrow+\infty,\ x\in U_0^{-1}(M).$$
Let $\ell'=U_0^{-1}(\ell)$. Since $\ell'\subset U_0^{-1}(M)$, $\ell'$ satisfies the hypothesis of Lemma~\ref{lem:line} with $q$ in place of $p$. Since $U_0^{-1}(Z_H)=Z$ and the directions of $Z_H$ and $\ell$ are orthogonal, the direction of $\ell'$ is orthogonal to $e_3$, so $\ell'\neq Z$. By (1), $\ell'\cap Z=\{U_0^{-1}(x_0)\}$. By Lemma~\ref{lem:line}(1), $\ell'$ is a ruling of $H_q$. Thus $\ell=U_0(\ell')$ is a ruling of $H$, and $\ell\subset H$.

(3) Let $\xi_1$ and $\xi_3$ be unit vectors in the directions of $\ell$ and $Z_H$, respectively. Since $\langle\xi_1,\xi_3\rangle=0$, there exists an orthogonal linear map $\Psi$ of $\mathbb R^3$ with $\Psi(\xi_1)=e_1$ and $\Psi(\xi_3)=e_3$. Let
$$U_*(x)=\Psi(x-x_0).$$
Since $x_0\in Z_H\cap\ell$, we have $U_*(Z_H)=Z$ and $U_*(\ell)=L$.

Now let $U$ be a Euclidean isometry with $U(Z_H)=Z$ and $U(\ell)=L$, and let $V=UU_0$. Recall that $Z_H=U_0(Z)$. Thus $U(H)=V(H_q)$ and $V(Z)=U(Z_H)=Z$. Thus $V(O)\in Z$, and the linear part of $V$ maps $e_3$ to $\pm e_3$, hence maps $\{x_3=0\}$ onto itself. Thus there exist an orthogonal linear map $\psi$ of $\mathbb R^2$, $\epsilon\in\{1,-1\}$, and $z_V\in\mathbb R$ with
$$V(x)=(\psi(x_1,x_2),\ \epsilon x_3+z_V)\qquad\text{for any }x\in\mathbb R^3.$$
Let $w(\theta)=(\cos\theta,\sin\theta)$ for $\theta\in\mathbb R$. There exist $\epsilon_\psi\in\{1,-1\}$ and $\vartheta_\psi\in\mathbb R$ with
$$\psi(w(\theta))=w(\epsilon_\psi\theta+\vartheta_\psi)\qquad\text{for any }\theta\in\mathbb R.$$
Let
$$p=\epsilon\epsilon_\psi q\qquad\text{and}\qquad z_1=z_V-p\vartheta_\psi.$$
Then $p\neq0$. For $(r,\theta)\in\mathbb R^2$ and $\theta'=\epsilon_\psi\theta+\vartheta_\psi$, we have $\epsilon q\theta+z_V=p\theta'+z_1$, so
$$V(H_q(r,\theta))=(rw(\theta'),\ \epsilon q\theta+z_V)=H_p(r,\theta')+z_1e_3.$$
Since $\theta\rightarrow\epsilon_\psi\theta+\vartheta_\psi$ is a bijection of $\mathbb R$,
$$U(H)=V(H_q)=H_p+z_1e_3.$$
Thus $U(H)\cap\{x_3=0\}=\{(rw(-z_1/p),0):r\in\mathbb R\}$, a line. By (2), $\ell\subset H$, so
$$L=U(\ell)\subset U(H)\cap\{x_3=0\}.$$
Hence $U(H)\cap\{x_3=0\}=L$, so $w(-z_1/p)=\pm(1,0)$, and $z_1=-kp\pi$ for some $k\in\mathbb Z$. Since $H_p+p\pi e_3=H_p$ (Definition-Lemma~\ref{deflem:helicoid}(3)),
$$U(H)=H_p-kp\pi e_3=H_p.$$
By Lemma~\ref{lem:class-invariance}, $U(M)\in\mathcal C$ has a $C^1$ graph end over the helicoid $U(H)=H_p$, so by Lemma~\ref{lem:graph-end-invariance}(1), $U(M)$ has a $C^1$ graph end over $H_p$. Since $Z=U(Z_H)\subset U(M)$ and $L=U(\ell)\subset U(M)$, $U(M)$ is in standard position with pitch $p$.

(4) Let $\sigma=\id_{\mathbb R^3}$ if $p>0$, and $\sigma(y)=(y_1,-y_2,y_3)$ if $p<0$. Then $\Theta=|p|^{-1}\sigma U$, and $\sigma U$ is a Euclidean isometry, so $\Theta$ is a similarity of ratio $|p|^{-1}$. By Definition-Lemma~\ref{deflem:helicoid}(3), $\sigma(H_p)=H_{|p|}$ and $|p|^{-1}H_{|p|}=H_1$, so by (3),
$$\Theta(H)=|p|^{-1}\sigma(H_p)=H_1.$$
Since $\sigma$ fixes $Z$ and $L$ pointwise and $|p|^{-1}Z=Z$, $|p|^{-1}L=L$, we have $\Theta(Z_H)=Z$ and $\Theta(\ell)=L$. By Lemma~\ref{lem:class-invariance}, $\Theta(M)\in\mathcal C$ has a $C^1$ graph end over the helicoid $\Theta(H)=H_1$, so by Lemma~\ref{lem:graph-end-invariance}(1), $\Theta(M)$ has a $C^1$ graph end over $H_1$. Since $Z\cup L\subset\Theta(M)$, $\Theta(M)$ is in standard position with pitch $1$.

(5) By Definition~\ref{defn:class}(1) and (2), $M$ satisfies the hypotheses of Lemma~\ref{lem:lines-meet} with $\ell_1=Z$ and $\ell_2=L$, whose directions $e_3$ and $e_1$ are orthogonal. By Lemma~\ref{lem:lines-meet}(1), $R_Z(M)=M$ and $R_L(M)=M$, so $R_ZR_L(M)=M$, and
\begin{equation*}R_ZR_L(x)=R_Z(x_1,-x_2,-x_3)=(-x_1,x_2,-x_3).\qedhere\end{equation*}
\end{proof}

\section{Surfaces with two orthogonal lines belong to \texorpdfstring{$\mathcal C$}{C}}\label{sec:two-lines}

We prove that a connected, properly embedded minimal surface $M\subset\mathbb R^3$ homeomorphic to a torus with one point removed and containing two straight lines with orthogonal directions belongs to $\mathcal C$ (Proposition~\ref{prop:membership}), and that $\mathcal C\neq\emptyset$ by the published embedded examples (Proposition~\ref{prop:examples}). The main step, Proposition~\ref{prop:graph-end}, works under the condition that the Gauss curvature of $M$ is bounded, and upgrades the convergence $\operatorname{dist}(x,\widehat H)\rightarrow0$ as $|x|\rightarrow+\infty$, $x\in M$, of Construction-Theorem~\ref{consthm:bb}(4) to a $C^1$ graph end of $M$ over $\widehat H$, using the nearest-point projection to a helicoid and the angle estimate of Subsection~\ref{subsec:tube}.

\subsection{The tube of the helicoid}\label{subsec:tube}

\begin{deflem}\label{deflem:tube}
Let $\langle r\rangle=(1+r^2)^{1/2}$, let $N_1(r,\theta)=(\sin\theta,-\cos\theta,r)/\langle r\rangle$ be the unit normal field of $H_1$ of Definition-Lemma~\ref{deflem:helicoid}(2), and let $\mathcal T:\mathbb R^2\times(-1,1)\rightarrow\mathbb R^3$ be the map
\begin{align*}
\mathcal T(r,\theta,s)&=H_1(r,\theta)+sN_1(r,\theta)\\
&=\Big(r\cos\theta+\frac s{\langle r\rangle}\sin\theta,\ r\sin\theta-\frac s{\langle r\rangle}\cos\theta,\ \theta+\frac{sr}{\langle r\rangle}\Big).
\end{align*}
Then:
\begin{enumerate}
\item $\mathcal T$ is a $C^\infty$ diffeomorphism of $\mathbb R^2\times(-1,1)$ onto the open set
$$V_1:=\{x\in\mathbb R^3:\operatorname{dist}(x,H_1)<1\},$$
and $\operatorname{dist}(\mathcal T(r,\theta,s),H_1)=|s|$.
\item Let $(\operatorname{pr},\operatorname{sd})=\mathcal T^{-1}$, the \emph{nearest-point projection} $\operatorname{pr}$ with values in $\mathbb R^2$ (so that $H_1\circ\operatorname{pr}$ is the nearest-point projection onto $H_1$) and the \emph{signed distance} $\operatorname{sd}$ with values in $(-1,1)$. For any $x\in V_1$, the point $H_1(\operatorname{pr}(x))$ is the unique point of $H_1$ nearest to $x$, $\nabla\operatorname{sd}(x)=N_1(\operatorname{pr}(x))$, the kernel of $d\operatorname{pr}_x$ is $\mathbb RN_1(\operatorname{pr}(x))$, and the derivative $D(\nabla\operatorname{sd})_x$ of the vector field $\nabla\operatorname{sd}$ has operator norm
$$\|D(\nabla\operatorname{sd})_x\|\leq\frac1{1-|\operatorname{sd}(x)|}.$$
For any $b=(r,\theta)\in\mathbb R^2$, the linear map
$$dN_1(b)\circ(dH_1(b))^{-1}:T_{H_1(b)}H_1\rightarrow\mathbb R^3$$
has operator norm $\langle r\rangle^{-2}\leq1$ for the Euclidean norms.
\item For $p\neq0$, the map $(r,\theta,s)\rightarrow H_p(r,\theta)+sN_p(r,\theta)$ is a $C^\infty$ diffeomorphism of $\mathbb R^2\times(-|p|,|p|)$ onto the open set $\{x\in\mathbb R^3:\operatorname{dist}(x,H_p)<|p|\}$, and $\operatorname{dist}(H_p(r,\theta)+sN_p(r,\theta),H_p)=|s|$.
\end{enumerate}
\end{deflem}
\begin{proof}
\noindent\textbf{Step 1.} Let $b=(r,\theta)\in\mathbb R^2$ and let
$$e_r:=\partial_rH_1(b)=(\cos\theta,\sin\theta,0),\qquad e_\theta:=\frac{\partial_\theta H_1(b)}{\langle r\rangle}=\frac{(-r\sin\theta,r\cos\theta,1)}{\langle r\rangle}.$$
By Definition-Lemma~\ref{deflem:helicoid}(2), $(e_r,e_\theta)$ is an orthonormal basis of $T_{H_1(b)}H_1$, and $N_1(b)\perp T_{H_1(b)}H_1$. A direct calculation, using $\langle r\rangle^2-r^2=1$, shows
$$\partial_rN_1(b)=\frac{(0,0,1)}{\langle r\rangle}-\frac{r(\sin\theta,-\cos\theta,r)}{\langle r\rangle^3}=\frac{e_\theta}{\langle r\rangle^2},\qquad \partial_\theta N_1(b)=\frac{(\cos\theta,\sin\theta,0)}{\langle r\rangle}=\frac{e_r}{\langle r\rangle}.$$
Let
$$\mathcal L_b:=dN_1(b)\circ(dH_1(b))^{-1}:T_{H_1(b)}H_1\rightarrow\mathbb R^3.$$
Since $dH_1(b)$ maps $(1,0)$ and $(0,1)$ to $e_r$ and $\langle r\rangle e_\theta$,
$$\mathcal L_be_r=\langle r\rangle^{-2}e_\theta,\qquad \mathcal L_be_\theta=\langle r\rangle^{-2}e_r.$$
Thus $\mathcal L_b(T_{H_1(b)}H_1)\subset T_{H_1(b)}H_1$, and $\mathcal L_b$ is a symmetric endomorphism of $T_{H_1(b)}H_1$ with eigenvalues $\pm\langle r\rangle^{-2}$ and eigenvectors $e_r\pm e_\theta$. In particular $\|\mathcal L_b\|=\langle r\rangle^{-2}\leq1$, which is the last sentence of (2).

\medskip

\noindent\textbf{Step 2.} We show that $d\mathcal T_{(b,s)}$ is an isomorphism for any $(b,s)\in\mathbb R^2\times(-1,1)$, $b=(r,\theta)$. For $v\in\mathbb R^2$ and $s'\in\mathbb R$,
$$d\mathcal T_{(b,s)}(v,s')=(\id+s\mathcal L_b)\big(dH_1(b)v\big)+s'N_1(b).$$
By \textbf{Step 1}, the eigenvalues of the endomorphism $\id+s\mathcal L_b$ of $T_{H_1(b)}H_1$ are $1\pm s\langle r\rangle^{-2}\geq1-|s|>0$, so $\id+s\mathcal L_b$ is an isomorphism of $T_{H_1(b)}H_1$. Since $dH_1(b)$ is injective and $N_1(b)\perp T_{H_1(b)}H_1$, $d\mathcal T_{(b,s)}$ is an isomorphism. Moreover $\mathcal T$ is $C^\infty$.

\medskip

\noindent\textbf{Step 3.} We show that $\mathcal T$ is injective. Let
$$\vartheta(r,s):=\frac{sr}{\langle r\rangle},\qquad \varpi(r,s):=\Big(r-\frac{is}{\langle r\rangle}\Big)e^{-i\vartheta(r,s)}\in\mathbb C\quad\text{for }(r,s)\in\mathbb R\times(-1,1).$$
For $(r,\theta,s)\in\mathbb R^2\times(-1,1)$, the point $y=\mathcal T(r,\theta,s)$ satisfies
$$y_3=\theta+\vartheta(r,s),\qquad y_1+iy_2=e^{i\theta}\Big(r-\frac{is}{\langle r\rangle}\Big)=e^{iy_3}\varpi(r,s).$$
Let $(r_j,\theta_j,s_j)\in\mathbb R^2\times(-1,1)$, $j\in\{1,2\}$, with
$$\mathcal T(r_1,\theta_1,s_1)=\mathcal T(r_2,\theta_2,s_2),\qquad x:=\mathcal T(r_1,\theta_1,s_1).$$
Then
$$\varpi(r_1,s_1)=e^{-ix_3}(x_1+ix_2)=\varpi(r_2,s_2).$$
If $\varpi$ is injective on $\mathbb R\times(-1,1)$, then $(r_1,s_1)=(r_2,s_2)$ and $\theta_1=x_3-\vartheta(r_1,s_1)=\theta_2$. It remains to show that $\varpi$ is injective on $\mathbb R\times(-1,1)$.

Since
$$\partial_r\vartheta=\frac{s}{\langle r\rangle}-\frac{sr^2}{\langle r\rangle^3}=\frac{s}{\langle r\rangle^3},\qquad\partial_s\vartheta=\frac{r}{\langle r\rangle},\quad\text{and}\quad\frac{1+r^2}{\langle r\rangle}=\langle r\rangle,$$
we have
$$\partial_r\varpi=e^{-i\vartheta}\Big(1+\frac{isr}{\langle r\rangle^3}-\frac{is}{\langle r\rangle^3}\Big(r-\frac{is}{\langle r\rangle}\Big)\Big)=e^{-i\vartheta}\Big(1-\frac{s^2}{\langle r\rangle^4}\Big)$$
and
$$\partial_s\varpi=e^{-i\vartheta}\Big(-\frac i{\langle r\rangle}-\frac{ir}{\langle r\rangle}\Big(r-\frac{is}{\langle r\rangle}\Big)\Big)=-e^{-i\vartheta}\Big(i\langle r\rangle+\frac{sr}{\langle r\rangle^2}\Big).$$
Let $\varpi_1:=\operatorname{Re}\varpi$ and $\varpi_2:=\Ima\varpi$. Since $|s|<1$, we have
$$|\vartheta(r,s)|\leq\frac{|r|}{\langle r\rangle}<1,\qquad\cos\vartheta(r,s)\geq\cos1>0,$$
and $1-s^2/\langle r\rangle^4\geq1-s^2>0$. Hence
$$\partial_r\varpi_1=\cos\vartheta\Big(1-\frac{s^2}{\langle r\rangle^4}\Big)>0$$
and
$$J:=\partial_r\varpi_1\partial_s\varpi_2-\partial_r\varpi_2\partial_s\varpi_1=\Ima\big(\overline{\partial_r\varpi}\partial_s\varpi\big)=-\langle r\rangle\Big(1-\frac{s^2}{\langle r\rangle^4}\Big)<0.$$
Moreover
$$\varpi_1(r,s)=r\cos\vartheta(r,s)-\frac{s}{\langle r\rangle}\sin\vartheta(r,s),$$
so $\varpi_1(r,s)\geq r\cos1-1$ for $r\geq0$ and $\varpi_1(r,s)\leq r\cos1+1$ for $r\leq0$. Thus, for any $s\in(-1,1)$, $r\rightarrow\varpi_1(r,s)$ is a strictly increasing bijection of $\mathbb R$ onto $\mathbb R$. Hence, for any $c\in\mathbb R$, there exists a function $r_c:(-1,1)\rightarrow\mathbb R$ with
$$\{(r,s)\in\mathbb R\times(-1,1):\varpi_1(r,s)=c\}=\{(r_c(s),s):s\in(-1,1)\},$$
$r_c$ is $C^\infty$ by the implicit function theorem, and $r_c'=-\partial_s\varpi_1/\partial_r\varpi_1$ at $(r_c(s),s)$. Thus
$$\frac{d}{ds}\varpi_2(r_c(s),s)=\partial_r\varpi_2r_c'(s)+\partial_s\varpi_2=\frac{J}{\partial_r\varpi_1}<0,$$
evaluated at $(r_c(s),s)$, so $s\rightarrow\varpi_2(r_c(s),s)$ is strictly decreasing on $(-1,1)$.

Now let $(r_1,s_1),(r_2,s_2)\in\mathbb R\times(-1,1)$ with $\varpi(r_1,s_1)=\varpi(r_2,s_2)$, and let $c:=\varpi_1(r_1,s_1)$. Then $r_j=r_c(s_j)$ for $j\in\{1,2\}$ and $\varpi_2(r_c(s_1),s_1)=\varpi_2(r_c(s_2),s_2)$, so $s_1=s_2$ and $r_1=r_c(s_1)=r_2$.

\medskip

\noindent\textbf{Step 4.} We prove (1) and the first claim of (2). By Definition-Lemma~\ref{deflem:helicoid}(1), $H_1$ is closed in $\mathbb R^3$. Let $x\in\mathbb R^3$, and let $H_1(b')$ be a point of $H_1$ nearest to $x$. Since the function $b''\rightarrow|x-H_1(b'')|^2$ on $\mathbb R^2$ attains a minimum at $b'$, the vector $x-H_1(b')$ is orthogonal to $\partial_rH_1(b')$ and $\partial_\theta H_1(b')$, so
$$x=H_1(b')+s'N_1(b')\qquad\text{with }|s'|=|x-H_1(b')|=\operatorname{dist}(x,H_1).$$
Hence any $x\in V_1$ belongs to $\mathcal T(\mathbb R^2\times(-1,1))$. Conversely, let $(b,s)\in\mathbb R^2\times(-1,1)$ and $x:=\mathcal T(b,s)$. Then $\operatorname{dist}(x,H_1)\leq|x-H_1(b)|=|s|<1$, and a point $H_1(b')$ of $H_1$ nearest to $x$ satisfies $x=\mathcal T(b',s')$ with $|s'|=\operatorname{dist}(x,H_1)\leq|s|<1$. By \textbf{Step 3}, $(b',s')=(b,s)$. In particular, $H_1(\operatorname{pr}(x))=H_1(b)$ is the unique point of $H_1$ nearest to $x$, and $\operatorname{dist}(x,H_1)=|s|$. Thus $\mathcal T$ is a bijection of $\mathbb R^2\times(-1,1)$ onto $V_1$, which is open since $\operatorname{dist}(\cdot,H_1)$ is continuous. By \textbf{Step 2} and the inverse function theorem, $\mathcal T$ is a $C^\infty$ diffeomorphism of $\mathbb R^2\times(-1,1)$ onto $V_1$. This proves (1).

\medskip

\noindent\textbf{Step 5.} We prove the remaining claims of (2). Let $x\in V_1$, let
$$(b,s):=\mathcal T^{-1}(x),\qquad b=(r,\theta),$$
and for $w\in\mathbb R^3$ let $w^\top$ be the orthogonal projection of $w$ onto $T_{H_1(b)}H_1$. By \textbf{Step 2}, $d\mathcal T_{(b,s)}$ maps $\mathbb R^2\times\{0\}$ onto $T_{H_1(b)}H_1$ through $(\id+s\mathcal L_b)\circ dH_1(b)$, and maps $(0,1)$ to $N_1(b)$. Hence, for any $w\in\mathbb R^3$,
$$d\operatorname{sd}_x(w)=\langle w,N_1(b)\rangle,\qquad d\operatorname{pr}_x(w)=\big((\id+s\mathcal L_b)\circ dH_1(b)\big)^{-1}(w^\top).$$
Thus $\nabla\operatorname{sd}(x)=N_1(b)=N_1(\operatorname{pr}(x))$, and
$$\ker d\operatorname{pr}_x=\{w\in\mathbb R^3:w^\top=0\}=\mathbb RN_1(\operatorname{pr}(x)).$$
Since $\nabla\operatorname{sd}=N_1\circ\operatorname{pr}$ on $V_1$, the chain rule implies
$$D(\nabla\operatorname{sd})_x(w)=dN_1(b)\big(d\operatorname{pr}_x(w)\big)=\mathcal L_b(\id+s\mathcal L_b)^{-1}(w^\top).$$
By \textbf{Step 1}, $\mathcal L_b(\id+s\mathcal L_b)^{-1}$ is a symmetric endomorphism of $T_{H_1(b)}H_1$ with eigenvalues $\lambda/(1+s\lambda)$, $\lambda\in\{\pm\langle r\rangle^{-2}\}$. Since $|\lambda|\leq1$ and $\kappa\rightarrow\kappa/(1-|s|\kappa)$ is increasing on $[0,1]$,
$$\Big|\frac{\lambda}{1+s\lambda}\Big|\leq\frac{|\lambda|}{1-|s||\lambda|}\leq\frac1{1-|s|}.$$
Since $|w^\top|\leq|w|$ and $s=\operatorname{sd}(x)$, we obtain
$$\|D(\nabla\operatorname{sd})_x\|\leq\frac1{1-|\operatorname{sd}(x)|}.$$

\medskip

\noindent\textbf{Step 6.} We prove (3). Let $p>0$. Then $H_p(r,\theta)=pH_1(r/p,\theta)$ and
$$N_p(r,\theta)=\frac{(\sin\theta,-\cos\theta,r/p)}{((r/p)^2+1)^{1/2}}=N_1(r/p,\theta),$$
so $H_p(r,\theta)+sN_p(r,\theta)=p\mathcal T(r/p,\theta,s/p)$. Since $(r,\theta,s)\rightarrow(r/p,\theta,s/p)$ is a diffeomorphism of $\mathbb R^2\times(-p,p)$ onto $\mathbb R^2\times(-1,1)$, and the homothety $x\rightarrow px$ multiplies distances by $p$ and maps $H_1$ onto $H_p$ (Definition-Lemma~\ref{deflem:helicoid}(3)), (3) for $p$ follows from (1).

Let $p<0$. The reflection $(x_1,x_2,x_3)\rightarrow(x_1,-x_2,x_3)$ of Definition-Lemma~\ref{deflem:helicoid}(3) is an isometry of $\mathbb R^3$ mapping $H_{|p|}$ onto $H_p$, and it maps
$$H_{|p|}(r,-\theta)=(r\cos\theta,-r\sin\theta,-|p|\theta)\quad\text{and}\quad N_{|p|}(r,-\theta)=\frac{(-|p|\sin\theta,-|p|\cos\theta,r)}{(r^2+p^2)^{1/2}}$$
to $H_p(r,\theta)$ and $N_p(r,\theta)$. Hence it maps $H_{|p|}(r,-\theta)+sN_{|p|}(r,-\theta)$ to $H_p(r,\theta)+sN_p(r,\theta)$. Since $(r,\theta,s)\rightarrow(r,-\theta,s)$ is a diffeomorphism of $\mathbb R^2\times(-|p|,|p|)$, (3) for $p$ follows from (3) for $|p|$.
\end{proof}

\begin{deflem}\label{deflem:angle}
Let $M\subset\mathbb R^3$ be a properly embedded minimal surface with Gauss curvature $\mathcal K$, and let $k_M:=\sup_M(-\mathcal K)^{1/2}$. Assume that $k_M<+\infty$.
Let $\delta:(0,+\infty)\rightarrow[0,+\infty]$ be the function
$$\delta(R)=\sup\{\operatorname{dist}(x,H_1):x\in M,\ |x|\geq R\},$$
with $\sup\emptyset=0$. Let $N_1$, $\operatorname{pr}$, and $\operatorname{sd}$ be as in Definition-Lemma~\ref{deflem:tube}, and let $R_0>0$ with $\delta(R_0)\leq1/4$. Then $\delta(R')\leq\delta(R)$ for $0<R\leq R'$. Any $x\in M$ with $|x|\geq R_0$ satisfies $\operatorname{dist}(x,H_1)<1$ and
$$|\operatorname{sd}(x)|=\operatorname{dist}(x,H_1)\leq\delta(|x|),$$
and for any $x\in M$ with $|x|\geq R_0+1$ and any $V\in T_xM$,
$$|\langle N_1(\operatorname{pr}(x)),V\rangle|\leq\Big(3+\frac{k_M}2\Big)\delta(|x|-1)^{1/2}|V|.$$
\end{deflem}
\begin{proof}
For $0<R\leq R'$, $\delta(R')\leq\delta(R)$ since $\{x\in M:|x|\geq R'\}\subset\{x\in M:|x|\geq R\}$. Since $M$ is minimal, the principal curvatures of $M$ at any point are $\pm(-\mathcal K)^{1/2}$, so the second fundamental form $\operatorname{II}$ of $M$ satisfies $|\operatorname{II}(V,V)|\leq k_M|V|^2$ for any tangent vector $V$ of $M$.

Let $x\in M$ with $|x|\geq R_0$. Then
$$\operatorname{dist}(x,H_1)\leq\delta(|x|)\leq\delta(R_0)\leq\frac14<1,$$
and, writing $x=\mathcal T(b,s)$, we have $\operatorname{dist}(x,H_1)=|s|=|\operatorname{sd}(x)|$ by Definition-Lemma~\ref{deflem:tube}(1).

Let $x\in M$ with $|x|\geq R_0+1$, and let $V\in T_xM$. Since both sides of the inequality are homogeneous of degree $1$ in $V$, we may assume that $|V|=1$. Since $M$ is closed in $\mathbb R^3$, it is complete, so by the Hopf--Rinow theorem there exists a unit speed geodesic $\gamma:[-1,1]\rightarrow M$ with $\gamma(0)=x$ and $\gamma'(0)=V$. For any $\mu\in[-1,1]$, $|\gamma(\mu)-x|\leq|\mu|\leq1$, so $|\gamma(\mu)|\geq|x|-1\geq R_0$. Hence $\operatorname{dist}(\gamma(\mu),H_1)\leq\delta(R_0)<1$, and $f(\mu):=\operatorname{sd}(\gamma(\mu))$ is a $C^\infty$ function on $[-1,1]$. Let $\delta_1:=\delta(|x|-1)$. By Definition-Lemma~\ref{deflem:tube}(1), the definition of $\delta$, and the monotonicity of $\delta$,
$$|f(\mu)|=\operatorname{dist}(\gamma(\mu),H_1)\leq\delta(|\gamma(\mu)|)\leq\delta_1\leq\delta(R_0)\leq\frac14\quad\text{for any }\mu\in[-1,1].$$
By Definition-Lemma~\ref{deflem:tube}(2), $\nabla\operatorname{sd}(y)=N_1(\operatorname{pr}(y))$, so
$$f'(\mu)=\langle N_1(\operatorname{pr}(\gamma(\mu))),\gamma'(\mu)\rangle,\qquad f''(\mu)=\big\langle D(\nabla\operatorname{sd})_{\gamma(\mu)}\gamma'(\mu),\gamma'(\mu)\big\rangle+\big\langle\nabla\operatorname{sd}(\gamma(\mu)),\gamma''(\mu)\big\rangle.$$
Since $|f(\mu)|\leq1/4$, Definition-Lemma~\ref{deflem:tube}(2) implies $\|D(\nabla\operatorname{sd})_{\gamma(\mu)}\|\leq4/3$. Since $\gamma$ is a geodesic of $M$, $\gamma''(\mu)$ is normal to $M$ and
$$|\gamma''(\mu)|=|\operatorname{II}(\gamma'(\mu),\gamma'(\mu))|\leq k_M.$$ Since $|\nabla\operatorname{sd}|=|\gamma'|=1$,
$$|f''(\mu)|\leq\frac43+k_M\leq2+k_M\quad\text{for any }\mu\in[-1,1].$$
Let $\mu_0\in(0,1]$. By Taylor's formula,
$$f(\mu_0)-f(0)-f'(0)\mu_0=\int_0^{\mu_0}(\mu_0-\mu)f''(\mu)d\mu,$$
so
$$|f'(0)|\mu_0\leq2\delta_1+\frac{(2+k_M)\mu_0^2}2.$$
If $\delta_1>0$, then $\delta_1^{1/2}\in(0,\frac12]$ since $\delta_1\leq\frac14$, and taking $\mu_0=\delta_1^{1/2}$ we obtain
$$|f'(0)|\leq2\delta_1^{1/2}+\Big(1+\frac{k_M}2\Big)\delta_1^{1/2}=\Big(3+\frac{k_M}2\Big)\delta_1^{1/2}.$$
If $\delta_1=0$, then $|f'(0)|\leq(2+k_M)\mu_0/2$ for any $\mu_0\in(0,1]$, so $f'(0)=0$. Since
$$f'(0)=\langle N_1(\operatorname{pr}(x)),V\rangle,$$
the lemma follows.
\end{proof}

\subsection{From distance to a graph end}\label{subsec:distance-graph}

\begin{lem}\label{lem:one-end}
Let $M\subset\mathbb R^3$ be a properly embedded minimal surface with exactly one end, and let $R>0$. Then $M\backslash\overline{\mathbb B}_R$ is non-empty and connected.
\end{lem}
\begin{proof}
Since $\Delta_M|x|^2=4$ on $M$, where $\Delta_M$ is the Laplace--Beltrami operator of $M$, the maximum principle shows that $M$ is unbounded and that the closure in $M$ of any connected component of $M\backslash\overline{\mathbb B}_R$ is not compact. Let $K:=M\cap\overline{\mathbb B}_R$. Then $K$ is compact and $M\backslash K=M\backslash\overline{\mathbb B}_R$. Since $M$ has exactly one end, exactly one connected component of $M\backslash K$ has non-compact closure in $M$. Thus $M\backslash\overline{\mathbb B}_R$ is non-empty and has exactly one connected component.
\end{proof}

\begin{prop}\label{prop:graph-end}
Let $M\subset\mathbb R^3$ be a properly embedded minimal surface with exactly one end and bounded Gauss curvature, and let $H$ be a helicoid. Assume that $\operatorname{dist}(x,H)\rightarrow0$ as $|x|\rightarrow+\infty$, $x\in M$. Then $M$ has a $C^1$ graph end over $H$.
\end{prop}

\begin{proof}
We divide the proof into several steps.

\medskip

\noindent\textbf{Step 1.} Let $U_0$ be a Euclidean isometry and $p\neq0$ with $H=U_0(H_p)$, and let $\Theta$ be a similarity of ratio $|p|^{-1}$ with $\Theta(H)=H_1$ (Definition-Lemma~\ref{deflem:helicoid}(3)). Since the hypotheses of the proposition are invariant under similarities, and by Lemma~\ref{lem:graph-end-invariance}(2) for $\Theta^{-1}$, possibly replacing $(M,H)$ with $(\Theta(M),H_1)$, we may assume that $H=H_1$.

\medskip

\noindent\textbf{Step 2.} In this step we fix the constants of the proof and show that the nearest-point projection is a local diffeomorphism on $M$ outside a ball. Let $k_M$ and $\delta$ be as in Definition-Lemma~\ref{deflem:angle}. Since the Gauss curvature of $M$ is bounded, $k_M<+\infty$. Since $\operatorname{dist}(x,H_1)\rightarrow0$ as $|x|\rightarrow+\infty$, $x\in M$,
\begin{equation}\label{eq:delta-limit}
\lim_{R\rightarrow+\infty}\delta(R)=0.
\end{equation}
Fix a real number $\delta_0\in(0,\frac14]$ with $(3+\frac{k_M}2)\delta_0^{1/2}\leq\frac12$, and fix $R_0>0$ with $\delta(R_0)\leq\delta_0$. Let
$$
\rho_1=R_0+2\qquad\text{and}\qquad M_1=M\backslash\overline{\mathbb B}_{\rho_1+1}.
$$
Let $N_1$, $\mathcal T$, $V_1$, $\operatorname{pr}$, and $\operatorname{sd}$ be as in Definition-Lemma~\ref{deflem:tube}.

Let $x\in M$ with $|x|\geq R_0$. Since $\delta(R_0)\leq\delta_0\leq\frac14$, Definition-Lemma~\ref{deflem:angle} implies $x\in V_1$ and
\begin{equation}\label{eq:sd-small}
|\operatorname{sd}(x)|=\operatorname{dist}(x,H_1)\leq\delta(|x|)\leq\delta(R_0)\leq\delta_0.
\end{equation}
We have
$$
x=H_1(\operatorname{pr}(x))+\operatorname{sd}(x)N_1(\operatorname{pr}(x)).
$$
Since $|N_1|=1$ and $|H_1(b)|=|b|$ for any $b\in\mathbb R^2$ (Definition-Lemma~\ref{deflem:helicoid}(1)),
\begin{equation}\label{eq:pr-norm}
\big||x|-|\operatorname{pr}(x)|\big|\leq|\operatorname{sd}(x)|\leq\delta_0.
\end{equation}

Let $x\in M$ with $|x|\geq R_0+1$, and let $V\in T_xM$. Since $|x|-1\geq R_0$, we have $\delta(|x|-1)\leq\delta_0$, and Definition-Lemma~\ref{deflem:angle} implies
\begin{equation}\label{eq:angle-half}
|\langle N_1(\operatorname{pr}(x)),V\rangle|\leq\Big(3+\frac{k_M}2\Big)\delta(|x|-1)^{1/2}|V|\leq\frac12|V|.
\end{equation}
For $V=N_1(\operatorname{pr}(x))$ the inequality \eqref{eq:angle-half} would read $1\leq\frac12$, so $N_1(\operatorname{pr}(x))\notin T_xM$. By Definition-Lemma~\ref{deflem:tube}(2), the kernel of the differential of $\operatorname{pr}$ at $x$ is $\mathbb RN_1(\operatorname{pr}(x))$. Since $\dim T_xM=2$, the differential of $\operatorname{pr}|_{M\cap V_1}$ at $x$ is an isomorphism $T_xM\rightarrow\mathbb R^2$. Since $M\cap V_1$ is open in $M$ and $\operatorname{pr}$ is smooth on $V_1$, the inverse function theorem implies:
\begin{equation}\label{eq:local-diffeo}
\begin{minipage}{0.85\textwidth}
any $x\in M$ with $|x|\geq R_0+1$ has an open neighborhood in $M$ on which $\operatorname{pr}$ is a diffeomorphism onto an open subset of $\mathbb R^2$.
\end{minipage}
\end{equation}

\medskip

\noindent\textbf{Step 3.} In this step we prove that $\operatorname{pr}$ is injective on $M_1$. Let
$$
\Gamma_1=\{x\in M\cap V_1:|\operatorname{pr}(x)|>\rho_1\},
$$
an open subset of $M$. For $x\in\Gamma_1$ we have
$$
|x|\geq|\operatorname{pr}(x)|-|\operatorname{sd}(x)|>\rho_1-1=R_0+1,
$$
so \eqref{eq:sd-small}, \eqref{eq:pr-norm}, and \eqref{eq:local-diffeo} hold at $x$. For $b\in W_{\rho_1}$ let
$$
I_b=\{s\in[-\delta_0,\delta_0]:\mathcal T(b,s)\in M\}.
$$
Let $b\in W_{\rho_1}$. Any $x\in\Gamma_1$ with $\operatorname{pr}(x)=b$ satisfies $x=\mathcal T(b,\operatorname{sd}(x))$ and $|\operatorname{sd}(x)|\leq\delta_0$ by \eqref{eq:sd-small}. Conversely, for $s\in I_b$ we have $\mathcal T(b,s)\in M\cap V_1$ and $\operatorname{pr}(\mathcal T(b,s))=b$. Thus
\begin{equation}\label{eq:fibre}
\Gamma_1\cap\operatorname{pr}^{-1}(b)=\{\mathcal T(b,s):s\in I_b\}.
\end{equation}
Since $M$ is closed in $\mathbb R^3$ and $\mathcal T$ is continuous, $I_b$ is compact, and if $b_j\in W_{\rho_1}$ converge to $b$ and $s_j\in I_{b_j}$, then, possibly passing to a subsequence, $s_j\rightarrow s$ for some $s\in I_b$. Let
$$
\Gamma_1^+=\{x\in\Gamma_1:\operatorname{sd}(x)=\max I_{\operatorname{pr}(x)}\}.
$$
For $x\in\Gamma_1$ we have $\operatorname{sd}(x)\in I_{\operatorname{pr}(x)}$, so $I_{\operatorname{pr}(x)}\neq\emptyset$. Since $\mathcal T$ is injective, \eqref{eq:fibre} implies that for any $b\in W_{\rho_1}$ with $I_b\neq\emptyset$,
$$
\Gamma_1^+\cap\operatorname{pr}^{-1}(b)=\{\mathcal T(b,\max I_b)\}.
$$
In particular $\operatorname{pr}$ is injective on $\Gamma_1^+$.

The set $\Gamma_1^+$ is closed in $\Gamma_1$. Suppose that $x_j\in\Gamma_1^+$ converge to $x\in\Gamma_1$ and $x\notin\Gamma_1^+$. Then there exists $s'\in I_{\operatorname{pr}(x)}$ with $s'>\operatorname{sd}(x)$. Let $x'=\mathcal T(\operatorname{pr}(x),s')$, so $x'\in\Gamma_1$ by \eqref{eq:fibre}, and let $s''=(s'+\operatorname{sd}(x))/2$. By \eqref{eq:local-diffeo} at $x'$ and the continuity of $\operatorname{sd}$, there exists an open neighborhood $\Gamma'$ of $x'$ in $\Gamma_1$ such that $\operatorname{pr}|_{\Gamma'}$ is a homeomorphism onto an open subset $\operatorname{pr}(\Gamma')$ of $\mathbb R^2$ and $\operatorname{sd}>s''$ on $\Gamma'$. Since $\operatorname{pr}(x_j)\rightarrow\operatorname{pr}(x)$ and $\operatorname{pr}(x)=\operatorname{pr}(x')$, for any $j\gg0$ there exists $x_j'\in\Gamma'$ with $\operatorname{pr}(x_j')=\operatorname{pr}(x_j)$. By \eqref{eq:fibre}, $\operatorname{sd}(x_j')\in I_{\operatorname{pr}(x_j)}$, and $\operatorname{sd}(x_j')>s''$. Since $\operatorname{sd}(x_j)\rightarrow\operatorname{sd}(x)$ and $\operatorname{sd}(x)<s''$, for any $j\gg0$,
$$
\max I_{\operatorname{pr}(x_j)}\geq\operatorname{sd}(x_j')>\operatorname{sd}(x_j),
$$
which contradicts $x_j\in\Gamma_1^+$.

The set $\Gamma_1^+$ is open in $\Gamma_1$. Suppose that $x\in\Gamma_1^+$ and that $x_j\in\Gamma_1\backslash\Gamma_1^+$ converge to $x$. For any $j$ let $s_j'=\max I_{\operatorname{pr}(x_j)}$ and $x_j'=\mathcal T(\operatorname{pr}(x_j),s_j')$. Then $s_j'>\operatorname{sd}(x_j)$, so $x_j'\neq x_j$, and $\operatorname{pr}(x_j')=\operatorname{pr}(x_j)$, $x_j'\in M$. Since $s_j'\in I_{\operatorname{pr}(x_j)}$ and $\operatorname{pr}(x_j)\rightarrow\operatorname{pr}(x)$, possibly passing to a subsequence, $s_j'\rightarrow s'$ for some $s'\in I_{\operatorname{pr}(x)}$, so $x_j'\rightarrow x'=\mathcal T(\operatorname{pr}(x),s')$, and
$$
s'=\lim_{j\rightarrow+\infty}s_j'\geq\lim_{j\rightarrow+\infty}\operatorname{sd}(x_j)=\operatorname{sd}(x).
$$
Since $x\in\Gamma_1^+$, $s'\leq\operatorname{sd}(x)$. Thus $s'=\operatorname{sd}(x)$ and $x'=\mathcal T(\operatorname{pr}(x),\operatorname{sd}(x))=x$. Hence $x_j\rightarrow x$, $x_j'\rightarrow x$, $x_j\neq x_j'$, and $\operatorname{pr}(x_j)=\operatorname{pr}(x_j')$, which contradicts \eqref{eq:local-diffeo} at $x$.

By Lemma~\ref{lem:one-end}, $M_1$ is non-empty and connected. We have $M_1\subset\Gamma_1$: for $x\in M_1$,
$$
|x|>\rho_1+1>R_0,
$$
so $x\in V_1$ and $|\operatorname{pr}(x)|\geq|x|-\delta_0>\rho_1$ by \eqref{eq:pr-norm}. Since $M_1$ is open in $M$, $\Gamma_1^+\cap M_1$ is open and closed in $M_1$. By Lemma~\ref{lem:one-end}, there exists $y\in M$ with $|y|>\rho_1+2$. Then $y\in\Gamma_1$. Let
$$
y^+=\mathcal T(\operatorname{pr}(y),\max I_{\operatorname{pr}(y)})\in\Gamma_1^+.
$$
Since $\operatorname{pr}(y^+)=\operatorname{pr}(y)$, \eqref{eq:pr-norm} at $y^+$ and at $y$ implies
$$
|y^+|\geq|\operatorname{pr}(y)|-\delta_0\geq|y|-2\delta_0>\rho_1+1,
$$
so $y^+\in\Gamma_1^+\cap M_1$. Since $M_1$ is connected, $M_1\subset\Gamma_1^+$, and $\operatorname{pr}$ is injective on $M_1$. By \eqref{eq:local-diffeo}, $\operatorname{pr}|_{M_1}$ is an injective local diffeomorphism into $\mathbb R^2$, so $\operatorname{pr}|_{M_1}$ is a diffeomorphism of $M_1$ onto the open set $\operatorname{pr}(M_1)\subset\mathbb R^2$.

\medskip

\noindent\textbf{Step 4.} In this step we construct the data of Definition~\ref{defn:graph-end}. Let $R=\rho_1+2$ and $A=\operatorname{pr}(M_1)\cap W_R$, an open subset of $\mathbb R^2$. By Lemma~\ref{lem:one-end}, there exists $x\in M$ with $|x|>R+1$. Then $x\in M_1$ and $|\operatorname{pr}(x)|\geq|x|-\delta_0>R$ by \eqref{eq:pr-norm}, so $\operatorname{pr}(x)\in A$ and $A\neq\emptyset$. The set $A$ is closed in $W_R$: let $b_j\in A$ converge to $b\in W_R$, and let $x_j\in M_1$ with $\operatorname{pr}(x_j)=b_j$. By \eqref{eq:sd-small}, $x_j=\mathcal T(b_j,s_j)$ with $s_j\in I_{b_j}$. Possibly passing to a subsequence, $s_j\rightarrow s$ for some $s\in I_b$, so $x_j\rightarrow x=\mathcal T(b,s)\in M$ and $\operatorname{pr}(x)=b$, and
$$
|x|\geq|H_1(b)|-|s|=|b|-|s|>R-\delta_0>\rho_1+1,
$$
so $x\in M_1$ and $b\in A$. Since $W_R$ is connected, $A=W_R$, that is,
$$
W_R\subset\operatorname{pr}(M_1).
$$
Let
$$
\Xi=(\operatorname{pr}|_{M_1})^{-1}\big|_{W_R}:W_R\rightarrow M\qquad\text{and}\qquad u=\operatorname{sd}\circ\Xi:W_R\rightarrow[-\delta_0,\delta_0].
$$
Since $\Xi$ and $\operatorname{sd}$ are smooth, $u\in C^1(W_R)$. For $b\in W_R$,
$$
\Xi(b)=\mathcal T\big(\operatorname{pr}(\Xi(b)),\operatorname{sd}(\Xi(b))\big)=\mathcal T(b,u(b))=H_1(b)+u(b)N_1(b).
$$
By \textbf{Step 3}, $\Xi$ is a diffeomorphism, in particular a homeomorphism, of $W_R$ onto the open subset $\Xi(W_R)$ of $M$. Let $K=M\backslash\Xi(W_R)$, a closed subset of $M$. For $x\in M$ with $|x|>R+1$ we have $x\in M_1$ and $|\operatorname{pr}(x)|\geq|x|-\delta_0>R$ by \eqref{eq:pr-norm}, so $\operatorname{pr}(x)\in W_R$, and $\Xi(\operatorname{pr}(x))=x$ since $\operatorname{pr}$ is injective on $M_1$. Thus $K\subset\overline{\mathbb B}_{R+1}$. Since $M$ is closed in $\mathbb R^3$, $K$ is compact. The complement $\mathbb R^2\backslash W_R$ is compact.

\medskip

\noindent\textbf{Step 5.} In this step we prove that $|u(b)|+|\nabla u(b)|\rightarrow0$ as $|b|\rightarrow+\infty$, $b\in W_R$. Let $b\in W_R$ and $x=\Xi(b)$. Then $x\in M_1$ and $|x|\geq|b|-\delta_0$ by \eqref{eq:pr-norm}. By \eqref{eq:sd-small} and since $\delta$ is decreasing (Definition-Lemma~\ref{deflem:angle}),
$$
|u(b)|=|\operatorname{sd}(x)|\leq\delta(|x|)\leq\delta(|b|-\delta_0).
$$

We identify a tangent vector $w$ of $\mathbb R^2$ at $b$ with $dH_1(b)(w)\in T_{H_1(b)}H_1$, and we write $|w|$ for the Euclidean norm of $dH_1(b)(w)$ in $\mathbb R^3$, which is the norm of the induced metric of $H_1$. By Definition-Lemma~\ref{deflem:helicoid}(2) with $p=1$ and the Cauchy--Schwarz inequality,
$$
|\nabla u(b)|=\sup\{|du_b(w)|:w\in T_{H_1(b)}H_1,\ |w|=1\}.
$$
Let $w\in T_{H_1(b)}H_1$, and let $dN_1(b)(w)$ be the derivative of $N_1$ at $b$ in the direction of $w$. Differentiating $\Xi=H_1+uN_1$,
$$
d\Xi_b(w)=w+u(b)dN_1(b)(w)+du_b(w)N_1(b).
$$
Since $\langle N_1(b),w\rangle=0$ and $\langle N_1(b),dN_1(b)(w)\rangle=0$ (as $|N_1|=1$),
$$
\langle N_1(b),d\Xi_b(w)\rangle=du_b(w).
$$
Since $d\Xi_b(w)\in T_xM$, $\operatorname{pr}(x)=b$ and $|x|>\rho_1+1>R_0+1$, \eqref{eq:angle-half} implies
$$
|du_b(w)|\leq c_b|d\Xi_b(w)|,\qquad\text{where }c_b=\Big(3+\frac{k_M}2\Big)\delta(|\Xi(b)|-1)^{1/2}\leq\frac12.
$$
By Definition-Lemma~\ref{deflem:tube}(2), $|dN_1(b)(w)|\leq|w|$. Since $|u(b)|\leq\delta_0\leq\frac14$, we have
$$
|d\Xi_b(w)|\leq\frac54|w|+|du_b(w)|.
$$
Thus
$$
|du_b(w)|\leq\frac54c_b|w|+c_b|du_b(w)|,
$$
and since $1-c_b\geq\frac12$,
$$
|du_b(w)|\leq\frac52c_b|w|.
$$
Since $|\Xi(b)|-1\geq|b|-\delta_0-1\geq|b|-2>0$ and $\delta$ is decreasing, $c_b\leq(3+\frac{k_M}2)\delta(|b|-2)^{1/2}$. Hence
$$
|u(b)|+|\nabla u(b)|\leq\delta(|b|-\delta_0)+\frac52\Big(3+\frac{k_M}2\Big)\delta(|b|-2)^{1/2},
$$
and the right-hand side tends to $0$ as $|b|\rightarrow+\infty$ by \eqref{eq:delta-limit}.

By \textbf{Steps 4 and 5}, $K$, $W_R$, and $u$ satisfy the conditions of Definition~\ref{defn:graph-end} for $M$ and $H_1$, so $M$ has a $C^1$ graph end over $H_1$. The proposition follows.
\end{proof}

\subsection{Membership and examples}\label{subsec:membership}

\begin{prop}\label{prop:membership}
Let $M\subset\mathbb R^3$ be a connected, properly embedded minimal surface homeomorphic to a torus with one point removed, and let $\ell_1,\ell_2\subset M$ be straight lines with orthogonal directions. Let $\widehat H$ be a helicoid as in Construction-Theorem~\ref{consthm:bb}(4). Then $M$ has a $C^1$ graph end over $\widehat H$, one of $\ell_1$, $\ell_2$ is the axis of $\widehat H$, and the other is a ruling of $\widehat H$. In particular $M\in\mathcal C$.
\end{prop}

\begin{proof}
By Lemma~\ref{lem:lines-meet}(2), there exists $x_0\in\mathbb R^3$ with $\ell_1\cap\ell_2=\{x_0\}$.

Let $U'$ be a Euclidean isometry and let $p\neq0$ with $\widehat H=U'(H_p)$. Let $i\in\{1,2\}$ and $y\in U'^{-1}(\ell_i)$. Then $U'(y)\in\ell_i\subset M$, and
$$
\operatorname{dist}(y,H_p)=\operatorname{dist}(U'(y),\widehat H)\qquad\text{and}\qquad|U'(y)|\geq|y|-|U'(0)|.
$$
Hence $\operatorname{dist}(y,H_p)\rightarrow0$ as $|y|\rightarrow+\infty$, $y\in U'^{-1}(\ell_i)$, in both directions along $U'^{-1}(\ell_i)$. Moreover $U'^{-1}(x_0)\in U'^{-1}(\ell_1)\cap U'^{-1}(\ell_2)$, and the directions of $U'^{-1}(\ell_1)$ and $U'^{-1}(\ell_2)$ are orthogonal, since the linear part of $U'$ is orthogonal. By Lemma~\ref{lem:line}(2), one of $U'^{-1}(\ell_1)$, $U'^{-1}(\ell_2)$ is $Z$ and the other is a ruling of $H_p$. Possibly reordering indices, we may assume that $U'^{-1}(\ell_1)$ is $Z$ and $U'^{-1}(\ell_2)$ is a ruling of $H_p$. By Definition-Lemma~\ref{deflem:axis}, $\ell_1$ is the axis of $\widehat H$ and $\ell_2$ is a ruling of $\widehat H$.

Since $M$ is homeomorphic to a torus with one point removed, $M$ has exactly one end.

Since $M$ is closed in $\mathbb R^3$, it is complete, and since $M$ is embedded, without boundary, and of finite topology, being homeomorphic to a torus with one point removed, the Gauss curvature of $M$ is bounded \cite[Corollary~1.2]{MP19}.

By Proposition~\ref{prop:graph-end}, $M$ has a $C^1$ graph end over $\widehat H$. Definition~\ref{defn:class}(1) and~(2) are hypotheses of the proposition. Definition~\ref{defn:class}(3) holds with $H=\widehat H$ and $\ell=\ell_2$: $M$ has a $C^1$ graph end over $\widehat H$, the axis $\ell_1$ of $\widehat H$ is contained in $M$, $\ell_2\subset M$, and the direction of $\ell_2$ is orthogonal to the direction of $\ell_1$. Thus $M\in\mathcal C$.
\end{proof}

\begin{prop}\label{prop:examples}
Let $M_{\text{WHW}}$ be an embedded $\mathcal He_1$ in the sense of Conjecture~\ref{conj:whw} (one exists by \cite[Theorem~1]{WHW09}), and let $M_{\text{HW}}$ be an embedded, symmetric, nonperiodic genus $1$ helicoid in the sense of \cite[pp.~767--768]{HW08} (one exists by \cite[Theorem~1.1]{HW08}). Then $M_{\text{WHW}}\in\mathcal C$ and $M_{\text{HW}}\in\mathcal C$. In particular $\mathcal C\neq\emptyset$.
\end{prop}

\begin{proof}
By the definition in Conjecture~\ref{conj:whw} \cite[p.~350, (1)]{WHW09}, $M_{\text{WHW}}$ is a properly immersed minimal surface of genus $1$ with exactly one end, which contains a vertical line and a horizontal line, and $M_{\text{WHW}}$ is embedded. Thus $M_{\text{WHW}}$ is a properly embedded minimal surface, connected since $M_{\text{WHW}}$ has exactly one end and any connected component of $M_{\text{WHW}}$ is non-compact ($\mathbb R^3$ contains no compact minimal surface without boundary). Since $M_{\text{WHW}}$ is closed in $\mathbb R^3$, $M_{\text{WHW}}$ is orientable. A connected, orientable, non-compact surface of genus $1$ with exactly one end is homeomorphic to a torus with one point removed \cite[Theorem~1]{Ric63}. The vertical line and the horizontal line in $M_{\text{WHW}}$ have orthogonal directions $e_3$ and $v\in\mathbb R^2\times\{0\}$.

By \cite[pp.~767--768]{HW08}, $M_{\text{HW}}$ is a properly immersed minimal surface which is conformally a torus with one point removed and contains $L$ and $Z$, and $M_{\text{HW}}$ is embedded. Thus $M_{\text{HW}}$ is a properly embedded minimal surface homeomorphic to a torus with one point removed, in particular connected. The lines $L$ and $Z$ have orthogonal directions $e_1$ and $e_3$.

By Proposition~\ref{prop:membership}, $M_{\text{WHW}}\in\mathcal C$ and $M_{\text{HW}}\in\mathcal C$. Since $M_{\text{WHW}}\in\mathcal C$, $\mathcal C\neq\emptyset$.
\end{proof}

\section{Poles of the Weierstrass data at the end}\label{sec:end}

In this section we prove Definition-Proposition~\ref{defprop:end}: for $M\in\mathcal C$ in standard position, the forms $dh$ and $\Omega$ of Definition~\ref{defn:weierstrass} have poles of order $2$ at the end $E$.

\begin{deflem}\label{deflem:half-turns}
Let $M\in\mathcal C$ be in standard position, let $N$ be a unit normal field of $M$, equip $M$ with the complex structure of $(M,N)$, and let $\overline M=M\cup\{E\}$ be as in Construction-Theorem~\ref{consthm:bb}(2). Then:
\begin{enumerate}
\item The restrictions $R_Z|_M$ and $R_L|_M$ are maps of $M$ onto $M$ and extend to antiholomorphic involutions $\widehat R_Z$ and $\widehat R_L$ of $\overline M$ with $\widehat R_Z(E)=\widehat R_L(E)=E$.
\item $\Fix(\widehat R_Z)=Z\cup\{E\}$ and $\Fix(\widehat R_L)=L\cup\{E\}$, where $\Fix$ denotes the fixed point set.
\item $\rho:=\widehat R_Z\widehat R_L=\widehat R_L\widehat R_Z$ is a holomorphic involution of $\overline M$ with $\rho(E)=E$ whose restriction to $M$ is $R_ZR_L|_M$ (Proposition~\ref{prop:standard}(5)).
\end{enumerate}
\end{deflem}

\begin{proof}
We prove (1). By Proposition~\ref{prop:standard}(5), $R_Z(M)=M$ and $R_L(M)=M$. Let $(R,A,a)$ be $(R_Z,Z,e_3)$ or $(R_L,L,e_1)$. Since $R$ is an isometry of $\mathbb R^3$, the restriction $R|_M$ is a diffeomorphism of $M$ preserving the induced metric, hence conformal. Let $x\in A$. Since $A\subset M$, we have $a\in T_xM$. We let $v\in T_xM$ be a unit vector with $v\perp a$. Since $R(x)=x$, $Ra=a$, and $Rv=-v$, the differential $d(R|_M)_x$ has determinant $-1$ on $T_xM$. The set of points of $M$ at which $d(R|_M)$ preserves the orientation is open and closed in $M$, and $M$ is connected. Thus $R|_M$ reverses the orientation at any point of $M$. Being conformal and orientation reversing, $R|_M$ is antiholomorphic for the complex structure of $(M,N)$.

Since $\overline M$ is compact and $E$ is not an isolated point of $\overline M$, the space $\overline M$ is the one-point compactification of $M=\overline M\backslash\{E\}$. Thus, for $R\in\{R_Z,R_L\}$, the homeomorphism $R|_M$ of $M$ extends to a homeomorphism $\widehat R$ of $\overline M$ with $\widehat R(E)=E$. We let $\widehat R_Z$ and $\widehat R_L$ be the extensions of $R_Z|_M$ and $R_L|_M$. Let $z_E$ be a holomorphic coordinate centered at $E$. The function $\overline{z_E}\circ\widehat R$ is defined on a neighborhood of $E$, holomorphic off $E$ since $R|_M$ is antiholomorphic, and continuous at $E$. By Riemann's removable singularity theorem, $\overline{z_E}\circ\widehat R$ is holomorphic at $E$, so $\widehat R$ is antiholomorphic on $\overline M$. Since $R^2=\id_{\mathbb R^3}$, the map $\widehat R^2$ is the identity on the dense subset $M$ of $\overline M$, hence on $\overline M$. This proves (1).

We prove (2). The fixed point set of $R_Z$ in $\mathbb R^3$ is $Z$, and $Z\subset M$, so $\Fix(R_Z|_M)=Z$. Since $\widehat R_Z(E)=E$, we obtain $\Fix(\widehat R_Z)=Z\cup\{E\}$. Likewise, the fixed point set of $R_L$ in $\mathbb R^3$ is $L$, and $L\subset M$, so $\Fix(\widehat R_L)=L\cup\{E\}$.

We prove (3). Since $R_Z$ and $R_L$ are diagonal, $R_ZR_L=R_LR_Z$. Thus the continuous maps $\widehat R_Z\widehat R_L$ and $\widehat R_L\widehat R_Z$ coincide on the dense subset $M$, hence on $\overline M$, and on $M$ they are the restriction of $R_ZR_L$. As a composite of two antiholomorphic maps, $\rho$ is holomorphic, and
$$\rho^2=\widehat R_Z\widehat R_L\widehat R_Z\widehat R_L=\widehat R_Z^2\widehat R_L^2=\id_{\overline M}.$$
Moreover $\rho(E)=E$ by (1).
\end{proof}

\begin{lem}\label{lem:axis-normal}
Let $M\in\mathcal C$ be in standard position with pitch $p$, and let $N$ be a unit normal field of $M$. Then there exists $\epsilon_0\in\{1,-1\}$ with
$$N(0,0,s)-\epsilon_0\operatorname{sgn}(p)\big(\sin(s/p),-\cos(s/p),0\big)\rightarrow0\qquad(|s|\rightarrow+\infty).$$
\end{lem}

\begin{proof}
Since $M$ is in standard position with pitch $p$, $M$ has a $C^1$ graph end over $H_p$ (Definition~\ref{defn:standard}). We let $K$, $W$, $u$ be as in Definition~\ref{defn:graph-end} for $M$ and $H_p$, and $\Xi(b)=H_p(b)+u(b)N_p(b)$ for $b\in W$. For $b=(r,\theta)\in\mathbb R^2$ let $\langle r\rangle_p=(r^2+p^2)^{1/2}$ and
$$e_r=\partial_rH_p=(\cos\theta,\sin\theta,0)\qquad\text{and}\qquad e_\theta=\langle r\rangle_p^{-1}\partial_\theta H_p=\langle r\rangle_p^{-1}(-r\sin\theta,r\cos\theta,p).$$
By Definition-Lemma~\ref{deflem:helicoid}(2), $(e_r,e_\theta,N_p)$ is an orthonormal basis of $\mathbb R^3$, and a direct calculation gives $e_r\times e_\theta=N_p$, so $e_\theta\times N_p=e_r$ and $N_p\times e_r=e_\theta$. Differentiating the formula for $N_p$ in Definition-Lemma~\ref{deflem:helicoid}(2),
$$\partial_\theta N_p=\frac p{\langle r\rangle_p}e_r\qquad\text{and}\qquad\partial_rN_p=\frac p{\langle r\rangle_p^2}e_\theta.$$
Hence, with $A_1=pu/\langle r\rangle_p^2$, $B_1=u_r$, and $B_2=u_\theta/\langle r\rangle_p$, on $W$ we have
$$\partial_r\Xi=e_r+A_1e_\theta+B_1N_p\qquad\text{and}\qquad\langle r\rangle_p^{-1}\partial_\theta\Xi=e_\theta+A_1e_r+B_2N_p,$$
and
$$\partial_r\Xi\times\langle r\rangle_p^{-1}\partial_\theta\Xi=(1-A_1^2)N_p+(A_1B_2-B_1)e_r+(A_1B_1-B_2)e_\theta.$$
Here $|A_1|\leq|u|/|p|$, since $\langle r\rangle_p^2\geq p^2$, and $|B_1|,|B_2|\leq|\nabla u|$ by the formula for $|\nabla u|$ in Definition-Lemma~\ref{deflem:helicoid}(2). By Definition~\ref{defn:graph-end}, $|u(b)|+|\nabla u(b)|\rightarrow0$ as $|b|\rightarrow+\infty$, and $\mathbb R^2\backslash W$ is compact, so there exists $R>0$ with $W_R\subset W$ and $|u|/|p|+|\nabla u|<\frac12$ on $W_R$. For $b\in W_R$ the cross product above is non-zero, as its $N_p$-component is $1-A_1^2>0$, so $d\Xi_b$ is injective. Since $\Xi$ is a $C^1$ map with values in the smooth surface $M$, $d\Xi_b(\mathbb R^2)\subset T_{\Xi(b)}M$, and by dimension $d\Xi_b(\mathbb R^2)=T_{\Xi(b)}M$. Hence $N(\Xi(b))=\pm\widetilde n(b)$, where $\widetilde n(b)$ is the cross product above divided by its length, and $|\widetilde n(b)-N_p(b)|\rightarrow0$ as $|b|\rightarrow+\infty$, since $A_1$, $B_1$, $B_2$ tend to $0$. For $b\in W_R$ let $\epsilon_0(b)\in\{1,-1\}$ be defined by $N(\Xi(b))=\epsilon_0(b)\widetilde n(b)$. The function $\epsilon_0$ is continuous and $W_R$ is connected, so $\epsilon_0$ is a constant in $\{1,-1\}$, and
\begin{equation}\label{eq:axis-end-normal}
N(\Xi(b))-\epsilon_0N_p(b)\rightarrow0\qquad(|b|\rightarrow+\infty,\ b\in W_R).
\end{equation}

By Lemma~\ref{lem:graph-end-exterior}(2) (applicable by Definition~\ref{defn:class}(2)), there exists $R'\geq R$ such that $K_{R'}$, $W_{R'}$, $u|_{W_{R'}}$ are as in Definition~\ref{defn:graph-end} for $M$ and $H_p$ and $\sup_{W_{R'}}|u|<|p|$. Since $K_{R'}$ is compact, there exists $R''>0$ with $K_{R'}\subset\mathbb B_{R''}$. Let $s\in\mathbb R$ with $|s|\geq R''$. Since $Z\subset M$ (Definition~\ref{defn:standard}), $x=(0,0,s)$ is a point of $M\backslash K_{R'}$, so $x=\Xi(b)$ for some $b\in W_{R'}$. Since
$$H_p(b)+u(b)N_p(b)=x=H_p(0,s/p)+0\cdot N_p(0,s/p)\qquad\text{and}\qquad|u(b)|<|p|,$$
Definition-Lemma~\ref{deflem:tube}(3) gives $b=(0,s/p)$. Thus $|b|=|s|/|p|\rightarrow+\infty$ as $|s|\rightarrow+\infty$, and by Definition-Lemma~\ref{deflem:helicoid}(2),
$$N_p(0,\theta)=\operatorname{sgn}(p)(\sin\theta,-\cos\theta,0)\qquad\text{for }\theta\in\mathbb R.$$
By \eqref{eq:axis-end-normal},
\begin{equation*}N(0,0,s)-\epsilon_0\operatorname{sgn}(p)\big(\sin(s/p),-\cos(s/p),0\big)\rightarrow0\qquad(|s|\rightarrow+\infty).\qedhere\end{equation*}
\end{proof}

\begin{lem}\label{lem:rotation}
Let $M\in\mathcal C$ be in standard position with pitch $p$, let $N$ be a unit normal field of $M$, and let $g$, $dh$, $\Omega=dg/g$ be the Weierstrass data of $(M,N)$. Let $\overline M$, $E$, the rotation $U$, $\alpha'\in\mathbb R$, and $g'$, $dh'$, $\Omega'$ be as in Construction-Theorem~\ref{consthm:bb}(2) and (3) for $(M,N)$. Then there exists $\epsilon\in\{1,-1\}$ with $Ue_3=\epsilon e_3$, $U^*dh'=\epsilon dh$, and $U^*\Omega'=\epsilon\Omega$.
\end{lem}

\begin{proof}
Let $M'$ and $N'$ be as in Construction-Theorem~\ref{consthm:bb}(3). We identify $M$ with $\overline M\backslash\{E\}$, write $*$ for the Hodge star of the Riemann surface $M$, and, for $\mathbf e'\in\mathbb R^3$, regard $\langle x,\mathbf e'\rangle$ as a function of $x\in M$. We divide the proof into several steps.

\medskip

\noindent\textbf{Step 0.} In this step we write the data of $(M',N')$, pulled back to $M$ by $U$, in terms of $\mathbf e:=U^{-1}e_3$.

Since $U$ is a rotation, $(U^{-1}e_1,U^{-1}e_2,\mathbf e)$ is a positively oriented orthonormal basis of $\mathbb R^3$. For $\mathbf e'\in\mathbb R^3$ let
$$dh_{\mathbf e'}=d\langle x,\mathbf e'\rangle+i{*d\langle x,\mathbf e'\rangle}.$$
In a local coordinate $z=\xi_1+i\xi_2$ on $M$ we have $*d\xi_1=d\xi_2$ and $*d\xi_2=-d\xi_1$, so
$$dh_{\mathbf e'}=\big(\partial_{\xi_1}\langle x,\mathbf e'\rangle-i\partial_{\xi_2}\langle x,\mathbf e'\rangle\big)dz=2\partial\langle x,\mathbf e'\rangle,$$
and $dh_{\mathbf e'}$ depends $\mathbb R$-linearly on $\mathbf e'$. Since
$$x_3\circ U=\langle U(\cdot),e_3\rangle=\langle\cdot,\mathbf e\rangle\qquad\text{on }M$$
and $U:M\rightarrow M'$ is biholomorphic (Lemma~\ref{lem:weierstrass}(3)), hence commutes with the Hodge stars, we have $U^*dh'=dh_{\mathbf e}$. Let
$$g_{\mathbf e}=g'\circ U\qquad\text{and}\qquad\Omega_{\mathbf e}=U^*\Omega'=dg_{\mathbf e}/g_{\mathbf e}.$$
Since $N(x)=U^{-1}N'(Ux)$ for $x\in M$, Lemma~\ref{lem:weierstrass}(1) for $(M',N')$ at $Ux$ implies
\begin{equation}\label{eq:normal-rotated}
N=\frac{2\operatorname{Re}g_{\mathbf e}U^{-1}e_1+2\Ima g_{\mathbf e}U^{-1}e_2+(|g_{\mathbf e}|^2-1)\mathbf e}{|g_{\mathbf e}|^2+1}.
\end{equation}
Let $\Phi'=(\Phi'_1,\Phi'_2,\Phi'_3)$ be the form $\Phi$ of $(M',N')$ (Definition~\ref{defn:weierstrass}). By the Weierstrass representation of $M'$, pulled back by $U$, we have
$$d\langle x,U^{-1}e_j\rangle=d(x_j\circ U)=\operatorname{Re}U^*\Phi'_j\qquad\text{for }j\in\{1,2\},$$
where
$$U^*\Phi'_1=\tfrac12\big(g_{\mathbf e}^{-1}-g_{\mathbf e}\big)dh_{\mathbf e}\qquad\text{and}\qquad U^*\Phi'_2=\tfrac i2\big(g_{\mathbf e}^{-1}+g_{\mathbf e}\big)dh_{\mathbf e}$$
are holomorphic $1$-forms on $M$. Since $\operatorname{Re}dh_{U^{-1}e_j}=d\langle x,U^{-1}e_j\rangle$ and a holomorphic $1$-form is determined by its real part, $U^*\Phi'_j=dh_{U^{-1}e_j}$ for $j\in\{1,2\}$. Hence, for $c_1,c_2,c_3\in\mathbb R$ and
$$\mathbf e'=c_1U^{-1}e_1+c_2U^{-1}e_2+c_3\mathbf e,$$
we have
\begin{equation}\label{eq:dh-direction}
dh_{\mathbf e'}=\big(C_1g_{\mathbf e}^{-1}+C_2g_{\mathbf e}+C_3\big)dh_{\mathbf e},\qquad C_1=\frac{c_1+ic_2}2,\quad C_2=\frac{-c_1+ic_2}2,\quad\text{and}\quad C_3=c_3.
\end{equation}
In particular $|C_1|=|C_2|=\frac12(c_1^2+c_2^2)^{1/2}$, and $C_1\neq0$ if and only if $\mathbf e'\neq\langle\mathbf e',\mathbf e\rangle\mathbf e$.

\medskip

\noindent\textbf{Step 1.} In this step we write $g_{\mathbf e}$ near $E$ and prove that $\mathbf e$ and $-\mathbf e$ are the only unit vectors $\mathbf e'$ for which $dh_{\mathbf e'}$ is meromorphic at $E$.

By Construction-Theorem~\ref{consthm:bb}(3), $dh_{\mathbf e}=U^*dh'$ and $\Omega_{\mathbf e}=U^*\Omega'$ extend to meromorphic $1$-forms on $\overline M$ with poles of order exactly $2$ at $E$. Since $dh_{\mathbf e}$ is holomorphic on $M$, the point $E$ is the only pole of $dh_{\mathbf e}$, and the residue theorem on the compact Riemann surface $\overline M$ implies $\operatorname{Res}_Edh_{\mathbf e}=0$. If $\alpha'=0$, then $\Omega_{\mathbf e}$ would be holomorphic at $E$ by Construction-Theorem~\ref{consthm:bb}(3). Thus $\alpha'\neq0$. The meromorphic $1$-form
$$\Psi:=\Omega_{\mathbf e}-i\alpha'dh_{\mathbf e}$$
on $\overline M$ is holomorphic at $E$ by Construction-Theorem~\ref{consthm:bb}(3). We let $w$ be a holomorphic coordinate centered at $E$ on an open neighborhood $D$ of $E$ such that $w(D)$ is an open disc and $\Psi$ is holomorphic on $D$, and we identify $D$ with $w(D)$ by $w$. Then $D\backslash\{E\}\subset M$. On $D\backslash\{E\}$ the forms $dh_{\mathbf e}$ and $\Omega_{\mathbf e}=\Psi+i\alpha'dh_{\mathbf e}$ are holomorphic, so $g_{\mathbf e}$ has no zeros and no poles in $D\backslash\{E\}$, since at a zero or a pole of order $m\geq1$ of $g_{\mathbf e}$ the form $dg_{\mathbf e}/g_{\mathbf e}$ has residue $m$ or $-m$. Since $dh_{\mathbf e}$ has a pole of order $2$ with residue $0$ at $E$, there exist $h_{-1}\in\mathbb C\backslash\{0\}$ and a holomorphic function $h_0$ on $D$ such that the function
$$h_{\mathbf e}:=h_{-1}w^{-1}+h_0\quad\text{on }D\backslash\{E\}$$
satisfies $d(h_{\mathbf e})=dh_{\mathbf e}$. Let $\Psi_0$ be a holomorphic function on $D$ with $d\Psi_0=\Psi$. On the connected set $D\backslash\{E\}$,
$$d\big(g_{\mathbf e}\exp(-i\alpha'h_{\mathbf e}-\Psi_0)\big)=g_{\mathbf e}\exp(-i\alpha'h_{\mathbf e}-\Psi_0)\big(\Omega_{\mathbf e}-i\alpha'dh_{\mathbf e}-\Psi\big)=0.$$
Thus there exists a holomorphic function $\Upsilon$ on $D$ without zeros, a non-zero constant multiple of $\exp(\Psi_0)$, such that
\begin{equation}\label{eq:g-local}
g_{\mathbf e}=\exp(i\alpha'h_{\mathbf e})\Upsilon\qquad\text{on }D\backslash\{E\}.
\end{equation}
Possibly shrinking $D$ to a smaller disc centered at $E$, we may assume that $|w|<1$ on $D$ and that there exist constants $B>0$ and $\delta>0$ with
$$|\alpha'h_0|\leq B\qquad\text{and}\qquad\delta\leq|\Upsilon|\leq1/\delta\qquad\text{on }D.$$
Since $i\alpha'h_{-1}\neq0$, the point $w=i\alpha'h_{-1}/\lambda$ is in $D$ for any sufficiently large $\lambda>0$. At $w=i\alpha'h_{-1}/\lambda$ we have $i\alpha'h_{\mathbf e}(w)=\lambda+i\alpha'h_0(w)$, so $|i\alpha'h_{\mathbf e}(w)-\lambda|\leq B$ and $|\exp(i\alpha'h_{\mathbf e}(w))|\geq e^{\lambda-B}$. Since $|w|=|\alpha'h_{-1}|/\lambda$ there, \eqref{eq:g-local} implies, for any $n\in\mathbb N$ and $w=i\alpha'h_{-1}/\lambda$,
\begin{equation}\label{eq:g-ray}
|g_{\mathbf e}(w)||w|^n\geq\delta e^{\lambda-B}|\alpha'h_{-1}|^n\lambda^{-n}\rightarrow+\infty\qquad(\lambda\rightarrow+\infty).
\end{equation}

\begin{claim}\label{claim:direction}
Let $\mathbf e'\in\mathbb R^3$ be a unit vector. Assume that $dh_{\mathbf e'}$ extends to a meromorphic $1$-form on a neighborhood of $E$ in $\overline M$. Then $\mathbf e'\in\{\mathbf e,-\mathbf e\}$.
\end{claim}

\begin{proof}
Write $\mathbf e'=c_1U^{-1}e_1+c_2U^{-1}e_2+c_3\mathbf e$ and let $C_1$, $C_2$, $C_3$ be as in \eqref{eq:dh-direction}. Suppose that $\mathbf e'\neq\langle\mathbf e',\mathbf e\rangle\mathbf e$, that is, $C_1\neq0$. Then also $C_2\neq0$. By \eqref{eq:dh-direction}, the function
$$\varphi_{\mathbf e'}:=dh_{\mathbf e'}/dh_{\mathbf e}-C_3=C_1g_{\mathbf e}^{-1}+C_2g_{\mathbf e}$$
is a quotient of $1$-forms meromorphic at $E$ with $dh_{\mathbf e}\not\equiv0$, hence meromorphic at $E$. Thus there exist a neighborhood $D_0\subset D$ of $E$, a constant $B_0>0$, and $n\in\mathbb N$ with $|\varphi_{\mathbf e'}(w)|\leq B_0|w|^{-n}$ for $w\in D_0\backslash\{E\}$. Since $|w|<1$ on $D_0$, at any point of $D_0\backslash\{E\}$ with $|g_{\mathbf e}|\geq1$ we have
$$|C_2||g_{\mathbf e}|\leq|\varphi_{\mathbf e'}|+|C_1||g_{\mathbf e}|^{-1}\leq B_0|w|^{-n}+|C_1|,$$
so $|g_{\mathbf e}(w)||w|^n\leq\max\{1,(B_0+|C_1|)/|C_2|\}$ on $D_0\backslash\{E\}$, which contradicts \eqref{eq:g-ray}. Hence $C_1$ and $C_2$ vanish, so $c_1$ and $c_2$ vanish and $\mathbf e'=c_3\mathbf e$. Since $\mathbf e'$ is a unit vector, $\mathbf e'\in\{\mathbf e,-\mathbf e\}$.
\end{proof}

\medskip

\noindent\textbf{Step 2.} In this step we prove that $\mathbf e\in\{e_3,-e_3\}$ or $\mathbf e\perp e_3$.

By Definition-Lemma~\ref{deflem:half-turns}(1), $\widehat R_Z$ is an antiholomorphic involution of $\overline M$ with $\widehat R_Z(E)=E$ and $\widehat R_Z|_M=R_Z|_M$. Since $R_Z$ is orthogonal and symmetric,
$$\langle x,\mathbf e\rangle\circ\widehat R_Z=\langle R_Z(x),\mathbf e\rangle=\langle x,R_Z\mathbf e\rangle\qquad\text{on }M.$$ Since $\widehat R_Z|_M$ is conformal and orientation reversing,
$$\widehat R_Z^*\big({*d\langle x,\mathbf e\rangle}\big)=-{*d\langle x,R_Z\mathbf e\rangle}.$$
Therefore
$$\widehat R_Z^*dh_{\mathbf e}=d\langle x,R_Z\mathbf e\rangle-i{*d\langle x,R_Z\mathbf e\rangle}=\overline{dh_{R_Z\mathbf e}},\qquad\text{that is,}\qquad dh_{R_Z\mathbf e}=\overline{\widehat R_Z^*dh_{\mathbf e}}\quad\text{on }M.$$
Since $\widehat R_Z$ is antiholomorphic and fixes $E$, and $dh_{\mathbf e}$ is meromorphic at $E$, the form $\overline{\widehat R_Z^*dh_{\mathbf e}}=dh_{R_Z\mathbf e}$ is meromorphic at $E$. Since $R_Z\mathbf e$ is a unit vector, Claim~\ref{claim:direction} implies $R_Z\mathbf e\in\{\mathbf e,-\mathbf e\}$. If $R_Z\mathbf e=\mathbf e$, then the first two components of $\mathbf e$ vanish and $\mathbf e\in\{e_3,-e_3\}$. If $R_Z\mathbf e=-\mathbf e$, then the third component of $\mathbf e$ vanishes, that is, $\mathbf e\perp e_3$.

\medskip

\noindent\textbf{Step 3.} In this step we prove that $\mathbf e\not\perp e_3$.

Suppose that $\mathbf e\perp e_3$, and write
$$\mathbf e=(\cos\vartheta_{\mathbf e},\sin\vartheta_{\mathbf e},0)\qquad\text{with }\vartheta_{\mathbf e}\in\mathbb R.$$ For $s\in\mathbb R$ let $\gamma(s)=(0,0,s)$, so $\gamma(s)\in Z\subset M$. Since $|\gamma(s)|\rightarrow+\infty$ as $s\rightarrow+\infty$ and compact subsets of $M$ are bounded in $\mathbb R^3$, the point $\gamma(s)$ leaves any compact subset of $M$, that is, $\gamma(s)\rightarrow E$ in $\overline M$ as $s\rightarrow+\infty$. We let $s_0$ be a real number such that $\gamma(s)\in D\backslash\{E\}$ for any $s\geq s_0$.

Since $\langle x,\mathbf e\rangle=0$ for $x\in Z$ and $\operatorname{Re}dh_{\mathbf e}=d\langle x,\mathbf e\rangle$, the function $s\rightarrow\operatorname{Re}h_{\mathbf e}(\gamma(s))$ is constant on $[s_0,+\infty)$. Since $h_{\mathbf e}$ has a pole at $E$, $|h_{\mathbf e}(\gamma(s))|\rightarrow+\infty$, hence $|\Ima h_{\mathbf e}(\gamma(s))|\rightarrow+\infty$. By continuity, $\Ima h_{\mathbf e}(\gamma(s))$ tends to $+\infty$ or to $-\infty$ as $s\rightarrow+\infty$. By \eqref{eq:g-local},
$$|g_{\mathbf e}(\gamma(s))|=e^{-\alpha'\Ima h_{\mathbf e}(\gamma(s))}|\Upsilon(\gamma(s))|.$$
Since $\alpha'\neq0$ and $\delta\leq|\Upsilon|\leq1/\delta$, $|g_{\mathbf e}(\gamma(s))|$ tends to $0$ or to $+\infty$, and by \eqref{eq:normal-rotated}, $N(\gamma(s))$ tends to $-\mathbf e$ or to $\mathbf e$. Since $\mathbf e$ is a unit vector, we obtain
\begin{equation}\label{eq:normal-axis}
|\langle N(\gamma(s)),\mathbf e\rangle|\rightarrow1\qquad(s\rightarrow+\infty).
\end{equation}

By Lemma~\ref{lem:axis-normal}, there exists $\epsilon_0\in\{1,-1\}$ with
$$N(\gamma(s))-\epsilon_0\operatorname{sgn}(p)\big(\sin(s/p),-\cos(s/p),0\big)\rightarrow0\qquad(s\rightarrow+\infty).$$
For $k\in\mathbb Z$ with $\operatorname{sgn}(k)=\operatorname{sgn}(p)$ let $s_k=p(\vartheta_{\mathbf e}+k\pi)$. Then $s_k\rightarrow+\infty$ as $|k|\rightarrow+\infty$, and
$$\langle(\sin(s_k/p),-\cos(s_k/p),0),\mathbf e\rangle=\sin(s_k/p-\vartheta_{\mathbf e})=\sin(k\pi)=0.$$
Thus $\langle N(\gamma(s_k)),\mathbf e\rangle\rightarrow0$ as $|k|\rightarrow+\infty$, which contradicts \eqref{eq:normal-axis}. Hence $\mathbf e\not\perp e_3$. By \textbf{Step 2}, $\mathbf e=U^{-1}e_3\in\{e_3,-e_3\}$, that is, $Ue_3\in\{e_3,-e_3\}$.

\medskip

\noindent\textbf{Step 4.} In this step we compute $U^*dh'$ and $U^*\Omega'$.

If $Ue_3=e_3$, then the rotation $U$ fixes $e_3$, so $U$ is the rotation by some angle $\vartheta_0$ about $Z$. By Lemma~\ref{lem:weierstrass}(3), $g'\circ U=e^{i\vartheta_0}g$ and $U^*dh'=dh$, and then
$$U^*\Omega'=\frac{d(e^{i\vartheta_0}g)}{e^{i\vartheta_0}g}=\Omega.$$

If $Ue_3=-e_3$, then the rotation $V:=U\circ R_L$ satisfies $Ve_3=U(-e_3)=e_3$, so $V$ is the rotation by some angle $\vartheta_0$ about $Z$, and $U=V\circ R_L$ since $R_L^2=\id_{\mathbb R^3}$. Let $M''=R_L(M)$ with the unit normal field $N''=R_LN\circ R_L^{-1}$, and let $g''$, $dh''$ be the Weierstrass data of $(M'',N'')$ (Construction-Theorem~\ref{consthm:bb}(1)). Then $M'=V(M'')$ and $N'=VN''\circ V^{-1}$. By Lemma~\ref{lem:weierstrass}(3),
$$g''\circ R_L=1/g,\qquad R_L^*dh''=-dh,\qquad g'\circ V=e^{i\vartheta_0}g'',\qquad\text{and}\qquad V^*dh'=dh''.$$
Hence $g'\circ U=e^{i\vartheta_0}g''\circ R_L=e^{i\vartheta_0}/g$, $U^*dh'=R_L^*V^*dh'=-dh$, and
$$U^*\Omega'=\frac{d(e^{i\vartheta_0}/g)}{e^{i\vartheta_0}/g}=-\Omega.$$
This proves the lemma, with $\epsilon=1$ if $Ue_3=e_3$ and $\epsilon=-1$ if $Ue_3=-e_3$.
\end{proof}

\begin{defprop}\label{defprop:end}
Let $M\in\mathcal C$ be in standard position, let $N$ be a unit normal field of $M$, let $g$, $dh$, $\Omega=dg/g$ be the Weierstrass data of $(M,N)$, and let $\overline M=M\cup\{E\}$ be as in Construction-Theorem~\ref{consthm:bb}(2) for $(M,N)$. Then:
\begin{enumerate}
\item $dh$ extends to a meromorphic $1$-form on $\overline M$ whose only pole is $E$, a pole of order $2$ with residue $0$.
\item $\Omega$ extends to a meromorphic $1$-form on $\overline M$ with a pole of order $2$ at $E$.
\item There exists a unique $\alpha\in\mathbb R$ such that $\Omega-i\alpha dh$ is holomorphic at $E$. Moreover $\alpha\neq0$ and $\operatorname{Res}_E\Omega=0$.
\end{enumerate}
\end{defprop}

\begin{proof}
Let $U$, $\alpha'$, $g'$, $dh'$, $\Omega'$ be as in Construction-Theorem~\ref{consthm:bb}(3) for $(M,N)$. By Lemma~\ref{lem:rotation}, there exists $\epsilon\in\{1,-1\}$ with
$$U^*dh'=\epsilon dh\qquad\text{and}\qquad U^*\Omega'=\epsilon\Omega.$$
By Construction-Theorem~\ref{consthm:bb}(3), $U^*dh'$ and $U^*\Omega'$ extend to meromorphic $1$-forms on $\overline M$ with poles of order exactly $2$ at $E$. Since $\epsilon\in\{1,-1\}$, so do $dh=\epsilon U^*dh'$ and $\Omega=\epsilon U^*\Omega'$. This proves (2) and that $E$ is a pole of order $2$ of $dh$. Since $dh$ is holomorphic on $M=\overline M\backslash\{E\}$, $E$ is the only pole of $dh$, and by the residue theorem on the compact Riemann surface $\overline M$, $\operatorname{Res}_Edh=0$. This proves (1).

We prove (3). Since $\epsilon^2=1$,
$$\Omega-i\alpha'dh=\epsilon\big(U^*\Omega'-i\alpha'U^*dh'\big),$$
which is holomorphic at $E$ by Construction-Theorem~\ref{consthm:bb}(3). Thus $\alpha=\alpha'$ has the property in (3). If $\alpha_1,\alpha_2\in\mathbb R$ and $\Omega-i\alpha_1dh$ and $\Omega-i\alpha_2dh$ are holomorphic at $E$, then so is $i(\alpha_2-\alpha_1)dh$, and since $dh$ has a pole at $E$, $\alpha_1=\alpha_2$. If $\alpha=0$, then $\Omega$ would be holomorphic at $E$, which contradicts (2). Thus $\alpha\neq0$. Finally, by (1),
\begin{equation*}\operatorname{Res}_E\Omega=\operatorname{Res}_E(\Omega-i\alpha dh)+i\alpha\operatorname{Res}_Edh=0.\qedhere\end{equation*}
\end{proof}

\begin{lem}\label{lem:half-turn-data}
Let $M\in\mathcal C$ be in standard position, let $N$ be a unit normal field of $M$ with Weierstrass data $g$, $dh$, $\Omega=dg/g$, and let $\widehat R_Z$, $\widehat R_L$, $\rho$ be as in Definition-Lemma~\ref{deflem:half-turns}. Regard $g$ as a meromorphic function on $M$ and $dh$, $\Omega$ as meromorphic $1$-forms on $\overline M$ (Definition-Proposition~\ref{defprop:end}). Then
\begin{alignat*}{3}
\widehat R_Z^*dh&=\overline{dh},&\qquad g\circ\widehat R_Z&=1/\overline g,&&\\
\widehat R_L^*dh&=-\overline{dh},& g\circ\widehat R_L&=-\overline g,&&\\
\rho^*dh&=-dh,& g\circ\rho&=-1/g,&\qquad\rho^*\Omega&=-\Omega.
\end{alignat*}
\end{lem}

\begin{proof}
Let $(R,\widehat R)$ be $(R_Z,\widehat R_Z)$ or $(R_L,\widehat R_L)$. By Definition-Lemma~\ref{deflem:half-turns}(1), $\widehat R|_M=R|_M$ is antiholomorphic on $M$, hence reverses the orientation of $(M,N)$.

We compute $\widehat R^*dh$. By Definition~\ref{defn:weierstrass}, $dh$ is a holomorphic $1$-form on $M$ with $\operatorname{Re}dh=dx_3$. Since $\widehat R$ is antiholomorphic on $M$, $\overline{\widehat R^*dh}$ is a holomorphic $1$-form on $M$, and
$$\operatorname{Re}\overline{\widehat R^*dh}=\operatorname{Re}\widehat R^*dh=\widehat R^*dx_3=d(x_3\circ R).$$
Since $x_3\circ R_Z=x_3$ and $x_3\circ R_L=-x_3$, the holomorphic $1$-forms $\overline{\widehat R_Z^*dh}-dh$ and $\overline{\widehat R_L^*dh}+dh$ on $M$ have real part $0$. Since a holomorphic $1$-form with real part $0$ vanishes, $\widehat R_Z^*dh=\overline{dh}$ and $\widehat R_L^*dh=-\overline{dh}$ on $M$, hence on $\overline M$.

We compute $g\circ\widehat R$. Let $x\in M$ and let $(v_1,v_2)$ be a positively oriented basis of $T_xM$, so $v_1\times v_2\in\mathbb R_{>0}N(x)$ (Definition~\ref{defn:weierstrass}). Since $R|_M$ reverses the orientation, $(Rv_1,Rv_2)$ is a negatively oriented basis of $T_{R(x)}M$, so $Rv_1\times Rv_2\in\mathbb R_{>0}\big(-N(R(x))\big)$. Since the rotation $R$ preserves cross products, $Rv_1\times Rv_2=R(v_1\times v_2)\in\mathbb R_{>0}RN(x)$. Thus
$$N\circ R=-RN\qquad\text{on }M.$$
Write $N=(n_1,n_2,n_3)$. By Lemma~\ref{lem:weierstrass}(1), the points of $M$ with $n_3\in\{1,-1\}$ are the poles and the zeros of $g$. Since $n_3=0$ on $Z$ (as $e_3\in T_xM$ for $x\in Z$), $g\not\equiv0$ and $g\not\equiv\infty$, so the poles and the zeros of $g$ form a discrete subset of $M$. Since $R_ZN=(-n_1,-n_2,n_3)$, we have $N\circ R_Z=(n_1,n_2,-n_3)$, and at the points with $n_3\notin\{1,-1\}$, using $n_1^2+n_2^2=1-n_3^2$,
$$g\circ\widehat R_Z=\frac{n_1+in_2}{1+n_3}=\frac{(n_1+in_2)(1-n_3)}{(n_1+in_2)(n_1-in_2)}=\frac{1-n_3}{n_1-in_2}=\frac1{\overline g}.$$
Since $R_LN=(n_1,-n_2,-n_3)$, we have $N\circ R_L=(-n_1,n_2,n_3)$, and at the points with $n_3\neq1$,
$$g\circ\widehat R_L=\frac{-n_1+in_2}{1-n_3}=-\overline g.$$
The maps $g\circ\widehat R_Z$, $1/\overline g$, $g\circ\widehat R_L$, and $-\overline g$ from $M$ to the Riemann sphere are continuous, and the identities $g\circ\widehat R_Z=1/\overline g$ and $g\circ\widehat R_L=-\overline g$ hold off a discrete subset of $M$, hence on $M$.

We compute the action of $\rho=\widehat R_Z\widehat R_L$. Since $\widehat R_Z^*dh=\overline{dh}$, $\widehat R_L^*dh=-\overline{dh}$, $g\circ\widehat R_Z=1/\overline g$, and $g\circ\widehat R_L=-\overline g$,
$$\rho^*dh=\widehat R_L^*\widehat R_Z^*dh=\widehat R_L^*\overline{dh}=\overline{\widehat R_L^*dh}=-dh\qquad\text{and}\qquad g\circ\rho=(g\circ\widehat R_Z)\circ\widehat R_L=\frac1{\overline{g\circ\widehat R_L}}=-\frac1g,$$
and therefore
$$\rho^*\Omega=\frac{d(g\circ\rho)}{g\circ\rho}=\frac{d(-1/g)}{-1/g}=-\frac{dg}g=-\Omega.$$
The three identities for $\rho$ hold on $M$, hence, for $dh$ and $\Omega$, on $\overline M$. The lemma follows.
\end{proof}

\section{Weierstrass data on the rhombic torus}\label{sec:normal}

In this section we prove Definition-Theorem~\ref{defthm:normal-form}, which reduces the uniqueness question for the members of $\mathcal C$ in standard position to finitely many parameters: for such a member $M$, the compactification $\overline M$ is a rhombic torus $\mathbb T_t$, and the Weierstrass data of $M$ are determined by $t$ and finitely many further parameters.

\subsection{The rhombic torus and the height differential}\label{subsec:rhombic}

\begin{defprop}\label{defprop:rhombic}
Let $M\in\mathcal C$ be in standard position, let $N$ be a unit normal field of $M$, and let $\overline M=M\cup\{E\}$, $\widehat R_Z$, $\widehat R_L$, and $\rho$ be as in Definition-Lemma~\ref{deflem:half-turns}. Let $(*)$ be the following conditions on a number $t>0$ and a biholomorphism $J:\overline M\rightarrow\mathbb T_t$:
$$J(E)=0,\qquad J\circ\widehat R_L=\overline J,\qquad\text{and}\qquad J\circ\widehat R_Z=-\overline J.$$
Then:
\begin{enumerate}
\item There exist $t>0$ and a biholomorphism $J:\overline M\rightarrow\mathbb T_t$ satisfying $(*)$.
\item If $t>0$ and $J:\overline M\rightarrow\mathbb T_t$ satisfy $(*)$, then $t$ and $-J$ satisfy $(*)$. If moreover $t'>0$ and a biholomorphism $J':\overline M\rightarrow\mathbb T_{t'}$ satisfy $(*)$, then $t'=t$ and $J'\in\{J,-J\}$.
\item If $t>0$ and $J:\overline M\rightarrow\mathbb T_t$ satisfy $(*)$, then $J\circ\rho=-J$, $J(O)=1+\Lambda_t$, and
$$J(L)=\big((\mathbb R+\Lambda_t)/\Lambda_t\big)\backslash\{0\}\qquad\text{and}\qquad J(Z)=\big((i\mathbb R+\Lambda_t)/\Lambda_t\big)\backslash\{0\}.$$
\end{enumerate}
\end{defprop}
\begin{proof}
\noindent\textbf{Step 1.} We show that there exist a lattice $\Gamma\subset\mathbb C$ with $\overline\Gamma=\Gamma$ and a biholomorphism $J_1:\overline M\rightarrow\mathbb C/\Gamma$ with
$$J_1(E)=0,\qquad J_1\circ\widehat R_L=\overline{J_1},\qquad\text{and}\qquad J_1\circ\widehat R_Z=-\overline{J_1}.$$
By Construction-Theorem~\ref{consthm:bb}(2), $\overline M$ is a compact Riemann surface of genus $1$, so there exist a lattice $\Gamma'\subset\mathbb C$ and a biholomorphism $J_0:\overline M\rightarrow\mathbb C/\Gamma'$ with $J_0(E)=0$. Any holomorphic map between complex tori fixing $0$ is induced by $z\rightarrow\mu z$ for a number $\mu\in\mathbb C$ that maps the first lattice into the second. By Definition-Lemma~\ref{deflem:half-turns}(1), $\widehat R_L$ is an antiholomorphic involution of $\overline M$ with $\widehat R_L(E)=E$, so $z+\Gamma'\rightarrow\overline{J_0\widehat R_LJ_0^{-1}(z+\Gamma')}$ is a holomorphic map $\mathbb C/\Gamma'\rightarrow\mathbb C/\overline{\Gamma'}$ fixing $0$, and there exists $\mu_1\in\mathbb C$ with
$$J_0\widehat R_LJ_0^{-1}(z+\Gamma')=\mu_1\overline z+\Gamma'\quad\text{for any }z\in\mathbb C.$$
Since $\widehat R_L^2=\id_{\overline M}$, we have $(|\mu_1|^2-1)z=\mu_1\overline{\mu_1\overline z}-z\in\Gamma'$ for any $z\in\mathbb C$. Since $\Gamma'$ is discrete and the continuous map $z\rightarrow(|\mu_1|^2-1)z$ vanishes at $0$, $|\mu_1|=1$. Let $\kappa\in\mathbb C$ be a number with $\kappa^2=\mu_1$, and let $\Gamma=\overline\kappa\Gamma'$ and $J_1=\overline\kappa J_0:\overline M\rightarrow\mathbb C/\Gamma$. Then $J_1(E)=0$, and since $|\kappa|=1$,
$$J_1\widehat R_LJ_1^{-1}(w+\Gamma)=\overline\kappa\mu_1\overline{\kappa w}+\Gamma=\overline\kappa^{2}\kappa^2\overline w+\Gamma=\overline w+\Gamma\quad\text{for any }w\in\mathbb C.$$
In particular $w+\Gamma\rightarrow\overline w+\Gamma$ is well defined on $\mathbb C/\Gamma$, that is, $\overline\omega\in\Gamma$ for any $\omega\in\Gamma$. Thus $\overline\Gamma=\Gamma$ and $J_1\circ\widehat R_L=\overline{J_1}$. By Definition-Lemma~\ref{deflem:half-turns}(3), $\rho$ is a holomorphic involution of $\overline M$ with $\rho(E)=E$, so there exists $\mu_2\in\mathbb C$ with $J_1\rho J_1^{-1}(w+\Gamma)=\mu_2w+\Gamma$ for any $w\in\mathbb C$, and $\rho^2=\id_{\overline M}$ implies $(\mu_2^2-1)w\in\Gamma$ for any $w\in\mathbb C$, whence $\mu_2^2=1$. Since $\rho=\widehat R_Z\widehat R_L$ and $\widehat R_L^2=\id_{\overline M}$, we have $\widehat R_Z=\rho\widehat R_L$. If $\mu_2=1$, then $\widehat R_Z=\widehat R_L$, which contradicts
$$\Fix(\widehat R_Z)=Z\cup\{E\}\neq L\cup\{E\}=\Fix(\widehat R_L)$$
(Definition-Lemma~\ref{deflem:half-turns}(2)). Thus $\mu_2=-1$, and $J_1\widehat R_ZJ_1^{-1}(w+\Gamma)=-\overline w+\Gamma$ for any $w\in\mathbb C$, that is, $J_1\circ\widehat R_Z=-\overline{J_1}$.

\medskip

\noindent\textbf{Step 2.} We show that there exist real numbers $r_1,r_2>0$ with
$$\Gamma=2r_1\mathbb Z+2ir_2\mathbb Z\qquad\text{or}\qquad\Gamma=2r_1\mathbb Z+(r_1+ir_2)\mathbb Z.$$
Since $\overline\Gamma=\Gamma$, for any $\omega\in\Gamma$ we have
$$2\operatorname{Re}\omega=\omega+\overline\omega\in\Gamma\cap\mathbb R\qquad\text{and}\qquad2i\Ima\omega=\omega-\overline\omega\in\Gamma\cap i\mathbb R.$$
Since $\Gamma$ spans $\mathbb C$ over $\mathbb R$, there exist $\omega,\omega'\in\Gamma$ with $\operatorname{Re}\omega\neq0$ and $\Ima\omega'\neq0$. Thus $\Gamma\cap\mathbb R$ and $\Gamma\cap i\mathbb R$ are non-zero discrete subgroups of $\mathbb R$ and $i\mathbb R$, and there exist $r_1,r_2>0$ with
$$\Gamma\cap\mathbb R=2r_1\mathbb Z\qquad\text{and}\qquad\Gamma\cap i\mathbb R=2ir_2\mathbb Z.$$
Let $\Gamma_0=(\Gamma\cap\mathbb R)+(\Gamma\cap i\mathbb R)$. Then $\Gamma_0\subset\Gamma$, and $2\omega=(\omega+\overline\omega)+(\omega-\overline\omega)\in\Gamma_0$ for any $\omega\in\Gamma$. Thus $\Gamma\subset\frac12\Gamma_0=r_1\mathbb Z+ir_2\mathbb Z$, and
$$\Gamma/\Gamma_0\subset\{\Gamma_0,\ r_1+\Gamma_0,\ ir_2+\Gamma_0,\ r_1+ir_2+\Gamma_0\}.$$
If $r_1+\omega_0\in\Gamma$ for some $\omega_0\in\Gamma_0$, then $r_1\in\Gamma\cap\mathbb R=2r_1\mathbb Z$ because $\Gamma_0\subset\Gamma$, which is false. If $ir_2+\omega_0\in\Gamma$ for some $\omega_0\in\Gamma_0$, then $ir_2\in\Gamma\cap i\mathbb R=2ir_2\mathbb Z$, which is false. Thus
$$\Gamma/\Gamma_0\subset\{\Gamma_0,\ r_1+ir_2+\Gamma_0\},$$
and either $\Gamma=\Gamma_0=2r_1\mathbb Z+2ir_2\mathbb Z$, or
$$\Gamma=\Gamma_0+(r_1+ir_2)\mathbb Z=2r_1\mathbb Z+(r_1+ir_2)\mathbb Z,$$
where the last equality holds because $2ir_2=2(r_1+ir_2)-2r_1$.

\medskip

\noindent\textbf{Step 3.} We show that $\Gamma=2r_1\mathbb Z+(r_1+ir_2)\mathbb Z$ and construct $t$ and $J$. Let $F\subset\mathbb C/\Gamma$ be the fixed set of $w+\Gamma\rightarrow\overline w+\Gamma$. Since $\overline w-w=-2i\Ima w$ and $\Gamma\cap i\mathbb R=2ir_2\mathbb Z$, the set $F$ is the image in $\mathbb C/\Gamma$ of
$$\{w\in\mathbb C:\overline w-w\in\Gamma\}=\{w\in\mathbb C:\Ima w\in r_2\mathbb Z\}.$$
Suppose that $\Gamma=2r_1\mathbb Z+2ir_2\mathbb Z$. Then $\{\Ima\omega:\omega\in\Gamma\}=2r_2\mathbb Z$. Let $F_0$ and $F_1$ be the images in $\mathbb C/\Gamma$ of the lines $\Ima w=0$ and $\Ima w=r_2$. For any $k\in\mathbb Z$, the line $\Ima w=kr_2$ is the translate of one of the lines $\Ima w=0$ and $\Ima w=r_2$ by an element of $2ir_2\mathbb Z\subset\Gamma$, so $F=F_0\cup F_1$. If $w_0+\omega=w_1$ with $\Ima w_0=0$, $\Ima w_1=r_2$, and $\omega\in\Gamma$, then $\Ima\omega=r_2\notin2r_2\mathbb Z$. Thus $F_0\cap F_1=\emptyset$. Since $F_0$ and $F_1$ are the images of the compact sets $[0,2r_1]$ and $ir_2+[0,2r_1]$, they are non-empty and closed, so $F$ is not connected. On the other hand, since $J_1\circ\widehat R_L=\overline{J_1}$, the homeomorphism $J_1$ maps $\Fix(\widehat R_L)=L\cup\{E\}$ onto $F$ (Definition-Lemma~\ref{deflem:half-turns}(2)). The line $L$ is contained in $M$ (Definition~\ref{defn:standard}), closed in $M$, connected, and not compact. Thus the closure of $L$ in $\overline M$ is contained in $L\cup\{E\}$, and it is compact, so it is not $L$. Therefore it is $L\cup\{E\}$, and $L\cup\{E\}$ is connected, which is a contradiction. Thus
$$\Gamma=2r_1\mathbb Z+(r_1+ir_2)\mathbb Z.$$
Let $t=r_2/r_1$ and $J=r_1^{-1}J_1$. Since $r_1^{-1}\Gamma=2\mathbb Z+(1+it)\mathbb Z=\Lambda_t$, the map $J:\overline M\rightarrow\mathbb T_t$ is a biholomorphism with $J(E)=0$. Since multiplication by the positive real number $r_1^{-1}$ commutes with complex conjugation, \textbf{Step 1} implies $J\circ\widehat R_L=\overline J$ and $J\circ\widehat R_Z=-\overline J$. This proves (1).

\medskip

\noindent\textbf{Step 4.} Let $t>0$ and $J:\overline M\rightarrow\mathbb T_t$ satisfy $(*)$. We prove (3) and the first sentence of (2). Since $\rho=\widehat R_Z\widehat R_L$,
$$J\circ\rho=-\overline J\circ\widehat R_L=-\overline{J\circ\widehat R_L}=-J.$$
Since $J\circ\widehat R_L\circ J^{-1}$ is the map $z\rightarrow\overline z$ of $\mathbb T_t$, Definition-Lemma~\ref{deflem:half-turns}(2) and Lemma~\ref{lem:lattice-real}(1) imply
$$J(L\cup\{E\})=J(\Fix(\widehat R_L))=(\mathbb R+\Lambda_t)/\Lambda_t.$$
Since $J\circ\widehat R_Z\circ J^{-1}$ is the map $z\rightarrow-\overline z$ of $\mathbb T_t$, Definition-Lemma~\ref{deflem:half-turns}(2) and Lemma~\ref{lem:lattice-real}(1) imply
$$J(Z\cup\{E\})=J(\Fix(\widehat R_Z))=(i\mathbb R+\Lambda_t)/\Lambda_t.$$ Since $J(E)=0$ and $J$ is injective, the formulas for $J(L)$ and $J(Z)$ follow. Since $O\in Z\cap L$ and $O\neq E$, Lemma~\ref{lem:lattice-real}(1) implies
$$J(O)\in\Big(\big((\mathbb R+\Lambda_t)/\Lambda_t\big)\cap\big((i\mathbb R+\Lambda_t)/\Lambda_t\big)\Big)\backslash\{0\}=\{1+\Lambda_t\}.$$
Finally $(-J)(E)=0$, $(-J)\circ\widehat R_L=-\overline J=\overline{(-J)}$, and $(-J)\circ\widehat R_Z=\overline J=-\overline{(-J)}$.

\medskip

\noindent\textbf{Step 5.} Let $t,J$ and $t',J'$ satisfy $(*)$. We prove the second sentence of (2). Then $\psi=J'J^{-1}:\mathbb T_t\rightarrow\mathbb T_{t'}$ is a biholomorphism with $\psi(0)=0$, so by the linearity of holomorphic maps between complex tori fixing $0$, there exists $\mu\in\mathbb C\backslash\{0\}$ with $\psi(z)=\mu z$ and $\mu\Lambda_t=\Lambda_{t'}$. Since $J\circ\widehat R_L=\overline J$ and $J'\circ\widehat R_L=\overline{J'}$, we have $\psi(\overline z)=\overline{\psi(z)}$ for any $z\in\mathbb T_t$, that is, $(\mu-\overline\mu)\overline z\in\Lambda_{t'}$ for any $z\in\mathbb C$. Since $\Lambda_{t'}$ is discrete, $\mu=\overline\mu$, so $\mu\in\mathbb R\backslash\{0\}$ and $\mu(\Lambda_t\cap\mathbb R)=\Lambda_{t'}\cap\mathbb R$. By Lemma~\ref{lem:lattice-real}(1), $2\mu\mathbb Z=2\mathbb Z$, so $\mu=\pm1$ and $\Lambda_{t'}=\Lambda_t$. By Lemma~\ref{lem:lattice-real}(1) again,
$$2it'\mathbb Z=\Lambda_{t'}\cap i\mathbb R=\Lambda_t\cap i\mathbb R=2it\mathbb Z,$$
so $t'=t$, and $J'=\psi\circ J=\mu J\in\{J,-J\}$.
\end{proof}

\begin{setup}\label{setup:rhombic}
Let $M$, $N$, $g$, $dh$, $\Omega$, $t$, and $J$ be as follows, and let $\overline M=M\cup\{E\}$, $\widehat R_Z$, $\widehat R_L$, and $\rho$ be as in Definition-Lemma~\ref{deflem:half-turns} and $O$, $L$, and $Z$ as in Definition~\ref{defn:standard}.
\begin{enumerate}
\item A surface $M\in\mathcal C$ in standard position and a unit normal field $N$ of $M$ with Weierstrass data $g$, $dh$, and $\Omega=dg/g$.
\item The number $t>0$ and a biholomorphism $J:\overline M\rightarrow\mathbb T_t$ as in Definition-Proposition~\ref{defprop:rhombic}, by which we identify $\overline M$ with $\mathbb T_t$, so that $E=0$, $O=1$, $\widehat R_L(z)=\overline z$, $\widehat R_Z(z)=-\overline z$, $\rho(z)=-z$, $L=\big((\mathbb R+\Lambda_t)/\Lambda_t\big)\backslash\{0\}$, and $Z=\big((i\mathbb R+\Lambda_t)/\Lambda_t\big)\backslash\{0\}$.
\end{enumerate}
Functions and forms on $\overline M$ are written as $\Lambda_t$-periodic functions and forms of the coordinate $z\in\mathbb C$.
\end{setup}

\begin{deflem}\label{deflem:height-differential}
Notation and conditions as in Set-up~\ref{setup:rhombic}. Then there exists a unique $c\in\mathbb R\backslash\{0\}$ with
$$dh=ic\big(\wp_t(z)-\nu(t)\big)dz.$$
For a closed curve $\gamma$ in $\mathbb T_t\backslash\{0\}$ of homology class $2$, $\tau$, or $2it$, the integral $\int_\gamma dh$ equals $-2\pi ic/t$, $-\pi ic/t$, or $0$, respectively. Replacing $J$ with $-J$ replaces $c$ with $-c$.
\end{deflem}
\begin{proof}
By Definition-Proposition~\ref{defprop:end}(1), $dh$ is a meromorphic $1$-form on $\mathbb T_t$ whose only pole is $0$, a pole of order $2$ with residue $0$. Write $dh=\phi(z)dz$. Then $\phi$ is a $\Lambda_t$-periodic meromorphic function on $\mathbb C$, holomorphic on $\mathbb C\backslash\Lambda_t$, and there exists $\lambda_1\in\mathbb C\backslash\{0\}$ with
$$\phi(z)=\lambda_1z^{-2}+O(1)\qquad\text{as }z\rightarrow0.$$
By Definition-Proposition~\ref{defprop:lattice}, $\wp_t=-\zeta_t'$ and $\zeta_t(z)=z^{-1}+O(z^3)$, so $\wp_t(z)=z^{-2}+O(z^2)$ as $z\rightarrow0$. Thus $\phi-\lambda_1\wp_t$ is a $\Lambda_t$-periodic holomorphic function on $\mathbb C$, hence a constant $\lambda_0\in\mathbb C$ by Liouville's theorem, and
$$dh=\big(\lambda_1\wp_t(z)+\lambda_0\big)dz.$$
By Lemma~\ref{lem:half-turn-data} and Definition-Proposition~\ref{defprop:lattice}(1), $\widehat R_L^*dh=-\overline{dh}$ and $\wp_t(\overline z)=\overline{\wp_t(z)}$, where $\widehat R_L(z)=\overline z$. Thus for any $z\in\mathbb C\backslash\Lambda_t$ we obtain
$$\lambda_1\overline{\wp_t(z)}+\lambda_0=-\overline{\lambda_1}\overline{\wp_t(z)}-\overline{\lambda_0},\qquad\text{that is,}\qquad(\lambda_1+\overline{\lambda_1})\overline{\wp_t(z)}+(\lambda_0+\overline{\lambda_0})=0.$$
Since $\wp_t$ is not constant, $\operatorname{Re}\lambda_1=\operatorname{Re}\lambda_0=0$. Since $\lambda_1\neq0$, there exist $c\in\mathbb R\backslash\{0\}$ and $s\in\mathbb R$ with $\lambda_1=ic$ and $\lambda_0=-ics$, so $dh=ic(\wp_t(z)-s)dz$.

Since $\operatorname{Re}dh=dx_3$ (Definition~\ref{defn:weierstrass}) and $x_3$ is a function on $M=\mathbb T_t\backslash\{0\}$, we have $\operatorname{Re}\int_\gamma dh=0$ for any closed curve $\gamma$ in $\mathbb T_t\backslash\{0\}$. Let $\gamma$ be such a curve of homology class $\tau$. Then $\int_\gamma dz=\tau$, and $\int_\gamma\wp_t(z)dz=-\widehat\eta_\tau$ by Lemma~\ref{lem:lattice-real}(2). Since $\widehat\eta_\tau=\eta(t)\tau-\pi i$ (Definition-Proposition~\ref{defprop:lattice}(2)) and $\tau=1+it$,
$$\int_\gamma dh=ic(-\widehat\eta_\tau-s\tau)=-ic\big(\eta(t)\tau-\pi i+s\tau\big),\qquad\operatorname{Re}\int_\gamma dh=c\big(t\eta(t)-\pi+ts\big).$$
Since $c\neq0$, $s=\pi/t-\eta(t)=\nu(t)$. Thus $dh=ic(\wp_t(z)-\nu(t))dz$, and since $\wp_t-\nu(t)$ is not identically zero, $c$ is determined by $dh$.

By Lemma~\ref{lem:lattice-real}(2), $\int_\gamma(\wp_t(z)-\nu(t))dz$ equals $-2\pi/t$, $-\pi/t$, or $0$ for a closed curve $\gamma$ in $\mathbb T_t\backslash\{0\}$ of homology class $2$, $\tau$, or $2it$, respectively. Multiplying by $ic$, we obtain $\int_\gamma dh=-2\pi ic/t$, $-\pi ic/t$, or $0$, respectively.

By Definition-Proposition~\ref{defprop:rhombic}(2), $t$ and $-J$ satisfy $(*)$, so Set-up~\ref{setup:rhombic} holds with $-J$ in place of $J$, and the coordinate of the new identification is $z'=-z$. Since $\wp_t$ is even,
$$dh=ic\big(\wp_t(-z')-\nu(t)\big)d(-z')=i(-c)\big(\wp_t(z')-\nu(t)\big)dz'.$$
The lemma follows.
\end{proof}

\begin{deflem}\label{deflem:height-zeros}
Notation and conditions as in Set-up~\ref{setup:rhombic}, and let $c$ be as in Definition-Lemma~\ref{deflem:height-differential}. Then:
\begin{enumerate}
\item $|g|=1$ on $Z$, that is, at the points $iy$ with $y\in\mathbb R\backslash2t\mathbb Z$.
\item $\nu(t)>e(t)$.
\item $dh$ has exactly two zeros in $\mathbb T_t$, both simple, namely the classes of $a$ and $-a$, where $a$ is the unique solution in $(0,1)$ of $\wp_t(a)=\nu(t)$, that is, of $G(t,a)=0$. In particular $dh=ic\big(\wp_t(z)-\wp_t(a)\big)dz$.
\end{enumerate}
\end{deflem}
\begin{proof}
(1) By Definition~\ref{defn:standard}, the line $Z$ is contained in $M$, so for any $x\in Z$ the tangent plane $T_xM$ contains $e_3$, and $N(x)\perp e_3$. By Lemma~\ref{lem:weierstrass}(1), $|g(x)|=1$. Since $\Lambda_t\cap i\mathbb R=2it\mathbb Z$ (Lemma~\ref{lem:lattice-real}(1)), the points of $Z$ (Set-up~\ref{setup:rhombic}(2)) are the classes of $iy$ with $y\in\mathbb R\backslash2t\mathbb Z$.

(2) and (3). Since $dh$ is holomorphic on $M=\mathbb T_t\backslash\{0\}$ and $c\neq0$, Definition-Lemma~\ref{deflem:height-differential} implies that the zeros of $dh$ in $\mathbb T_t$ are the solutions $z\in\mathbb T_t$ of $\wp_t(z)=\nu(t)$, and for any such solution $z_0$, the order of vanishing of $dh$ at $z_0$ equals the order of vanishing of $\wp_t-\nu(t)$ at $z_0$. Since the induced metric of $M$ is $\frac14\big(|g|+|g|^{-1}\big)^2|dh|^2$ and does not vanish on $M$, any zero of $dh$ in $M$ is a zero or a pole of $g$. By (1), $g$ has no zero and no pole on $Z$, so $dh$ has no zero on $Z$. Since $\nu(t)\in\mathbb R$ (Definition-Proposition~\ref{defprop:lattice}(1)), we use Lemma~\ref{lem:wp-real}(4) with $\lambda_0=\nu(t)$. If $\nu(t)<e(t)$, the solutions are $\pm iy$ with $y\in(0,t)$, and they are points of $Z$ by (1). If $\nu(t)=e(t)$, the only solution is $1=O\in Z$. Since $dh$ has no zero on $Z$, neither $\nu(t)<e(t)$ nor $\nu(t)=e(t)$ holds, so $\nu(t)>e(t)$, which is (2). By Lemma~\ref{lem:wp-real}(4), the solutions are then $\pm a$, both simple, where $a\in(0,1)$ and $\wp_t(a)=\nu(t)$. By Lemma~\ref{lem:wp-real}(2), $a$ is the unique solution of $\wp_t(a)=\nu(t)$ in $(0,1)$. Substituting $\nu(t)=\wp_t(a)$ in Definition-Lemma~\ref{deflem:height-differential} implies $dh=ic(\wp_t(z)-\wp_t(a))dz$.
\end{proof}

\subsection{The Gauss map}\label{subsec:gauss}

\begin{lem}\label{lem:gauss-divisor}
Notation and conditions as in Set-up~\ref{setup:rhombic}, and let $a\in(0,1)$ be as in Definition-Lemma~\ref{deflem:height-zeros}. Then $g$ is holomorphic and without zeros on $\mathbb T_t\backslash\{0,a,-a\}$, and $g$ has a simple zero at one of the points $a$, $-a$ and a simple pole at the other. For exactly one $J'\in\{J,-J\}$, in the identification of $\overline M$ with $\mathbb T_t$ by $J'$, the function $g$ has the simple zero at $a$ and the simple pole at $-a$.
\end{lem}

\begin{proof}
The function $g$ is meromorphic on $M=\mathbb T_t\backslash\{0\}$, and the zeros and the poles of $g$ on $M$ are exactly the zeros of $dh$ on $M$, and for any $P\in M$,
$$\lvert\mult_P\operatorname{div}(g)\rvert=\mult_P\operatorname{div}(dh).$$
By Definition-Lemma~\ref{deflem:height-zeros}(3), the zeros of $dh$ on $M$ are the points $a$ and $-a$, which are distinct, and both are simple. Thus $g$ is holomorphic and without zeros on $\mathbb T_t\backslash\{0,a,-a\}$, and
$$\mult_a\operatorname{div}(g)\in\{1,-1\}\qquad\text{and}\qquad\mult_{-a}\operatorname{div}(g)\in\{1,-1\}.$$
By Lemma~\ref{lem:half-turn-data}, $g\circ\rho=-1/g$, and $\rho(z)=-z$ by Set-up~\ref{setup:rhombic}(2). Thus $g(-z)g(z)=-1$, so
$$\mult_{-a}\operatorname{div}(g)=-\mult_a\operatorname{div}(g),$$
that is, $g$ has a simple zero at one of the points $a$, $-a$ and a simple pole at the other.

By Definition-Proposition~\ref{defprop:rhombic}(2), $t$ and $-J$ are as in Set-up~\ref{setup:rhombic}(2), and $a$ depends only on $t$ (Definition-Lemma~\ref{deflem:height-zeros}(3)), so $a$ is also the number of Definition-Lemma~\ref{deflem:height-zeros} for $-J$. The point with coordinate $z$ in the identification by $J$ has coordinate $-z$ in the identification by $-J$. Thus $g$ has the simple zero at $a$ in the identification by $J$ if and only if $g$ has the simple zero at $-a$ in the identification by $-J$. Since the simple zero of $g$ is at one of the points $a$, $-a$, there exists exactly one $J'\in\{J,-J\}$ for which $g$ has the simple zero at $a$, and then $g$ has the simple pole at $-a$. The lemma follows.
\end{proof}

\begin{defprop}\label{defprop:gm}
Let $t>0$, $a\in(0,1)$, and $m\in\mathbb Z$. We let $g_m$ be the meromorphic function on $\mathbb C\backslash\Lambda_t$ given by
$$g_m(z)=i\exp\{2(a-m)\zeta_t(z)+2m\eta(t)z\}\frac{\sigma_t(z-a)}{\sigma_t(z+a)}.$$
Then $g_m$ is $\Lambda_t$-periodic, holomorphic and without zeros on
$$\mathbb C\backslash\big(\Lambda_t\cup(a+\Lambda_t)\cup(-a+\Lambda_t)\big),$$
has a simple zero at $a$ and a simple pole at $-a$, and satisfies, for any $z\in\mathbb C\backslash\Lambda_t$ at which $g_m$ is holomorphic and without zeros,
$$g_m(\overline z)=-\overline{g_m(z)},\qquad g_m(-z)g_m(z)=-1,\qquad\text{and}\qquad g_m(-\overline z)\overline{g_m(z)}=1.$$
Moreover $g_m(1)=i$.
\end{defprop}

\begin{proof}
Since $\Lambda_t=2\mathbb Z+\tau\mathbb Z$, for the periodicity we only need to prove $g_m(z+\omega)=g_m(z)$ for $\omega\in\{2,\tau\}$. Let $\omega\in\Lambda_t$. By Definition-Proposition~\ref{defprop:lattice}(3), the signs in $\sigma_t(z-a+\omega)/\sigma_t(z-a)$ and $\sigma_t(z+a+\omega)/\sigma_t(z+a)$ coincide, so by Definition-Proposition~\ref{defprop:lattice}(2)(3),
$$\frac{g_m(z+\omega)}{g_m(z)}=\exp\{2(a-m)\widehat\eta_\omega+2m\eta(t)\omega\}\frac{\exp\{\widehat\eta_\omega(z-a+\omega/2)\}}{\exp\{\widehat\eta_\omega(z+a+\omega/2)\}}=\exp\{-2m\widehat\eta_\omega+2m\eta(t)\omega\}.$$
Since $\widehat\eta_2=2\eta(t)$ and $\widehat\eta_\tau=\eta(t)\tau-\pi i$, the exponent is $-4m\eta(t)+4m\eta(t)=0$ for $\omega=2$ and $-2m(\eta(t)\tau-\pi i)+2m\eta(t)\tau=2\pi im$ for $\omega=\tau$. Thus $g_m(z+2)=g_m(z)$ and $g_m(z+\tau)=g_m(z)$.

Since $a,2a\in(0,2)$ and $\Lambda_t\cap\mathbb R=2\mathbb Z$ (Lemma~\ref{lem:lattice-real}(1)), we have $a,2a\notin\Lambda_t$, so $\Lambda_t$, $a+\Lambda_t$, and $-a+\Lambda_t$ are pairwise disjoint. The exponential factor is holomorphic and without zeros on $\mathbb C\backslash\Lambda_t$, since $\zeta_t$ is holomorphic on $\mathbb C\backslash\Lambda_t$ (Lemma~\ref{lem:lattice-real}(3)). The function $\sigma_t$ is holomorphic on $\mathbb C$ with simple zeros exactly at the points of $\Lambda_t$, so $\sigma_t(z-a)$ has simple zeros exactly at the points of $a+\Lambda_t$ and $\sigma_t(z+a)$ has simple zeros exactly at the points of $-a+\Lambda_t$. Thus $g_m$ is holomorphic and without zeros on the complement of $\Lambda_t\cup(a+\Lambda_t)\cup(-a+\Lambda_t)$ in $\mathbb C$, has a simple zero at $a$, and has a simple pole at $-a$.

Since $a$, $m$, and $\eta(t)$ are real, $\zeta_t(\overline z)=\overline{\zeta_t(z)}$, and $\sigma_t(\overline z)=\overline{\sigma_t(z)}$ (Definition-Proposition~\ref{defprop:lattice}(1)), we have $-ig_m(\overline z)=\overline{-ig_m(z)}=i\overline{g_m(z)}$, that is, $g_m(\overline z)=-\overline{g_m(z)}$. Since $\zeta_t$ and $\sigma_t$ are odd (Definition-Proposition~\ref{defprop:lattice}(1)),
$$-ig_m(-z)=\exp\{-2(a-m)\zeta_t(z)-2m\eta(t)z\}\frac{\sigma_t(z+a)}{\sigma_t(z-a)}=\frac1{-ig_m(z)},$$
that is, $g_m(-z)g_m(z)=-1$. Replacing $z$ with $\overline z$ in the second identity and using the first, $g_m(-\overline z)=-1/g_m(\overline z)=1/\overline{g_m(z)}$.

Finally, by Definition-Proposition~\ref{defprop:lattice}(3) with $z=a-1$ and since $\sigma_t$ is odd,
$$\sigma_t(1+a)=-e^{2\eta(t)a}\sigma_t(a-1)=e^{2\eta(t)a}\sigma_t(1-a),$$
where $\sigma_t(1-a)\neq0$ since $1-a\in(0,1)$. Since $\zeta_t(1)=\eta(t)$,
$$-ig_m(1)=e^{2(a-m)\eta(t)+2m\eta(t)}\frac{\sigma_t(1-a)}{\sigma_t(1+a)}=1,$$
that is, $g_m(1)=i$.
\end{proof}

\begin{deflem}\label{deflem:gauss-log}
Notation and conditions as in Set-up~\ref{setup:rhombic}, with $J$ replaced with $-J$ if necessary so that $g$ has the simple zero at $a$ and the simple pole at $-a$ (Lemma~\ref{lem:gauss-divisor}), where $a\in(0,1)$ is as in Definition-Lemma~\ref{deflem:height-zeros}. Let $D_a$ be the meromorphic function on $\mathbb C$ given by
$$D_a(z)=\zeta_t(z-a)-\zeta_t(z+a).$$
Then there exist a unique integer $m$ and a number $C\in\mathbb C\backslash\{0\}$ with $g=-iCg_m$, where $g_m$ is the function of Definition-Proposition~\ref{defprop:gm} for $(t,a,m)$, and
$$\Omega=\frac{dg}g=\Big(2(m-a)\wp_t(z)+2m\eta(t)+D_a(z)\Big)dz.$$
\end{deflem}

\begin{proof}
We divide the proof into several steps.

\medskip

\noindent\textbf{Step 1.} In this step we show that $D_a$ is an elliptic function for $\Lambda_t$ whose poles in $\mathbb T_t$ are exactly $a$ and $-a$, both simple, with
$$\operatorname{Res}_aD_a=1\qquad\text{and}\qquad\operatorname{Res}_{-a}D_a=-1.$$
By Definition-Proposition~\ref{defprop:lattice}(2), for any $\omega\in\Lambda_t$,
$$D_a(z+\omega)-D_a(z)=\widehat\eta_\omega-\widehat\eta_\omega=0.$$
Since $a,2a\in(0,2)$ and $\Lambda_t\cap\mathbb R=2\mathbb Z$ (Lemma~\ref{lem:lattice-real}(1)), we have $a,-a,2a\notin\Lambda_t$, so $a$, $-a$, and $0$ are three distinct points of $\mathbb T_t$. The function $\zeta_t$ is holomorphic on $\mathbb C\backslash\Lambda_t$ (Lemma~\ref{lem:lattice-real}(3)), and $\zeta_t(z)=z^{-1}+O(z^3)$ as $z\rightarrow0$ (Definition-Proposition~\ref{defprop:lattice}). Thus $\zeta_t(z-a)$ has a simple pole with residue $1$ at $a$ and is holomorphic at $-a$ and at $0$, and $\zeta_t(z+a)$ has a simple pole with residue $1$ at $-a$ and is holomorphic at $a$ and at $0$. Thus the claim of this step holds, and $D_a$ is holomorphic at $0$.

\medskip

\noindent\textbf{Step 2.} In this step we show that there exist $\lambda_1,\lambda_0\in\mathbb C$ with
$$\Omega=\big(\lambda_1\wp_t(z)+\lambda_0+D_a(z)\big)dz.$$
By Definition-Proposition~\ref{defprop:end}(2), $\Omega$ extends to a meromorphic $1$-form on $\overline M=\mathbb T_t$. Let $w_\Omega$ be the $\Lambda_t$-periodic meromorphic function on $\mathbb C$ with $\Omega=w_\Omega(z)dz$. By Lemma~\ref{lem:gauss-divisor} and the choice of $J$, $g$ is holomorphic and without zeros on $\mathbb T_t\backslash\{0,a,-a\}$, has a simple zero at $a$, and has a simple pole at $-a$. Thus $w_\Omega=g'/g$ is holomorphic on $\mathbb T_t\backslash\{0,a,-a\}$ and has simple poles at $a$ and $-a$ with
$$\operatorname{Res}_aw_\Omega=1\qquad\text{and}\qquad\operatorname{Res}_{-a}w_\Omega=-1.$$
By Definition-Proposition~\ref{defprop:end}(2)(3), $\Omega$ has a pole of order $2$ at $E=0$ and $\operatorname{Res}_0\Omega=0$. By \textbf{Step 1}, $w_\Omega-D_a$ is an elliptic function for $\Lambda_t$ whose only pole in $\mathbb T_t$ is $0$, of order $\leq2$, with residue $0$. Let $\lambda_1$ be the coefficient of $z^{-2}$ in the Laurent expansion of $w_\Omega$ at $0$. Since $\zeta_t'=-\wp_t$ and $\zeta_t(z)=z^{-1}+O(z^3)$, we have $\wp_t(z)=z^{-2}+O(z^2)$ as $z\rightarrow0$. Thus $w_\Omega-D_a-\lambda_1\wp_t$ is an elliptic function without pole at $0$, hence without poles, hence a constant $\lambda_0\in\mathbb C$.

\medskip

\noindent\textbf{Step 3.} In this step we show that $\lambda_1,\lambda_0\in\mathbb R$. By Lemma~\ref{lem:half-turn-data}, $g\circ\widehat R_Z=1/\overline g$, and $\widehat R_Z(z)=-\overline z$ by Set-up~\ref{setup:rhombic}(2). Thus the meromorphic function $z\rightarrow\overline{g(-\overline z)}$ is equal to $1/g$. The derivative of $z\rightarrow\overline{g(-\overline z)}$ is $z\rightarrow-\overline{g'(-\overline z)}$, so taking logarithmic derivatives, we obtain $-\overline{w_\Omega(-\overline z)}=-w_\Omega(z)$, that is,
$$w_\Omega(-\overline z)=\overline{w_\Omega(z)}.$$
Since $\wp_t$ is even and $\wp_t(\overline z)=\overline{\wp_t(z)}$ (Definition-Proposition~\ref{defprop:lattice}(1)), $\wp_t(-\overline z)=\overline{\wp_t(z)}$. Since $a\in\mathbb R$, $\zeta_t$ is odd, and $\zeta_t(\overline z)=\overline{\zeta_t(z)}$ (Definition-Proposition~\ref{defprop:lattice}(1)),
$$D_a(-\overline z)=\zeta_t(-\overline z-a)-\zeta_t(-\overline z+a)=\zeta_t(\overline z-a)-\zeta_t(\overline z+a)=\overline{D_a(z)}.$$
By \textbf{Step 2},
$$w_\Omega(-\overline z)=\lambda_1\overline{\wp_t(z)}+\lambda_0+\overline{D_a(z)}\qquad\text{and}\qquad\overline{w_\Omega(z)}=\overline{\lambda_1}\overline{\wp_t(z)}+\overline{\lambda_0}+\overline{D_a(z)}.$$
Thus
$$\big(\lambda_1-\overline{\lambda_1}\big)\overline{\wp_t(z)}=\overline{\lambda_0}-\lambda_0$$
for $z\in\mathbb C\backslash\Lambda_t$. Since $\wp_t$ is not constant, $\lambda_1=\overline{\lambda_1}$, and then $\lambda_0=\overline{\lambda_0}$.

\medskip

\noindent\textbf{Step 4.} In this step we show that $\lambda_1=2(m-a)$ and $\lambda_0=2m\eta(t)$ for an integer $m$, which implies the formula for $\Omega$, and that $g=-iCg_m$. The open set
$$\mathbb C\backslash\big(\Lambda_t\cup(a+\Lambda_t)\cup(-a+\Lambda_t)\big)$$
is connected, since it is the complement of a discrete subset of $\mathbb C$. Since $\sigma_t$ is holomorphic on $\mathbb C$ with simple zeros exactly at the points of $\Lambda_t$ and $\zeta_t$ is holomorphic on $\mathbb C\backslash\Lambda_t$, the function
$$z\rightarrow\exp\{-\lambda_1\zeta_t(z)+\lambda_0z\}\frac{\sigma_t(z-a)}{\sigma_t(z+a)}$$
is holomorphic and without zeros on the open set. Since $\zeta_t'=-\wp_t$ and $\sigma_t'/\sigma_t=\zeta_t$, the logarithmic derivative of the function is
$$\lambda_1\wp_t(z)+\lambda_0+\zeta_t(z-a)-\zeta_t(z+a)=w_\Omega(z),$$
the logarithmic derivative of $g$. Thus there exists $C\in\mathbb C\backslash\{0\}$ with
$$g(z)=C\exp\{-\lambda_1\zeta_t(z)+\lambda_0z\}\frac{\sigma_t(z-a)}{\sigma_t(z+a)}$$
on the open set. Let $\omega\in\Lambda_t$. By Definition-Proposition~\ref{defprop:lattice}(3), the signs in $\sigma_t(z-a+\omega)/\sigma_t(z-a)$ and $\sigma_t(z+a+\omega)/\sigma_t(z+a)$ coincide. Since $g$ is $\Lambda_t$-periodic, by Definition-Proposition~\ref{defprop:lattice}(2)(3),
$$1=\frac{g(z+\omega)}{g(z)}=\exp\{-\lambda_1\widehat\eta_\omega+\lambda_0\omega\}\frac{\exp\{\widehat\eta_\omega(z-a+\omega/2)\}}{\exp\{\widehat\eta_\omega(z+a+\omega/2)\}}=\exp\{-(\lambda_1+2a)\widehat\eta_\omega+\lambda_0\omega\}.$$
For $\omega=2$, $\widehat\eta_2=2\eta(t)$, so $\exp\{2(\lambda_0-(\lambda_1+2a)\eta(t))\}=1$. By \textbf{Step 3}, the exponent is real, so
$$\lambda_0=(\lambda_1+2a)\eta(t).$$
For $\omega=\tau$, $\widehat\eta_\tau=\eta(t)\tau-\pi i$, so
$$1=\exp\{-(\lambda_1+2a)(\eta(t)\tau-\pi i)+(\lambda_1+2a)\eta(t)\tau\}=\exp\{\pi i(\lambda_1+2a)\}.$$
Since $\lambda_1+2a\in\mathbb R$, there exists an integer $m$ with $\lambda_1+2a=2m$. Thus
$$\lambda_1=2(m-a)\qquad\text{and}\qquad\lambda_0=2m\eta(t).$$
Substituting $-\lambda_1=2(a-m)$ and $\lambda_0=2m\eta(t)$ in the formula for $g$ above, we obtain
$$g(z)=C\exp\{2(a-m)\zeta_t(z)+2m\eta(t)z\}\frac{\sigma_t(z-a)}{\sigma_t(z+a)}=-iCg_m(z),$$
and the integer $m$ is unique, since $2(m-a)=\lambda_1$ is the coefficient of $z^{-2}$ in the Laurent expansion of $w_\Omega$ at $0$ (\textbf{Step 2}).
\end{proof}

\begin{defthm}\label{defthm:normal-form}
Let $M\in\mathcal C$ be in standard position. Then there exist a unit normal field $N$ of $M$, numbers $t>0$, $a\in(0,1)$, and $c\in\mathbb R\backslash\{0\}$, an integer $m$, and a biholomorphism $X=(X_1,X_2,X_3):\mathbb T_t\backslash\{0\}\rightarrow M$, for the complex structure of $(M,N)$, with the following properties, where $g$ and $dh$ are the Weierstrass data of $(M,N)$ pulled back by $X$, and $X$, $g$, $dh$ are also regarded as $\Lambda_t$-periodic objects on $\mathbb C\backslash\Lambda_t$:
\begin{enumerate}
\item $X$ is the restriction to $\mathbb T_t\backslash\{0\}$ of the inverse of a biholomorphism $\overline M\rightarrow\mathbb T_t$ that maps $E$ to $0$, where $\overline M=M\cup\{E\}$ is as in Construction-Theorem~\ref{consthm:bb}(2) for $(M,N)$, and $X(1)=O$. For $z\in\mathbb C\backslash\Lambda_t$,
$$X(\overline z)=R_L(X(z)),\qquad X(-\overline z)=R_Z(X(z)),\qquad\text{and}\qquad X(-z)=\big(-X_1(z),X_2(z),-X_3(z)\big).$$
The map $X$ maps
$$\big((\mathbb R+\Lambda_t)/\Lambda_t\big)\backslash\{0\}\ \text{onto}\ L\qquad\text{and}\qquad\big((i\mathbb R+\Lambda_t)/\Lambda_t\big)\backslash\{0\}\ \text{onto}\ Z.$$
\item $dh=ic(\wp_t(z)-\nu(t))dz$.
\item $\wp_t(a)=\nu(t)$, that is, $G(t,a)=0$.
\item $g=g_m$ (Definition-Proposition~\ref{defprop:gm}).
\item $X(z)=\operatorname{Re}\int_1^z\Phi$ for $z\in\mathbb C\backslash\Lambda_t$, where $\Phi$ is the form of Definition~\ref{defn:weierstrass} for $(M,N)$ pulled back by $X$, and the integral is taken along any path in $\mathbb C\backslash\Lambda_t$ from $1$ to $z$. In particular $\operatorname{Re}\int_\gamma\Phi=0$ for any closed curve $\gamma$ in $\mathbb T_t\backslash\{0\}$.
\end{enumerate}
\end{defthm}

\begin{proof}
We divide the proof into several steps.

\medskip

\noindent\textbf{Step 1.} In this step we choose $N$ and construct $t$, $a$, $c$, $m$, $X$ satisfying (2)--(4). Since $Z\cup L\subset M$ (Definition~\ref{defn:standard}), $T_OM$ is the $x_1x_3$-plane, so $N(O)\in\{(0,1,0),(0,-1,0)\}$ for any unit normal field $N$ of $M$. Let $N$ be the unit normal field of $M$ with $N(O)=(0,1,0)$, that is, with $g(O)=i$ (Lemma~\ref{lem:weierstrass}(1)), equip $M$ with the complex structure of $(M,N)$, and let $\overline M=M\cup\{E\}$ be as in Construction-Theorem~\ref{consthm:bb}(2) for $(M,N)$. Let $t>0$ and $J:\overline M\rightarrow\mathbb T_t$ be as in Definition-Proposition~\ref{defprop:rhombic}, and let $a\in(0,1)$ be as in Definition-Lemma~\ref{deflem:height-zeros}. By Lemma~\ref{lem:gauss-divisor}, possibly replacing $J$ with $-J$, we may assume that, in the identification of $\overline M$ with $\mathbb T_t$ by $J$, $g$ has the simple zero at $a$ and the simple pole at $-a$. Let $c$ be as in Definition-Lemma~\ref{deflem:height-differential}, let $m$ be as in Definition-Lemma~\ref{deflem:gauss-log}, and let $X=(J|_M)^{-1}:\mathbb T_t\backslash\{0\}\rightarrow M$. Then (2) is Definition-Lemma~\ref{deflem:height-differential}, and (3) is Definition-Lemma~\ref{deflem:height-zeros}(3). By Definition-Lemma~\ref{deflem:gauss-log}, $g=-iCg_m$ for some $C\in\mathbb C\backslash\{0\}$. Since $O=1$ (Set-up~\ref{setup:rhombic}(2), which holds for $J$ and for $-J$, as $-1\equiv1\pmod{\Lambda_t}$) and $g_m(1)=i$ (Definition-Proposition~\ref{defprop:gm}), we have $i=g(1)=-iC\cdot i=C$. Thus $g=g_m$, which is (4).

\medskip

\noindent\textbf{Step 2.} In this step we prove (1). The map $X$ is the restriction of $J^{-1}$, and $J(E)=0$. By Definition-Proposition~\ref{defprop:rhombic}(3), $J(O)=1+\Lambda_t$, where $O$ is the origin of $\mathbb R^3$, so $X(1)=O$. By Set-up~\ref{setup:rhombic}(2), $\widehat R_L(z)=\overline z$, $\widehat R_Z(z)=-\overline z$, and $\rho(z)=-z$, and by Definition-Lemma~\ref{deflem:half-turns}(1)(3), the restrictions of $\widehat R_L$, $\widehat R_Z$, and $\rho$ to $M$ are $R_L|_M$, $R_Z|_M$, and $R_ZR_L|_M$. Thus, for $z\in\mathbb C\backslash\Lambda_t$,
\begin{gather*}
X(\overline z)=R_L(X(z))\qquad\text{and}\qquad X(-\overline z)=R_Z(X(z)),\\
X(-z)=R_ZR_L(X(z))=\big(-X_1(z),X_2(z),-X_3(z)\big).
\end{gather*}
By Definition-Proposition~\ref{defprop:rhombic}(3),
$$J(L)=\big((\mathbb R+\Lambda_t)/\Lambda_t\big)\backslash\{0\}\qquad\text{and}\qquad J(Z)=\big((i\mathbb R+\Lambda_t)/\Lambda_t\big)\backslash\{0\},$$
which is the last sentence of (1).

\medskip

\noindent\textbf{Step 3.} In this step we prove (5). On $M$, the coordinate functions $x_1,x_2,x_3$ of $\mathbb R^3$ satisfy $(dx_1,dx_2,dx_3)|_M=\operatorname{Re}\Phi$ for the form $\Phi$ of Definition~\ref{defn:weierstrass}. Pulling back by $X$, $dX=\operatorname{Re}\Phi$ on $\mathbb C\backslash\Lambda_t$ with $\Phi$ as in (5). Let $z\in\mathbb C\backslash\Lambda_t$. Since $\mathbb C\backslash\Lambda_t$ is connected, there exists a path in $\mathbb C\backslash\Lambda_t$ from $1$ to $z$, and for any such path,
$$X(z)-X(1)=\operatorname{Re}\int_1^z\Phi.$$
Since $X(1)=O$ by \textbf{Step 2}, the first sentence of (5) follows. For a closed curve $\gamma$ in $\mathbb T_t\backslash\{0\}$, $\operatorname{Re}\int_\gamma\Phi=\int_\gamma dX=0$, since $X$ is a function on $\mathbb T_t\backslash\{0\}$.
\end{proof}

\begin{setup}\label{setup:normal}
Let $M$, $p$, $N$, $X=(X_1,X_2,X_3)$, $t$, $a$, $m$, $c$, $g$, $dh$, $\Omega$, and $\alpha$ be as follows.
\begin{enumerate}
\item A surface $M\in\mathcal C$ in standard position with pitch $p$, a unit normal field $N$ of $M$, numbers $t>0$, $a\in(0,1)$, and $c\in\mathbb R\backslash\{0\}$, an integer $m$, and a biholomorphism $X=(X_1,X_2,X_3):\mathbb T_t\backslash\{0\}\rightarrow M$, for the complex structure of $(M,N)$, satisfying (1)--(5) of Definition-Theorem~\ref{defthm:normal-form}.
\item The Weierstrass data $g$ and $dh$ of $(M,N)$ pulled back by $X$ to $\mathbb T_t\backslash\{0\}$ and written in the coordinate $z\in\mathbb C$, and $\Omega=dg/g$.
\item The real number $\alpha$ of Definition-Proposition~\ref{defprop:end}(3) for $(M,N)$.
\end{enumerate}
\end{setup}

\section{The integer \texorpdfstring{$m$}{m} is \texorpdfstring{$0$}{0} or \texorpdfstring{$1$}{1}}\label{sec:axis}

The main result of this section is Proposition~\ref{prop:m01}, which states that $m\in\{0,1\}$ in Set-up~\ref{setup:normal}.

\begin{lem}\label{lem:axial-integral}
Let $t>0$, $0<a<1$, and $m\in\mathbb Z$, and let
$$
f(z)=\zeta_t(z-a)-\zeta_t(z+a)+2m\eta(t)+2(m-a)\nu(t).
$$
Then:
\begin{enumerate}
\item The function $f$ is $\Lambda_t$-periodic and even, $f(\overline z)=\overline{f(z)}$, and $f$ is holomorphic on
$$
\mathbb C\backslash\big((a+\Lambda_t)\cup(-a+\Lambda_t)\big).
$$
The imaginary axis $i\mathbb R$ does not intersect $(a+\Lambda_t)\cup(-a+\Lambda_t)$, and $f(iy)\in\mathbb R$ for $y\in\mathbb R$.
\item Along the imaginary axis,
$$
\int_0^{2t}f(iy)dy=2\pi(2m-1)\qquad\text{and}\qquad\int_0^tf(iy)dy=\int_t^{2t}f(iy)dy=\pi(2m-1).
$$
\end{enumerate}
\end{lem}

\begin{proof}
For $0<x<1$ let $D_x(z)=\zeta_t(z-x)-\zeta_t(z+x)$, so that
$$
f(z)=D_a(z)+2m\eta(t)+2(m-a)\nu(t).
$$
We divide the proof into four steps.

\medskip

\noindent\textbf{Step 1.} In this step we prove (1). By Lemma~\ref{lem:lattice-real}(3), $\zeta_t$ is holomorphic on $\mathbb C\backslash\Lambda_t$, so $D_a$ and $f$ are holomorphic on $\mathbb C\backslash((a+\Lambda_t)\cup(-a+\Lambda_t))$. For $\omega\in\Lambda_t$, Definition-Proposition~\ref{defprop:lattice}(2) implies
$$
D_a(z+\omega)=\zeta_t(z-a)+\widehat\eta_\omega-\zeta_t(z+a)-\widehat\eta_\omega=D_a(z),
$$
so $f$ is $\Lambda_t$-periodic. Since $\zeta_t$ is odd (Definition-Proposition~\ref{defprop:lattice}(1)),
$$
D_a(-z)=\zeta_t(-z-a)-\zeta_t(-z+a)=-\zeta_t(z+a)+\zeta_t(z-a)=D_a(z),
$$
so $f$ is even. Since $\zeta_t(\overline w)=\overline{\zeta_t(w)}$ and $\eta(t),\nu(t)\in\mathbb R$ (Definition-Proposition~\ref{defprop:lattice}(1)), and $a,m\in\mathbb R$, we have $f(\overline z)=\overline{f(z)}$. Any $\omega\in\Lambda_t$ has the form $\omega=2j+k\tau=(2j+k)+ikt$ with $j,k\in\mathbb Z$, so $\operatorname{Re}\omega\in\mathbb Z$. Since $0<a<1$, $\operatorname{Re}(\pm a+\omega)\neq0$ for any $\omega\in\Lambda_t$, that is, $i\mathbb R$ does not intersect $(a+\Lambda_t)\cup(-a+\Lambda_t)$. Finally, for $y\in\mathbb R$,
$$
\overline{f(iy)}=f(\overline{iy})=f(-iy)=f(iy),
$$
so $f(iy)\in\mathbb R$. In particular $y\rightarrow f(iy)$ is a continuous real function on $\mathbb R$, and so is $y\rightarrow D_a(iy)$.

\medskip

\noindent\textbf{Step 2.} In this step we compute the derivative in $x$ of
$$
\Upsilon(x)=\int_0^{2t}D_x(iy)dy\qquad(0<x<1).
$$
By \textbf{Step 1} (with $x$ in place of $a$), $iy-x\notin\Lambda_t$ and $iy+x\notin\Lambda_t$ for $(x,y)\in(0,1)\times\mathbb R$, so the function $(x,y)\rightarrow D_x(iy)$ is $C^\infty$ on $(0,1)\times\mathbb R$. Since $\zeta_t'=-\wp_t$,
$$
\partial_xD_x(z)=\wp_t(z-x)+\wp_t(z+x).
$$
Let $P_x(z)=-\zeta_t(z-x)-\zeta_t(z+x)$. Then $P_x$ is holomorphic on $\mathbb C\backslash((x+\Lambda_t)\cup(-x+\Lambda_t))$ and $P_x'=\partial_xD_x$, so $\frac{d}{dy}P_x(iy)=i\partial_xD_x(iy)$. Differentiating under the integral sign, we obtain
$$
\Upsilon'(x)=\int_0^{2t}\partial_xD_x(iy)dy=-i\big(P_x(2it)-P_x(0)\big).
$$
Since $2it=2\tau-2\in\Lambda_t$ and $\pm x\notin\Lambda_t$, Definition-Proposition~\ref{defprop:lattice}(2) implies
$$
P_x(2it)-P_x(0)=-\big(\zeta_t(2it-x)-\zeta_t(-x)\big)-\big(\zeta_t(2it+x)-\zeta_t(x)\big)=-2\widehat\eta_{2it}=-4i\big(t\eta(t)-\pi\big).
$$
Since $t\nu(t)=\pi-t\eta(t)$, we obtain $\Upsilon'(x)=-4(t\eta(t)-\pi)=4t\nu(t)$. Thus
\begin{equation}\label{eq:axial-upsilon-diff}
\Upsilon(x)-\Upsilon(x_1)=4t\nu(t)(x-x_1)\qquad\text{for any }x,x_1\in(0,1).
\end{equation}

\medskip

\noindent\textbf{Step 3.} In this step we prove that
$$
\lim_{x\rightarrow0^+}\Upsilon(x)=-2\pi.
$$
Let $r_0>0$ be a real number smaller than the distance from $0$ to $\Lambda_t\backslash\{0\}$, and let
$$
\zeta_1(w)=\zeta_t(w)-w^{-1}\qquad(0<|w|<r_0).
$$
Since $\zeta_t$ is holomorphic on $\{0<|w|<r_0\}$ and $\zeta_t(w)=w^{-1}+O(w^3)$ as $w\rightarrow0$ (Definition-Proposition~\ref{defprop:lattice}), $\zeta_1$ extends to a holomorphic function on $\{|w|<r_0\}$. Let
$$
C_1=\max_{|w|\leq r_0/2}|\zeta_1'(w)|.
$$
Fix a real number $y_1$ with $0<y_1<\min\{t,r_0/4\}$, and let $S_1=\{iy:y_1\leq y\leq2t-y_1\}$. By Lemma~\ref{lem:lattice-real}(1), $\Lambda_t\cap i\mathbb R=2it\mathbb Z$, so $S_1\cap\Lambda_t=\emptyset$, and $d_1=\operatorname{dist}(S_1,\Lambda_t)>0$. Let $x$ be a real number with
$$
0<x<\min\{r_0/4,d_1/2\}.
$$
Then
$$
\Upsilon(x)=\int_0^{y_1}D_x(iy)dy+\int_{y_1}^{2t-y_1}D_x(iy)dy+\int_{2t-y_1}^{2t}D_x(iy)dy.
$$

(a) Let $y\in[0,y_1]$. Then $|iy\pm x|\leq y_1+x<r_0/2$, and
\begin{gather*}
D_x(iy)=\frac1{iy-x}-\frac1{iy+x}+\zeta_1(iy-x)-\zeta_1(iy+x),\\
\frac1{iy-x}-\frac1{iy+x}=\frac{2x}{(iy)^2-x^2}=-\frac{2x}{y^2+x^2}.
\end{gather*}
By the mean value inequality for $\zeta_1$ on the segment from $iy-x$ to $iy+x$, we have
$$
|\zeta_1(iy-x)-\zeta_1(iy+x)|\leq2xC_1.
$$
Since $\int_0^{y_1}2x/(y^2+x^2)dy=2\arctan(y_1/x)$,
$$
\Big|\int_0^{y_1}D_x(iy)dy+2\arctan\frac{y_1}x\Big|\leq2xC_1y_1.
$$
Thus $\int_0^{y_1}D_x(iy)dy\rightarrow-\pi$ as $x\rightarrow0^+$.

(b) Since $2it\in\Lambda_t$, \textbf{Step 1} (with $x$ in place of $a$) implies $D_x(i(2t-y))=D_x(-iy)=D_x(iy)$ for $y\in\mathbb R$. Substituting $y\rightarrow2t-y$, we obtain
$$
\int_{2t-y_1}^{2t}D_x(iy)dy=\int_0^{y_1}D_x(iy)dy,
$$
which tends to $-\pi$ as $x\rightarrow0^+$ by (a).

(c) Let $K_1=\{w\in\mathbb C:\operatorname{dist}(w,S_1)\leq d_1/2\}$. Then $K_1$ is compact and $\operatorname{dist}(w,\Lambda_t)\geq d_1/2$ for any $w\in K_1$, so $\zeta_t$ is uniformly continuous on $K_1$. Since $x<d_1/2$, we have $iy\pm x\in K_1$ for $y\in[y_1,2t-y_1]$, and $|(iy+x)-(iy-x)|=2x$. Hence
$$
\max_{y_1\leq y\leq2t-y_1}|D_x(iy)|\rightarrow0\qquad(x\rightarrow0^+),
$$
and $\int_{y_1}^{2t-y_1}D_x(iy)dy\rightarrow0$ as $x\rightarrow0^+$.

By (a), (b), and (c), $\Upsilon(x)\rightarrow-2\pi$ as $x\rightarrow0^+$. Letting $x_1\rightarrow0^+$ in \eqref{eq:axial-upsilon-diff}, we obtain
\begin{equation}\label{eq:axial-upsilon}
\Upsilon(x)=4t\nu(t)x-2\pi\qquad\text{for any }x\in(0,1).
\end{equation}

\medskip

\noindent\textbf{Step 4.} In this step we prove (2). By \eqref{eq:axial-upsilon} with $x=a$, $\int_0^{2t}D_a(iy)dy=\Upsilon(a)=4t\nu(t)a-2\pi$. Since $t\big(\eta(t)+\nu(t)\big)=\pi$, we obtain
$$
\int_0^{2t}f(iy)dy=4t\nu(t)a-2\pi+4mt\eta(t)+4(m-a)t\nu(t)=4mt\big(\eta(t)+\nu(t)\big)-2\pi=2\pi(2m-1).
$$
Since $2it\in\Lambda_t$, \textbf{Step 1} implies $f(i(2t-y))=f(-iy)=f(iy)$ for $y\in\mathbb R$. Substituting $y\rightarrow2t-y$, we obtain $\int_t^{2t}f(iy)dy=\int_0^tf(iy)dy$. Since
$$
\int_0^tf(iy)dy+\int_t^{2t}f(iy)dy=2\pi(2m-1),
$$
we have $\int_0^tf(iy)dy=\int_t^{2t}f(iy)dy=\pi(2m-1)$. The lemma follows.
\end{proof}

\pagebreak[3]
\begin{defprop}\label{defprop:axis}
Notation and conditions as in Set-up~\ref{setup:normal}. Then:
\begin{enumerate}
\item For $0<y<2t$, $iy\notin\Lambda_t$ and $X(iy)=(0,0,X_3(iy))$. Moreover $X(it)=O$.
\item The map $y\rightarrow X_3(iy)$ is a $C^\infty$ diffeomorphism of $(0,2t)$ onto $\mathbb R$ with
$$
\frac{d}{dy}X_3(iy)=c\big(\nu(t)-\wp_t(iy)\big)\neq0.
$$
\item $|g(iy)|=1$ for $0<y<2t$. Let $\varphi:(0,2t)\rightarrow\mathbb R$ be continuous with $g(iy)=e^{i\varphi(y)}$ (such $\varphi$ exist, and any two differ by a constant in $2\pi\mathbb Z$), and let $\delta(y)=\varphi(y)-\alpha X_3(iy)$. Then $\delta$ is $C^\infty$ and extends continuously to $[0,2t]$.
\item $\delta(t)-\delta(0)=\delta(2t)-\delta(t)=\pi(2m-1)$.
\item $\alpha=1/p$.
\item For $y\in(0,2t)$, $T_{X(iy)}M=T_{X(iy)}H_p$ if and only if $\delta(y)-\delta(t)\in\pi\mathbb Z$.
\end{enumerate}
\end{defprop}

\begin{proof}
We divide the proof into four steps.

\medskip

\noindent\textbf{Step 1.} In this step we prove (1) and (2). By Lemma~\ref{lem:lattice-real}(1), $\Lambda_t\cap i\mathbb R=2it\mathbb Z$. Thus $iy\notin\Lambda_t$ for $0<y<2t$, and
$$
\big((i\mathbb R+\Lambda_t)/\Lambda_t\big)\backslash\{0\}=\{iy+\Lambda_t:0<y<2t\}.
$$
By Definition-Theorem~\ref{defthm:normal-form}(1), $X$ maps $\{iy+\Lambda_t:0<y<2t\}$ onto $Z$, so $X_1(iy)=X_2(iy)=0$ for $0<y<2t$. Since $it-1=\tau-2\in\Lambda_t$ and $X(1)=O$ (Definition-Theorem~\ref{defthm:normal-form}(1)), we have $X(it)=O$. By Definition-Theorem~\ref{defthm:normal-form}(5), the third component of $\Phi$ is $dh$, so $X_3(z)=\operatorname{Re}\int_1^zdh$, and $y\rightarrow X_3(iy)$ is $C^\infty$ on $(0,2t)$. Since $\wp_t(iy)\in\mathbb R$ (Lemma~\ref{lem:wp-real}(3)), Definition-Theorem~\ref{defthm:normal-form}(2) implies
\begin{equation}\label{eq:axis-height}
\frac{d}{dy}X_3(iy)=\operatorname{Re}\big(ic(\wp_t(iy)-\nu(t))i\big)=c\big(\nu(t)-\wp_t(iy)\big).
\end{equation}
By Lemma~\ref{lem:wp-real}(3), $\wp_t(iy)\leq e(t)$. By Definition-Theorem~\ref{defthm:normal-form}(3), $\nu(t)=\wp_t(a)$ with $0<a<1$, and by Lemma~\ref{lem:wp-real}(2), $\wp_t(a)>\wp_t(1)=e(t)$. Thus
$$
\nu(t)-\wp_t(iy)>0\qquad\text{for }0<y<2t,
$$
and the derivative \eqref{eq:axis-height} has the sign of $c\neq0$. Since $\wp_t=-\zeta_t'$ and $\zeta_t(w)=w^{-1}+O(w^3)$ as $w\rightarrow0$ (Definition-Proposition~\ref{defprop:lattice}), we have $\wp_t(iy)=-y^{-2}+O(y^2)$ as $y\rightarrow0^+$. Hence
$$
\int_y^t\big(\nu(t)-\wp_t(is)\big)ds\rightarrow+\infty\qquad(y\rightarrow0^+).
$$
Since $\wp_t(i(2t-y))=\wp_t(iy)$ (Lemma~\ref{lem:wp-real}(3)), also $\int_t^y(\nu(t)-\wp_t(is))ds\rightarrow+\infty$ as $y\rightarrow2t^-$. Since $X_3(it)=0$, we have $X_3(iy)=\int_t^yc(\nu(t)-\wp_t(is))ds$, so
$$
cX_3(iy)\rightarrow-\infty\quad(y\rightarrow0^+)\qquad\text{and}\qquad cX_3(iy)\rightarrow+\infty\quad(y\rightarrow2t^-).
$$
Thus $y\rightarrow X_3(iy)$ is a strictly monotone $C^\infty$ map of $(0,2t)$ onto $\mathbb R$ with non-vanishing derivative, hence a $C^\infty$ diffeomorphism.

\medskip

\noindent\textbf{Step 2.} In this step we prove (3) and (4). By Definition-Theorem~\ref{defthm:normal-form}(4), $g=g_m$. For $0<y<2t$, $iy\notin\Lambda_t$ by (1), and $iy\notin(a+\Lambda_t)\cup(-a+\Lambda_t)$ by Lemma~\ref{lem:axial-integral}(1), so $g$ is holomorphic and without zeros at $iy$ (Definition-Proposition~\ref{defprop:gm}). Since $X(iy)\in Z$ by (1), Definition-Lemma~\ref{deflem:height-zeros}(1) (for $(M,N)$ and a biholomorphism $J$ as in Definition-Proposition~\ref{defprop:rhombic}) implies $|g(iy)|=1$. Since $y\rightarrow g(iy)$ is a $C^\infty$ map of the interval $(0,2t)$ into the unit circle, functions $\varphi$ as in (3) exist and are $C^\infty$, and two of them differ by a continuous function with values in $2\pi\mathbb Z$, that is, by a constant in $2\pi\mathbb Z$. Thus $\delta$ is $C^\infty$.

We compute $\Omega-i\alpha dh$ in the coordinate $z$. The logarithmic derivative of $g_m$, computed with $\zeta_t'=-\wp_t$ and $\sigma_t'/\sigma_t=\zeta_t$ (Definition-Proposition~\ref{defprop:lattice}), is
$$
\Omega=\frac{dg}g=\big(2(m-a)\wp_t(z)+2m\eta(t)+\zeta_t(z-a)-\zeta_t(z+a)\big)dz.
$$
Let $\alpha'=2(a-m)/c\in\mathbb R$. By Definition-Theorem~\ref{defthm:normal-form}(2), $i\alpha'dh=2(m-a)\big(\wp_t(z)-\nu(t)\big)dz$, so the terms with $\wp_t$, which has a pole of order $2$ at $0$, cancel, and
$$
\Omega-i\alpha'dh=f(z)dz,\qquad\text{where}\quad f(z)=\zeta_t(z-a)-\zeta_t(z+a)+2m\eta(t)+2(m-a)\nu(t).
$$
By Lemma~\ref{lem:axial-integral}(1), $f$ is holomorphic at $0$. The point $0\in\mathbb T_t$ corresponds to $E$ (Definition-Theorem~\ref{defthm:normal-form}(1)), so $\Omega-i\alpha'dh$ is holomorphic at $E$, and the uniqueness in Definition-Proposition~\ref{defprop:end}(3) implies
$$
\alpha=\alpha'=\frac{2(a-m)}c\qquad\text{and}\qquad\Omega-i\alpha dh=f(z)dz.
$$

Along the segment $\{iy:0<y<2t\}$ we have $z=iy$ and $dz=idy$. Since $g(iy)=e^{i\varphi(y)}$, Definition-Theorem~\ref{defthm:normal-form}(2), and \eqref{eq:axis-height},
$$
\Omega=i\varphi'(y)dy,\qquad dh=ic\big(\wp_t(iy)-\nu(t)\big)idy=\frac{d}{dy}X_3(iy)dy,\qquad\text{and}\qquad\Omega-i\alpha dh=f(iy)idy.
$$
Thus $i\delta'(y)=i\varphi'(y)-i\alpha\frac{d}{dy}X_3(iy)=if(iy)$, that is, $\delta'(y)=f(iy)$. Hence, for $0<y_1<y_2<2t$,
$$
\delta(y_2)-\delta(y_1)=\int_{y_1}^{y_2}f(iy)dy.
$$
By Lemma~\ref{lem:axial-integral}(1), $y\rightarrow f(iy)$ is continuous on $\mathbb R$, so $\delta(y)=\delta(t)+\int_t^yf(is)ds$ extends continuously to $[0,2t]$. By Lemma~\ref{lem:axial-integral}(2),
$$
\delta(t)-\delta(0)=\int_0^tf(iy)dy=\pi(2m-1)\qquad\text{and}\qquad\delta(2t)-\delta(t)=\int_t^{2t}f(iy)dy=\pi(2m-1).
$$

\medskip

\noindent\textbf{Step 3.} In this step we prove (5). By Lemma~\ref{lem:axis-normal}, there exists $\epsilon_0\in\{1,-1\}$ with
$$
N(0,0,s)-\epsilon_0\operatorname{sgn}(p)\big(\sin(s/p),-\cos(s/p),0\big)\rightarrow0\qquad(|s|\rightarrow+\infty).
$$

We identify a vector $(v_1,v_2,0)$ with $v_1+iv_2\in\mathbb C$. By Lemma~\ref{lem:weierstrass}(1) and $|g(iy)|=1$,
$$
N(X(iy))=(\cos\varphi(y),\sin\varphi(y),0),
$$
which is identified with $e^{i\varphi(y)}$, and $(\sin\vartheta,-\cos\vartheta,0)$ is identified with $-ie^{i\vartheta}$ for $\vartheta\in\mathbb R$. By (2), $|X_3(iy)|\rightarrow+\infty$ as $y\rightarrow0^+$, so, with $s=X_3(iy)$, Lemma~\ref{lem:axis-normal} implies
$$
e^{i\varphi(y)}+i\epsilon_0\operatorname{sgn}(p)e^{iX_3(iy)/p}\rightarrow0\qquad(y\rightarrow0^+).
$$
Let $\beta=\alpha-1/p$. Then $\varphi(y)-X_3(iy)/p=\delta(y)+\beta X_3(iy)$, and $\delta(y)\rightarrow\delta(0)$ as $y\rightarrow0^+$ by (3). Multiplying by $e^{-iX_3(iy)/p-i\delta(y)}$, which has absolute value $1$, we obtain
$$
e^{i\beta X_3(iy)}\rightarrow-i\epsilon_0\operatorname{sgn}(p)e^{-i\delta(0)}\qquad(y\rightarrow0^+).
$$
By \textbf{Step 1}, the map $y\rightarrow X_3(iy)$ is a homeomorphism of $(0,t)$ onto $(-\infty,0)$ if $c>0$ and onto $(0,+\infty)$ if $c<0$, and $cX_3(iy)\rightarrow-\infty$ as $y\rightarrow0^+$. Thus $e^{i\beta x}$ has a limit as $x\rightarrow-\infty$ if $c>0$, and as $x\rightarrow+\infty$ if $c<0$. Since $e^{i\beta x}$ has no limit as $x\rightarrow+\infty$ or as $x\rightarrow-\infty$ unless $\beta=0$, we obtain $\beta=0$, that is, $\alpha=1/p$.

\medskip

\noindent\textbf{Step 4.} In this step we prove (6). Let $0<y<2t$, $s=X_3(iy)$, and $x=X(iy)=(0,0,s)$. Then $x=H_p(0,s/p)\in H_p$, $T_xH_p$ is the plane orthogonal to $N_p(0,s/p)$, which by Definition-Lemma~\ref{deflem:helicoid}(2) is identified with $\operatorname{sgn}(p)e^{i(s/p-\pi/2)}$, and $T_xM$ is the plane orthogonal to $N(x)$, which is identified with $e^{i\varphi(y)}$. Thus $T_xM=T_xH_p$ if and only if $N(x)=\pm N_p(0,s/p)$, that is, if and only if
$$
\varphi(y)-s/p+\pi/2\in\pi\mathbb Z.
$$
By (5), $\varphi(y)-s/p=\delta(y)$, so $T_xM=T_xH_p$ if and only if $\delta(y)+\pi/2\in\pi\mathbb Z$. By (1), $X_3(it)=0$. Since $it\equiv1\pmod{\Lambda_t}$ (Lemma~\ref{lem:lattice-real}(1)), $g$ is $\Lambda_t$-periodic, and $g_m(1)=i$ (Definition-Proposition~\ref{defprop:gm}), we have $e^{i\varphi(t)}=g(it)=i$, so
$$
\delta(t)=\varphi(t)-\alpha X_3(it)=\varphi(t)\in\pi/2+2\pi\mathbb Z.
$$
Since $\delta(t)+\pi/2\in\pi\mathbb Z$, $\delta(y)+\pi/2\in\pi\mathbb Z$ if and only if $\delta(y)-\delta(t)\in\pi\mathbb Z$. The definition-proposition follows.
\end{proof}

\subsection{Transversality along the axis}\label{subsec:transversality}

\begin{lem}[{cf.~\cite[Theorem~2.5]{HW09}}]\label{lem:intersection}
Let $M\in\mathcal C$ be in standard position with pitch $p$. Then
$$M\cap H_p=Z\cup L.$$
\end{lem}
\begin{proof}
By Definition-Lemma~\ref{deflem:axis}, $Z\subset H_p$ and $L=\{H_p(r,0):r\in\mathbb R\}\subset H_p$. By Definition~\ref{defn:standard}, $Z\cup L\subset M$. Thus $Z\cup L\subset M\cap H_p$, and we only need to prove $M\cap H_p\subset Z\cup L$.

Let $\Theta$ be the similarity of Proposition~\ref{prop:standard}(4) for $H=H_p$, $\ell=L$, and $U=\id_{\mathbb R^3}$, that is,
$$\Theta(x)=p^{-1}x\ \text{ if }p>0,\qquad \Theta(x)=|p|^{-1}(x_1,-x_2,x_3)\ \text{ if }p<0.$$
Then $\Theta(M)\in\mathcal C$ is in standard position with pitch $1$. By Definition-Lemma~\ref{deflem:helicoid}(3), $\Theta(H_p)=H_1$, and $\Theta(Z)=Z$, $\Theta(L)=L$. Since $\Theta$ is bijective, $M\cap H_p=\Theta^{-1}(\Theta(M)\cap H_1)$ and $Z\cup L=\Theta^{-1}(Z\cup L)$. Thus, possibly replacing $M$ with $\Theta(M)$, we may assume that $p=1$.

Let $H_1^+=\{H_1(r,\theta):r\geq 0,\ \theta\in\mathbb R\}$. The helicoid of \cite[p.~547]{HW09} is $H_1^+\cup R_Z(H_1^+)$. Since $R_Z(H_1(r,\theta))=H_1(-r,\theta)$ by Definition-Lemma~\ref{deflem:helicoid}(3), $H_1^+\cup R_Z(H_1^+)=H_1$. The $x$-axis and the $z$-axis of \cite{HW09} are $L$ and $Z$.

By Definition~\ref{defn:class}(1)(2), $M$ is a properly embedded minimal surface, and $M$ is homeomorphic to a torus with one point removed.

Let $K$, $W$, $u$ be as in Definition~\ref{defn:graph-end} for $M$ and $H_1$, and let $\Xi(b)=H_1(b)+u(b)N_1(b)$ for $b\in W$. By Lemma~\ref{lem:graph-end-exterior}(2), there exists $R>0$ such that $W_R\subset W$, the set $K_R=M\backslash\Xi(W_R)$ is compact, and $\Xi|_{W_R}$ is a homeomorphism of $W_R$ onto $M\backslash K_R$. Since the map $H_1$ is a diffeomorphism of $\mathbb R^2$ onto the surface $H_1$ and $W_R$ is connected and open, $H_1(W_R)$ is a domain in $H_1$ (Definition-Lemma~\ref{deflem:helicoid}(1)). Outside the compact set $K_R$, the surface $M$ coincides with the graph
$$\Xi(W_R)=\big\{P+(u\circ H_1^{-1})(P)N_1(H_1^{-1}(P)):P\in H_1(W_R)\big\}$$
along the unit normal field $N_1$ of $H_1$. By Definition-Lemma~\ref{deflem:helicoid}(1)(2), $|H_1(b)|=|b|$ for any $b\in\mathbb R^2$, and the norm of the gradient of $u\circ H_1^{-1}$ at $H_1(b)$ is $|\nabla u(b)|$. Thus, by Definition~\ref{defn:graph-end},
$$|(u\circ H_1^{-1})(P)|+|\nabla(u\circ H_1^{-1})(P)|\rightarrow 0\qquad\text{as }|P|\rightarrow+\infty,\ P\in H_1(W_R),$$
so $M$ is asymptotic to $H_1$ at infinity in the sense of \cite[Definition~2.9]{HW09}.

Thus $M$ is a properly embedded minimal surface of genus $1$ with one end, asymptotic to $H_1$ at infinity and containing $Z\cup L$, that is, an embedded, nonperiodic, symmetric genus $1$ helicoid in the sense of \cite[pp.~547 and 549]{HW09}. By \cite[Theorem~2.5(1)(2)]{HW09}, $M\backslash(Z\cup L)$ consists of two connected components, and both are contained in $\mathbb R^3\backslash H_1$. Thus $M\cap H_1\subset Z\cup L$. The lemma follows.
\end{proof}

\begin{prop}\label{prop:m01}
Notation and conditions as in Set-up~\ref{setup:normal}. Then $m\in\{0,1\}$.
\end{prop}
\begin{proof}
\noindent\textbf{Step 1.} We show that $T_xM\neq T_xH_p$ for any $x\in Z\backslash\{O\}$.

Suppose that $T_xM=T_xH_p$ for some $x\in Z\backslash\{O\}$. Here $x\in Z\subset M\cap H_p$ by Definition~\ref{defn:standard} and Definition-Lemma~\ref{deflem:axis}. If $M$ and $H_p$ coincided in a neighborhood of $x$ in $\mathbb R^3$, then, since $M$ and $H_p$ are connected real-analytic surfaces closed in $\mathbb R^3$, the unique continuation of real-analytic surfaces would imply $M=H_p$. But $M$ is homeomorphic to a torus with one point removed (Definition~\ref{defn:class}(2)), which is not simply connected, whereas $H_p$ is homeomorphic to $\mathbb R^2$ (Definition-Lemma~\ref{deflem:helicoid}(1)). Thus the minimal surfaces $M$ and $H_p$ are tangent at $x$ and do not coincide near $x$. Hence there exist an integer $k\geq 2$ and an open ball $V$ centered at $x$ such that the connected components of $(M\cap H_p\cap V)\backslash\{x\}$ are $2k$ arcs $\gamma_1,\dots,\gamma_{2k}$ emanating from $x$. Since $Z\cap L=\{O\}$, $x\notin L$. Since $L$ is closed, possibly shrinking $V$, we may assume that $V\cap L=\emptyset$.

The set $(Z\cap V)\backslash\{x\}$ is the union of two open segments $I_1,I_2$. Since $Z\subset M\cap H_p$, each $I_j$ is contained in one of $\gamma_1,\dots,\gamma_{2k}$, so at most $2$ of the pairwise disjoint arcs $\gamma_1,\dots,\gamma_{2k}$ meet $Z$. Since $2k\geq 4$, possibly reordering indices, we may assume that $\gamma_3\cap Z=\emptyset$. Since $V\cap L=\emptyset$, we obtain
$$\emptyset\neq\gamma_3\subset(M\cap H_p)\backslash(Z\cup L),$$
which contradicts Lemma~\ref{lem:intersection}.

\medskip

\noindent\textbf{Step 2.} Let $\delta$ be as in Definition-Proposition~\ref{defprop:axis}(3), and let $y\in(t,2t)$. By Definition-Proposition~\ref{defprop:axis}(1) and (2), $X(iy)\in Z$, and $X(iy)\neq X(it)=O$ since $y\rightarrow X_3(iy)$ is injective on $(0,2t)$. By \textbf{Step 1}, $T_{X(iy)}M\neq T_{X(iy)}H_p$. By Definition-Proposition~\ref{defprop:axis}(6),
$$\delta(y)-\delta(t)\notin\pi\mathbb Z\qquad\text{for any }y\in(t,2t).$$
Since $y\rightarrow\delta(y)-\delta(t)$ is continuous on $[t,2t]$, vanishes at $t$, and takes no value in $\pi\mathbb Z$ on $(t,2t)$, we have $|\delta(y)-\delta(t)|<\pi$ for any $y\in(t,2t)$. By continuity at $2t$ and by Definition-Proposition~\ref{defprop:axis}(3) and (4),
$$|\pi(2m-1)|=|\delta(2t)-\delta(t)|\leq\pi.$$
Thus $|2m-1|\leq 1$. Since $m\in\mathbb Z$, $m\in\{0,1\}$.
\end{proof}

\section{Spin structures and the parity of \texorpdfstring{$m$}{m}}\label{sec:spin}

In this section we show that the integer $m$ of Set-up~\ref{setup:normal} is odd, so that $m=1$ by Proposition~\ref{prop:m01} (Theorem~\ref{thm:m1}).

\subsection{Spin structures}\label{subsec:spin}

\begin{defn}\label{defn:spin}
Let $Y$ be a connected Riemann surface with holomorphic cotangent bundle $\mathbf K_Y$.
\begin{enumerate}
\item A \emph{spin structure} on $Y$ is a pair $(\mathcal S,\mu)$ of a complex line bundle $\mathcal S\rightarrow Y$ and a smooth fiber-preserving surjective map $\mu:\mathcal S\rightarrow\mathbf K_Y$ with $\mu(\lambda\varsigma)=\lambda^2\mu(\varsigma)$ for $\lambda\in\mathbb C$ \cite[Definition~1]{KS96}. We write $\mathcal S$ for $(\mathcal S,\mu)$ when $\mu$ is clear. Two spin structures $(\mathcal S,\mu)$ and $(\mathcal S',\mu')$ are \emph{isomorphic} if there exists a line bundle isomorphism $\iota_0:\mathcal S\rightarrow\mathcal S'$ with $\mu'\circ\iota_0=\mu$.
\item Let $(\mathcal S,\mu)$ be a spin structure on $Y$. For a Riemann surface $Y_1$ and a biholomorphism $F_0:Y_1\rightarrow Y$, we denote by $F_0^*\mathcal S$ the spin structure on $Y_1$ consisting of the pull-back bundle $F_0^*\mathcal S$ and the map $(dF_0)^*\circ\mu$, where $(dF_0)^*:F_0^*\mathbf K_Y\rightarrow\mathbf K_{Y_1}$ is the pull-back of $(1,0)$-forms.
\item The bundle $\mathcal S$ carries a unique holomorphic structure for which a local section $\varsigma$ is holomorphic if and only if $\mu(\varsigma)$ is holomorphic, and a meromorphic section is locally $f\varsigma_0$ with $f$ meromorphic and $\varsigma_0$ a holomorphic section without zeros.
\item Let $\gamma$ be a smooth embedded closed curve in $Y$. A nowhere-zero smooth vector field $v$ along $\gamma$ \emph{lifts to $\mathcal S$ along $\gamma$} if there exists a smooth section $\varsigma$ of $\mathcal S$ along $\gamma$ with $\mu(\varsigma)(v)\in\mathbb R_{>0}$ at each point of $\gamma$. The quadratic form of \cite[Section~2]{KS96} is
$$\mathfrak q_{\mathcal S}:\mathrm H_1(Y;\mathbb Z/2)\rightarrow\mathbb Z/2,\qquad\mathfrak q_{\mathcal S}(\mathfrak c)=\operatorname{wind}(\gamma,v)+1,$$
where $\gamma$ is a smooth embedded closed curve representing $\mathfrak c$, $v$ is a nowhere-zero smooth vector field along $\gamma$ that lifts to $\mathcal S$ along $\gamma$, and $\operatorname{wind}(\gamma,v)\in\mathbb Z/2$ is the total turning number mod $2$ of $\gamma'$ against $v$. The right side does not depend on the choices of $\gamma$ and $v$ \cite[Section~2, Theorem~1]{KS96}.
\item For $Y$ compact,
$$\operatorname{Arf}(\mathfrak q_{\mathcal S})=\big(\#\mathrm H_1(Y;\mathbb Z/2)\big)^{-1/2}\sum_{\mathfrak c\in \mathrm H_1(Y;\mathbb Z/2)}(-1)^{\mathfrak q_{\mathcal S}(\mathfrak c)}\in\{1,-1\},$$
and $\mathcal S$ is \emph{even} if $\operatorname{Arf}(\mathfrak q_{\mathcal S})=1$ and \emph{odd} if $\operatorname{Arf}(\mathfrak q_{\mathcal S})=-1$.
\item Let $X:Y\rightarrow\mathbb R^3$ be a conformal immersion. The $\mathbb C^3$-valued $(1,0)$-form $\partial X$ \emph{lifts} to $(\mathcal S,\mu)$ if there exist smooth sections $\varsigma_1,\varsigma_2$ of $\mathcal S$ with
$$\partial X=\Big(\mu(\varsigma_1)-\mu(\varsigma_2),\ i\big(\mu(\varsigma_1)+\mu(\varsigma_2)\big),\ \tfrac12\big(\mu(\varsigma_1+\varsigma_2)-\mu(\varsigma_1-\varsigma_2)\big)\Big)$$
\cite[pp.~6--7]{KS96}. We denote by $\mathcal S_X$ the spin structure on $Y$, unique up to isomorphism, to which $\partial X$ lifts \cite[Theorem~3(i)]{KS96}.
\end{enumerate}
\end{defn}

The holomorphic structure in Definition~\ref{defn:spin}(3) exists since, on a simply connected open set $V$ with coordinate $z$ and a nowhere-zero smooth section $\varsigma_*$ of $\mathcal S|_V$, $\mu(\varsigma_*)=\phi dz$ with $\phi$ without zeros (as $\mu(\lambda\varsigma)=\lambda^2\mu(\varsigma)$ and $\mu$ is surjective on each fiber), the section $\varsigma_0=\phi^{-1/2}\varsigma_*$ satisfies $\mu(\varsigma_0)=dz$, the ratio $f$ of two such sections, for coordinates $z$ and $z'$, satisfies $f^2=dz'/dz$, which is holomorphic without zeros, and a continuous function $f$ with $f^2$ holomorphic is holomorphic. The holomorphic structure is unique since the condition determines the holomorphic local sections.

\begin{lem}\label{lem:spin-forms}
Let $Y$ be a connected Riemann surface and $(\mathcal S,\mu)$ a spin structure on $Y$. Then:
\begin{enumerate}
\item If $\overline Y$ is a compact Riemann surface of genus $1$, $y_0\in\overline Y$, and $Y=\overline Y\backslash\{y_0\}$, then $\mathcal S\cong\overline{\mathcal S}|_Y$ for a spin structure $\overline{\mathcal S}$ on $\overline Y$, unique up to isomorphism.
\item For $\mathfrak c_1,\mathfrak c_2\in \mathrm H_1(Y;\mathbb Z/2)$, with $\cdot$ the intersection number mod $2$,
$$\mathfrak q_{\mathcal S}(\mathfrak c_1+\mathfrak c_2)=\mathfrak q_{\mathcal S}(\mathfrak c_1)+\mathfrak q_{\mathcal S}(\mathfrak c_2)+\mathfrak c_1\cdot\mathfrak c_2.$$
\item If $\mathfrak c\in \mathrm H_1(Y;\mathbb Z/2)$ is represented by a smooth embedded closed curve $\gamma$ in a connected open set $Y'\subset Y$, and $[\gamma]_{Y'}\in \mathrm H_1(Y';\mathbb Z/2)$ is the class of $\gamma$, then
$$\mathfrak q_{\mathcal S}(\mathfrak c)=\mathfrak q_{\mathcal S|_{Y'}}([\gamma]_{Y'}).$$
\item If $Y'\subset Y$ is a connected open set, $\gamma$ is a smooth embedded closed curve in $Y'$, and $\mathcal S'$, $\mathcal S''$ are spin structures on $Y'$ with $\mathcal S'\cong\mathcal S''$, then
$$\mathfrak q_{\mathcal S'}([\gamma]_{Y'})=\mathfrak q_{\mathcal S''}([\gamma]_{Y'}).$$
\item For a Riemann surface $Y_1$ and a biholomorphism $F_0:Y_1\rightarrow Y$,
$$\mathfrak q_{F_0^*\mathcal S}=\mathfrak q_{\mathcal S}\circ(F_0)_*.$$
\item If $Y$ is compact, then
$$\operatorname{Arf}(\mathfrak q_{\mathcal S})=(-1)^{\dim \mathrm H^0(Y,\mathcal S)}.$$
\item If $Y$ is compact of genus $1$ and $\mathfrak c_1,\mathfrak c_2$ is a basis of $\mathrm H_1(Y;\mathbb Z/2)$, then $\operatorname{Arf}(\mathfrak q_{\mathcal S})=-1$ if and only if
$$\mathfrak q_{\mathcal S}(\mathfrak c_1)=\mathfrak q_{\mathcal S}(\mathfrak c_2)=1.$$
\end{enumerate}
\end{lem}

\begin{proof}
We prove (1). We first count the isomorphism classes of spin structures on $Y$. Let $(\mathcal S',\mu')$ be a spin structure on $Y$. Any point of $Y$ has a simply connected coordinate disc $D$, with coordinate $u$, over which $\mathcal S$ and $\mathcal S'$ have holomorphic sections without zeros $\varsigma_0$ and $\varsigma_0'$ with $\mu(\varsigma_0)=\mu'(\varsigma_0')=du$: if $\varsigma_1$ is a holomorphic section without zeros of $\mathcal S|_D$, then $\mu(\varsigma_1)=\phi du$ with $\phi$ holomorphic without zeros, and $\varsigma_0=\phi^{-1/2}\varsigma_1$. For an open set $V\subset Y$ let $\mathcal I_{\mathcal S'}(V)$ be the set of line bundle isomorphisms $\iota:\mathcal S|_V\rightarrow\mathcal S'|_V$ with $\mu'\circ\iota=\mu$. The isomorphism $\iota$ with $\iota(\varsigma_0)=\varsigma_0'$ belongs to $\mathcal I_{\mathcal S'}(D)$, and for $\iota_1,\iota_2\in\mathcal I_{\mathcal S'}(V)$ with $V$ connected, $\iota_2=f\iota_1$ with $f^2=1$, so $f\in\{1,-1\}$ is constant. Thus $\mathcal I_{\mathcal S'}$ is a torsor under the constant sheaf $\{1,-1\}\cong\mathbb Z/2$ on $Y$, and $(\mathcal S,\mu)\cong(\mathcal S',\mu')$ if and only if $\mathcal I_{\mathcal S'}(Y)\neq\emptyset$, that is, $[\mathcal I_{\mathcal S'}]=0\in \mathrm H^1(Y;\mathbb Z/2)$. For a second spin structure $(\mathcal S'',\mu'')$, composition of isomorphisms shows that $[\mathcal I_{\mathcal S''}]-[\mathcal I_{\mathcal S'}]$ is the class of the torsor of isomorphisms $\mathcal S'\rightarrow\mathcal S''$ that carry $\mu'$ to $\mu''$. Hence $(\mathcal S',\mu')\rightarrow[\mathcal I_{\mathcal S'}]$ is injective on isomorphism classes. It is surjective: for a $\{1,-1\}$-torsor $\mathcal L$ on $Y$, viewed as a double cover $\mathcal L\rightarrow Y$, the bundle $\mathcal S'=(\mathcal S\times_Y\mathcal L)/\{1,-1\}$, where $-1$ acts by $(\varsigma,\ell)\rightarrow(-\varsigma,-\ell)$, with $\lambda[\varsigma,\ell]=[\lambda\varsigma,\ell]$ and $\mu'([\varsigma,\ell])=\mu(\varsigma)$, is a spin structure, and a local section $\ell$ of $\mathcal L$ defines
$$(\varsigma\rightarrow[\varsigma,\ell])\in\mathcal I_{\mathcal S'},$$
so that $\mathcal I_{\mathcal S'}\cong\mathcal L$. Therefore the number of isomorphism classes of spin structures on $Y$ is $\#\mathrm H^1(Y;\mathbb Z/2)$.

Now let $\overline Y$, $y_0$, and $Y=\overline Y\backslash\{y_0\}$ be as in (1). Spin structures exist on $\overline Y$ \cite[Section~1]{KS96}. Since $Y$ is homotopy equivalent to a wedge of two circles,
$$\#\mathrm H^1(Y;\mathbb Z/2)=\#\mathrm H^1(\overline Y;\mathbb Z/2)=4,$$
so by the count above the restriction from isomorphism classes of spin structures on $\overline Y$ to isomorphism classes on $Y$ is a map between two sets with $4$ elements, and it suffices to show that it is injective. Let $(\overline{\mathcal S},\overline\mu)$ and $(\overline{\mathcal S}',\overline\mu')$ be spin structures on $\overline Y$ and $\iota_0:\overline{\mathcal S}|_Y\rightarrow\overline{\mathcal S}'|_Y$ an isomorphism with $\overline\mu'\circ\iota_0=\overline\mu$. Let $D\subset\overline Y$ be a coordinate disc about $y_0$, with coordinate $u$, and $\varsigma_0$, $\varsigma_0'$ holomorphic sections without zeros of $\overline{\mathcal S}|_D$, $\overline{\mathcal S}'|_D$ with $\overline\mu(\varsigma_0)=\overline\mu'(\varsigma_0')=du$. On $D\backslash\{y_0\}$, $\iota_0(\varsigma_0)=f\varsigma_0'$ with $f^2=1$. Since $D\backslash\{y_0\}$ is connected, $f$ is a constant $\pm1$, and $\iota_0(\varsigma_0)=f\varsigma_0'$ extends $\iota_0$ over $y_0$, with $\overline\mu'\circ\iota_0=\overline\mu$ by continuity.

We prove (2)--(7). By \cite[Section~2, Theorem~1]{KS96}, $\mathfrak q_{\mathcal S}$ satisfies (2). The formula for $\mathfrak q_{\mathcal S}$ in Definition~\ref{defn:spin}(4) involves only $\mu$ on $\mathcal S|_{Y'}$ and the complex structure of $Y'$ along $\gamma$ for any open set $Y'\supset\gamma$, which implies (3). For (4), let $v$ be a nowhere-zero smooth vector field along $\gamma$ that lifts to $\mathcal S'$ along $\gamma$, and let $\iota_0:\mathcal S'\rightarrow\mathcal S''$ be an isomorphism of spin structures on $Y'$. Since $\mu''\circ\iota_0=\mu'$, a section $\varsigma$ of $\mathcal S'$ along $\gamma$ with $\mu'(\varsigma)(v)\in\mathbb R_{>0}$ satisfies
$$\mu''(\iota_0\circ\varsigma)(v)=\mu'(\varsigma)(v)\in\mathbb R_{>0}.$$
Thus $v$ lifts to both $\mathcal S'$ and $\mathcal S''$ along $\gamma$, and both sides of
$$\mathfrak q_{\mathcal S'}([\gamma]_{Y'})=\mathfrak q_{\mathcal S''}([\gamma]_{Y'})$$
are $\operatorname{wind}(\gamma,v)+1$. For a smooth embedded closed curve $\gamma_1$ in $Y_1$, a nowhere-zero smooth vector field $v$ along $\gamma_1$ lifts to $F_0^*\mathcal S$ along $\gamma_1$ if and only if $dF_0(v)$ lifts to $\mathcal S$ along $F_0\circ\gamma_1$, since $((dF_0)^*\mu(\varsigma))(v)=\mu(\varsigma)(dF_0(v))$. Since $dF_0$ is complex linear,
$$\operatorname{wind}(\gamma_1,v)=\operatorname{wind}(F_0\circ\gamma_1,dF_0(v)).$$
Hence
$$\mathfrak q_{F_0^*\mathcal S}=\mathfrak q_{\mathcal S}\circ(F_0)_*.$$
For $Y$ compact, by \cite[p.~4]{KS96} (see also \cite{Ati71}),
$$\operatorname{Arf}(\mathfrak q_{\mathcal S})=(-1)^{\dim \mathrm H^0(Y,\mathcal S)}.$$

Assume that $Y$ is compact of genus $1$, and let $\mathfrak c_1,\mathfrak c_2$ be a basis of $\mathrm H_1(Y;\mathbb Z/2)$. Since the intersection form on $\mathrm H_1(Y;\mathbb Z/2)\cong(\mathbb Z/2)^2$ is non-degenerate and alternating, $\mathfrak c_1\cdot\mathfrak c_2=1$. By (2), $\mathfrak q_{\mathcal S}(0)=0$ and
$$\mathfrak q_{\mathcal S}(\mathfrak c_1+\mathfrak c_2)=\mathfrak q_{\mathcal S}(\mathfrak c_1)+\mathfrak q_{\mathcal S}(\mathfrak c_2)+1,$$
so
$$2\operatorname{Arf}(\mathfrak q_{\mathcal S})=1+(-1)^{\mathfrak q_{\mathcal S}(\mathfrak c_1)}+(-1)^{\mathfrak q_{\mathcal S}(\mathfrak c_2)}-(-1)^{\mathfrak q_{\mathcal S}(\mathfrak c_1)+\mathfrak q_{\mathcal S}(\mathfrak c_2)},$$
which is $-2$ if $\mathfrak q_{\mathcal S}(\mathfrak c_1)=1$ and $\mathfrak q_{\mathcal S}(\mathfrak c_2)=1$, and $2$ in the other three cases. The lemma follows.
\end{proof}

\begin{lem}\label{lem:spin-sections}
Let $Y$ be a connected Riemann surface and $X:Y\rightarrow\mathbb R^3$ a conformal immersion. Then:
\begin{enumerate}
\item $\mathcal S_{X|_{Y'}}\cong\mathcal S_X|_{Y'}$ for any connected open subset $Y'\subset Y$.
\item $\mathcal S_{X\circ F_0}\cong F_0^*\mathcal S_X$ for any biholomorphism $F_0:Y_1\rightarrow Y$ of a connected Riemann surface $Y_1$.
\item If $X$ is minimal, $x_3\circ X$ is not constant, and $g$, $dh$ are the Weierstrass data of $X$ (Definition~\ref{defn:weierstrass}) for the unit normal field $N:Y\rightarrow\mathbb S^2$ of $X$ for which the complex structure of Definition~\ref{defn:weierstrass} is that of $Y$, then $\mathcal S_X$ has a holomorphic section $\varsigma\not\equiv0$ with $\mu(\varsigma)=gdh/4$.
\item If $(\mathcal S,\mu)$ and $(\mathcal S',\mu')$ are spin structures on $Y$ with meromorphic sections $\varsigma\not\equiv0$ of $\mathcal S$ and $\varsigma'\not\equiv0$ of $\mathcal S'$ with $\mu(\varsigma)=\mu'(\varsigma')$, then $(\mathcal S,\mu)\cong(\mathcal S',\mu')$. In particular, for $X$, $g$, and $dh$ as in (3), a spin structure $(\mathcal S,\mu)$ on $Y$ with a meromorphic section $\varsigma\not\equiv0$ with $\mu(\varsigma)=gdh/4$ satisfies $(\mathcal S,\mu)\cong\mathcal S_X$.
\end{enumerate}
\end{lem}

\begin{proof}
We prove (1) and (2). The restrictions to $Y'$ of the sections $\varsigma_1$, $\varsigma_2$ of $\mathcal S_X$ in Definition~\ref{defn:spin}(6) show that $\partial(X|_{Y'})$ lifts to $\mathcal S_X|_{Y'}$, and their pull-backs by $F_0$ show that $\partial(X\circ F_0)=F_0^*\partial X$ lifts to $F_0^*\mathcal S_X$. By the uniqueness in \cite[Theorem~3(i)]{KS96}, $\mathcal S_{X|_{Y'}}\cong\mathcal S_X|_{Y'}$ and $\mathcal S_{X\circ F_0}\cong F_0^*\mathcal S_X$.

We prove (3). By \cite[pp.~5--7 and the remark after Theorem~4]{KS96} and \cite[Theorem~1]{Bob98}, the sections $\varsigma_1$, $\varsigma_2$ of $\mathcal S_X$ in Definition~\ref{defn:spin}(6) are, since $X$ is minimal, meromorphic, hence holomorphic, with
$$\partial X=\big(1-\widetilde g^2,\ i(1+\widetilde g^2),\ 2\widetilde g\big)\mu(\varsigma_1)\qquad\text{and}\qquad\varsigma_2=\widetilde g\varsigma_1,$$
where $\widetilde g$ is the meromorphic function for which the unit normal is
$$N=\frac{(2\widetilde g,\lvert \widetilde g\rvert^2-1)}{\lvert \widetilde g\rvert^2+1}\in\mathbb C\times\mathbb R$$
\cite[p.~7]{KS96}. By Lemma~\ref{lem:weierstrass}(1), the Gauss map $g$ of Definition~\ref{defn:weierstrass} satisfies
$$N=\frac{(2g,\lvert g\rvert^2-1)}{\lvert g\rvert^2+1},$$
and $N$ determines $\widetilde g$ by stereographic projection, so $\widetilde g=g$. Since the third component of $\partial X$ is $\partial(x_3\circ X)=\frac12dh$ (Definition~\ref{defn:weierstrass}), $2g\mu(\varsigma_1)=\frac12dh$, so
$$\mu(\varsigma_2)=g^2\mu(\varsigma_1)=\frac{gdh}{4}.$$
Here $dh=2\partial(x_3\circ X)\not\equiv0$ because $x_3\circ X$ is not constant, and $g\not\equiv0$ because $g\equiv0$ would imply $N\equiv-e_3$ by Lemma~\ref{lem:weierstrass}(1), hence $d(x_3\circ X)\equiv0$. Thus $\varsigma=\varsigma_2$ is a holomorphic section of $\mathcal S_X$ with $\varsigma\not\equiv0$ and $\mu(\varsigma)=gdh/4$.

We prove (4). Let $Y_0\subset Y$ be the complement of the discrete set of zeros and poles of $\varsigma$ and $\varsigma'$, and define $\iota_0(\lambda\varsigma(y))=\lambda\varsigma'(y)$ for $y\in Y_0$ and $\lambda\in\mathbb C$. Near a point $y_0\in Y\backslash Y_0$ let $\varsigma_0$, $\varsigma_0'$ be holomorphic sections without zeros of $\mathcal S$, $\mathcal S'$, and write $\varsigma=f\varsigma_0$ and $\varsigma'=f'\varsigma_0'$ with $f$, $f'$ meromorphic. Then
$$f^2\mu(\varsigma_0)=f'^2\mu'(\varsigma_0'),$$
where $\mu(\varsigma_0)$ and $\mu'(\varsigma_0')$ are holomorphic $1$-forms without zeros, so
$$\mult_{y_0}\operatorname{div}(f)=\mult_{y_0}\operatorname{div}(f'),$$ the function $f'/f$ extends holomorphically and without zeros to $y_0$, and $\iota_0(\varsigma_0)=(f'/f)\varsigma_0'$ extends $\iota_0$ to a line bundle isomorphism near $y_0$. On $Y_0$,
$$\mu'(\iota_0(\lambda\varsigma))=\lambda^2\mu'(\varsigma')=\lambda^2\mu(\varsigma)=\mu(\lambda\varsigma),$$
so $\mu'\circ\iota_0=\mu$ on $\mathcal S$ by continuity. The second sentence of (4) follows from the first one and the section of $\mathcal S_X$ in (3).
\end{proof}

\begin{lem}[{cf.~\cite[Section~7, Table~1]{KS96} and \cite[Theorem~3 and the example after it]{Ati71}}]\label{lem:torus-spin}
Let $t>0$ and let $(\mathcal S,\mu)$ be a spin structure on $\mathbb T_t$. If $\mathcal S$ has a meromorphic section $\varsigma\not\equiv0$ with $\mu(\varsigma)=dz$, then $\mathcal S$ is odd. If $\mathcal S$ has a meromorphic section $\varsigma\not\equiv0$ with $\mu(\varsigma)=(\wp_t(z)-e(t))dz$, then $\mathcal S$ is even.
\end{lem}

\begin{proof}
By Lemma~\ref{lem:spin-forms}(6),
$$\operatorname{Arf}(\mathfrak q_{\mathcal S})=(-1)^{\dim \mathrm H^0(\mathbb T_t,\mathcal S)}.$$
Near any point write $\varsigma=f\varsigma_0$ with $\varsigma_0$ a holomorphic section without zeros and $f$ meromorphic. Then $\mu(\varsigma)=f^2\mu(\varsigma_0)$ with $\mu(\varsigma_0)$ a holomorphic $1$-form without zeros, so
$$\mult_y\operatorname{div}(\varsigma)=\tfrac12\mult_y\operatorname{div}(\mu(\varsigma))\qquad\text{for any }y\in\mathbb T_t.$$
If $\mu(\varsigma)=dz$, then $\varsigma$ is a holomorphic section without zeros, so $\mathcal S$ is holomorphically trivial, $\dim \mathrm H^0(\mathbb T_t,\mathcal S)=1$, and $\mathcal S$ is odd. If $\mu(\varsigma)=(\wp_t(z)-e(t))dz$, then, since the divisor of $\mu(\varsigma)$ on $\mathbb T_t$ is $2[1]-2[0]$ (Lemma~\ref{lem:wp-real}(4) for the zeros and Definition-Proposition~\ref{defprop:lattice} for the pole), where $[1]$ and $[0]$ are the points $1+\Lambda_t$ and $0+\Lambda_t$, the divisor of $\varsigma$ is $[1]-[0]$. Since $1\notin\Lambda_t$, the degree-$0$ line bundle $\mathcal S\cong\mathcal O_{\mathbb T_t}([1]-[0])$ is non-trivial by Abel's theorem, so $\mathrm H^0(\mathbb T_t,\mathcal S)=0$ and $\mathcal S$ is even.
\end{proof}

\subsection{The spin structure of the normal form}\label{subsec:spinor}

\begin{defprop}\label{defprop:spinor}
Notation and conditions as in Set-up~\ref{setup:normal}. Let
$$\psi_m(z)=\exp\{(a-m)\zeta_t(z)+m\eta(t)z\}\frac{\sigma_t(z-a)}{\sigma_t(z)}\qquad(z\in\mathbb C\backslash\Lambda_t).$$
Let $\chi_m:\Lambda_t\rightarrow\{1,-1\}$ be the character with $\chi_m(2)=1$ and $\chi_m(\tau)=(-1)^m$. Let $\mathcal S_m$ be the holomorphic line bundle $(\mathbb C\times\mathbb C)/\Lambda_t$ over $\mathbb T_t$, where $\omega\in\Lambda_t$ acts by
$$(z,w)\rightarrow(z+\omega,\chi_m(\omega)w),$$
and let $\mu_m([z,w])=w^2dz$. Then:
\begin{enumerate}
\item $\psi_m$ is holomorphic on $\mathbb C\backslash\Lambda_t$, the zeros of $\psi_m$ are the points of $a+\Lambda_t$, all simple, and $\psi_m(z+2)=\psi_m(z)$ and $\psi_m(z+\tau)=(-1)^m\psi_m(z)$. Hence $\psi_m(z+\omega)=\chi_m(\omega)\psi_m(z)$ for $\omega\in\Lambda_t$.
\item $gdh=c\sigma_t(a)^{-2}\psi_m(z)^2dz$ on $\mathbb T_t\backslash\{0\}$.
\item $(\mathcal S_m,\mu_m)$ is a spin structure on $\mathbb T_t$. If $m$ is even, $\mathcal S_m$ has a meromorphic section $\varsigma\not\equiv0$ with $\mu_m(\varsigma)=dz$. If $m$ is odd, $\mathcal S_m$ has a meromorphic section $\varsigma\not\equiv0$ with
$$\mu_m(\varsigma)=(\wp_t(z)-e(t))dz.$$
Let $\iota_M:M\rightarrow\mathbb R^3$ be the inclusion. Then
$$\mathcal S_{\iota_M\circ X}\cong\mathcal S_m|_{\mathbb T_t\backslash\{0\}}.$$
\item $\mathcal S_m$ is odd if $m$ is even, and even if $m$ is odd.
\end{enumerate}
\end{defprop}

\begin{proof}
We write $\zeta=\zeta_t$, $\sigma=\sigma_t$, $\wp=\wp_t$, $\eta=\eta(t)$, and $e=e(t)$.

We prove (1). Since $a\in(0,1)$, $a\notin\Lambda_t$ (Lemma~\ref{lem:lattice-real}(1)), so by Definition-Proposition~\ref{defprop:lattice} $\psi_m$ is holomorphic on $\mathbb C\backslash\Lambda_t$ with simple zeros exactly at the points of $a+\Lambda_t$. Let $\omega\in\Lambda_t$. By Definition-Proposition~\ref{defprop:lattice}(3),
$$\sigma(z'+\omega)=\pm\exp\{\widehat\eta_\omega(z'+\omega/2)\}\sigma(z'),$$
where the sign depends only on $\omega$, so it cancels in the quotient:
$$\frac{\sigma(z-a+\omega)}{\sigma(z+\omega)}=e^{-a\widehat\eta_\omega}\frac{\sigma(z-a)}{\sigma(z)}.$$
Since $\zeta(z+\omega)=\zeta(z)+\widehat\eta_\omega$, the exponent of $\psi_m(z+\omega)$ is $(a-m)\zeta(z)+m\eta z+(a-m)\widehat\eta_\omega+m\eta\omega$, so
$$\psi_m(z+\omega)=\exp\{m(\eta\omega-\widehat\eta_\omega)\}\psi_m(z).$$
By Definition-Proposition~\ref{defprop:lattice}(2), $\widehat\eta_2=2\eta$ and $\widehat\eta_\tau=\eta\tau-\pi i$, so the factor is $1$ for $\omega=2$ and $e^{m\pi i}=(-1)^m$ for $\omega=\tau$. Since $\omega\rightarrow\widehat\eta_\omega$ is additive, $\omega\rightarrow\exp\{m(\eta\omega-\widehat\eta_\omega)\}$ is a character of $\Lambda_t=2\mathbb Z+\tau\mathbb Z$ with the values of $\chi_m$ at $2$ and $\tau$, hence equal to $\chi_m$.

We prove (2). By Definition-Theorem~\ref{defthm:normal-form}(2), (3), and Definition-Proposition~\ref{defprop:lattice}(4),
$$dh=ic(\wp(z)-\wp(a))dz=-ic\frac{\sigma(z-a)\sigma(z+a)}{\sigma(z)^2\sigma(a)^2}dz,$$
and by Definition-Theorem~\ref{defthm:normal-form}(4) and Definition-Proposition~\ref{defprop:gm},
$$g=i\exp\{2(a-m)\zeta(z)+2m\eta z\}\frac{\sigma(z-a)}{\sigma(z+a)}.$$
Since $i\cdot(-i)=1$, as meromorphic forms on $\mathbb C\backslash\Lambda_t$,
$$gdh=c\exp\{2(a-m)\zeta(z)+2m\eta z\}\frac{\sigma(z-a)^2}{\sigma(z)^2\sigma(a)^2}dz=\frac{c}{\sigma(a)^2}\psi_m(z)^2dz.$$
Both sides are $\Lambda_t$-invariant, the left side by Definition-Theorem~\ref{defthm:normal-form} and the right side by (1) since $\chi_m^2=1$, so (2) holds on $\mathbb T_t\backslash\{0\}$.

We prove (3). The group $\Lambda_t$ acts freely and properly discontinuously on $\mathbb C\times\mathbb C$ by holomorphic bundle maps, so $\mathcal S_m$ is a holomorphic line bundle over $\mathbb T_t$. Since
$$(\chi_m(\omega)w)^2d(z+\omega)=w^2dz,$$
$\mu_m$ is well defined. It is smooth, fiber-preserving, and surjective, and $\mu_m(\lambda\varsigma)=\lambda^2\mu_m(\varsigma)$, so $(\mathcal S_m,\mu_m)$ is a spin structure. A local section of $\mathcal S_m$ over an open set $V\subset\mathbb T_t$ is $[z,f(z)]$ with $f$ continuous on the preimage of $V$ in $\mathbb C$ and $f(z+\omega)=\chi_m(\omega)f(z)$, and $\mu_m([z,f(z)])=f(z)^2dz$. Since a continuous $f$ is holomorphic if and only if $f^2$ is holomorphic, the holomorphic structure of the quotient bundle $\mathcal S_m$ is the one of Definition~\ref{defn:spin}(3). Hence the meromorphic sections of $\mathcal S_m$ over $V$ are the sections $[z,f(z)]$ with $f$ meromorphic and $f(z+\omega)=\chi_m(\omega)f(z)$ for $\omega\in\Lambda_t$.

If $m$ is even, then $\chi_m\equiv1$, and $[z,1]$ is a holomorphic section with $\mu_m([z,1])=dz$. Now assume that $m$ is odd, and let
$$\psi_\wp(z)=\frac{e^{\eta z}\sigma(z-1)}{\sigma(z)\sigma(1)},$$
a meromorphic function on $\mathbb C$ ($\sigma(1)\neq0$ since $1\notin\Lambda_t$). By Definition-Proposition~\ref{defprop:lattice}(3), $\sigma(z'+2)=-e^{2\eta(z'+1)}\sigma(z')$. With $z'=z-1$, $\sigma(z+1)=-e^{2\eta z}\sigma(z-1)$. By Definition-Proposition~\ref{defprop:lattice}(4) for the pair $(z,1)$, for $z\in\mathbb C\backslash\Lambda_t$,
$$\wp(z)-e=-\frac{\sigma(z-1)\sigma(z+1)}{\sigma(z)^2\sigma(1)^2}=\frac{e^{2\eta z}\sigma(z-1)^2}{\sigma(z)^2\sigma(1)^2}=\psi_\wp(z)^2.$$
For $\omega\in\Lambda_t$, by Definition-Proposition~\ref{defprop:lattice}(3), where the sign depends only on $\omega$ and cancels,
$$\frac{\sigma(z-1+\omega)}{\sigma(z+\omega)}=e^{-\widehat\eta_\omega}\frac{\sigma(z-1)}{\sigma(z)},\qquad\text{so}\qquad\psi_\wp(z+\omega)=e^{\eta\omega-\widehat\eta_\omega}\psi_\wp(z).$$
By Definition-Proposition~\ref{defprop:lattice}(2), the multiplier $e^{\eta\omega-\widehat\eta_\omega}$ is $1$ for $\omega=2$ and $e^{\pi i}=-1$ for $\omega=\tau$, so it is the character $\chi_m$ ($m$ odd). Thus $[z,\psi_\wp(z)]$ is a meromorphic section of $\mathcal S_m$ with $\mu_m([z,\psi_\wp(z)])=(\wp(z)-e)dz$.

Let $C$ be a complex number with $C^2=c/(4\sigma(a)^2)$, where $\sigma(a)\neq0$ since $a\notin\Lambda_t$. By (1), $\varsigma=[z,C\psi_m(z)]$ is a holomorphic section of $\mathcal S_m$ over $\mathbb T_t\backslash\{0\}$ with $\varsigma\not\equiv0$, and by (2),
$$\mu_m(\varsigma)=C^2\psi_m(z)^2dz=\frac{c}{4\sigma(a)^2}\psi_m(z)^2dz=\frac{gdh}{4}.$$
By Definition-Theorem~\ref{defthm:normal-form}, $X$ is a biholomorphism of $\mathbb T_t\backslash\{0\}$ onto $M$ for the complex structure of $(M,N)$, so $\iota_M\circ X$ is a conformal minimal immersion of the connected Riemann surface $\mathbb T_t\backslash\{0\}$ with Weierstrass data $g$, $dh$ for the unit normal $N\circ X$, which defines the complex structure of $\mathbb T_t\backslash\{0\}$, and $x_3\circ\iota_M\circ X$ is not constant since $dh\not\equiv0$ (Definition-Theorem~\ref{defthm:normal-form}(2)). By Lemma~\ref{lem:spin-sections}(4) on $Y=\mathbb T_t\backslash\{0\}$,
$$\mathcal S_{\iota_M\circ X}\cong\mathcal S_m|_{\mathbb T_t\backslash\{0\}}.$$

Finally, (4) follows from (3) and Lemma~\ref{lem:torus-spin}.
\end{proof}

\subsection{Closing the end}\label{subsec:cap}

\begin{lem}\label{lem:cap}
Let $M\in\mathcal C$ and let $Q\subset M$ be compact. Then there exist an open ball $\mathbb B$ in $\mathbb R^3$, a smooth compact embedded surface $\Sigma$ in $\mathbb R^3$ without boundary, and a homeomorphism $\varphi:M\cup\{\infty\}\rightarrow\Sigma$ of the one-point compactification such that:
\begin{enumerate}
\item $Q\subset\mathbb B$.
\item $\Sigma\cap\mathbb B=M\cap\mathbb B$.
\item $\varphi(x)=x$ for $x\in M\cap\mathbb B$.
\end{enumerate}
In particular $\Sigma$ is homeomorphic to a torus.
\end{lem}

\begin{proof}
We divide the proof into several steps.

\medskip

\noindent\textbf{Step 1.} We reduce to the case where $M$ is in standard position with pitch $1$. Since similarities map open balls onto open balls, the lemma for $(\Theta(M),\Theta(Q))$ implies the lemma for $(M,Q)$ for any similarity $\Theta$. By Proposition~\ref{prop:standard}(3)(4), possibly replacing $(M,Q)$ with $(\Theta(M),\Theta(Q))$, we may assume that $M$ is in standard position with pitch $1$. We let $R>0$ be a real number with $Q\subset\mathbb B_R$.

\medskip

\noindent\textbf{Step 2.} We construct a $C^\infty$ diffeomorphism $\Psi$ of $\mathbb R^3$ with $\Psi|_{\mathbb B_R}=\id_{\mathbb B_R}$ and a real number $R'>R$ such that $M'=\Psi(M)$ satisfies \eqref{eq:cap-straight}. Let $\mathcal T$ and $V_1$ be as in Definition-Lemma~\ref{deflem:tube}, so that $V_1=\mathcal T(\mathbb R^2\times(-1,1))$.
Since $|H_1(r,\theta)|^2=r^2+\theta^2$ (Definition-Lemma~\ref{deflem:helicoid}(1)), we have
\begin{equation}\label{eq:cap-norm}
|H_1(b)|=|b|\qquad(b\in\mathbb R^2).
\end{equation}

Since $M$ is in standard position with pitch $1$, $M$ has a $C^1$ graph end over $H_1$. Let $K$, $W$, $u$ be as in Definition~\ref{defn:graph-end} for $M$ and $H_1$, and let $\Xi(b)=H_1(b)+u(b)N_1(b)$ for $b\in W$. By Definition~\ref{defn:class}(2) and Lemma~\ref{lem:graph-end-exterior}(2), there exists $R_0>0$ such that for any $R_*\geq R_0$, we have $W_{R_*}\subset W$, the set $K_{R_*}:=M\backslash\Xi(W_{R_*})$ is compact, and $\sup_{W_{R_*}}|u|\rightarrow0$ as $R_*\rightarrow+\infty$. We fix a real number $R_1\geq\max(R_0,R)$ with $|u|\leq\frac14$ on $W_{R_1}$. Then
$$M\backslash K_{R_1}=\{\mathcal T(b,u(b)):b\in W_{R_1}\}\subset V_1.$$
Since $M\backslash K_{R_1}$ is a smooth surface and is the graph $\{\mathcal T(b,u(b)):b\in W_{R_1}\}$ of the $C^1$ function $u$ in the coordinates $\mathcal T$, the implicit function theorem implies $u\in C^\infty(W_{R_1})$.

Let $\delta_1\in C^\infty(\mathbb R^2,[0,1])$ be a function with $\delta_1(b)=0$ for $|b|\leq R_1+1$ and $\delta_1(b)=1$ for $|b|\geq R_1+2$. Let $s_0=\frac{19}{20}$, and let $\delta_2\in C^\infty(\mathbb R,[0,1])$ be a function with
$$\delta_2|_{[-\frac12,\frac12]}=1,\qquad\delta_2|_{\mathbb R\backslash[-s_0,s_0]}=0,\quad\text{and}\quad\sup|\delta_2'|\leq3,$$
which exists since $(s_0-\frac12)^{-1}=\frac{20}9<3$. Let $v=\delta_1u$ on $W_{R_1}$ and $v=0$ on $\{|b|<R_1+1\}$. Since $\delta_1u=0$ on $W_{R_1}\cap\{|b|<R_1+1\}$, we have $v\in C^\infty(\mathbb R^2)$ and $|v|\leq\frac14$.

For $b\in\mathbb R^2$, the map $s\rightarrow s+\delta_2(s)v(b)$ of $(-1,1)$ has derivative
$$1+\delta_2'(s)v(b)\geq1-3\cdot\tfrac14=\tfrac14$$
and equals $s$ for $|s|>s_0$. Hence $s\rightarrow s+\delta_2(s)v(b)$ is an increasing $C^\infty$ bijection of $(-1,1)$ onto $(-1,1)$. Thus the map $(b,s)\rightarrow(b,s+\delta_2(s)v(b))$ is a $C^\infty$ bijection of $\mathbb R^2\times(-1,1)$ onto itself with Jacobian determinant $1+\delta_2'(s)v(b)>0$, hence a diffeomorphism. Let $\widehat\Psi:\mathbb R^3\rightarrow\mathbb R^3$ be the map with
$$\widehat\Psi(\mathcal T(b,s))=\mathcal T(b,s+\delta_2(s)v(b))\quad\big((b,s)\in\mathbb R^2\times(-1,1)\big)\qquad\text{and}\qquad\widehat\Psi(x)=x\quad(x\notin V_1).$$
By Definition-Lemma~\ref{deflem:tube}(1), the set
$$V_0:=\mathcal T(\mathbb R^2\times[-s_0,s_0])=\{x\in\mathbb R^3:\operatorname{dist}(x,H_1)\leq s_0\}$$
is closed. Since $\widehat\Psi$ is the identity on the open set $\mathbb R^3\backslash V_0$, is a diffeomorphism of the open set $V_1$ onto $V_1$, and $\mathbb R^3=(\mathbb R^3\backslash V_0)\cup V_1$, the map $\widehat\Psi$ is a $C^\infty$ diffeomorphism of $\mathbb R^3$. Let $\Psi=\widehat\Psi^{-1}$.

Let $x\in\mathbb B_{R_1}\cap V_1$ and write $x=\mathcal T(b,s)$. By \eqref{eq:cap-norm},
$$|x|\geq|H_1(b)|-|s||N_1(b)|>|b|-1,$$
so $|b|<R_1+1$, $v(b)=0$, and $\widehat\Psi(x)=x$. Since $\widehat\Psi$ fixes the points of $\mathbb B_{R_1}\backslash V_1$ and $R_1\geq R$, we have $\Psi|_{\mathbb B_R}=\id_{\mathbb B_R}$.

For $|b|\geq R_1+2$, we have $v(b)=u(b)$ and $\delta_2(0)=1$, so
$$\widehat\Psi(H_1(b))=\widehat\Psi(\mathcal T(b,0))=\mathcal T(b,u(b))=\Xi(b),$$
that is, $\Psi(\Xi(b))=H_1(b)$. Since $R_1+2\geq R_0$, the set $K_{R_1+2}$ is compact, and
$$\Psi(M)=\Psi(K_{R_1+2})\cup H_1(W_{R_1+2}).$$
We fix a real number $R'>R_1+2$ with $\Psi(K_{R_1+2})\subset\mathbb B_{R'}$. Let $M'=\Psi(M)$. Since $\Psi$ is bijective with $\Psi|_{\mathbb B_R}=\id_{\mathbb B_R}$, and by \eqref{eq:cap-norm} and $\{|b|\geq R'\}\subset W_{R_1+2}$,
\begin{equation}\label{eq:cap-straight}
M'\cap\mathbb B_R=M\cap\mathbb B_R\qquad\text{and}\qquad M'\backslash\mathbb B_{R'}=\{H_1(b):|b|\geq R'\}.
\end{equation}
Since $\Psi$ is a diffeomorphism of $\mathbb R^3$, $M'$ is a connected properly embedded smooth surface by Definition~\ref{defn:class}(1).

\medskip

\noindent\textbf{Step 3.} We map $H_1$ onto a plane. Let $\mathcal G:\mathbb R^3\rightarrow\mathbb R^3$ be the rotation about $Z$ by the angle $x_3$,
$$\mathcal G(x)=(x_1\cos x_3-x_2\sin x_3,\ x_1\sin x_3+x_2\cos x_3,\ x_3).$$
Then $\mathcal G$ is a $C^\infty$ diffeomorphism (the inverse rotates about $Z$ by the angle $-x_3$),
$$|\mathcal G(x)|=|x|\qquad\text{and}\qquad\mathcal G(x_1,0,x_3)=H_1(x_1,x_3),$$
so $\mathcal G$ maps the plane $P_0:=\{x\in\mathbb R^3:x_2=0\}$ onto $H_1$. Let $M''=\mathcal G^{-1}(M')$. By \eqref{eq:cap-straight}, $M''$ is a connected properly embedded smooth surface with
$$M''\backslash\mathbb B_{R'}=P_0\backslash\mathbb B_{R'}.$$
Let $r_2(x)=(x_1^2+x_3^2)^{1/2}$, so that $|x|^2=r_2(x)^2+x_2^2$, and let $R''=R'+\frac12$.

\medskip

\noindent\textbf{Step 4.} We construct a disc $D''$ outside $\mathbb B_{R''}$ with boundary in $P_0$. In the half-plane $\{y_1\geq0\}$ of the $(y_1,y_2)$-plane $\mathbb R^2$, let $\Gamma_{\angle}$ be the polygonal path
$$(R'',0)\rightarrow(R''+2,0)\rightarrow(R''+2,R''+3)\rightarrow(0,R''+3).$$
Let $\delta_3\in C^\infty(\mathbb R,[0,+\infty))$ be even with support in $[-\frac18,\frac18]$ and $\int\delta_3=1$, and let $f_0=|\cdot|*\delta_3$. Then $f_0$ is smooth and convex, $f_0(\xi_1)=|\xi_1|$ for $|\xi_1|\geq\frac18$, and $|\xi_1|\leq f_0\leq\frac18$ on $[-\frac18,\frac18]$. For each of the corners $(R''+2,0)$ and $(R''+2,R''+3)$, let $(\xi_1,\xi_2)$ be orthonormal coordinates centred at the corner in which $\Gamma_{\angle}$ near the corner is the graph $\xi_2=|\xi_1|$. Let $\Gamma_0$ be the arc that coincides with $\Gamma_{\angle}$ away from $(R''+2,0)$ and $(R''+2,R''+3)$ and is the graph $\xi_2=f_0(\xi_1)$ near each corner. Thus $\Gamma_0$ and $\Gamma_{\angle}$ coincide outside the discs of radius $\frac14$ about $(R''+2,0)$ and $(R''+2,R''+3)$, and $\Gamma_0$ is a smooth embedded arc from $(R'',0)$ to $(0,R''+3)$ containing the segments
$$\{(y_1,0):R''\leq y_1\leq R''+\tfrac74\}\qquad\text{and}\qquad\{(y_1,R''+3):0\leq y_1\leq R''+\tfrac74\},$$
$\Gamma_0\cap\{y_1=0\}=\{(0,R''+3)\}$, and any point $(y_1,y_2)$ of $\Gamma_0$ outside the first segment satisfies $y_1>R''+1$ or $y_2>R''+1$. Hence
\begin{equation}\label{eq:cap-arc}
\begin{aligned}
y_1^2+y_2^2&>R''^2&&\text{for }(y_1,y_2)\in\Gamma_0\backslash\{(R'',0)\},\quad\text{and}\\
y_1^2+y_2^2&>(R''+1)^2&&\text{for }(y_1,y_2)\in\Gamma_0\backslash\{(y_1,0):R''\leq y_1<R''+\tfrac74\}.
\end{aligned}
\end{equation}
Let
$$D''=\{x\in\mathbb R^3:(r_2(x),x_2)\in\Gamma_0\},$$
the surface obtained by rotating $\Gamma_0$ about the $x_2$-axis. Since $\Gamma_0$ is a smooth embedded arc in $\{y_1>0\}$ except at $(0,R''+3)$, near which $\Gamma_0$ is a segment orthogonal to the axis $\{y_1=0\}$, $D''$ is a smooth embedded closed disc. The boundary of $D''$ is the circle
$$\Gamma'':=\{x\in P_0:r_2(x)=R''\}.$$
Let
$$A'':=\{x\in P_0:R''\leq r_2(x)<R''+\tfrac74\}\subset D''.$$
Then \eqref{eq:cap-arc} implies
\begin{equation}\label{eq:cap-disc}
|x|>R''\quad\text{for }x\in D''\backslash\Gamma''\qquad\text{and}\qquad|x|>R''+1\quad\text{for }x\in D''\backslash A''.
\end{equation}

\medskip

\noindent\textbf{Step 5.} We construct $\Sigma$ and $\mathbb B$. Let $M''_{\leq R''}=M''\cap\overline{\mathbb B}_{R''}$ and $\Sigma_0=M''_{\leq R''}\cup D''$.
\begin{enumerate}
\item $M''_{\leq R''}$ is a compact surface with boundary $\Gamma''$. The surface $M''$ coincides with $P_0$ on the open set $\{|x|>R'\}$, and the function $|x|^2|_{P_0}=r_2^2|_{P_0}$ has no critical points on $P_0\backslash\{O\}$. Thus $R''^2$ is a regular value of $|x|^2|_{M''}$, and $M''\cap\{|x|=R''\}=\Gamma''$. Since $M''$ is closed in $\mathbb R^3$, $M''_{\leq R''}$ is compact.
\item $M''_{\leq R''}\cap D''=\Gamma''$, by (1) and \eqref{eq:cap-disc}.
\item $\Sigma_0$ is a smooth embedded surface without boundary. Near a point $x_*\in\Sigma_0$ with $|x_*|<R''$, $\Sigma_0$ coincides with $M''$, since $D''\subset\{|x|\geq R''\}$. Near a point $x_*\in D''\backslash\Gamma''$, which satisfies $|x_*|>R''$ by \eqref{eq:cap-disc}, $\Sigma_0$ coincides with $D''\backslash\Gamma''$, since $M''_{\leq R''}\subset\overline{\mathbb B}_{R''}$. Let $x_*\in\Gamma''$ and let $V_*=\{x\in\mathbb R^3:|x-x_*|<\frac14\}$, so that $R''-\frac14<|x|<R''+\frac14$ for $x\in V_*$. Since $R''-\frac14>R'$,
$$M''_{\leq R''}\cap V_*=P_0\cap\{|x|\leq R''\}\cap V_*,$$
and by \eqref{eq:cap-disc},
$$D''\cap V_*=A''\cap V_*=P_0\cap\{|x|\geq R''\}\cap V_*.$$
Hence $\Sigma_0\cap V_*=P_0\cap V_*$.
\item $\Sigma_0$ is compact, by (1) and the compactness of $D''$.
\item $\Sigma_0\cap\mathbb B_{R''}=M''\cap\mathbb B_{R''}$, by \eqref{eq:cap-disc}.
\end{enumerate}
Let $\Sigma=\mathcal G(\Sigma_0)$ and $\mathbb B=\mathbb B_R$. By (3) and (4), $\Sigma$ is a smooth, compact, embedded surface without boundary. Since $|\mathcal G(x)|=|x|$, we have $\mathcal G(\mathbb B_{R''})=\mathbb B_{R''}$, so by (5),
$$\Sigma\cap\mathbb B_{R''}=\mathcal G(M''\cap\mathbb B_{R''})=M'\cap\mathbb B_{R''}.$$
Since $R<R'<R''$, \eqref{eq:cap-straight} implies $\Sigma\cap\mathbb B=M'\cap\mathbb B_R=M\cap\mathbb B$, and $Q\subset\mathbb B$.

\medskip

\noindent\textbf{Step 6.} We construct $\varphi$. Let
$$M'_{\leq R''}=\mathcal G(M''_{\leq R''})=M'\cap\overline{\mathbb B}_{R''},\qquad\Gamma'=\mathcal G(\Gamma'')=\{H_1(b):|b|=R''\},\quad\text{and}\quad D_\Sigma=\mathcal G(D'').$$
By \textbf{Step 5}(2), $\Sigma=M'_{\leq R''}\cup D_\Sigma$ and $M'_{\leq R''}\cap D_\Sigma=\Gamma'$, and $D_\Sigma$ is a closed disc with boundary circle $\Gamma'$. By \eqref{eq:cap-straight} and $R''>R'$,
$$M'\backslash\mathbb B_{R''}=\{H_1(b):|b|\geq R''\}.$$
By Definition-Lemma~\ref{deflem:helicoid}(1) and \eqref{eq:cap-straight}, the map $b\rightarrow\Psi^{-1}(H_1(R''^2b/|b|^2))$ of $\{0<|b|\leq R''\}$ onto $\Psi^{-1}(M'\backslash\mathbb B_{R''})$, extended by sending $0$ to $\infty$, shows that $D_M:=\Psi^{-1}(M'\backslash\mathbb B_{R''})\cup\{\infty\}$ is a closed disc in $M\cup\{\infty\}$ with boundary $\Psi^{-1}(\Gamma')$, and $M\cup\{\infty\}=\Psi^{-1}(M'_{\leq R''})\cup D_M$ with intersection $\Psi^{-1}(\Gamma')$. Extending $\Psi|_{\Psi^{-1}(\Gamma')}$ radially to a homeomorphism $\varphi_D:D_M\rightarrow D_\Sigma$ and letting $\varphi=\Psi$ on $\Psi^{-1}(M'_{\leq R''})$ and $\varphi=\varphi_D$ on $D_M$, we obtain a homeomorphism $\varphi:M\cup\{\infty\}\rightarrow\Sigma$ with $\varphi(x)=x$ for $x\in M\cap\mathbb B_R$.

By Definition~\ref{defn:class}(2), $M\cup\{\infty\}$ is homeomorphic to a torus. Since $\varphi$ is a homeomorphism, $\Sigma$ is homeomorphic to a torus. The lemma follows.
\end{proof}

\subsection{Parity}\label{subsec:parity}

\begin{prop}\label{prop:cap-parity}
Let $M\in\mathcal C$, let $N$ be a unit normal field of $M$, equip $M$ with the complex structure of $(M,N)$, and let $\overline M=M\cup\{E\}$ be the compact Riemann surface of genus $1$ of Construction-Theorem~\ref{consthm:bb}(2). Let $\iota_M:M\rightarrow\mathbb R^3$ be the inclusion, let $\mathcal S_{\iota_M}$ be the spin structure on $M$ induced by $\iota_M$ (Definition~\ref{defn:spin}), and let $\overline{\mathcal S}_{\iota_M}$ be the spin structure on $\overline M$ with $\overline{\mathcal S}_{\iota_M}|_M\cong\mathcal S_{\iota_M}$, unique up to isomorphism by Lemma~\ref{lem:spin-forms}(1). Then $\overline{\mathcal S}_{\iota_M}$ is even.
\end{prop}

\begin{proof}
We divide the proof into several steps.

\medskip

\noindent\textbf{Step 1.} We construct the curves. By Construction-Theorem~\ref{consthm:bb}(2), $\overline M$ is a compact Riemann surface of genus $1$. We identify $\overline M$ with $\mathbb C/\Lambda_M$ for a lattice $\Lambda_M\subset\mathbb C$ with basis $\lambda_1,\lambda_2$. Let $z_E\in\mathbb C$ be a point mapped to $E$. We let $z_0\in\mathbb C$ be a point outside the union of the sets $z_E-\{y\lambda_j:0\leq y\leq1\}+\Lambda_M$, $j\in\{1,2\}$, each of which is a countable union of segments, and for $j\in\{1,2\}$ we let $\gamma_j\subset\overline M$ be the image of the segment
$$\{z_0+y\lambda_j:0\leq y\leq1\}.$$
Then $E\notin\gamma_1\cup\gamma_2$, and $\gamma_1$ and $\gamma_2$ are smooth embedded closed curves in $M$ (the charts of the complex structure of $(M,N)$ are smooth charts of $M$) intersecting transversally in exactly one point, so $\gamma_1\cup\gamma_2$ is connected, and the classes $\mathfrak c_1,\mathfrak c_2$ of $\gamma_1,\gamma_2$ form a basis of $\mathrm H_1(\overline M;\mathbb Z/2)$.

\medskip

\noindent\textbf{Step 2.} We construct a closed surface. By Lemma~\ref{lem:cap} with $Q=\gamma_1\cup\gamma_2$, there exist an open ball $\mathbb B\supset\gamma_1\cup\gamma_2$, a smooth, compact, embedded surface $\Sigma\subset\mathbb R^3$ without boundary with $\Sigma\cap\mathbb B=M\cap\mathbb B$, and a homeomorphism $\varphi:M\cup\{\infty\}\rightarrow\Sigma$ with $\varphi(x)=x$ for $x\in M\cap\mathbb B$, and $\Sigma$ is homeomorphic to a torus. Let $M_{\mathbb B}$ be the connected component of $M\cap\mathbb B$ containing $\gamma_1\cup\gamma_2$. Since $M\cap\mathbb B=\Sigma\cap\mathbb B$, $M_{\mathbb B}$ is an open subset of $M$ and of $\Sigma$.

Since $\Sigma$ is homeomorphic to a torus, $\Sigma$ is orientable, so $\Sigma$ has a unit normal field $N'$. On $M_{\mathbb B}$, $N'=\epsilon_0N$ for a locally constant function $\epsilon_0:M_{\mathbb B}\rightarrow\{1,-1\}$, which is constant since $M_{\mathbb B}$ is connected. Let $N_\Sigma=\epsilon_0N'$, so that $N_\Sigma|_{M_{\mathbb B}}=N|_{M_{\mathbb B}}$. Equip $\Sigma$ with the structure of a Riemann surface defined, as in Definition~\ref{defn:weierstrass}, by the conformal class of the induced metric and the orientation of $N_\Sigma$ (the complex structure in Definition~\ref{defn:weierstrass} is defined without using minimality). Since $M_{\mathbb B}$ is open in $\Sigma$ and in $M$, the metrics induced on $M_{\mathbb B}$ by $\Sigma$ and by $M$ are both the metric induced by $\mathbb R^3$, and $N_\Sigma|_{M_{\mathbb B}}=N|_{M_{\mathbb B}}$, the complex structure of $\Sigma$ restricted to $M_{\mathbb B}$ coincides with the complex structure of $(M,N)$ restricted to $M_{\mathbb B}$. Thus the inclusion $\iota_\Sigma:\Sigma\rightarrow\mathbb R^3$ is a conformal embedding of the compact connected Riemann surface $\Sigma$, and the spin structure $\mathcal S_{\iota_\Sigma}$ on $\Sigma$ is defined (Definition~\ref{defn:spin}).

\medskip

\noindent\textbf{Step 3.} We compare the quadratic forms on $\mathfrak c_1,\mathfrak c_2$. Let $\iota_{M_{\mathbb B}}:M_{\mathbb B}\rightarrow\mathbb R^3$ be the inclusion, so that
$$\iota_{M_{\mathbb B}}=\iota_M|_{M_{\mathbb B}}=\iota_\Sigma|_{M_{\mathbb B}}.$$ By Lemma~\ref{lem:spin-sections}(1),
$$\mathcal S_{\iota_M}|_{M_{\mathbb B}}\cong\mathcal S_{\iota_{M_{\mathbb B}}}\cong\mathcal S_{\iota_\Sigma}|_{M_{\mathbb B}}.$$
Since $\overline{\mathcal S}_{\iota_M}|_M\cong\mathcal S_{\iota_M}$ and $\gamma_j\subset M_{\mathbb B}$, Lemma~\ref{lem:spin-forms}(3) (on $\overline M$ with $Y'=M$, on $M$ with $Y'=M_{\mathbb B}$, and on $\Sigma$ with $Y'=M_{\mathbb B}$) and (4) imply
\begin{equation}\label{eq:cap-forms}
\begin{aligned}
\mathfrak q_{\overline{\mathcal S}_{\iota_M}}(\mathfrak c_j)&=\mathfrak q_{\mathcal S_{\iota_M}}([\gamma_j]_M)=\mathfrak q_{\mathcal S_{\iota_M}|_{M_{\mathbb B}}}([\gamma_j]_{M_{\mathbb B}})\\
&=\mathfrak q_{\mathcal S_{\iota_\Sigma}|_{M_{\mathbb B}}}([\gamma_j]_{M_{\mathbb B}})=\mathfrak q_{\mathcal S_{\iota_\Sigma}}([\gamma_j]_\Sigma)\qquad(j\in\{1,2\}).
\end{aligned}
\end{equation}

\medskip

\noindent\textbf{Step 4.} We show that $[\gamma_1]_\Sigma,[\gamma_2]_\Sigma$ is a basis of $\mathrm H_1(\Sigma;\mathbb Z/2)$. Let $\widetilde\varphi:\overline M\rightarrow\Sigma$ be the map with $\widetilde\varphi|_M=\varphi|_M$ and $\widetilde\varphi(E)=\varphi(\infty)$. Since $\overline M$ is compact Hausdorff and $\overline M\backslash\{E\}=M$, the identity of $M$ extends, by sending $E$ to $\infty$, to a homeomorphism $\overline M\rightarrow M\cup\{\infty\}$, so $\widetilde\varphi$ is a homeomorphism. Since $\widetilde\varphi(x)=x$ for $x\in\gamma_j$, we have $\widetilde\varphi_*(\mathfrak c_j)=[\gamma_j]_\Sigma$ for $j\in\{1,2\}$, and
$$\widetilde\varphi_*:\mathrm H_1(\overline M;\mathbb Z/2)\rightarrow\mathrm H_1(\Sigma;\mathbb Z/2)$$
is an isomorphism. Moreover $\Sigma$ is a compact Riemann surface of genus $1$, since $\Sigma$ is homeomorphic to a torus.

\medskip

\noindent\textbf{Step 5.} We conclude the proof. Since $\iota_\Sigma$ is an embedding of the compact connected surface $\Sigma$, $\mathcal S_{\iota_\Sigma}$ is even \cite[Theorem~5(ii)]{KS96} (see also \cite[p.~12]{Bob98}). By \textbf{Step 4} and Lemma~\ref{lem:spin-forms}(7), there exists $j\in\{1,2\}$ with
$$\mathfrak q_{\mathcal S_{\iota_\Sigma}}([\gamma_j]_\Sigma)=0.$$
By \eqref{eq:cap-forms}, $\mathfrak q_{\overline{\mathcal S}_{\iota_M}}(\mathfrak c_j)=0$ for this $j$. Since $\mathfrak c_1,\mathfrak c_2$ is a basis of $\mathrm H_1(\overline M;\mathbb Z/2)$, Lemma~\ref{lem:spin-forms}(7) implies that $\overline{\mathcal S}_{\iota_M}$ is even.
\end{proof}

\begin{thm}\label{thm:m1}
Notation and conditions as in Set-up~\ref{setup:normal}. Then $m=1$.
\end{thm}

\begin{proof}
Equip $M$ with the complex structure of $(M,N)$, let $\overline M=M\cup\{E\}$ be as in Construction-Theorem~\ref{consthm:bb}(2) for $(M,N)$, let $\iota_M:M\rightarrow\mathbb R^3$ be the inclusion, let $\mathcal S_{\iota_M}$ be the spin structure on $M$ induced by $\iota_M$ (Definition~\ref{defn:spin}), and let $\overline{\mathcal S}_{\iota_M}$ be the spin structure on $\overline M$ with $\overline{\mathcal S}_{\iota_M}|_M\cong\mathcal S_{\iota_M}$, unique up to isomorphism by Lemma~\ref{lem:spin-forms}(1). By Definition-Theorem~\ref{defthm:normal-form}(1), there exists a biholomorphism $\overline X:\mathbb T_t\rightarrow\overline M$ with
$$\overline X(0)=E\qquad\text{and}\qquad\overline X|_{\mathbb T_t\backslash\{0\}}=X.$$

\medskip

\noindent\textbf{Step 1.} We pull back the spin structure. By Lemma~\ref{lem:spin-sections}(2),
$$\mathcal S_{\iota_M\circ X}\cong X^*\mathcal S_{\iota_M}\quad\text{on }\mathbb T_t\backslash\{0\}.$$

\medskip

\noindent\textbf{Step 2.} We identify the extension. The spin structure $\overline X^*\overline{\mathcal S}_{\iota_M}$ on $\mathbb T_t$ satisfies
$$(\overline X^*\overline{\mathcal S}_{\iota_M})|_{\mathbb T_t\backslash\{0\}}=X^*(\overline{\mathcal S}_{\iota_M}|_M)\cong X^*\mathcal S_{\iota_M}\cong\mathcal S_{\iota_M\circ X}.$$
By Definition-Proposition~\ref{defprop:spinor}(3),
$$\mathcal S_m|_{\mathbb T_t\backslash\{0\}}\cong\mathcal S_{\iota_M\circ X}.$$
Since $\mathbb T_t$ is a compact Riemann surface of genus $1$, Lemma~\ref{lem:spin-forms}(1) with $y_0=0$ implies
$$\overline X^*\overline{\mathcal S}_{\iota_M}\cong\mathcal S_m.$$

\medskip

\noindent\textbf{Step 3.} We show that $m$ is odd. By \textbf{Step 2} and Lemma~\ref{lem:spin-forms}(4) with $Y'=\mathbb T_t$ and (5) for $F_0=\overline X$, 
$$\mathfrak q_{\mathcal S_m}=\mathfrak q_{\overline{\mathcal S}_{\iota_M}}\circ\overline X_*,$$
since each non-zero class in $\mathrm H_1(\mathbb T_t;\mathbb Z/2)$ is the class of the image of the segment $[0,\omega]$ for some $\omega\in\{2,\tau,2+\tau\}$, a smooth embedded closed curve, and $\mathfrak q_{\mathcal S}(0)=0$ for any spin structure $\mathcal S$ by Lemma~\ref{lem:spin-forms}(2). Since $\overline X_*$ is a bijection of $\mathrm H_1(\mathbb T_t;\mathbb Z/2)$ onto $\mathrm H_1(\overline M;\mathbb Z/2)$, Proposition~\ref{prop:cap-parity} implies
$$\operatorname{Arf}(\mathfrak q_{\mathcal S_m})=\operatorname{Arf}(\mathfrak q_{\overline{\mathcal S}_{\iota_M}})=1.$$
Thus $\mathcal S_m$ is even, and $m$ is odd by Definition-Proposition~\ref{defprop:spinor}(4).

\medskip

\noindent\textbf{Step 4.} By Proposition~\ref{prop:m01}, $m\in\{0,1\}$. Since $m$ is odd, $m=1$.
\end{proof}

\section{The period problem}\label{sec:period}

For $0<t<T_*$ and $a=a(t)$, the real parts of all periods of the $\mathbb C^3$-valued $1$-form $\Phi$ on $\mathbb T_t\backslash\{0\}$ built from $dh=ic(\wp_t(z)-\nu(t))dz$ with $c\in\mathbb R\backslash\{0\}$ and $g=g_1$ vanish if and only if $\mathcal H(t)=0$ (see Proposition~\ref{prop:period-reduction}), where $\mathcal H$ is a real function on $(0,T_*)$ (see Definition-Proposition~\ref{defprop:period}), $T_*=1/t_*$ for the unique zero $t_*$ of the explicit function $F$ (see Definition-Proposition~\ref{defprop:F-zero}), and $a(t)$ is the root of $\wp_t(a)=\nu(t)$ in $(0,1)$ (see Definition-Proposition~\ref{defprop:root}(2)).

\subsection{The function \texorpdfstring{$F$}{F} and the root \texorpdfstring{$a(t)$}{a(t)}}\label{subsec:F}

\begin{deflem}\label{deflem:F}
For an integer $n\geq1$ let
$$b_n=\sum_{d\mid n}(-1)^{d(n/d-1)}d,$$
the sum over the positive divisors $d$ of $n$. Then:
\begin{enumerate}
\item $1\leq b_n\leq\sum_{d\mid n}d\leq n^2$ for $n\geq1$.
\item For $t>0$,
$$F(t)=\frac{\pi^2}4-2\pi^2\sum_{n\geq1}\frac{ne^{-\pi nt}}{1-(-1)^ne^{-\pi nt}}=\frac{\pi^2}4-2\pi^2\sum_{n\geq1}b_ne^{-\pi nt},$$
and each series converges absolutely.
\item For any real $x$ with $0\leq x<1$,
$$\sum_{n\geq1}b_nx^n\leq\sum_{n\geq1}n^2x^n=\frac{x(1+x)}{(1-x)^3}.$$
\end{enumerate}
\end{deflem}
\begin{proof}
(1) Write $n=2^kj$ with $k\geq0$ and $j$ odd. We first show that $b_n=\sum_{d\mid j}d$ if $k=0$, and $b_n=(2^{k+1}-3)\sum_{d\mid j}d$ if $k\geq1$. If $k=0$, then $d$ and $n/d$ are odd for any $d\mid n$, so $d(n/d-1)$ is even and $b_n=\sum_{d\mid j}d$. Let $k\geq1$. If $d\mid n$ and $d$ is even, then $d(n/d-1)$ is even. If $d\mid n$ and $d$ is odd, then $n/d=2^k(j/d)$ is even, so $d(n/d-1)$ is odd. The odd divisors of $n$ are the divisors of $j$, and the even divisors of $n$ are the numbers $2d'$ with $d'\mid n/2$. Thus
$$b_n=2\sum_{d'\mid n/2}d'-\sum_{d\mid j}d.$$
Since $j$ is odd, the divisors of $n/2=2^{k-1}j$ are the numbers $2^id$ with $0\leq i\leq k-1$ and $d\mid j$, each written in exactly one way, so
$$\sum_{d'\mid n/2}d'=\Big(\sum_{i=0}^{k-1}2^i\Big)\sum_{d\mid j}d=(2^k-1)\sum_{d\mid j}d.$$
Therefore
$$b_n=\big(2(2^k-1)-1\big)\sum_{d\mid j}d=(2^{k+1}-3)\sum_{d\mid j}d.$$

Since $\sum_{d\mid j}d\geq1$ and $2^{k+1}-3\geq1$ for $k\geq1$, we obtain $b_n\geq1$. Each term of the sum defining $b_n$ is $\pm d\leq d$, so $b_n\leq\sum_{d\mid n}d$. Finally $\sum_{d\mid n}d\leq\sum_{d=1}^nd=n(n+1)/2\leq n^2$.

(2) Fix $t>0$ and let $x=e^{-\pi t}$, so $0<x<1$ and
$$e^{i\pi n\tau}=e^{i\pi n}e^{-\pi nt}=(-1)^nx^n\quad\text{for any }n\geq1.$$
We use \cite[23.8.1]{OOL+26}. In the notation of \cite[\S23.2(i)]{OOL+26} with $\omega_1=1$ and $\omega_3=\tau/2$ (see the proof of Definition-Proposition~\ref{defprop:lattice}), $\eta_1=\eta(t)$ \cite[23.2.12]{OOL+26}, and the nome is $e^{i\pi\tau/2}$, whose $2n$-th power is $(-1)^nx^n$. We take $z=1$. Then $1\notin\Lambda_t$ (Lemma~\ref{lem:lattice-real}(1)), and
$$|\Ima(z/\omega_1)|=0<t=2\Ima(\omega_3/\omega_1).$$
Thus \cite[23.8.1]{OOL+26} holds at $z=1$. Since $\csc^2(\pi/2)=1$ and $\cos(n\pi)=(-1)^n$, \cite[23.8.1]{OOL+26} at $z=1$ reads
$$e(t)+\eta(t)-\frac{\pi^2}4=-2\pi^2\sum_{n\geq1}\frac{n(-1)^nx^n}{1-(-1)^nx^n}(-1)^n=-2\pi^2\sum_{n\geq1}\frac{nx^n}{1-(-1)^nx^n}.$$
This is the first equality of (2). Since $|1-(-1)^nx^n|\geq1-x>0$, the $n$-th term of the first series has absolute value $\leq nx^n/(1-x)$, so the series converges absolutely.

For $d\geq1$, since $|(-1)^dx^d|<1$,
$$\frac{dx^d}{1-(-1)^dx^d}=\sum_{m\geq0}(-1)^{dm}dx^{d(m+1)}=\sum_{m\geq1}(-1)^{d(m-1)}dx^{dm}.$$
By (1),
$$\sum_{d\geq1}\sum_{m\geq1}dx^{dm}=\sum_{n\geq1}\Big(\sum_{d\mid n}d\Big)x^n\leq\sum_{n\geq1}n^2x^n<+\infty,$$
so the double series $\sum_{d\geq1}\sum_{m\geq1}(-1)^{d(m-1)}dx^{dm}$ converges absolutely, and we may regroup the terms of the double series by $n=dm$. The coefficient of $x^n$ is then $\sum_{d\mid n}(-1)^{d(n/d-1)}d=b_n$. This proves the second equality of (2) and the absolute convergence of $\sum_{n\geq1}b_nx^n$.

(3) The inequality holds termwise since $0\leq b_n\leq n^2$ by (1) and $x\geq0$, and for $0\leq x<1$
$$\sum_{n\geq1}n^2x^n=\sum_{m\geq0}m^2x^m=\frac{x(1+x)}{(1-x)^3}.$$
\end{proof}

\begin{defprop}\label{defprop:F-zero}
Let $b_n$ be as in Definition-Lemma~\ref{deflem:F}. Then for $t>0$
$$F'(t)=2\pi^3\sum_{n\geq1}nb_ne^{-\pi nt}>0.$$
Moreover $F(t)\rightarrow\pi^2/4$ as $t\rightarrow+\infty$ and $F(t)\rightarrow-\infty$ as $t\rightarrow0^+$. Hence $F$ has exactly one zero in $(0,+\infty)$, denoted $t_*$, and $F(t)<0$ for $0<t<t_*$ and $F(t)>0$ for $t>t_*$. Let $T_*=1/t_*$.
\end{defprop}
\begin{proof}
Let $t>0$ and $x=e^{-\pi t}\in(0,1)$. By Definition-Lemma~\ref{deflem:F}(2), $F(t)=\frac{\pi^2}4-2\pi^2\sum_{n\geq1}b_nx^n$, and the power series $\sum_{n\geq1}b_nx^n$ has radius of convergence $\geq1$ since $1\leq b_n\leq n^2$ (Definition-Lemma~\ref{deflem:F}(1)), so termwise differentiation gives
$$F'(t)=2\pi^3\sum_{n\geq1}nb_ne^{-\pi nt}>0.$$

By Definition-Lemma~\ref{deflem:F}(1) and~(3),
$$\frac{x}{1-x}=\sum_{n\geq1}x^n\leq\sum_{n\geq1}b_nx^n\leq\frac{x(1+x)}{(1-x)^3}.$$
As $t\rightarrow+\infty$, $x\rightarrow0^+$, so $\sum_{n\geq1}b_nx^n\rightarrow0$ and $F(t)\rightarrow\pi^2/4$. As $t\rightarrow0^+$, $x\rightarrow1^-$, so $\sum_{n\geq1}b_nx^n\geq x/(1-x)\rightarrow+\infty$ and $F(t)\rightarrow-\infty$.

Since $F$ is continuous and strictly increasing on $(0,+\infty)$, $F(t)\rightarrow-\infty$ as $t\rightarrow0^+$, and $F(t)\rightarrow\pi^2/4>0$ as $t\rightarrow+\infty$, the rest of Definition-Proposition~\ref{defprop:F-zero} follows.
\end{proof}

\begin{lem}\label{lem:inversion}
Let $t>0$, and use the notation of Definition-Proposition~\ref{defprop:lattice} for the parameters $t$ and $1/t$, so that $\Lambda_{1/t}=2\mathbb Z+(1+i/t)\mathbb Z$ and $\wp_{1/t}$, $\zeta_{1/t}$, $\sigma_{1/t}$ are the Weierstrass functions of $\Lambda_{1/t}$. Then:
\begin{enumerate}
\item $\Lambda_t=it\Lambda_{1/t}$.
\item For $w\in\mathbb C\backslash\Lambda_{1/t}$, $\wp_t(itw)=-t^{-2}\wp_{1/t}(w)$ and $\zeta_t(itw)=(it)^{-1}\zeta_{1/t}(w)$. For $w\in\mathbb C$, $\sigma_t(itw)=it\sigma_{1/t}(w)$.
\item $t\eta(t)+\eta(1/t)/t=\pi$ and $\nu(t)-e(t)=F(1/t)/t^2$.
\end{enumerate}
\end{lem}
\begin{proof}
(1) We have $2j+n(1+it)=(2j+n)+int$ for $j,n\in\mathbb Z$, and
$$\{2j+n:\ j\in\mathbb Z\}=\{m\in\mathbb Z:\ m\equiv n\pmod 2\}\quad\text{for any }n\in\mathbb Z.$$
Hence
\begin{gather*}\Lambda_t=\{m+int:\ m,n\in\mathbb Z,\ m\equiv n\pmod 2\},\\ \Lambda_{1/t}=\{m+in/t:\ m,n\in\mathbb Z,\ m\equiv n\pmod 2\}.\end{gather*}
Since $it(m+in/t)=-n+imt$ and $(m,n)\rightarrow(-n,m)$ is a bijection of the set of $(m,n)\in\mathbb Z^2$ with $m-n$ even onto itself, with inverse $(m,n)\rightarrow(n,-m)$, we have $it\Lambda_{1/t}=\Lambda_t$.

(2) By (1), $\Lambda_t=c\Lambda_{1/t}$ for $c=it$, and $itw\notin\Lambda_t$ if and only if $w\notin\Lambda_{1/t}$. Thus (2) follows from \cite[23.10.17--23.10.19]{OOL+26} with $c=it$ and $(it)^{-2}=-t^{-2}$.

(3) Since $1\notin\Lambda_t$ (Lemma~\ref{lem:lattice-real}(1)), $-i/t\notin\Lambda_{1/t}$ by (1). Since $1=it\cdot(-i/t)$ and $\zeta_{1/t}$ is odd (see Definition-Proposition~\ref{defprop:lattice}(1)), (2) implies
$$\eta(t)=\zeta_t(1)=(it)^{-1}\zeta_{1/t}(-i/t)=-(it)^{-1}\zeta_{1/t}(i/t).$$
By Definition-Proposition~\ref{defprop:lattice}(2) with $1/t$ in place of $t$,
$$\zeta_{1/t}(z+2i/t)-\zeta_{1/t}(z)=2i\big(\eta(1/t)/t-\pi\big)\quad\text{for any }z\in\mathbb C\backslash\Lambda_{1/t}.$$
At $z=-i/t$, since $\zeta_{1/t}$ is odd, we obtain $2\zeta_{1/t}(i/t)=2i(\eta(1/t)/t-\pi)$. Therefore
$$\eta(t)=-\frac{i\big(\eta(1/t)/t-\pi\big)}{it}=\frac\pi t-\frac{\eta(1/t)}{t^2},$$
and multiplication by $t$ implies the first equality of (3).

By (2) with $w=-i/t$ and since $\wp_{1/t}$ is even (see Definition-Proposition~\ref{defprop:lattice}(1)),
$$e(t)=\wp_t(1)=-t^{-2}\wp_{1/t}(-i/t)=-t^{-2}\wp_{1/t}(i/t).$$
Since $i/t-1=(1+i/t)-2\in\Lambda_{1/t}$, $\wp_{1/t}(i/t)=\wp_{1/t}(1)=e(1/t)$, so $e(t)=-e(1/t)/t^2$. Thus
\begin{equation*}\nu(t)-e(t)=\frac\pi t-\eta(t)-e(t)=\frac{\eta(1/t)+e(1/t)}{t^2}=\frac{F(1/t)}{t^2}.\qedhere\end{equation*}
\end{proof}

\begin{defprop}\label{defprop:root}
The following hold:
\begin{enumerate}
\item For $t>0$, the equation $G(t,a)=0$ has a solution $a\in(0,1)$ if and only if $\nu(t)>e(t)$, and $\nu(t)>e(t)$ if and only if $t<T_*$.
\item For $0<t<T_*$ the solution $a\in(0,1)$ of $G(t,a)=0$ is unique. We denote it by $a(t)$.
\item For $t>0$ and $0<a<1$, $\partial G/\partial a(t,a)=\wp_t'(a)<0$. Hence, if $0<t<T_*$, $a_-,a_+\in(0,1)$, and $G(t,a_-)>0>G(t,a_+)$, then $a_-<a(t)<a_+$. If $t>0$ and there exist $a_-,a_+\in(0,1)$ with $G(t,a_-)>0>G(t,a_+)$, then $t<T_*$.
\item The function $t\rightarrow a(t)$ is real-analytic on $(0,T_*)$.
\end{enumerate}
\end{defprop}
\begin{proof}
(1) and (2) Let $t>0$. By Lemma~\ref{lem:wp-real}(2), $\wp_t$ maps $(0,1]$ bijectively onto $[e(t),+\infty)$ with $\wp_t(1)=e(t)$, so $\wp_t$ maps $(0,1)$ bijectively onto $(e(t),+\infty)$. Thus $\wp_t(a)=\nu(t)$ has a solution $a\in(0,1)$ if and only if $\nu(t)>e(t)$, and the solution is then unique. By Lemma~\ref{lem:inversion}(3) and Definition-Proposition~\ref{defprop:F-zero}, $\nu(t)>e(t)$ if and only if $F(1/t)>0$, that is, $t<T_*$.

(3) By Lemma~\ref{lem:wp-real}(2), $\partial G/\partial a(t,a)=\wp_t'(a)<0$ for $0<a<1$. Thus $G(t,\cdot)$ is continuous and strictly decreasing on $(0,1)$. If $0<t<T_*$ and $$G(t,a_-)>0>G(t,a_+),$$ then $G(t,a_-)>G(t,a(t))=0>G(t,a_+)$, so $a_-<a(t)<a_+$. If $t>0$ and $G(t,a_-)>0>G(t,a_+)$ for some $a_-,a_+\in(0,1)$, then the intermediate value theorem on the closed interval with ends $a_-$ and $a_+$, which is contained in $(0,1)$, implies that $G(t,\cdot)$ has a zero in $(0,1)$, so $t<T_*$ by (1).

(4) By Lemma~\ref{lem:lattice-real}(3), $G$ is real-analytic on $(0,+\infty)\times(0,1)$. Let $t_1\in(0,T_*)$ and $a_1=a(t_1)$. Then $G(t_1,a_1)=0$ and $\partial G/\partial a(t_1,a_1)=\wp_{t_1}'(a_1)\neq0$ by (3). By the real-analytic implicit function theorem \cite[Theorem~2.3.5]{KP02}, there exist an open interval $I$ with $t_1\in I\subset(0,T_*)$ and a real-analytic function $\widetilde a: I\rightarrow(0,1)$ such that $\widetilde a(t_1)=a_1$ and $G(t,\widetilde a(t))=0$ for any $t\in I$. By (2), $\widetilde a(t)=a(t)$ for any $t\in I$. Thus $a$ is real-analytic near any point of $(0,T_*)$.
\end{proof}

\subsection{The period function}\label{subsec:period-function}

\begin{defprop}\label{defprop:kernel}
For $t>0$, $0<a<1$, and $z\in\mathbb C\backslash\Lambda_t$ let
$$A_{t,a}(z)=\exp\{2(a-1)\zeta_t(z)+2\eta(t)z\}\frac{\sigma_t(z-a)^2}{\sigma_t(z)^2\sigma_t(a)^2}.$$
Then:
\begin{enumerate}
\item $A_{t,a}$ is holomorphic on $\mathbb C\backslash\Lambda_t$, $A_{t,a}(z+\omega)=A_{t,a}(z)$ for $\omega\in\Lambda_t$, and the zeros of $A_{t,a}$ are the points of $a+\Lambda_t$, each of order $2$. Moreover $A_{t,a}(\overline z)=\overline{A_{t,a}(z)}$.
\item The residue of $A_{t,a}$ at any point of $\Lambda_t$ is $0$, and $A_{t,a}$ has a holomorphic primitive $\Psi_{t,a}$ on $\mathbb C\backslash\Lambda_t$. For $\omega\in\Lambda_t$ the number
$$\mathfrak p_{t,a}(\omega)=\Psi_{t,a}(z+\omega)-\Psi_{t,a}(z)$$
does not depend on $z$ or on the primitive. For a continuous closed curve $\gamma$ in $\mathbb T_t\backslash\{0\}$ of homology class $\omega$ with a lift $\widetilde\gamma$, let
$$\int_\gamma A_{t,a}(z)dz=\Psi_{t,a}(\widetilde\gamma(1))-\Psi_{t,a}(\widetilde\gamma(0)),$$
which is the usual integral for piecewise $C^1$ curves. Then $\int_\gamma A_{t,a}(z)dz=\mathfrak p_{t,a}(\omega)$, the map $\mathfrak p_{t,a}:\Lambda_t\rightarrow\mathbb C$ is additive, and
$$\mathfrak p_{t,a}(\overline\omega)=\overline{\mathfrak p_{t,a}(\omega)}.$$
\item The map $(t,a,z)\rightarrow A_{t,a}(z)$ is real-analytic on the open set
$$\{(t,a,z):t>0,\ 0<a<1,\ z\in\mathbb C\backslash\Lambda_t\}.$$
\end{enumerate}
\end{defprop}

\begin{proof}
Fix $t>0$ and $0<a<1$, and write $A=A_{t,a}$, $\Psi_A=\Psi_{t,a}$, $\mathfrak p=\mathfrak p_{t,a}$, and $\eta=\eta(t)$. Since $0<a<1$, $a\notin\Lambda_t$ (Lemma~\ref{lem:lattice-real}(1)), so $\sigma_t(a)\neq0$, and $\zeta_t$, hence $A$, is holomorphic on $\mathbb C\backslash\Lambda_t$ (Definition-Proposition~\ref{defprop:lattice}).

(1) Let $\omega\in\Lambda_t$. By Definition-Proposition~\ref{defprop:lattice}(2), $\zeta_t(z+\omega)=\zeta_t(z)+\widehat\eta_\omega$. By Definition-Proposition~\ref{defprop:lattice}(3), there exists $\epsilon_\omega\in\{1,-1\}$, depending only on $\omega$, such that for any $z\in\mathbb C$,
$$\sigma_t(z-a+\omega)=\epsilon_\omega e^{\widehat\eta_\omega(z-a+\omega/2)}\sigma_t(z-a)\qquad\text{and}\qquad\sigma_t(z+\omega)=\epsilon_\omega e^{\widehat\eta_\omega(z+\omega/2)}\sigma_t(z).$$
Thus
$$\sigma_t(z-a+\omega)^2/\sigma_t(z+\omega)^2=e^{-2a\widehat\eta_\omega}\sigma_t(z-a)^2/\sigma_t(z)^2,$$
and $A(z+\omega)=\chi(\omega)A(z)$ for $z\in\mathbb C\backslash\Lambda_t$, where
$$\chi(\omega)=\exp\{2(a-1)\widehat\eta_\omega+2\eta\omega\}e^{-2a\widehat\eta_\omega}=\exp\{2\eta\omega-2\widehat\eta_\omega\}.$$
Since $\omega\rightarrow\widehat\eta_\omega$ is additive, $\chi:\Lambda_t\rightarrow\mathbb C^\times$ is a homomorphism. Since $\widehat\eta_2=2\eta$ and $\widehat\eta_\tau=\eta\tau-\pi i$,
$$\chi(2)=e^{4\eta-4\eta}=1\qquad\text{and}\qquad\chi(\tau)=e^{2\eta\tau-2\eta\tau+2\pi i}=1.$$
Since $2$ and $\tau$ generate $\Lambda_t$, $\chi=1$, that is, $A(z+\omega)=A(z)$ for any $\omega\in\Lambda_t$.

On $\mathbb C\backslash\Lambda_t$ the functions $\exp\{2(a-1)\zeta_t(z)+2\eta z\}$ and $\sigma_t(z)^{-2}\sigma_t(a)^{-2}$ have no zeros, so the zeros of $A$ are the zeros of $\sigma_t(z-a)^2$, namely the points of $a+\Lambda_t$, and $(a+\Lambda_t)\cap\Lambda_t=\emptyset$ as $a\notin\Lambda_t$. Since the zeros of $\sigma_t$ are simple, each zero of $A$ has order $2$.

By Definition-Proposition~\ref{defprop:lattice}(1), $\overline{\Lambda_t}=\Lambda_t$, $\zeta_t(\overline z)=\overline{\zeta_t(z)}$, $\sigma_t(\overline z)=\overline{\sigma_t(z)}$, and $\eta\in\mathbb R$. Since $a\in\mathbb R$, $\sigma_t(\overline z-a)=\overline{\sigma_t(z-a)}$ and $\sigma_t(a)\in\mathbb R$. Since $\exp\overline w=\overline{\exp w}$ for $w\in\mathbb C$, each factor of $A(\overline z)$ is the conjugate of the corresponding factor of $A(z)$, so $A(\overline z)=\overline{A(z)}$ for any $z\in\mathbb C\backslash\Lambda_t$.

(2) Since $Adz$ is $\Lambda_t$-periodic by (1), the integral of $Adz$ over the boundary of the period parallelogram $\{2x+\tau y:x,y\in[-\frac12,\frac12]\}$, whose only point of $\Lambda_t$ is the interior point $0$, vanishes, so $\operatorname{Res}_\omega A=\operatorname{Res}_0A=0$ for any $\omega\in\Lambda_t$. Hence $A$ has a holomorphic primitive $\Psi_A$ on the connected open set $\mathbb C\backslash\Lambda_t$. For $\omega\in\Lambda_t$, the derivative of $z\rightarrow\Psi_A(z+\omega)-\Psi_A(z)$ is $A(z+\omega)-A(z)=0$ by (1), so $\mathfrak p(\omega)=\Psi_A(z+\omega)-\Psi_A(z)$ does not depend on $z\in\mathbb C\backslash\Lambda_t$. Since two primitives of $A$ differ by a constant, $\mathfrak p(\omega)$ does not depend on the primitive. For $\omega,\omega'\in\Lambda_t$ and $z\in\mathbb C\backslash\Lambda_t$,
$$\mathfrak p(\omega+\omega')=\big(\Psi_A(z+\omega+\omega')-\Psi_A(z+\omega)\big)+\big(\Psi_A(z+\omega)-\Psi_A(z)\big)=\mathfrak p(\omega')+\mathfrak p(\omega).$$
Let $\gamma$ be a continuous closed curve in $\mathbb T_t\backslash\{0\}$ of homology class $\omega$, and let $\widetilde\gamma$ be a lift of $\gamma$. Then $\widetilde\gamma([0,1])\subset\mathbb C\backslash\Lambda_t$ and $\widetilde\gamma(1)=\widetilde\gamma(0)+\omega$, so
$$\int_\gamma A_{t,a}(z)dz=\Psi_A(\widetilde\gamma(0)+\omega)-\Psi_A(\widetilde\gamma(0))=\mathfrak p(\omega).$$
If $\widetilde\gamma$ is piecewise $C^1$, then by the fundamental theorem of calculus
$$\int_\gamma A_{t,a}(z)dz=\int_0^1A(\widetilde\gamma(x))\widetilde\gamma'(x)dx.$$

Since $\overline{\Lambda_t}=\Lambda_t$, the function $z\rightarrow\overline{\Psi_A(\overline z)}$ is holomorphic on $\mathbb C\backslash\Lambda_t$ with derivative $\overline{A(\overline z)}=A(z)$ by (1). Thus there exists $C_0\in\mathbb C$ such that $\overline{\Psi_A(\overline z)}=\Psi_A(z)+C_0$, that is, $\Psi_A(\overline z)=\overline{\Psi_A(z)}+\overline{C_0}$, for any $z\in\mathbb C\backslash\Lambda_t$. For $\omega\in\Lambda_t$ we have $\overline\omega\in\Lambda_t$, and for $z\in\mathbb C\backslash\Lambda_t$,
$$\mathfrak p(\overline\omega)=\Psi_A(\overline z+\overline\omega)-\Psi_A(\overline z)=\big(\overline{\Psi_A(z+\omega)}+\overline{C_0}\big)-\big(\overline{\Psi_A(z)}+\overline{C_0}\big)=\overline{\mathfrak p(\omega)}.$$

(3) The set in (3) is the intersection of $\{(t,a,z):0<a<1\}$ with the preimage of the open set of Lemma~\ref{lem:lattice-real}(3) under $(t,a,z)\rightarrow(t,z)$, hence open. By Lemma~\ref{lem:lattice-real}(3), $(t,z)\rightarrow\zeta_t(z)$ is real-analytic on the open set $\{(t,z):t>0,\ z\in\mathbb C\backslash\Lambda_t\}$, $(t,z)\rightarrow\sigma_t(z)$ is real-analytic on $(0,+\infty)\times\mathbb C$, and $\eta$ is real-analytic on $(0,+\infty)$. Composing with the maps $(t,a,z)\rightarrow(t,z)$, $(t,z-a)$, $(t,a)$, and since $\sigma_t(z)\neq0$ for $z\notin\Lambda_t$ and $\sigma_t(a)\neq0$ for $0<a<1$, the map $(t,a,z)\rightarrow A_{t,a}(z)$ is real-analytic on the set in (3).
\end{proof}

\begin{lem}\label{lem:kernel-gauss}
Let $t>0$ and $0<a<1$ with $\wp_t(a)=\nu(t)$, let $c\in\mathbb R\backslash\{0\}$, let $dh=ic(\wp_t(z)-\nu(t))dz$, and let $g_1$ be the function of Definition-Proposition~\ref{defprop:gm} with $m=1$. Then, as meromorphic $1$-forms on $\mathbb C\backslash\Lambda_t$,
$$g_1dh=cA_{t,a}(z)dz\qquad\text{and}\qquad g_1^{-1}dh=-cA_{t,a}(-z)dz.$$
In particular $g_1dh$ and $g_1^{-1}dh$ are holomorphic on $\mathbb C\backslash\Lambda_t$.
\end{lem}

\begin{proof}
Write $\eta=\eta(t)$. By Definition-Proposition~\ref{defprop:gm},
$$g_1(z)=i\exp\{2(a-1)\zeta_t(z)+2\eta z\}\frac{\sigma_t(z-a)}{\sigma_t(z+a)}\qquad(z\in\mathbb C\backslash\Lambda_t).$$
Since $\wp_t(a)=\nu(t)$, Definition-Proposition~\ref{defprop:lattice}(4) implies, for $z\in\mathbb C\backslash\Lambda_t$,
$$\frac{dh}{dz}=ic(\wp_t(z)-\wp_t(a))=-ic\frac{\sigma_t(z-a)\sigma_t(z+a)}{\sigma_t(z)^2\sigma_t(a)^2}.$$
Since $i\cdot(-ic)=c$, for $z\in\mathbb C\backslash(\Lambda_t\cup(-a+\Lambda_t))$ we obtain
$$g_1(z)\frac{dh}{dz}=c\exp\{2(a-1)\zeta_t(z)+2\eta z\}\frac{\sigma_t(z-a)^2}{\sigma_t(z)^2\sigma_t(a)^2}=cA_{t,a}(z).$$
Both sides of the first identity are meromorphic on $\mathbb C\backslash\Lambda_t$ and coincide outside the discrete set $-a+\Lambda_t$, so the first identity holds as an identity of meromorphic functions on $\mathbb C\backslash\Lambda_t$. Since $g_1(z)^{-1}=-g_1(-z)$ (see Definition-Proposition~\ref{defprop:gm}) and $\wp_t$ is even, the first identity at $-z$ implies
$$g_1^{-1}dh=-g_1(-z)\cdot ic(\wp_t(-z)-\nu(t))dz=-cA_{t,a}(-z)dz.$$
Since $-z\notin\Lambda_t$ for $z\notin\Lambda_t$, the functions $A_{t,a}(z)$ and $A_{t,a}(-z)$ are holomorphic on $\mathbb C\backslash\Lambda_t$ by Definition-Proposition~\ref{defprop:kernel}(1). The lemma follows.
\end{proof}

\begin{defprop}\label{defprop:period}
For $t>0$ let $\gamma_t:[-1,1]\rightarrow\mathbb C$, $\gamma_t(x)=-1+\tfrac x2(1-it)$, and for $0<a<1$ let
$$P(t,a)=\int_{\gamma_t}A_{t,a}(z)dz.$$
Then the image of $\gamma_t$ in $\mathbb T_t$ is a closed curve in $\mathbb T_t\backslash\{0\}$ of homology class $1-it$, and
$$P(t,a)=\frac{1-it}2\int_{-1}^1A_{t,a}(\gamma_t(x))dx=\mathfrak p_{t,a}(1-it)$$
(see Definition-Proposition~\ref{defprop:kernel}). Moreover $\int_{-1}^1A_{t,a}(x+it/2)dx\in\mathbb R$, and
$$\operatorname{Re}P(t,a)=\frac12\int_{-1}^1A_{t,a}(x+it/2)dx=\operatorname{Re}\int_{-1/2}^{1/2}A_{t,a}(x+it/2)dx.$$
The function $(t,a)\rightarrow\operatorname{Re}P(t,a)$ is real-analytic on $(0,+\infty)\times(0,1)$. For $0<t<T_*$, with $a(t)$ as in Definition-Proposition~\ref{defprop:root}(2), the \emph{period function} is
$$\mathcal H(t)=\operatorname{Re}P(t,a(t)),$$
and $\mathcal H$ is real-analytic on $(0,T_*)$.
\end{defprop}

\begin{proof}
Fix $t>0$ and $0<a<1$, and write $A=A_{t,a}$ and $\mathfrak p=\mathfrak p_{t,a}$.

Since $\Ima\gamma_t(x)=-xt/2\in[-t/2,t/2]$ for $x\in[-1,1]$ and $\{\Ima\omega:\omega\in\Lambda_t\}=t\mathbb Z$ (see Lemma~\ref{lem:lattice-real}(1)), a point $\omega\in\Lambda_t$ on $\gamma_t$ would satisfy $\Ima\omega=0$, hence $\omega=\gamma_t(0)=-1$, which contradicts $\Lambda_t\cap\mathbb R=2\mathbb Z$. Thus $\gamma_t$ does not intersect $\Lambda_t$. Moreover
$$\gamma_t(1)-\gamma_t(-1)=1-it=2-\tau\in\Lambda_t.$$
Since $\gamma_t$, reparametrized by $[0,1]$, is a $C^1$ lift of the image of $\gamma_t$ in $\mathbb T_t$ and $\gamma_t'(x)=\frac{1-it}2$, Definition-Proposition~\ref{defprop:kernel}(2) implies
$$P(t,a)=\int_{-1}^1A(\gamma_t(x))\gamma_t'(x)dx=\frac{1-it}2\int_{-1}^1A(\gamma_t(x))dx=\mathfrak p(1-it).$$

Let $\beta:[-1,1]\rightarrow\mathbb C$, $\beta(x)=x+it/2$. Since $\Ima\beta(x)=t/2\notin t\mathbb Z$, $\beta$ does not intersect $\Lambda_t$, and $\beta(1)-\beta(-1)=2\in\Lambda_t$. Thus the image of $\beta$ in $\mathbb T_t$ is a closed curve in $\mathbb T_t\backslash\{0\}$ of homology class $2$, and $\int_{-1}^1A(x+it/2)dx=\mathfrak p(2)$ by Definition-Proposition~\ref{defprop:kernel}(2). Since $2=(1-it)+(1+it)$ and $\overline{1-it}=1+it$, Definition-Proposition~\ref{defprop:kernel}(2) implies
$$\int_{-1}^1A(x+it/2)dx=\mathfrak p(2)=\mathfrak p(1-it)+\mathfrak p(1+it)=P(t,a)+\overline{P(t,a)}=2\operatorname{Re}P(t,a).$$
Thus $\int_{-1}^1A(x+it/2)dx\in\mathbb R$, and the first equality of the display for $\operatorname{Re}P(t,a)$ in the statement holds.

For $x\in\mathbb R$, since $A$ has period $\tau=1+it$ and $A(\overline z)=\overline{A(z)}$ (see Definition-Proposition~\ref{defprop:kernel}(1)),
$$A(x+1+it/2)=A(x+1+it/2-\tau)=A(x-it/2)=\overline{A(x+it/2)}.$$
Thus the continuous function $x\rightarrow\operatorname{Re}A(x+it/2)$ on $\mathbb R$ has period $1$, so the integrals of $\operatorname{Re}A(x+it/2)$ over $[-1,0]$, $[0,1]$, and $[-\frac12,\frac12]$ coincide, and
$$\int_{-1}^1\operatorname{Re}A(x+it/2)dx=2\int_{-1/2}^{1/2}\operatorname{Re}A(x+it/2)dx.$$
Since $\int_{-1}^1A(x+it/2)dx$ is real, the second equality of the display for $\operatorname{Re}P(t,a)$ in the statement follows.

Since
$$(t,a,x)\rightarrow\frac{1-it}2A_{t,a}\big(-1+\tfrac x2(1-it)\big)$$
is real-analytic on a neighborhood of $(0,+\infty)\times(0,1)\times[-1,1]$ by Definition-Proposition~\ref{defprop:kernel}(3) and $\gamma_t([-1,1])\cap\Lambda_t=\emptyset$, the integral $P(t,a)$ of $\frac{1-it}2A_{t,a}(\gamma_t(x))$ over $x\in[-1,1]$ is real-analytic on $(0,+\infty)\times(0,1)$, and so is $\operatorname{Re}P$.

By Definition-Proposition~\ref{defprop:root}(2) and (4), the map $(0,T_*)\rightarrow(0,+\infty)\times(0,1)$, $t\rightarrow(t,a(t))$, is real-analytic, so $\mathcal H(t)=\operatorname{Re}P(t,a(t))$ is real-analytic on $(0,T_*)$.
\end{proof}

\begin{prop}\label{prop:period-reduction}
Let $0<t<T_*$, $a=a(t)$, and $c\in\mathbb R\backslash\{0\}$, and on $\mathbb C\backslash\Lambda_t$ let
$$dh=ic(\wp_t(z)-\nu(t))dz,\qquad g=g_1,\qquad\text{and}\qquad\Phi=\Big(\tfrac12(g^{-1}-g),\ \tfrac i2(g^{-1}+g),\ 1\Big)dh,$$
where $g_1$ is the function of Definition-Proposition~\ref{defprop:gm} with $m=1$. Then $g$ is a $\Lambda_t$-periodic meromorphic function on $\mathbb C\backslash\Lambda_t$, and the components of $\Phi$ are $\Lambda_t$-periodic holomorphic $1$-forms on $\mathbb C\backslash\Lambda_t$, so $\Phi$ is a holomorphic $\mathbb C^3$-valued $1$-form on $\mathbb T_t\backslash\{0\}$. Each component of $\Phi$ has a holomorphic primitive on $\mathbb C\backslash\Lambda_t$, and integrals over continuous closed curves in $\mathbb T_t\backslash\{0\}$ are defined through the primitives as in Definition-Proposition~\ref{defprop:kernel}(2). Moreover, $\operatorname{Re}\int_\gamma\Phi=0$ for any closed curve $\gamma$ in $\mathbb T_t\backslash\{0\}$ if and only if $\mathcal H(t)=0$.
\end{prop}

\begin{proof}
Write $A=A_{t,a}$, $\Psi_A=\Psi_{t,a}$, $\mathfrak p=\mathfrak p_{t,a}$, and $\nu=\nu(t)$. By Definition-Proposition~\ref{defprop:root}(2), $a\in(0,1)$ and $G(t,a)=0$, that is, $\wp_t(a)=\nu$. Thus Lemma~\ref{lem:kernel-gauss} implies
$$gdh=cA(z)dz\qquad\text{and}\qquad g^{-1}dh=-cA(-z)dz.$$

By Definition-Proposition~\ref{defprop:gm}, $g$ is $\Lambda_t$-periodic and meromorphic on $\mathbb C\backslash\Lambda_t$. The components of $\Phi=(\Phi_1,\Phi_2,\Phi_3)$ are $\Phi_3=dh$ and
$$\Phi_1=\tfrac12(g^{-1}-g)dh=-\tfrac c2\big(A(-z)+A(z)\big)dz\qquad\text{and}\qquad\Phi_2=\tfrac i2(g^{-1}+g)dh=\tfrac{ic}2\big(A(z)-A(-z)\big)dz.$$
By Definition-Proposition~\ref{defprop:kernel}(1) and $-\Lambda_t=\Lambda_t$, the functions $A(z)$ and $A(-z)$ are holomorphic and $\Lambda_t$-periodic on $\mathbb C\backslash\Lambda_t$, and so is $\wp_t-\nu$ by Definition-Proposition~\ref{defprop:lattice}. Thus $\Phi_1$, $\Phi_2$, $\Phi_3$ are $\Lambda_t$-periodic holomorphic $1$-forms on $\mathbb C\backslash\Lambda_t$. The functions $\Psi_A(z)$, $-\Psi_A(-z)$, and $-ic(\zeta_t(z)+\nu z)$ are holomorphic primitives on $\mathbb C\backslash\Lambda_t$ of $A(z)$, $A(-z)$, and $ic(\wp_t(z)-\nu)$, respectively, since $\zeta_t'=-\wp_t$. As in Definition-Proposition~\ref{defprop:kernel}(2), for a holomorphic primitive $\Psi$ on $\mathbb C\backslash\Lambda_t$ of a $\Lambda_t$-periodic holomorphic function and a continuous closed curve $\gamma$ in $\mathbb T_t\backslash\{0\}$ with a lift $\widetilde\gamma$, the number $\Psi(\widetilde\gamma(1))-\Psi(\widetilde\gamma(0))$ depends only on $\gamma$, and it is the integral over $\gamma$.

Let $\gamma$ be a continuous closed curve in $\mathbb T_t\backslash\{0\}$ of homology class $\omega\in\Lambda_t$, with a lift $\widetilde\gamma$ from $z_0$ to $z_0+\omega$ in $\mathbb C\backslash\Lambda_t$. By Definition-Proposition~\ref{defprop:kernel}(2), $\int_\gamma gdh=c\mathfrak p(\omega)$. Since $z\rightarrow c\Psi_A(-z)$ is a primitive of $-cA(-z)$, $-z_0\notin\Lambda_t$, and $\mathfrak p$ is additive,
$$\int_\gamma g^{-1}dh=c\big(\Psi_A(-z_0-\omega)-\Psi_A(-z_0)\big)=c\mathfrak p(-\omega)=-c\mathfrak p(\omega).$$
Thus
$$\int_\gamma\Phi_1=\tfrac12\Big(\int_\gamma g^{-1}dh-\int_\gamma gdh\Big)=-c\mathfrak p(\omega)\qquad\text{and}\qquad\int_\gamma\Phi_2=\tfrac i2\Big(\int_\gamma g^{-1}dh+\int_\gamma gdh\Big)=0.$$
By Lemma~\ref{lem:lattice-real}(2), $\int_\gamma(\wp_t(z)-\nu)dz=-\widehat\eta_\omega-\nu\omega$, which is additive in $\omega\in\Lambda_t$ and equals $-2\pi/t$ and $-\pi/t$ for $\omega=2$ and $\omega=\tau$. Since $2$ and $\tau$ generate $\Lambda_t$, $\int_\gamma(\wp_t(z)-\nu)dz\in\mathbb R$, so $\int_\gamma\Phi_3\in ic\mathbb R=i\mathbb R$. Since $c\in\mathbb R\backslash\{0\}$, we obtain
$$\operatorname{Re}\int_\gamma\Phi=\big(-c\operatorname{Re}\mathfrak p(\omega),\ 0,\ 0\big),\qquad\text{so}\qquad\operatorname{Re}\int_\gamma\Phi=0\iff\operatorname{Re}\mathfrak p(\omega)=0.$$

Assume that $\operatorname{Re}\int_\gamma\Phi=0$ for any closed curve $\gamma$ in $\mathbb T_t\backslash\{0\}$. Since the image of $\gamma_t$ in $\mathbb T_t$ is a closed curve in $\mathbb T_t\backslash\{0\}$ of homology class $1-it$ (see Definition-Proposition~\ref{defprop:period}), we obtain $\operatorname{Re}\mathfrak p(1-it)=0$. Since $\mathfrak p(1-it)=P(t,a)$ by Definition-Proposition~\ref{defprop:period}, $\mathcal H(t)=\operatorname{Re}P(t,a(t))=0$.

Conversely, assume that $\mathcal H(t)=0$. Then
$$\operatorname{Re}\mathfrak p(1-it)=\operatorname{Re}P(t,a)=0.$$
By Definition-Proposition~\ref{defprop:kernel}(2),
$$\mathfrak p(1+it)=\mathfrak p(\overline{1-it})=\overline{\mathfrak p(1-it)},$$
so $\operatorname{Re}\mathfrak p(1+it)=0$. Since $\Lambda_t$ is generated by $1+it=\tau$ and $1-it=2-\tau$, and $\operatorname{Re}\mathfrak p$ is additive, $\operatorname{Re}\mathfrak p(\omega)=0$ for any $\omega\in\Lambda_t$. Thus $\operatorname{Re}\int_\gamma\Phi=0$ for any closed curve $\gamma$ in $\mathbb T_t\backslash\{0\}$.
\end{proof}

\section{The period function for small \texorpdfstring{$t$}{t}}\label{sec:small}

In this section we prove Proposition~\ref{prop:small-t}. We work on the dual lattice $\Lambda_{1/t}$, where the expansion parameter $e^{-\pi/(2t)}$ is small.

\subsection{Bounds for the root \texorpdfstring{$a(t)$}{a(t)}}\label{subsec:dual}

\begin{defprop}\label{defprop:dual}
For $t>0$ and $0<a<1$ let
$$\begin{gathered}\kappa_0=\frac{\pi}{2t},\quad \kappa=\frac{\pi(1-a)}t,\quad \epsilon=\frac{\pi(a-\frac12)}t,\\ q=e^{-\kappa_0},\quad Q=-q^2,\quad \varrho=e^{-\pi a/t},\quad\text{and}\quad \beta=e^{-\kappa}.\end{gathered}$$
Then
$$0<q<1,\qquad q^2<\varrho<1,\qquad q^2<\beta<1,\qquad\text{and}\qquad\kappa>0.$$
Moreover
$$\varrho\beta=q^2,\quad \varrho=qe^{-\epsilon},\quad \beta=qe^{\epsilon},\quad\text{and}\quad \kappa=\kappa_0-\epsilon.$$
Let $f(x)=x/(1-x)^2$ for $x\in\mathbb C\backslash\{1\}$, and for $x\in\mathbb C\backslash\{0\}$ with $x\notin\{Q^n:n\in\mathbb Z\}$ let
$$f_Q(x)=\sum_{n\in\mathbb Z}f(Q^nx).$$
The series converges absolutely, $f(1/x)=f(x)$ for $x\in\mathbb C\backslash\{0,1\}$, $f_Q(1/x)=f_Q(x)$, and
$$f_Q(x)=f(x)+\sum_{n\geq1}\big(f(Q^nx)+f(Q^n/x)\big).$$
If $x\in\mathbb R$, then $f_Q(x)\in\mathbb R$.
\end{defprop}

\begin{proof}
Since $\kappa_0>0$, $0<q=e^{-\kappa_0}<1$. Since $0<a<1$, $-\pi/t<-\pi a/t<0$, so
$$q^2=e^{-\pi/t}<\varrho<1.$$
Since $0<1-a<1$, $\kappa>0$ and $q^2=e^{-\pi/t}<\beta=e^{-\pi(1-a)/t}<1$. Moreover
\begin{gather*}
\varrho\beta=e^{-\pi a/t-\pi(1-a)/t}=q^2,\qquad qe^{-\epsilon}=e^{-\frac\pi{2t}-\frac{\pi(a-\frac12)}t}=\varrho,\\
qe^{\epsilon}=e^{-\frac\pi{2t}+\frac{\pi(a-\frac12)}t}=\beta,\qquad\text{and}\qquad\kappa_0-\epsilon=\frac\pi{2t}-\frac{\pi(a-\frac12)}t=\kappa.
\end{gather*}

Since $f(1/x)=f(x)$ for $x\in\mathbb C\backslash\{0,1\}$, $|f(y)|\leq4|y|$ for $|y|\leq\frac12$, and $|Q|=q^2<1$, the series converges absolutely, grouping the terms $n$ and $-n$ yields the last formula in the statement, and $f_Q(1/x)=f_Q(x)$. For $x\in\mathbb R$ all terms are real.
\end{proof}

\begin{lem}\label{lem:dual-exp}
Let $t>0$ and $0<a<1$, and let $Q$ and $\varrho$ be as in Definition-Proposition~\ref{defprop:dual}. Then $e^{i\pi(1+i/t)}=Q$, and $e^{i\pi w}\notin\{Q^n:n\in\mathbb Z\}$ for $w\in\mathbb C\backslash\Lambda_{1/t}$. Moreover $-ia/t\notin\Lambda_{1/t}$ and $e^{i\pi(-ia/t)}=1/\varrho$.
\end{lem}

\begin{proof}
Since $e^{i\pi}=-1$, $e^{i\pi(1+i/t)}=-e^{-\pi/t}=-q^2=Q$. If $w\in\mathbb C$ and $e^{i\pi w}=Q^n=e^{i\pi n(1+i/t)}$ for some $n\in\mathbb Z$, then $e^{i\pi(w-n(1+i/t))}=1$, so $w-n(1+\frac it)\in2\mathbb Z$ and $w\in\Lambda_{1/t}=2\mathbb Z+(1+\frac it)\mathbb Z$. Since $\Lambda_t\cap\mathbb R=2\mathbb Z$ by Lemma~\ref{lem:lattice-real}(1) and $0<a<1$, $a\notin\Lambda_t$. Since $it\cdot(-ia/t)=a$ and $\Lambda_t=it\Lambda_{1/t}$ by Lemma~\ref{lem:inversion}(1), $-ia/t\notin\Lambda_{1/t}$. Finally $e^{i\pi(-ia/t)}=e^{\pi a/t}=1/\varrho$.
\end{proof}

\begin{lem}\label{lem:G-dual}
Let $t>0$ and $0<a<1$, and let $q$, $Q$, $\varrho$, $f$, and $f_Q$ be as in Definition-Proposition~\ref{defprop:dual}. Then $\varrho\notin\{Q^n:n\in\mathbb Z\}$, and
$$G(t,a)=\frac{\pi^2}{t^2}f_Q(\varrho)=\frac{\pi^2}{t^2}\Big(f(\varrho)+\sum_{n\geq1}\big(f(Q^n\varrho)+f(Q^n/\varrho)\big)\Big).$$
\end{lem}

\begin{proof}
Since $\varrho\in(q^2,1)$ and $|Q^n|=q^{2n}\notin(q^2,1)$ for any $n\in\mathbb Z$, $\varrho\notin\{Q^n:n\in\mathbb Z\}$.

\medskip

\noindent\textbf{Step 1.} We show that for any $w\in\mathbb C\backslash\Lambda_{1/t}$,
\begin{equation}\label{eq:wp-dual}
\wp_{1/t}(w)=-\eta(1/t)-\pi^2f_Q(e^{i\pi w}).
\end{equation}
Let $\omega_1=1$ and $\omega_3=\frac12(1+\frac it)$. Then $\Lambda_{1/t}=2\omega_1\mathbb Z+2\omega_3\mathbb Z$, $\Ima(\omega_3/\omega_1)=\frac1{2t}>0$, and $\eta_1=\zeta_{1/t}(\omega_1)=\eta(1/t)$ \cite[\S23.2(i), 23.2.12]{OOL+26}. Thus, by \cite[23.8.3]{OOL+26}, for any $w\in\mathbb C\backslash\Lambda_{1/t}$,
$$\wp_{1/t}(w)=-\eta(1/t)+\frac{\pi^2}4\sum_{n\in\mathbb Z}\csc^2\frac{\pi w_n}{2},\qquad\text{where}\quad w_n=w+n\Big(1+\frac it\Big).$$
For $w'\in\mathbb C\backslash2\mathbb Z$ and $\xi'=e^{i\pi w'}$,
\begin{equation}\label{eq:sin-xi}
\sin^2\frac{\pi w'}2=-\frac{(1-\xi')^2}{4\xi'},
\end{equation}
so $\frac{\pi^2}4\csc^2\frac{\pi w'}2=-\pi^2f(\xi')$.
Let $w$ be a point of $\mathbb C\backslash\Lambda_{1/t}$. If $w_n\in2\mathbb Z$ for some $n\in\mathbb Z$, then $w=w_n-n(1+\frac it)\in\Lambda_{1/t}$, a contradiction. Hence $w_n\notin2\mathbb Z$ for any $n\in\mathbb Z$. By Lemma~\ref{lem:dual-exp}, $e^{i\pi(1+i/t)}=Q$, so
$$e^{i\pi w_n}=Q^ne^{i\pi w}\quad\text{for any }n\in\mathbb Z.$$
By Lemma~\ref{lem:dual-exp}, $e^{i\pi w}\notin\{Q^n:n\in\mathbb Z\}$, and by Definition-Proposition~\ref{defprop:dual}, $\sum_{n\in\mathbb Z}f(Q^ne^{i\pi w})$ converges absolutely to $f_Q(e^{i\pi w})$. Thus \eqref{eq:wp-dual} holds.

\medskip

\noindent\textbf{Step 2.} Let $w_a=a/(it)=-ia/t$. By Lemma~\ref{lem:dual-exp}, $w_a\notin\Lambda_{1/t}$ and $e^{i\pi w_a}=1/\varrho$. Since $itw_a=a$, Lemma~\ref{lem:inversion}(2) implies $\wp_t(a)=-t^{-2}\wp_{1/t}(w_a)$. Since $f_Q(1/\varrho)=f_Q(\varrho)$ by Definition-Proposition~\ref{defprop:dual}, \eqref{eq:wp-dual} implies
$$\wp_t(a)=\frac{\eta(1/t)}{t^2}+\frac{\pi^2}{t^2}f_Q(\varrho).$$

\medskip

\noindent\textbf{Step 3.} By Lemma~\ref{lem:inversion}(3), $t\eta(t)+\eta(1/t)/t=\pi$, so $\eta(t)+\eta(1/t)/t^2-\pi/t=0$. Since
$$G(t,a)=\wp_t(a)-\nu(t)=\wp_t(a)+\eta(t)-\pi/t,$$
\textbf{Step 2} implies
$$G(t,a)=\frac{\pi^2}{t^2}f_Q(\varrho)+\Big(\frac{\eta(1/t)}{t^2}+\eta(t)-\frac\pi t\Big)=\frac{\pi^2}{t^2}f_Q(\varrho).$$
The second equality of the lemma is the formula for $f_Q(\varrho)$ in Definition-Proposition~\ref{defprop:dual}.
\end{proof}

\begin{lem}\label{lem:root-half}
The following hold:
\begin{enumerate}
\item Let $t>0$, and let $q$, $Q$, $f$, and $f_Q$ be as in Definition-Proposition~\ref{defprop:dual}. Then
$$f_Q(q)=\sum_{j\geq0}\frac{4q^{4j+2}}{(1-q^{4j+2})^2}>0.$$
\item $G(t,\tfrac12)>0$ for $t>0$.
\end{enumerate}
\end{lem}

\begin{proof}
(1) Since $0<q<1$, $|Q^n|=q^{2n}\neq q$ for any $n\in\mathbb Z$, so $q\notin\{Q^n:n\in\mathbb Z\}$ and $f_Q(q)=\sum_{n\in\mathbb Z}f(Q^nq)$ is absolutely convergent by Definition-Proposition~\ref{defprop:dual}. For $n\geq0$, $Q^nq=(-1)^nq^{2n+1}$. For $k\geq1$, $f(Q^{-k}q)=f(Q^k/q)=f\big((-1)^kq^{2k-1}\big)$ since $f(1/x)=f(x)$. Thus each term equals $f(y)$ with $y\in\{\pm q^{2j+1}:j\geq0\}$, and for any $j\geq0$ exactly two terms have $|y|=q^{2j+1}$: the term $n=j$, with $y=(-1)^jq^{2j+1}$, and the term $n=-(j+1)$, with $y=(-1)^{j+1}q^{2j+1}$. By absolute convergence,
$$f_Q(q)=\sum_{j\geq0}\big(f(q^{2j+1})+f(-q^{2j+1})\big).$$
For $y\in\mathbb R$ with $|y|<1$,
$$f(y)+f(-y)=\frac{y}{(1-y)^2}-\frac{y}{(1+y)^2}=\frac{y\big((1+y)^2-(1-y)^2\big)}{(1-y^2)^2}=\frac{4y^2}{(1-y^2)^2}.$$
Taking $y=q^{2j+1}$ implies the formula of (1), and each term of the series is positive.

(2) For $a=\frac12$, $\varrho=e^{-\pi/(2t)}=q$. By Lemma~\ref{lem:G-dual} and (1), $G(t,\frac12)=\frac{\pi^2}{t^2}f_Q(q)>0$.
\end{proof}

\begin{lem}\label{lem:root-upper}
Let $0<t\leq1/4$, and let $q$, $Q$, $\varrho$, $f$, and $f_Q$ be as in Definition-Proposition~\ref{defprop:dual}. Then:
\begin{enumerate}
\item $q<1/100$.
\item $f_Q(q/2)<0$, that is, $G\big(t,\tfrac12+\tfrac t\pi\log2\big)<0$, where $\tfrac12+\tfrac t\pi\log2\in(\tfrac12,1)$.
\item $t<T_*$.
\item $q/2<\varrho<q$ for $\varrho$ taken at $a=a(t)$, and $\tfrac12<a(t)<\tfrac12+\tfrac t\pi\log2$.
\end{enumerate}
\end{lem}

\begin{proof}
(1) Since $t\leq1/4$ and $\pi>3$, $\kappa_0=\pi/(2t)\geq2\pi>6$, so $q=e^{-\kappa_0}<e^{-6}$. Since $e>5/2$, $e^6>(5/2)^6=15625/64>100$. Thus $q<1/100$.

(2) Let $a_1=\frac12+\frac t\pi\log2$. Since $0<\log2<1$ and $t/\pi\leq1/(4\pi)<1/12$, $\frac12<a_1<\frac12+\frac1{12}<1$. At $a=a_1$, $\varrho=e^{-\pi a_1/t}=e^{-\pi/(2t)}e^{-\log2}=q/2$, so $G(t,a_1)=\frac{\pi^2}{t^2}f_Q(q/2)$ by Lemma~\ref{lem:G-dual}. Thus it suffices to show $f_Q(q/2)<0$. Since $Q\cdot\frac q2=-\frac{q^3}2$ and $Q/\frac q2=-2q$, the expansion of $f_Q$ in Definition-Proposition~\ref{defprop:dual} reads
$$f_Q(q/2)=f(q/2)+f(-q^3/2)+f(-2q)+\sum_{n\geq2}\big(f(Q^nq/2)+f(2Q^n/q)\big).$$
We use the elementary inequalities
\begin{equation}\label{eq:elem-ineq}
(1-y)^{-2}-1\leq2.05y\ \text{ for }0\leq y\leq\tfrac1{100},\qquad\text{and}\qquad(1+y)^{-2}\geq1-2y\ \text{ for }y\geq0.
\end{equation}
The first holds because $(1-y)^{-2}-1=(2y-y^2)/(1-y)^2\leq2y/0.9801$ and $2/0.9801<2.05$. The second holds because $(1+y)^2(1-2y)=1-3y^2-2y^3\leq1$. Since $q/2\leq1/100$, \eqref{eq:elem-ineq} implies
$$f(q/2)=\frac q2\Big(1-\frac q2\Big)^{-2}\leq\frac q2\Big(1+2.05\cdot\frac q2\Big)\leq\frac q2+0.52q^2\quad\text{and}\quad f(-2q)=-\frac{2q}{(1+2q)^2}\leq-2q+8q^2.$$
Moreover $f(-q^3/2)=-\frac{q^3}2(1+\frac{q^3}2)^{-2}<0$. Since $q<1/100$,
$$f(q/2)+f(-q^3/2)+f(-2q)<-\frac32q+8.52q^2\leq-\frac32q+0.0852q<-\frac{13}{10}q.$$
For $n\geq2$, $|Q^nq/2|=q^{2n+1}/2$ and $|2Q^n/q|=2q^{2n-1}$, so $\max\{q^{2n+1}/2,2q^{2n-1}\}\leq2q^3\leq2\cdot10^{-6}$, and
$$\sum_{n\geq2}\Big(\frac{q^{2n+1}}2+2q^{2n-1}\Big)=\frac{(2+q^2/2)q^3}{1-q^2}.$$
Since $|f(y)|\leq|y|/(1-|y|)^2$ for $|y|<1$ and $q^2<10^{-4}$,
$$\sum_{n\geq2}\big(|f(Q^nq/2)|+|f(2Q^n/q)|\big)\leq\frac{(2+q^2/2)q^3}{(1-q^2)(1-2\cdot10^{-6})^2}\leq\frac{2.00005q^3}{0.9999\cdot0.999996}<3q^3.$$
Therefore
$$f_Q(q/2)<-\frac{13}{10}q+3q^3=q\Big(-\frac{13}{10}+3q^2\Big)<0,$$
and $G(t,a_1)<0$.

(3) By Lemma~\ref{lem:root-half}(2) and (2), $G(t,\frac12)>0>G(t,a_1)$, where $\frac12,a_1\in(0,1)$. By the last sentence of Definition-Proposition~\ref{defprop:root}(3), $t<T_*$.

(4) By (3) and Definition-Proposition~\ref{defprop:root}(3), $\frac12<a(t)<a_1$. Since $a\rightarrow e^{-\pi a/t}$ is strictly decreasing,
\begin{equation*}\frac q2=e^{-\pi a_1/t}<\varrho=e^{-\pi a(t)/t}<e^{-\pi/(2t)}=q.\qedhere\end{equation*}
\end{proof}

\begin{lem}\label{lem:root-balance}
Let $0<t\leq1/4$, so that $t<T_*$ by Lemma~\ref{lem:root-upper}(3), and let $a=a(t)$, with the notation of Definition-Proposition~\ref{defprop:dual}. Then $0<\epsilon\leq6q$ and $q<\beta\leq2q$.
\end{lem}

\begin{proof}
By Lemma~\ref{lem:root-upper}(1) and~(4), $q<1/100$, $q/2<\varrho<q$, and $a(t)>\frac12$. Hence, by Definition-Proposition~\ref{defprop:dual}, $q<\beta=q^2/\varrho<2q$ and $\epsilon=\pi(a(t)-\frac12)/t>0$. Since $G(t,a(t))=0$ by Definition-Proposition~\ref{defprop:root}(2), Lemma~\ref{lem:G-dual} implies $f_Q(\varrho)=0$.

\medskip

\noindent\textbf{Step 1.} We show that $|f(\varrho)+f(-\beta)|\leq4q^3$. By Definition-Proposition~\ref{defprop:dual},
$$0=f_Q(\varrho)=f(\varrho)+f(Q/\varrho)+r,\qquad\text{where}\quad r=f(Q\varrho)+\sum_{n\geq2}\big(f(Q^n\varrho)+f(Q^n/\varrho)\big).$$
Since $Q/\varrho=-q^2/\varrho=-\beta$, we obtain $f(\varrho)+f(-\beta)=-r$.
Since $q/2<\varrho<q$, $|Q\varrho|=q^2\varrho<q^3$, and for $n\geq2$, $|Q^n\varrho|<q^{2n+1}$ and
$$|Q^n/\varrho|=q^{2n}/\varrho<2q^{2n-1}\leq2q^3\leq2\cdot10^{-6}.$$
Since $|f(y)|\leq|y|/(1-|y|)^2$ for $|y|<1$,
$$|r|\leq\frac{1}{(1-2\cdot10^{-6})^2}\Big(q^3+\sum_{n\geq2}\big(q^{2n+1}+2q^{2n-1}\big)\Big)=\frac{1}{(1-2\cdot10^{-6})^2}\Big(q^3+\frac{(2+q^2)q^3}{1-q^2}\Big).$$
Since $q^2<10^{-4}$, $(2+q^2)/(1-q^2)<2.0001/0.9999<2.00031$ and $(1-2\cdot10^{-6})^{-2}<1.000005$. Thus
$$|r|<1.000005\cdot3.00031q^3<3.0004q^3\leq4q^3.$$

\medskip

\noindent\textbf{Step 2.} We show that $0<\beta-\varrho\leq12q^2$. Since $\varrho<q<\beta$, $\beta-\varrho>0$. Since $\varrho<q<1/100$ and $\beta<2q$, \eqref{eq:elem-ineq} implies
$$f(\varrho)\leq\varrho(1+2.05\varrho)\leq\varrho+2.05q^2\qquad\text{and}\qquad-f(-\beta)=\frac{\beta}{(1+\beta)^2}\geq\beta-2\beta^2\geq\beta-8q^2.$$
By \textbf{Step 1}, $-f(-\beta)\leq f(\varrho)+4q^3$. Thus $\beta-8q^2\leq\varrho+2.05q^2+4q^3$. Since $4q^3\leq0.04q^2$,
$$\beta-\varrho\leq10.05q^2+4q^3\leq10.09q^2\leq12q^2.$$

Since $\sinh x\geq x$ for $x\geq0$, Definition-Proposition~\ref{defprop:dual} implies
$$\beta-\varrho=qe^{\epsilon}-qe^{-\epsilon}=2q\sinh\epsilon\geq2q\epsilon.$$
By \textbf{Step 2},
\begin{equation*}\epsilon\leq\frac{\beta-\varrho}{2q}\leq6q.\qedhere\end{equation*}
\end{proof}

\begin{lem}\label{lem:small-parameters}
Let $0<t\leq1/8$, so that $t<T_*$ by Lemma~\ref{lem:root-upper}(3), and let $a=a(t)$, with the notation of Definition-Proposition~\ref{defprop:dual}. Then
\begin{gather*}
\varrho\leq q\leq\beta=e^{-\kappa}\leq2q,\qquad\kappa_0-6q\leq\kappa\leq\kappa_0<\kappa+1,\\
\kappa>\frac{25}2,\qquad q<10^{-5},\qquad\text{and}\qquad\kappa q<10^{-4}.
\end{gather*}
\end{lem}

\begin{proof}
By Lemma~\ref{lem:root-balance}, $q<\beta\leq2q$. By Lemma~\ref{lem:root-upper}(4), $\varrho<q$, and $q\leq\beta=e^{-\kappa}$ by Definition-Proposition~\ref{defprop:dual}.

By Definition-Proposition~\ref{defprop:dual} and Lemma~\ref{lem:root-balance}, $\kappa=\kappa_0-\epsilon$ with $0<\epsilon\leq6q$. Hence $\kappa_0-6q\leq\kappa<\kappa_0$. Since $q<1/100$ by Lemma~\ref{lem:root-upper}(1), $6q<1$, so $\kappa_0=\kappa+\epsilon\leq\kappa+6q<\kappa+1$.

Since $t\leq1/8$, $\kappa_0=\pi/(2t)\geq4\pi>12.56$. Since $e>2.7$, $e^2>7.29>7$, so
$$e^{12}>7^6=117649>10^5.$$
Thus
$$q=e^{-\kappa_0}<e^{-12}<10^{-5}\qquad\text{and}\qquad\kappa\geq\kappa_0-6q>12.56-6\cdot10^{-5}>\frac{25}2.$$

The function $x\rightarrow xe^{-x}$ is strictly decreasing on $[1,+\infty)$, since $\frac{d}{dx}(xe^{-x})=(1-x)e^{-x}<0$ for $x>1$. Since $q\leq e^{-\kappa}$ and $\kappa>\frac{25}2$, $\kappa q\leq\kappa e^{-\kappa}<\frac{25}2e^{-25/2}$. Since $e^{1/2}>1+\frac12$ and $e^{12}>7^6$,
\begin{equation}\label{eq:exp-25-2}
e^{25/2}>\frac32\cdot7^6=176473.5.
\end{equation}
Thus
\begin{equation*}\kappa q<\frac{12.5}{176473.5}<7.1\cdot10^{-5}<10^{-4}.\qedhere\end{equation*}
\end{proof}

\subsection{The product formula}\label{subsec:product}

\begin{deflem}\label{deflem:period-dual}
Let $t>0$ and $0<a<1$. For $w\in\mathbb C\backslash\Lambda_{1/t}$ let
$$\mathcal A(w)=itA_{t,a}(itw),$$
which is defined since $itw\notin\Lambda_t$, and which satisfies $A_{t,a}(z)dz=\mathcal A(w)dw$ for $z=itw$. The line $\{\tfrac12+iy:y\in\mathbb R\}$ does not intersect $\Lambda_{1/t}$, and
$$\operatorname{Re}P(t,a)=-\operatorname{Re}\int_{-1/(2t)}^{1/(2t)}\mathcal A\big(\tfrac12+iy\big)idy.$$
\end{deflem}
\begin{proof}
By Lemma~\ref{lem:inversion}(1), $\Lambda_t=it\Lambda_{1/t}$, so $w\notin\Lambda_{1/t}$ if and only if $itw\notin\Lambda_t$. Thus $\mathcal A$ is defined and holomorphic on $\mathbb C\backslash\Lambda_{1/t}$ by Definition-Proposition~\ref{defprop:kernel}(1), and $A_{t,a}(z)dz=\mathcal A(w)dw$ since $dz=itdw$. For $y\in\mathbb R$,
$$it\big(\tfrac12+iy\big)=-ty+\tfrac{it}2,\qquad \Ima\big(-ty+\tfrac{it}2\big)=\tfrac t2\notin t\mathbb Z=\{\Ima\omega:\omega\in\Lambda_t\}$$
by Lemma~\ref{lem:lattice-real}(1), so $-ty+\frac{it}2\notin\Lambda_t$ and $\frac12+iy\notin\Lambda_{1/t}$.

By Definition-Proposition~\ref{defprop:period} and the substitution $x=-ty$, under which $x=\mp\frac12$ corresponds to $y=\pm\frac1{2t}$,
$$\operatorname{Re}P(t,a)=\operatorname{Re}\int_{-1/2}^{1/2}A_{t,a}\big(x+\tfrac{it}2\big)dx=\operatorname{Re}\Big(t\int_{-1/(2t)}^{1/(2t)}A_{t,a}\big(-ty+\tfrac{it}2\big)dy\Big).$$
Since
$$\mathcal A\big(\tfrac12+iy\big)i=it\cdot iA_{t,a}\big(-ty+\tfrac{it}2\big)=-tA_{t,a}\big(-ty+\tfrac{it}2\big),$$
the right side equals
$$-\operatorname{Re}\int_{-1/(2t)}^{1/(2t)}\mathcal A\big(\tfrac12+iy\big)idy.$$
The lemma follows.
\end{proof}

\begin{defprop}\label{defprop:product}
Let $t>0$ and $0<a<1$, let $q$, $Q$, $\varrho$, $\beta$, and $\kappa$ be as in Definition-Proposition~\ref{defprop:dual}, and let $\mathcal A$ be as in Definition-Lemma~\ref{deflem:period-dual}. Let
\begin{gather*}
\Pi_0=\prod_{n\geq1}(1-Q^n),\qquad \Pi(x)=\prod_{n\geq1}(1-Q^nx)(1-Q^n/x)\quad(x\in\mathbb C\backslash\{0\}),\\
\text{and}\qquad C_0=\frac{\Pi_0^4}{(1-\varrho)^2\Pi(\varrho)^2},
\end{gather*}
and for $w\in\mathbb C\backslash\Lambda_{1/t}$, with $\xi=e^{i\pi w}$, let
$$\mathcal A_0(w)=\frac{i\pi^2}{t\beta}\frac{\xi^2}{(1-\xi)^2}\exp\Big(\frac{2\kappa\xi}{1-\xi}\Big),$$
and for $x\in\mathbb C\backslash\{0\}$ with $\Pi(x)\neq0$ let
$$\mathcal R(x)=C_0\Big(\frac{(1-\varrho x)\Pi(\varrho x)}{\Pi(x)}\Big)^2\exp\Big(-2\kappa\frac{x\Pi'(x)}{\Pi(x)}\Big).$$
Then the products converge absolutely and locally uniformly, $\Pi$ is holomorphic on $\mathbb C\backslash\{0\}$, $\Pi(1/x)=\Pi(x)$, $\Pi_0>0$, $\Pi(\varrho)>0$, and $C_0>0$. For $w\in\mathbb C\backslash\Lambda_{1/t}$ we have $\xi\neq1$ and $\Pi(\xi)\neq0$, and
$$\mathcal A(w)=\mathcal A_0(w)\mathcal R(\xi).$$
\end{defprop}
\begin{proof}
We let $w_a=-ia/t$, so that $itw_a=a$. By Lemma~\ref{lem:inversion}, $\Lambda_{1/t}=2\mathbb Z+(1+i/t)\mathbb Z$.

\medskip

\noindent\textbf{Step 1.} Since $|Q|=q^2<1$ (Definition-Proposition~\ref{defprop:dual}), $\sum_{n\geq1}|Q^n|<+\infty$, and for any compact subset $K$ of $\mathbb C\backslash\{0\}$ and any $x\in K$,
$$\sum_{n\geq1}\big(|Q^nx|+|Q^n/x|\big)\leq\sup_{x'\in K}\big(|x'|+|x'|^{-1}\big)\sum_{n\geq1}q^{2n}<+\infty.$$
Thus the product defining $\Pi_0$ converges absolutely, and the product defining $\Pi$ converges absolutely and uniformly on $K$. By Weierstrass's theorem, $\Pi$ is holomorphic on $\mathbb C\backslash\{0\}$, and $\Pi(x)=0$ if and only if some factor vanishes, that is,
$$\Pi(x)=0\iff x\in\{Q^n,Q^{-n}:n\geq1\}.$$
The substitution $x\rightarrow1/x$ exchanges $1-Q^nx$ and $1-Q^n/x$, so $\Pi(1/x)=\Pi(x)$. The factors $1-Q^n$ of $\Pi_0$ are real and in $[1-q^{2n},1+q^{2n}]\subset(0,2)$, so $\Pi_0>0$. Since $q^2<\varrho<1$ (Definition-Proposition~\ref{defprop:dual}), the factors of $\Pi(\varrho)$ are real, $|Q^n\varrho|<1$, and $|Q^n/\varrho|=q^{2n}/\varrho<q^{2n-2}\leq1$. Thus all of them are positive, $\Pi(\varrho)>0$, and $C_0>0$.

By Lemma~\ref{lem:dual-exp}, $\xi\notin\{Q^n:n\in\mathbb Z\}$ for $w\in\mathbb C\backslash\Lambda_{1/t}$. In particular, $\xi\neq1$ and $\Pi(\xi)\neq0$. Moreover $w_a\notin\Lambda_{1/t}$ and $e^{i\pi w_a}=1/\varrho$ (Lemma~\ref{lem:dual-exp}).

\medskip

\noindent\textbf{Step 2.} For $w'\in\mathbb C$ and $\xi'=e^{i\pi w'}$ we have $2\cos(\pi w')=\xi'+1/\xi'$, so
$$(1-Q^n\xi')(1-Q^n/\xi')=1-2Q^n\cos(\pi w')+Q^{2n}.$$
Thus, with the half-periods $1$ and $\frac12(1+i/t)$ of $\Lambda_{1/t}$, whose nome has square $e^{i\pi(1+i/t)}=Q$ (Lemma~\ref{lem:dual-exp}), and with $\zeta_{1/t}(1)=\eta(1/t)$ \cite[23.2.12]{OOL+26}, \cite[23.8.6]{OOL+26} reads
\begin{equation}\label{eq:sigma-dual}
\sigma_{1/t}(w')=\frac2\pi e^{\eta(1/t)w'^2/2}\sin\frac{\pi w'}2\frac{\Pi(e^{i\pi w'})}{\Pi_0^2}\qquad(w'\in\mathbb C).
\end{equation}
For $w'\in\mathbb C\backslash\Lambda_{1/t}$, all factors on the right of \eqref{eq:sigma-dual} are non-zero, since $w'\notin2\mathbb Z$ and $\Pi(e^{i\pi w'})\neq0$ by \textbf{Step 1}. Since $\sigma_{1/t}'/\sigma_{1/t}=\zeta_{1/t}$ (Definition-Proposition~\ref{defprop:lattice}) and $\frac{d}{dw'}\Pi(e^{i\pi w'})=i\pi\xi'\Pi'(\xi')$, the logarithmic derivative of \eqref{eq:sigma-dual} is
\begin{equation}\label{eq:zeta-dual}
\zeta_{1/t}(w')=\eta(1/t)w'+\frac\pi2\cot\frac{\pi w'}2+i\pi\frac{\xi'\Pi'(\xi')}{\Pi(\xi')}\qquad(w'\in\mathbb C\backslash\Lambda_{1/t},\ \xi'=e^{i\pi w'}).
\end{equation}

\medskip

\noindent\textbf{Step 3.} Let $w\in\mathbb C\backslash\Lambda_{1/t}$. By Lemma~\ref{lem:inversion}(2), $\zeta_t(itw)=(it)^{-1}\zeta_{1/t}(w)$, and $\sigma_t(itw')=it\sigma_{1/t}(w')$ for any $w'\in\mathbb C$. We insert the identity for $\zeta_t$ and the identity for $\sigma_t$ with $w'=w$, $w'=w-w_a$, and $w'=w_a$, where $itw-a=it(w-w_a)$ and $itw_a=a$, into the definition of $A_{t,a}$ (Definition-Proposition~\ref{defprop:kernel}):
\begin{align*}
\mathcal A(w)=itA_{t,a}(itw)&=it\exp\Big\{\frac{2(a-1)}{it}\zeta_{1/t}(w)+2\eta(t)itw\Big\}\frac{(it)^2\sigma_{1/t}(w-w_a)^2}{(it)^4\sigma_{1/t}(w)^2\sigma_{1/t}(w_a)^2}\\
&=\frac1{it}e^{\mathfrak l(w)}\mathfrak s(w),
\end{align*}
where
$$\mathfrak l(w)=\frac{2(a-1)}{it}\zeta_{1/t}(w)+2it\eta(t)w\qquad\text{and}\qquad\mathfrak s(w)=\frac{\sigma_{1/t}(w-w_a)^2}{\sigma_{1/t}(w)^2\sigma_{1/t}(w_a)^2};$$
here $\sigma_{1/t}(w)\neq0\neq\sigma_{1/t}(w_a)$ since $w,w_a\notin\Lambda_{1/t}$ (Definition-Proposition~\ref{defprop:lattice}).

\medskip

\noindent\textbf{Step 4.} We insert \eqref{eq:sigma-dual} with $w'=w-w_a$, $w'=w$, and $w'=w_a$ into $\mathfrak s(w)$, where
$$e^{i\pi(w-w_a)}=\varrho\xi,\qquad e^{i\pi w}=\xi,\qquad e^{i\pi w_a}=1/\varrho,\qquad\text{and}\qquad\Pi(1/\varrho)=\Pi(\varrho)$$
by \textbf{Step 1}. The Gaussian factors contribute $e^{\eta(1/t)[(w-w_a)^2-w^2-w_a^2]}=e^{-2\eta(1/t)ww_a}$, the products contribute $\Pi(\varrho\xi)^2/(\Pi(\xi)^2\Pi(\varrho)^2)$, and the constant factors contribute
$$\frac{(2/\pi)^2\Pi_0^{-4}}{(2/\pi)^4\Pi_0^{-8}}=\frac{\pi^2}4\Pi_0^4.$$
By \eqref{eq:sin-xi}, whose two sides also vanish for $w'\in2\mathbb Z$, and $(1-1/\varrho)^2/(4/\varrho)=(1-\varrho)^2/(4\varrho)$, the sine factors contribute
$$\frac{\sin^2\frac{\pi(w-w_a)}2}{\sin^2\frac{\pi w}2\sin^2\frac{\pi w_a}2}=\frac{-\frac{(1-\varrho\xi)^2}{4\varrho\xi}}{\frac{(1-\xi)^2}{4\xi}\cdot\frac{(1-\varrho)^2}{4\varrho}}=-\frac{4(1-\varrho\xi)^2}{(1-\xi)^2(1-\varrho)^2}.$$
Thus
\begin{align*}
\mathfrak s(w)&=-\pi^2e^{-2\eta(1/t)ww_a}\frac{\Pi_0^4}{(1-\varrho)^2\Pi(\varrho)^2}\frac{(1-\varrho\xi)^2\Pi(\varrho\xi)^2}{(1-\xi)^2\Pi(\xi)^2}\\
&=-\pi^2e^{-2\eta(1/t)ww_a}\frac{C_0}{(1-\xi)^2}\Big(\frac{(1-\varrho\xi)\Pi(\varrho\xi)}{\Pi(\xi)}\Big)^2.
\end{align*}

\medskip

\noindent\textbf{Step 5.} Since $\frac{2(a-1)}{it}=\frac{2i(1-a)}t$ and $-2\eta(1/t)ww_a=\frac{2ia}t\eta(1/t)w$, \eqref{eq:zeta-dual} with $w'=w$ implies
$$\mathfrak l(w)-2\eta(1/t)ww_a=\frac{2i(1-a)}t\Big(\eta(1/t)w+\frac\pi2\cot\frac{\pi w}2+i\pi\frac{\xi\Pi'(\xi)}{\Pi(\xi)}\Big)+2it\eta(t)w+\frac{2ia}t\eta(1/t)w.$$
The terms linear in $w$ add up to $2iw\big(\eta(1/t)/t+t\eta(t)\big)=2\pi iw$ by Lemma~\ref{lem:inversion}(3), and $e^{2\pi iw}=\xi^2$. Since $\cot\frac{\pi w'}2=i\frac{\xi'+1}{\xi'-1}$ for $\xi'=e^{i\pi w'}\neq1$, $\xi\neq1$, and $\kappa=\pi(1-a)/t$ (Definition-Proposition~\ref{defprop:dual}),
\begin{gather*}
\frac{2i(1-a)}t\cdot\frac\pi2\cot\frac{\pi w}2=i\kappa\cdot i\frac{\xi+1}{\xi-1}=\kappa\frac{1+\xi}{1-\xi}=\kappa+\frac{2\kappa\xi}{1-\xi},\\
\frac{2i(1-a)}t\cdot i\pi\frac{\xi\Pi'(\xi)}{\Pi(\xi)}=-2\kappa\frac{\xi\Pi'(\xi)}{\Pi(\xi)}.
\end{gather*}
Hence
$$e^{\mathfrak l(w)}e^{-2\eta(1/t)ww_a}=\xi^2e^{\kappa}\exp\Big(\frac{2\kappa\xi}{1-\xi}\Big)\exp\Big(-2\kappa\frac{\xi\Pi'(\xi)}{\Pi(\xi)}\Big).$$
By \textbf{Steps 3 and 4},
\begin{align*}
\mathcal A(w)=\frac1{it}e^{\mathfrak l(w)}\mathfrak s(w)&=\frac{-\pi^2e^{\kappa}}{it}\cdot\frac{\xi^2}{(1-\xi)^2}\exp\Big(\frac{2\kappa\xi}{1-\xi}\Big)\cdot C_0\Big(\frac{(1-\varrho\xi)\Pi(\varrho\xi)}{\Pi(\xi)}\Big)^2\exp\Big(-2\kappa\frac{\xi\Pi'(\xi)}{\Pi(\xi)}\Big)\\
&=\mathcal A_0(w)\mathcal R(\xi),
\end{align*}
since $e^{-\kappa}=\beta$ (Definition-Proposition~\ref{defprop:dual}) implies
$$\frac{-\pi^2e^{\kappa}}{it}=\frac{i\pi^2e^{\kappa}}t=\frac{i\pi^2}{t\beta}.$$
\end{proof}

\begin{setup}\label{setup:small}
Let $t$, $a$, $q$, $Q$, $\varrho$, $\beta$, $\kappa_0$, $\kappa$, $\epsilon$, $\Pi_0$, $\Pi$, $C_0$, $\mathcal A$, $\mathcal A_0$, $\mathcal R$, $\Pi^\circ$, $\mathcal U$, $\mathcal V$, and $B$ be as follows.
\begin{enumerate}
\item A number $t$ with $0<t\leq1/8$, so that $t<T_*$ by Lemma~\ref{lem:root-upper}(3), and $a=a(t)$.
\item The numbers $q$, $Q$, $\varrho$, $\beta$, $\kappa_0$, $\kappa$, and $\epsilon$ of Definition-Proposition~\ref{defprop:dual} for this $a$, and $\Pi_0$, $\Pi$, $C_0$, $\mathcal A$, $\mathcal A_0$, and $\mathcal R$ as in Definition-Proposition~\ref{defprop:product}.
\item For $x\in\mathbb C\backslash\{0\}$, the functions
$$\Pi^\circ(x)=\prod_{n\geq1}(1-Q^n\varrho x)\prod_{n\geq2}\Big(1-\frac{Q^n}{\varrho x}\Big)\qquad\text{and}\qquad \mathcal U(x)=(1-\varrho x)\Big(1+\frac\beta x\Big).$$
\item For $x\in\mathbb C\backslash\{0\}$ with $\Pi(x)\neq0$, the function
$$\mathcal V(x)=C_0\Pi^\circ(x)^2\Pi(x)^{-2}\exp\Big(-2\kappa\frac{x\Pi'(x)}{\Pi(x)}\Big).$$
\item For $x>0$, the function $B(x)=\beta/x+\varrho x$.
\end{enumerate}
\end{setup}

\begin{lem}\label{lem:small-factors}
Notation and conditions as in Set-up~\ref{setup:small}, and let $x\in\mathbb C$ with $q\leq|x|\leq1/q$. Then $\Pi(x)\neq0$, $\mathcal R(x)=\mathcal V(x)\mathcal U(x)^2$, and $|\mathcal V(x)-1|\leq40\kappa q$.
\end{lem}
\begin{proof}
By Lemma~\ref{lem:small-parameters} and Lemma~\ref{lem:root-upper}(4),
$$q<10^{-5},\qquad \kappa>\frac{25}2,\qquad \kappa q<10^{-4},\qquad \frac q2<\varrho\leq q,\qquad\text{and}\qquad \beta\leq2q,$$
and $|Q^n|=q^{2n}$ and $\varrho\beta=q^2$ by Definition-Proposition~\ref{defprop:dual}. For complex numbers $c_n$ with $\sum_n|c_n|<+\infty$,
\begin{equation}\label{eq:product-bound}
\Big|\prod_n(1+c_n)-1\Big|\leq\exp\Big(\sum_n|c_n|\Big)-1\leq\Big(\sum_n|c_n|\Big)\exp\Big(\sum_n|c_n|\Big).
\end{equation}

\medskip

\noindent\textbf{Step 1.} For any $x'\in\mathbb C\backslash\{0\}$,
$$\sum_{n\geq1}|Q^n\varrho x'|+\sum_{n\geq2}\Big|\frac{Q^n}{\varrho x'}\Big|\leq\sum_{n\geq1}q^{2n}\Big(\varrho|x'|+\frac1{\varrho|x'|}\Big)<+\infty,$$
so the product defining $\Pi^\circ(x')$ converges absolutely. The factor $n=1$ of the second product in
$$\Pi(\varrho x')=\prod_{n\geq1}(1-Q^n\varrho x')\Big(1-\frac{Q^n}{\varrho x'}\Big)$$
is
$$1-\frac Q{\varrho x'}=1+\frac{q^2}{\varrho x'}=1+\frac\beta{x'},$$
and the other factors form $\Pi^\circ(x')$. Thus
$$\Pi(\varrho x')=\Big(1+\frac\beta{x'}\Big)\Pi^\circ(x')\qquad(x'\in\mathbb C\backslash\{0\}),$$
in particular for $x'=x$.

\medskip

\noindent\textbf{Step 2.} Since $|x|\leq1/q$ and $\varrho\leq q$, $|Q^n\varrho x|\leq q^{2n}$. Since $|x|\geq q$ and $\varrho>q/2$, $|Q^n/(\varrho x)|\leq2q^{2n-2}$ for $n\geq2$. Let
$$\Delta^\circ=\sum_{n\geq1}|Q^n\varrho x|+\sum_{n\geq2}\Big|\frac{Q^n}{\varrho x}\Big|.$$
Then
$$\Delta^\circ\leq\frac{q^2}{1-q^2}+\frac{2q^2}{1-q^2}=\frac{3q^2}{1-q^2}\leq3.0001q^2,$$
and by \eqref{eq:product-bound},
$$|\Pi^\circ(x)-1|\leq\Delta^\circ e^{\Delta^\circ}\leq3.001q^2\leq5q^2.$$

\medskip

\noindent\textbf{Step 3.} Since $q\leq|x|\leq1/q$,
$$|Q^nx|\leq q^{2n-1}\qquad\text{and}\qquad|Q^n/x|\leq q^{2n-1}\qquad(n\geq1).$$
Thus
$$\Delta=\sum_{n\geq1}\big(|Q^nx|+|Q^n/x|\big)\leq\frac{2q}{1-q^2}\leq2.0001q,$$
and by \eqref{eq:product-bound},
$$|\Pi(x)-1|\leq\Delta e^{\Delta}\leq2.0002q\leq4q.$$
In particular $|\Pi(x)|\geq1-2.0002q>0$, so $\Pi(x)\neq0$, and $\mathcal R(x)$ and $\mathcal V(x)$ are defined. By \textbf{Step 1},
$$\mathcal R(x)=C_0(1-\varrho x)^2\Big(1+\frac\beta x\Big)^2\Pi^\circ(x)^2\Pi(x)^{-2}\exp\Big(-2\kappa\frac{x\Pi'(x)}{\Pi(x)}\Big)=\mathcal V(x)\mathcal U(x)^2.$$

\medskip

\noindent\textbf{Step 4.} By \textbf{Step 3},
$$|\Pi(x)^{-1}-1|=\frac{|1-\Pi(x)|}{|\Pi(x)|}\leq\frac{2.0002q}{1-2.0002q}\leq2.0003q,$$
so
$$|\Pi(x)^{-2}-1|=|\Pi(x)^{-1}-1||\Pi(x)^{-1}+1|\leq2.0003q(2+2.0003q)\leq4.001q\leq12q.$$

\medskip

\noindent\textbf{Step 5.} Since the product $\Pi$ converges absolutely and locally uniformly (Definition-Proposition~\ref{defprop:product}) and $\Pi(x)\neq0$ (\textbf{Step 3}), the logarithmic derivative of $\Pi$ at $x$ is the sum of the logarithmic derivatives of the factors $1-Q^nx$ and $1-Q^n/x$, so
$$\frac{x\Pi'(x)}{\Pi(x)}=\sum_{n\geq1}\Big(-\frac{Q^nx}{1-Q^nx}+\frac{Q^n/x}{1-Q^n/x}\Big).$$
Any $c\in\{Q^nx,Q^n/x:n\geq1\}$ satisfies $|c|\leq q$ by \textbf{Step 3}, so $|c/(1-c)|\leq|c|/(1-q)$, and
$$\Big|\frac{x\Pi'(x)}{\Pi(x)}\Big|\leq\frac{\Delta}{1-q}\leq2.0002q\leq4q.$$

\medskip

\noindent\textbf{Step 6.} By Definition-Proposition~\ref{defprop:product}, $C_0>0$, and $C_0=\Pi_0^4(1-\varrho)^{-2}\Pi(\varrho)^{-2}$. We bound the three factors.
\begin{enumerate}
\item The factors of $\Pi_0$ are $1-Q^n$ with $|Q^n|=q^{2n}$, so by \eqref{eq:product-bound},
$$|\Pi_0-1|\leq\frac{q^2}{1-q^2}e^{q^2/(1-q^2)}\leq1.0001q^2.$$
Since $\Pi_0$ is real, $\Pi_0\in[1-1.0001q^2,1+1.0001q^2]$. Since $(1-y)^4\geq1-4y$ and $(1+y)^4\leq e^{4y}\leq1+4.0001y$ for $0\leq y\leq10^{-9}$,
$$\Pi_0^4\in[1-4.001q^2,1+4.001q^2].$$
\item Since $\varrho\leq q$,
$$1\leq(1-\varrho)^{-2}=1+\frac{2\varrho-\varrho^2}{(1-\varrho)^2}\leq1+\frac{2\varrho}{(1-\varrho)^2}\leq1+2.0001q.$$
\item By \textbf{Step 1} with $x'=1$, $\Pi(\varrho)=(1+\beta)\Pi^\circ(1)$. Since $q\leq1\leq1/q$, the argument of \textbf{Step 2} with $x=1$ shows that $\Pi^\circ(1)$, which is real, satisfies $|\Pi^\circ(1)-1|\leq3.001q^2$. Thus $\Pi^\circ(1)^{-2}\in[1-6.002q^2,1+6.01q^2]$. Since $\beta\leq2q$, $(1+\beta)^{-2}\in[1-2\beta,1]\subset[1-4q,1]$.
\end{enumerate}
Since $q<10^{-5}$,
\begin{gather*}
C_0\leq(1+4.001q^2)(1+2.0001q)(1+6.01q^2)\leq1+2.0003q,\\
C_0\geq(1-4.001q^2)(1-4q)(1-6.002q^2)\geq1-4.001q.
\end{gather*}
Hence $|C_0-1|\leq4.001q\leq20q$.

\medskip

\noindent\textbf{Step 7.} Let $\varpi=-2\kappa x\Pi'(x)/\Pi(x)$. By \textbf{Step 5} and $\kappa q<10^{-4}$, $|\varpi|\leq8\kappa q\leq8\cdot10^{-4}$. Since $|e^{\varpi}-1|\leq e^{|\varpi|}-1\leq|\varpi|e^{|\varpi|}$,
$$|e^{\varpi}-1|\leq8.007\kappa q.$$
By \textbf{Step 2},
$$|\Pi^\circ(x)^2-1|=|\Pi^\circ(x)-1||\Pi^\circ(x)+1|\leq5q^2(2+5q^2)\leq10.1q^2.$$
By \textbf{Steps 6 and 4} and the bounds on $|e^{\varpi}-1|$ and $|\Pi^\circ(x)^2-1|$ above, the four factors $C_0$, $\Pi^\circ(x)^2$, $\Pi(x)^{-2}$, and $e^{\varpi}$ of $\mathcal V(x)$ satisfy
$$|C_0-1|\leq20q,\qquad|\Pi^\circ(x)^2-1|\leq10.1q^2,\qquad|\Pi(x)^{-2}-1|\leq12q,\quad\text{and}\quad|e^{\varpi}-1|\leq8.007\kappa q,$$
so by \eqref{eq:product-bound},
$$|\mathcal V(x)-1|\leq\Delta_{\mathcal V}e^{\Delta_{\mathcal V}},\qquad \Delta_{\mathcal V}=20q+10.1q^2+12q+8.007\kappa q\leq32.001q+8.007\kappa q.$$
Since $\kappa>12.5$, $q<\kappa q/12.5$, so $32.001q<2.561\kappa q$ and $\Delta_{\mathcal V}\leq10.568\kappa q\leq1.06\cdot10^{-3}$. Therefore
$$|\mathcal V(x)-1|\leq10.568\cdot1.0011\kappa q\leq10.58\kappa q\leq40\kappa q.$$
The lemma follows.
\end{proof}

\begin{lem}\label{lem:relative-error}
Notation and conditions as in Set-up~\ref{setup:small}, and let $x$ be a real number with $q\leq x\leq1/q$. Then
$$\mathcal U(ix)=1-q^2-iB(x)\qquad\text{and}\qquad |\mathcal R(ix)-1|\leq100\kappa q+4B(x)+3B(x)^2.$$
\end{lem}
\begin{proof}
Let $b=B(x)$, so $b>0$. Since $\varrho\beta=q^2$ (Definition-Proposition~\ref{defprop:dual}),
$$\mathcal U(ix)=(1-i\varrho x)\Big(1+\frac\beta{ix}\Big)=(1-i\varrho x)\Big(1-i\frac\beta x\Big)=1-\varrho\beta-i\Big(\frac\beta x+\varrho x\Big)=1-q^2-ib.$$
Thus $|\mathcal U(ix)^2|=(1-q^2)^2+b^2\leq1+b^2$, and
$$\mathcal U(ix)^2-1=\big(-2q^2+q^4-b^2\big)-2i(1-q^2)b.$$
The real part has modulus $2q^2-q^4+b^2\leq2q^2+b^2$ and the imaginary part has modulus $\leq2b$, so
$$|\mathcal U(ix)^2-1|\leq2q^2+2b+b^2.$$
Since $|ix|=x\in[q,1/q]$, Lemma~\ref{lem:small-factors} implies $\mathcal R(ix)=\mathcal V(ix)\mathcal U(ix)^2$ and $|\mathcal V(ix)-1|\leq40\kappa q$. Thus
$$\mathcal R(ix)-1=(\mathcal V(ix)-1)\mathcal U(ix)^2+(\mathcal U(ix)^2-1)\qquad\text{and}\qquad|\mathcal R(ix)-1|\leq40\kappa q(1+b^2)+2q^2+2b+b^2.$$
By Lemma~\ref{lem:small-parameters}, $\kappa q<10^{-4}$, so $40\kappa qb^2\leq b^2$. Since $q<1<\kappa$, $2q^2<2\kappa q$. Therefore
$$|\mathcal R(ix)-1|\leq42\kappa q+2b+2b^2\leq100\kappa q+4B(x)+3B(x)^2.$$
\end{proof}

\subsection{Approximation of \texorpdfstring{$\mathcal H$}{H} by \texorpdfstring{$\mathcal H_0$}{H0}}\label{subsec:comparison}

\begin{defprop}\label{defprop:chord}
Let $t>0$ and $0<a<1$, with the notation of Definition-Propositions~\ref{defprop:dual} and~\ref{defprop:product}. The function $y\rightarrow\mathcal A_0(\tfrac12+iy)$ is continuous on $\mathbb R$. Let
$$\mathcal H_0=-\operatorname{Re}\int_{-1/(2t)}^{1/(2t)}\mathcal A_0\big(\tfrac12+iy\big)idy,$$
which depends on $t$ and $a$, and which is written $\mathcal H_0(t)$ for $0<t<T_*$ and $a=a(t)$. Then
$$\mathcal H_0=\frac{\pi}{2t}\int_{-\tanh\kappa_0}^{\tanh\kappa_0}e^{-\kappa u}\frac{(\tanh^2\kappa_0-u^2)\cos(\kappa\operatorname{sech}\kappa_0)+2\operatorname{sech}\kappa_0\sin(\kappa\operatorname{sech}\kappa_0)}{\operatorname{sech}^2\kappa_0+(u-1)^2}du.$$
\end{defprop}

\begin{proof}
Since $q=e^{-\kappa_0}$,
$$\operatorname{sech}\kappa_0=\frac{2q}{1+q^2}\in(0,1),\qquad\tanh\kappa_0=\frac{1-q^2}{1+q^2}\in(0,1),\qquad\text{and}\qquad\operatorname{sech}^2\kappa_0+\tanh^2\kappa_0=1.$$

\medskip

\noindent\textbf{Step 1.} Let $y\in\mathbb R$ and $x=e^{-\pi y}$. Then $e^{i\pi(1/2+iy)}=ix\neq1$. By Definition-Lemma~\ref{deflem:period-dual}, $\frac12+iy\notin\Lambda_{1/t}$. Thus $\mathcal A_0(\tfrac12+iy)$ is defined, and by the formula for $\mathcal A_0$ in Definition-Proposition~\ref{defprop:product} with $\xi=ix\neq1$, the function $y\rightarrow\mathcal A_0(\tfrac12+iy)$ is continuous on $\mathbb R$.

For $w\in\mathbb C\backslash2\mathbb Z$ we have $e^{i\pi w}\neq1$. For such $w$ let
$$\mu(w)=\cot\frac{\pi w}2=i\frac{e^{i\pi w}+1}{e^{i\pi w}-1}.$$
Then $\mu$ is holomorphic on $\mathbb C\backslash2\mathbb Z$, $\mu(w)\neq i$ since $e^{i\pi w}+1\neq e^{i\pi w}-1$, and
$$e^{i\pi w}=\frac{\mu(w)+i}{\mu(w)-i}.$$
Multiplying the numerator and the denominator of $i(ix+1)/(ix-1)$ by $-ix-1$, we obtain
$$\mu\big(\tfrac12+iy\big)=\frac{2x+i(x^2-1)}{1+x^2}\qquad\text{and}\qquad\big|\mu\big(\tfrac12+iy\big)\big|^2=\frac{4x^2+(x^2-1)^2}{(1+x^2)^2}=1.$$
Assume that $|y|\leq\frac1{2t}$. Since $q=e^{-\pi/(2t)}$, we have $x\in[q,1/q]$. The function $x\rightarrow2x/(1+x^2)$ is invariant under $x\rightarrow1/x$ and increasing on $(0,1]$, so
$$\operatorname{Re}\mu\big(\tfrac12+iy\big)=\frac{2x}{1+x^2}\geq\frac{2q}{1+q^2}=\operatorname{sech}\kappa_0.$$
For $y=-\frac1{2t}$ and $y=\frac1{2t}$ we have $x=1/q$ and $x=q$ respectively. Hence
$$\mu\Big(\frac12-\frac i{2t}\Big)=\operatorname{sech}\kappa_0+i\tanh\kappa_0\qquad\text{and}\qquad\mu\Big(\frac12+\frac i{2t}\Big)=\operatorname{sech}\kappa_0-i\tanh\kappa_0.$$

\medskip

\noindent\textbf{Step 2.} For $v\in\mathbb C\backslash\{i\}$ let
$$\vartheta(v)=\frac{i\pi}{2t}\frac{v+i}{v-i}e^{i\kappa v}.$$
We show that $\mathcal A_0(w)=\vartheta(\mu(w))\mu'(w)$ for any $w\in\mathbb C\backslash\Lambda_{1/t}$. Since $2\mathbb Z\subset\Lambda_{1/t}$, the function $\mu$ is holomorphic on $\mathbb C\backslash\Lambda_{1/t}$. Let $\xi=e^{i\pi w}$ and $v=\mu(w)$. Since $\xi=(v+i)/(v-i)$,
$$\xi-1=\frac{2i}{v-i},\qquad\frac{\xi}{1-\xi}=\frac{iv-1}2,\qquad\text{and}\qquad\frac{\xi}{(1-\xi)^2}=-\frac{v^2+1}4.$$
Since $e^{-\kappa}=\beta$ (Definition-Proposition~\ref{defprop:dual}), we have $$\exp\big(2\kappa\xi/(1-\xi)\big)=e^{i\kappa v-\kappa}=\beta e^{i\kappa v}.$$ Since $d\xi/dw=i\pi\xi$, the chain rule implies
$$\mu'(w)=i\pi\xi\cdot\frac{-2i}{(\xi-1)^2}=\frac{2\pi\xi}{(\xi-1)^2}=-\frac\pi2\xi(v-i)^2.$$
Therefore
\begin{align*}
\mathcal A_0(w)&=\frac{i\pi^2}{t\beta}\xi\cdot\frac{\xi}{(1-\xi)^2}\cdot\beta e^{i\kappa v}=-\frac{i\pi^2}{4t}\xi(v+i)(v-i)e^{i\kappa v}\\
&=\frac{i\pi}{2t}\frac{v+i}{v-i}e^{i\kappa v}\cdot\Big(-\frac\pi2\xi(v-i)^2\Big)=\vartheta(v)\mu'(w).
\end{align*}
For $y\in\mathbb R$ we have $\frac12+iy\notin\Lambda_{1/t}$ by \textbf{Step 1}, and $\frac{d}{dy}\mu(\tfrac12+iy)=i\mu'(\tfrac12+iy)$. Hence
$$\int_{-1/(2t)}^{1/(2t)}\mathcal A_0\big(\tfrac12+iy\big)idy=\int_{-1/(2t)}^{1/(2t)}\vartheta\big(\mu(\tfrac12+iy)\big)\frac{d}{dy}\mu\big(\tfrac12+iy\big)dy.$$

\medskip

\noindent\textbf{Step 3.} Let
$$\Delta=\{v\in\mathbb C:|v-\cosh\kappa_0|<\cosh\kappa_0\}.$$
Since $|i-\cosh\kappa_0|^2=1+\cosh^2\kappa_0$, we have $i\notin\Delta$. Thus $\vartheta$ is holomorphic on the convex open set $\Delta$, and by the Cauchy theorem there exists a holomorphic function $\Theta$ on $\Delta$ with $\Theta'=\vartheta$. If $v\in\mathbb C$ satisfies $|v|\leq1$ and $\operatorname{Re}v\geq\operatorname{sech}\kappa_0$, then $v\in\Delta$, since
$$|v-\cosh\kappa_0|^2=|v|^2-2\cosh\kappa_0\operatorname{Re}v+\cosh^2\kappa_0\leq1-2+\cosh^2\kappa_0<\cosh^2\kappa_0.$$
By \textbf{Step 1}, $\mu(\tfrac12+iy)\in\Delta$ for any $y\in[-\frac1{2t},\frac1{2t}]$. For any $u\in[-\tanh\kappa_0,\tanh\kappa_0]$ we have
$$|\operatorname{sech}\kappa_0+iu|^2\leq\operatorname{sech}^2\kappa_0+\tanh^2\kappa_0=1,$$
so $\operatorname{sech}\kappa_0+iu\in\Delta$, and $$\frac{d}{du}\Theta(\operatorname{sech}\kappa_0+iu)=i\vartheta(\operatorname{sech}\kappa_0+iu).$$ By \textbf{Steps 1 and 2},
\begin{align*}
\int_{-1/(2t)}^{1/(2t)}\mathcal A_0\big(\tfrac12+iy\big)idy&=\Theta(\operatorname{sech}\kappa_0-i\tanh\kappa_0)-\Theta(\operatorname{sech}\kappa_0+i\tanh\kappa_0)\\
&=-i\int_{-\tanh\kappa_0}^{\tanh\kappa_0}\vartheta(\operatorname{sech}\kappa_0+iu)du.
\end{align*}

\medskip

\noindent\textbf{Step 4.} Let $u\in\mathbb R$ and $v=\operatorname{sech}\kappa_0+iu$. Multiplying the numerator and the denominator of
$$\frac{v+i}{v-i}=\frac{\operatorname{sech}\kappa_0+i(1+u)}{\operatorname{sech}\kappa_0-i(1-u)}$$
by $\operatorname{sech}\kappa_0+i(1-u)$, and using $\operatorname{sech}^2\kappa_0-1=-\tanh^2\kappa_0$, we obtain
$$\frac{v+i}{v-i}=\frac{\operatorname{sech}^2\kappa_0-(1-u^2)+2i\operatorname{sech}\kappa_0}{\operatorname{sech}^2\kappa_0+(1-u)^2}=\frac{u^2-\tanh^2\kappa_0+2i\operatorname{sech}\kappa_0}{\operatorname{sech}^2\kappa_0+(u-1)^2},$$
where $$\operatorname{sech}^2\kappa_0+(u-1)^2\geq\operatorname{sech}^2\kappa_0>0.$$ Since $$e^{i\kappa v}=e^{-\kappa u}e^{i\kappa\operatorname{sech}\kappa_0}$$ and
$$\operatorname{Re}\Big[e^{i\kappa\operatorname{sech}\kappa_0}\big(u^2-\tanh^2\kappa_0+2i\operatorname{sech}\kappa_0\big)\Big]=(u^2-\tanh^2\kappa_0)\cos(\kappa\operatorname{sech}\kappa_0)-2\operatorname{sech}\kappa_0\sin(\kappa\operatorname{sech}\kappa_0),$$
we have
\begin{equation}\label{eq:chord-real}
\operatorname{Re}\big(-i\vartheta(v)\big)=\frac{\pi}{2t}e^{-\kappa u}\frac{(u^2-\tanh^2\kappa_0)\cos(\kappa\operatorname{sech}\kappa_0)-2\operatorname{sech}\kappa_0\sin(\kappa\operatorname{sech}\kappa_0)}{\operatorname{sech}^2\kappa_0+(u-1)^2}.
\end{equation}
By \textbf{Step 3},
$$\mathcal H_0=-\int_{-\tanh\kappa_0}^{\tanh\kappa_0}\operatorname{Re}\big(-i\vartheta(\operatorname{sech}\kappa_0+iu)\big)du,$$
and by \eqref{eq:chord-real} the formula for $\mathcal H_0$ follows.
\end{proof}

\begin{lem}\label{lem:comparison-lower}
Notation and conditions as in Set-up~\ref{setup:small}, and let $\mathcal H_0(t)$ be as in Definition-Proposition~\ref{defprop:chord}. Then
$$\mathcal H_0(t)>70\frac\pi t.$$
\end{lem}

\begin{proof}
By Lemma~\ref{lem:small-parameters},
$$q<10^{-5},\qquad\kappa>\frac{25}2,\qquad\text{and}\qquad\kappa q<10^{-4}.$$
Since $q=e^{-\kappa_0}$,
$$\operatorname{sech}\kappa_0=\frac{2q}{1+q^2}\leq2q\qquad\text{and}\qquad1-\tanh\kappa_0=\frac{2q^2}{1+q^2}\leq2q^2.$$
For $u\in[-\tanh\kappa_0,\tanh\kappa_0]$ let
$$\psi(u)=e^{-\kappa u}\frac{(\tanh^2\kappa_0-u^2)\cos(\kappa\operatorname{sech}\kappa_0)+2\operatorname{sech}\kappa_0\sin(\kappa\operatorname{sech}\kappa_0)}{\operatorname{sech}^2\kappa_0+(u-1)^2},$$
so that, by Definition-Proposition~\ref{defprop:chord}, $$\mathcal H_0(t)=\frac{\pi}{2t}\int_{-\tanh\kappa_0}^{\tanh\kappa_0}\psi(u)du.$$

\medskip

\noindent\textbf{Step 1.} Since $$0<\kappa\operatorname{sech}\kappa_0\leq2\kappa q<2\cdot10^{-4},$$ we have $\sin(\kappa\operatorname{sech}\kappa_0)>0$ and
$$\cos(\kappa\operatorname{sech}\kappa_0)\geq1-\frac{(\kappa\operatorname{sech}\kappa_0)^2}2>\frac9{10}.$$
For any $u\in[-\tanh\kappa_0,\tanh\kappa_0]$, we have $$e^{-\kappa u}>0,\quad\tanh^2\kappa_0-u^2\geq0,\quad2\operatorname{sech}\kappa_0\sin(\kappa\operatorname{sech}\kappa_0)>0,\quad\text{and}\quad\operatorname{sech}^2\kappa_0+(u-1)^2>0.$$ Thus $\psi(u)>0$.

\medskip

\noindent\textbf{Step 2.} Let $u_-=-1+\frac1{2\kappa}$ and $u_+=-1+\frac2\kappa$. Since $4\kappa q^2=4(\kappa q)q<4\cdot10^{-9}<1$, we have $1-\tanh\kappa_0\leq2q^2<\frac1{2\kappa}$, that is, $-\tanh\kappa_0<u_-$. Since $\kappa>\frac{25}2$,
$$u_+<-1+0.16<0<\tanh\kappa_0.$$
Thus
$$[u_-,u_+]\subset[-\tanh\kappa_0,\tanh\kappa_0].$$
Let $u\in[u_-,u_+]$ and $u_1=u+1$, so that $\frac1{2\kappa}\leq u_1\leq\frac2\kappa<0.16$.
\begin{enumerate}
\item Since $2\kappa u_1\geq1$, we have $2q^2\leq4\kappa q^2u_1\leq4\cdot10^{-9}u_1$, so
$$\tanh\kappa_0+u=u_1-(1-\tanh\kappa_0)\geq u_1-2q^2\geq(1-4\cdot10^{-9})u_1.$$
Moreover $\tanh\kappa_0-u=1+\tanh\kappa_0-u_1\geq2-2q^2-0.16\geq1.83$. Hence
$$\tanh^2\kappa_0-u^2=(\tanh\kappa_0+u)(\tanh\kappa_0-u)\geq1.83(1-4\cdot10^{-9})u_1\geq\frac32u_1.$$
\item Since $\operatorname{sech}^2\kappa_0\leq4q^2$, $8\kappa q^2<1$, and $4-u_1\geq3.84$, we have
$$u_1(4-u_1)\geq3.84u_1\geq\frac{3.84}{2\kappa}>4q^2\geq\operatorname{sech}^2\kappa_0,$$
so
$$\operatorname{sech}^2\kappa_0+(u-1)^2=\operatorname{sech}^2\kappa_0+(2-u_1)^2=4-u_1(4-u_1)+\operatorname{sech}^2\kappa_0\leq4.$$
\item $e^{-\kappa u}=e^{\kappa}e^{-\kappa u_1}$.
\end{enumerate}
Hence, by \textbf{Step 1} and (1)--(3),
$$\psi(u)\geq e^{-\kappa u}\frac{(\tanh^2\kappa_0-u^2)\cos(\kappa\operatorname{sech}\kappa_0)}{\operatorname{sech}^2\kappa_0+(u-1)^2}\geq e^{\kappa}e^{-\kappa u_1}\cdot\frac{\frac32u_1\cdot\frac9{10}}4=\frac{27}{80}e^{\kappa}u_1e^{-\kappa u_1}.$$

\medskip

\noindent\textbf{Step 3.} Since $\psi>0$ on $[-\tanh\kappa_0,\tanh\kappa_0]$ (\textbf{Step 1}), \textbf{Step 2} and the substitution $u_2=\kappa u_1$ imply
$$\mathcal H_0(t)\geq\frac{\pi}{2t}\int_{u_-}^{u_+}\psi(u)du\geq\frac{\pi}{2t}\cdot\frac{27}{80}e^{\kappa}\int_{1/(2\kappa)}^{2/\kappa}u_1e^{-\kappa u_1}du_1=\frac{\pi}{2t}\cdot\frac{27}{80}\cdot\frac{e^{\kappa}}{\kappa^2}\int_{1/2}^{2}u_2e^{-u_2}du_2.$$
Since $\frac{d}{du_2}\big(-(u_2+1)e^{-u_2}\big)=u_2e^{-u_2}$,
$$\int_{1/2}^{2}u_2e^{-u_2}du_2=\frac32\exp(-1/2)-3\exp(-2).$$
Since $\exp(1)<2.72<2.7225=1.65^2$, we have $\exp(-1/2)>1/1.65>0.606$. Since $\exp(2)>7$, we have $\exp(-2)<1/7<0.1429$. Thus
$$\int_{1/2}^{2}u_2e^{-u_2}du_2>0.909-0.4287>\frac38,$$
and, since $81\cdot16=1296>1280$,
$$\mathcal H_0(t)\geq\frac\pi t\cdot\frac{81}{1280}\cdot\frac{e^{\kappa}}{\kappa^2}\geq\frac\pi t\cdot\frac{e^{\kappa}}{16\kappa^2}.$$

\medskip

\noindent\textbf{Step 4.} The derivative of $r\rightarrow e^r/r^2$ is $e^r(r-2)/r^3>0$ for $r>2$. Since $\kappa>\frac{25}2$ and $e^{25/2}>176473.5$ by \eqref{eq:exp-25-2},
$$\frac{e^{\kappa}}{\kappa^2}>\frac{e^{25/2}}{(25/2)^2}>\frac{176473.5}{156.25}>1129>16\cdot70.$$
By \textbf{Step 3}, $\mathcal H_0(t)>70\pi/t$. The lemma follows.
\end{proof}

\begin{lem}\label{lem:period-error}
Notation and conditions as in Set-up~\ref{setup:small}, and let $\mathcal H_0(t)$ be as in Definition-Proposition~\ref{defprop:chord}. Then
$$|\mathcal H(t)-\mathcal H_0(t)|<69\frac\pi t.$$
\end{lem}

\begin{proof}
By Definition-Proposition~\ref{defprop:dual} and Lemma~\ref{lem:small-parameters},
\begin{gather*}
\beta e^{\kappa}=1,\quad\varrho\beta=q^2,\quad\varrho\leq q\leq\beta\leq2q,\quad q=e^{-\kappa_0},\\
q<10^{-5},\quad\kappa>\frac{25}2,\quad\kappa q<10^{-4},\quad\text{and}\quad\kappa_0<\kappa+1.
\end{gather*}
Hence $\varrho e^{\kappa}=\varrho/\beta\leq1$.

\medskip

\noindent\textbf{Step 1.} For $j\in\{0,1,2\}$ let
$$I_j=\int_{-1/(2t)}^{1/(2t)}\big|\mathcal A_0\big(\tfrac12+iy\big)\big|B(e^{-\pi y})^jdy,$$
where the integrand is continuous by Definition-Proposition~\ref{defprop:chord}. For $x>0$ let
$$\delta(x)=\frac{x}{1+x^2}\exp\Big(\kappa\frac{1-x^2}{1+x^2}\Big).$$
We show that
$$I_j=\frac\pi t\int_q^{1/q}\delta(x)B(x)^jdx,\quad I_0\leq\frac\pi t\Big(\frac{e^{\kappa}}{2\kappa}+\kappa_0\Big),\quad I_1\leq\frac{3\pi}t,\quad\text{and}\quad I_2\leq\frac{2\pi}t.$$

(a) Let $y\in\mathbb R$ and $x=e^{-\pi y}$, so that $\xi=e^{i\pi(1/2+iy)}=ix$. Then
$$\Big|\frac{\xi^2}{(1-\xi)^2}\Big|=\frac{x^2}{1+x^2},\qquad\frac{2\kappa\xi}{1-\xi}=\frac{2\kappa ix(1+ix)}{1+x^2}=\frac{2\kappa(ix-x^2)}{1+x^2},\qquad\text{and}\qquad\Big|\frac{i\pi^2}{t\beta}\Big|=\frac{\pi^2e^{\kappa}}t.$$
By the formula for $\mathcal A_0$ in Definition-Proposition~\ref{defprop:product},
$$\big|\mathcal A_0\big(\tfrac12+iy\big)\big|=\frac{\pi^2}{t}\frac{x^2}{1+x^2}\exp\Big(\kappa-\frac{2\kappa x^2}{1+x^2}\Big)=\frac{\pi^2}{t}x\delta(x).$$
The map $y\rightarrow e^{-\pi y}$ is a decreasing bijection from $[-\frac1{2t},\frac1{2t}]$ onto $[q,1/q]$, and $dy=-dx/(\pi x)$. Hence
$$I_j=\frac\pi t\int_q^{1/q}\delta(x)B(x)^jdx,$$
and it remains to show that
$$\int_q^{1/q}\delta(x)dx\leq\frac{e^{\kappa}}{2\kappa}+\kappa_0,\qquad\int_q^{1/q}\delta(x)B(x)dx\leq3,\qquad\text{and}\qquad\int_q^{1/q}\delta(x)B(x)^2dx\leq2.$$

(b) Since $\frac{1-x^2}{1+x^2}\leq1$ for $x>0$, $\frac{1-x^2}{1+x^2}\leq1-x^2$ for $0<x\leq1$ (equivalent to $(1-x^2)x^2\geq0$), and $\frac{1-x^2}{1+x^2}\leq0$ for $x\geq1$, we have
$$\exp\Big(\kappa\frac{1-x^2}{1+x^2}\Big)\leq\begin{cases}e^{\kappa}&\text{for }x>0,\\ e^{\kappa(1-x^2)}&\text{for }0<x\leq1,\\ 1&\text{for }x\geq1.\end{cases}$$

(c) By (b), $\delta(x)\leq e^{\kappa}xe^{-\kappa x^2}$ for $0<x\leq1$ and $\delta(x)\leq\frac{x}{1+x^2}$ for $x\geq1$. Since
\begin{gather*}
\int_0^1xe^{-\kappa x^2}dx=\frac{1-e^{-\kappa}}{2\kappa}\leq\frac1{2\kappa},\\
\int_1^{1/q}\frac{x}{1+x^2}dx=\frac12\log\frac{1+q^{-2}}2=\kappa_0+\frac12\log\frac{1+q^2}2<\kappa_0,
\end{gather*}
we have
$$\int_q^{1/q}\delta(x)dx\leq\frac{e^{\kappa}}{2\kappa}+\kappa_0.$$

(d) Recall $B(x)=\beta/x+\varrho x$. By (b) and $\beta e^{\kappa}=1$, $\delta(x)\beta/x\leq\beta e^{\kappa}/(1+x^2)=1/(1+x^2)$ for $x>0$. By (b) and $\varrho e^{\kappa}\leq1$, $\delta(x)\varrho x\leq x^2/(1+x^2)$ for $0<x\leq1$, and $\delta(x)\varrho x\leq\varrho x^2/(1+x^2)\leq\varrho$ for $x\geq1$. Since $\varrho\leq q$,
$$\int_q^{1/q}\delta(x)B(x)dx\leq\int_0^{\infty}\frac{dx}{1+x^2}+\int_0^1\frac{x^2}{1+x^2}dx+\varrho\Big(\frac1q-1\Big)\leq\frac\pi2+\Big(1-\frac\pi4\Big)+1=2+\frac\pi4<3.$$

(e) Since $\varrho\beta=q^2$, we have $B(x)^2=\beta^2/x^2+2q^2+\varrho^2x^2$. We bound the three terms.
\begin{enumerate}
\item By (b) and $\beta^2e^{\kappa}=\beta$, $\delta(x)\beta^2/x^2\leq\beta/(x(1+x^2))$ for $x>0$. Since
$$\int_q^{\infty}\frac{dx}{x(1+x^2)}=\Big[\log x-\frac12\log(1+x^2)\Big]_q^{\infty}=\frac12\log\frac{1+q^2}{q^2}=\kappa_0+\frac12\log(1+q^2)\leq\kappa_0+1,$$
$\beta\leq2q$, and $\kappa_0<\kappa+1$, we have
$$\int_q^{1/q}\delta(x)\frac{\beta^2}{x^2}dx\leq2q(\kappa+2)=2\kappa q+4q<2\cdot10^{-4}+4\cdot10^{-5}<10^{-3}.$$
\item Since $q^2e^{\kappa}=q^2/\beta\leq q$ and $\kappa_0<\kappa+1$, (c) implies
$$2q^2\int_q^{1/q}\delta(x)dx\leq\frac{q^2e^{\kappa}}{\kappa}+2q^2\kappa_0\leq\frac q\kappa+2q\cdot(\kappa q+q)<10^{-6}+2\cdot10^{-5}\cdot1.1\cdot10^{-4}<10^{-5}.$$
\item By (b) and $\varrho^2e^{\kappa}=\varrho\cdot\varrho/\beta\leq\varrho$,
$$\delta(x)\varrho^2x^2\leq\varrho x^3\quad(0<x\leq1)\qquad\text{and}\qquad\delta(x)\varrho^2x^2\leq\frac{\varrho^2x^3}{1+x^2}\leq\varrho^2x\quad(x\geq1).$$
Since $\varrho\leq q$,
$$\int_q^{1/q}\delta(x)\varrho^2x^2dx\leq\varrho\int_0^1x^3dx+\varrho^2\int_1^{1/q}xdx\leq\frac\varrho4+\frac{\varrho^2}{2q^2}<10^{-5}+\frac12.$$
\end{enumerate}
Thus
$$\int_q^{1/q}\delta(x)B(x)^2dx<10^{-3}+10^{-5}+10^{-5}+\frac12<2.$$

\medskip

\noindent\textbf{Step 2.} Since $t<T_*$ and $a=a(t)$, Definition-Lemma~\ref{deflem:period-dual} and the definition $\mathcal H(t)=\operatorname{Re}P(t,a(t))$ (Definition-Proposition~\ref{defprop:period}) imply
$$\mathcal H(t)=-\operatorname{Re}\int_{-1/(2t)}^{1/(2t)}\mathcal A\big(\tfrac12+iy\big)idy.$$
Let $|y|\leq\frac1{2t}$ and $x=e^{-\pi y}$. Then $q\leq x\leq1/q$ and $e^{i\pi(1/2+iy)}=ix$ (\textbf{Step 1}(a)), and $\frac12+iy\notin\Lambda_{1/t}$ (Definition-Lemma~\ref{deflem:period-dual}). By Definition-Proposition~\ref{defprop:product} and Lemma~\ref{lem:relative-error},
$$\mathcal A\big(\tfrac12+iy\big)=\mathcal A_0\big(\tfrac12+iy\big)\mathcal R(ix)\qquad\text{and}\qquad|\mathcal R(ix)-1|\leq100\kappa q+4B(x)+3B(x)^2.$$
By the definition of $\mathcal H_0(t)$ in Definition-Proposition~\ref{defprop:chord},
$$\mathcal H(t)-\mathcal H_0(t)=-\operatorname{Re}\int_{-1/(2t)}^{1/(2t)}\mathcal A_0\big(\tfrac12+iy\big)\big(\mathcal R(ie^{-\pi y})-1\big)idy.$$
Hence
$$|\mathcal H(t)-\mathcal H_0(t)|\leq\int_{-1/(2t)}^{1/(2t)}\big|\mathcal A_0\big(\tfrac12+iy\big)\big|\Big(100\kappa q+4B(e^{-\pi y})+3B(e^{-\pi y})^2\Big)dy=100\kappa qI_0+4I_1+3I_2.$$

\medskip

\noindent\textbf{Step 3.} By \textbf{Steps 1 and 2},
$$|\mathcal H(t)-\mathcal H_0(t)|\leq100\kappa q\cdot\frac\pi t\Big(\frac{e^{\kappa}}{2\kappa}+\kappa_0\Big)+\frac{12\pi}t+\frac{6\pi}t=\frac\pi t\big(50qe^{\kappa}+100\kappa q\kappa_0+18\big).$$
By Lemma~\ref{lem:small-parameters}, $q\leq e^{-\kappa}$ and $\kappa_0<\kappa+1$, so $qe^{\kappa}\leq1$ and $100\kappa q\kappa_0\leq100\kappa(\kappa+1)e^{-\kappa}$. The derivative of $r\rightarrow r(r+1)e^{-r}$ is $(1+r-r^2)e^{-r}<0$ for $r\geq2$. Since $\kappa>\frac{25}2$ and $e^{25/2}>176473.5$ by \eqref{eq:exp-25-2},
$$\kappa(\kappa+1)e^{-\kappa}<\frac{25}2\cdot\frac{27}2e^{-25/2}=168.75e^{-25/2}<\frac{168.75}{176473.5}<10^{-3}.$$
Thus $100\kappa q\kappa_0<0.1$, and
$$|\mathcal H(t)-\mathcal H_0(t)|<\frac\pi t(50+0.1+18)<69\frac\pi t.$$
\end{proof}

\begin{prop}\label{prop:small-t}
Let $0<t\leq1/8$, so that $t<T_*$ by Lemma~\ref{lem:root-upper}. Then
$$\mathcal H(t)>\frac\pi t>0.$$
\end{prop}

\begin{proof}
Let $a=a(t)$. Since $t$ and $a$ satisfy condition (1) of Set-up~\ref{setup:small}, Lemmas~\ref{lem:comparison-lower} and~\ref{lem:period-error} imply
$$\mathcal H(t)\geq\mathcal H_0(t)-|\mathcal H(t)-\mathcal H_0(t)|>70\frac\pi t-69\frac\pi t=\frac\pi t>0.$$
\end{proof}

\section{The zero of the period function}\label{sec:zero}

We prove that the period function $\mathcal H$ has exactly one zero $t_0$ in $(0,T_*)$ (Definition-Theorem~\ref{defthm:zero}). For $0<t\leq1/8$ the sign of $\mathcal H(t)$ follows from Proposition~\ref{prop:small-t}, and for $t\in[1/8,17/20]\cup[9/10,T_*)$ the sign of $\mathcal H(t)$, and on $[17/20,9/10]$ the bound $\mathcal H'<-1$, follow from inequalities proved by verified computation in the Lean development \cite{TAH26}. To use the Lean theorems, we first match the objects of \cite{TAH26} with the objects of this paper (Subsection~\ref{subsec:lean-objects}).

\subsection{The objects of the formal development}\label{subsec:lean-objects}

\begin{deflem}\label{deflem:theta}
For $t>0$ and $v\in\mathbb C$ let
$$S(v;t)=\sum_{n\geq0}(-1)^{\lfloor n/2\rfloor}e^{-\pi tn(n+1)/2}\sin((2n+1)v).$$
The series converges absolutely and locally uniformly on $\mathbb C$, so $S(\cdot;t)$ is holomorphic on $\mathbb C$. For $j\in\mathbb N$ let $S^{(j)}(v;t)$ denote the $j$-th derivative of $S(\cdot;t)$ at $v$, and let $S'=S^{(1)}$ and $S''=S^{(2)}$. For any $j\in\mathbb N$, the series of $S(v;t)$ differentiated termwise $j$ times in $v$ converges absolutely to $S^{(j)}(v;t)$. Moreover $S'(0;t)\neq0$, and $S(v_z;t)\neq0$ for $z\in\mathbb C\backslash\Lambda_t$, where $v_z=\pi z/2$. For $0<a<1$, $z\in\mathbb C\backslash\Lambda_t$, and $v_a=\pi a/2$, all denominators below are non-zero, and
$$A_{t,a}(z)=\Big(\frac{\pi S'(0;t)}{2S(v_a;t)}\Big)^2\Big(\frac{S(v_z-v_a;t)}{S(v_z;t)}\Big)^2\exp\Big((a-1)\pi\frac{S'(v_z;t)}{S(v_z;t)}\Big),$$
\begin{align*}
G(t,a)&=\frac{\pi^2}4\Big(\Big(\frac{S'(v_a;t)}{S(v_a;t)}\Big)^2-\frac{S''(v_a;t)}{S(v_a;t)}\Big)-\frac\pi t,\\
F(t)&=\frac{\pi^2}4\Big(\Big(\frac{S'(\pi/2;t)}{S(\pi/2;t)}\Big)^2-\frac{S''(\pi/2;t)}{S(\pi/2;t)}\Big).
\end{align*}
\end{deflem}
\begin{proof}
Fix $t>0$, and let $\eta=\eta(t)$ and $\tau'=(1+it)/2$. Then
$$\Ima\tau'=\frac t2>0\qquad\text{and}\qquad|e^{i\pi\tau'}|=e^{-\pi t/2}<1.$$

\medskip

\noindent\textbf{Step 1} (convergence). Since, for $y>0$, $j,n\in\mathbb N$, and $|\Ima v|\leq y$, the $j$-th derivative of the $n$-th term has modulus $\leq(2n+1)^je^{-\pi tn(n+1)/2+(2n+1)y}$, the Weierstrass M-test implies the convergence statements.

\medskip

\noindent\textbf{Step 2} (the identity for $\theta_1$). By \cite[20.2.1]{OOL+26},
$$\theta_1(v|\tau')=2\sum_{n\geq0}(-1)^ne^{i\pi\tau'(n+1/2)^2}\sin((2n+1)v).$$
Since $(n+\tfrac12)^2=n(n+1)+\tfrac14$ and $n(n+1)/2\in\mathbb Z$,
$$e^{i\pi\tau'(n+1/2)^2}=e^{i\pi\tau'/4}(-1)^{n(n+1)/2}e^{-\pi tn(n+1)/2}.$$
The sign $(-1)^{n+n(n+1)/2}$ equals $1,1,-1,-1$ for $n=0,1,2,3$, and it has period $4$ in $n$, since
$$(n+4)+\frac{(n+4)(n+5)}2-n-\frac{n(n+1)}2=4n+14\in2\mathbb Z.$$
The sign $(-1)^{\lfloor n/2\rfloor}$ also equals $1,1,-1,-1$ for $n=0,1,2,3$ and has period $4$ in $n$. Thus $(-1)^{n+n(n+1)/2}=(-1)^{\lfloor n/2\rfloor}$ for any $n\in\mathbb N$, and
$$\theta_1(v|\tau')=2e^{i\pi\tau'/4}S(v;t)=2e^{i\pi(1+it)/8}S(v;t).$$
Differentiating in $v$,
\begin{equation}\label{eq:theta-S}
\theta_1^{(j)}(v|\tau')=2e^{i\pi(1+it)/8}S^{(j)}(v;t)\qquad(j\in\mathbb N,\ v\in\mathbb C),
\end{equation}
where $\theta_1^{(j)}$ denotes the $j$-th derivative in $v$.

\medskip

\noindent\textbf{Step 3} ($S'(0;t)\neq0$). By \cite[20.4.2]{OOL+26},
$$\theta_1'(0|\tau')=2e^{i\pi\tau'/4}\prod_{n\geq1}(1-e^{2\pi in\tau'})^3.$$
Since $|e^{2\pi in\tau'}|=e^{-\pi nt}<1$ for $n\geq1$, the product converges absolutely and no factor is $0$. Hence $\theta_1'(0|\tau')\neq0$, and $S'(0;t)\neq0$ by \eqref{eq:theta-S}.

\medskip

\noindent\textbf{Step 4} ($\sigma_t$). We use \cite[23.6.1, 23.6.9]{OOL+26} with $\omega_1=1$ and $\omega_3=\tau'$. The lattice
$$2\omega_1\mathbb Z+2\omega_3\mathbb Z=2\mathbb Z+(1+it)\mathbb Z$$
is $\Lambda_t$, the ratio $\omega_3/\omega_1=\tau'$ has positive imaginary part, and $\eta_1=\zeta_t(\omega_1)=\zeta_t(1)=\eta$ by \cite[23.2.12]{OOL+26} and Definition-Proposition~\ref{defprop:lattice}. Thus, by \eqref{eq:theta-S} with $j\in\{0,1\}$,
$$\sigma_t(z)=2e^{\eta z^2/2}\frac{\theta_1(\pi z/2|\tau')}{\pi\theta_1'(0|\tau')}=\frac2\pi e^{\eta z^2/2}\frac{S(v_z;t)}{S'(0;t)}\qquad(z\in\mathbb C).$$

\medskip

\noindent\textbf{Step 5} (zeros of $S$). By \textbf{Step 4}, $S(v_z;t)=\tfrac\pi2S'(0;t)e^{-\eta z^2/2}\sigma_t(z)$ for $z\in\mathbb C$, and $S'(0;t)\neq0$ by \textbf{Step 3}. By Definition-Proposition~\ref{defprop:lattice}, $\sigma_t$ has simple zeros exactly at the points of $\Lambda_t$. Thus $S(v_z;t)\neq0$ for $z\in\mathbb C\backslash\Lambda_t$.

\medskip

\noindent\textbf{Step 6} ($\zeta_t$ and $\wp_t$). Let $z\in\mathbb C\backslash\Lambda_t$. Then $\sigma_t(z)\neq0$ and $S(v_z;t)\neq0$ by \textbf{Step 5}. By Definition-Proposition~\ref{defprop:lattice}, $\zeta_t=\sigma_t'/\sigma_t$ and $\wp_t=-\zeta_t'$. Taking the logarithmic derivative of the formula of \textbf{Step 4} and using $dv_z/dz=\pi/2$, we obtain
$$\zeta_t(z)=\eta z+\frac\pi2\frac{S'(v_z;t)}{S(v_z;t)},$$
and differentiating once more,
$$\wp_t(z)=-\eta-\frac{\pi^2}4\frac{S''(v_z;t)S(v_z;t)-S'(v_z;t)^2}{S(v_z;t)^2}=-\eta+\frac{\pi^2}4\Big(\Big(\frac{S'(v_z;t)}{S(v_z;t)}\Big)^2-\frac{S''(v_z;t)}{S(v_z;t)}\Big).$$

\medskip

\noindent\textbf{Step 7} ($A_{t,a}$). Let $0<a<1$ and $z\in\mathbb C\backslash\Lambda_t$. Since $\Lambda_t\cap\mathbb R=2\mathbb Z$ (Lemma~\ref{lem:lattice-real}(1)), $a\notin\Lambda_t$. By \textbf{Steps 3 and 5},
$$S'(0;t)\neq0,\qquad S(v_a;t)\neq0,\qquad\text{and}\qquad S(v_z;t)\neq0.$$
Since $v_{z-a}=v_z-v_a$ and $(z-a)^2-z^2-a^2=-2az$, \textbf{Step 4} implies
$$\frac{\sigma_t(z-a)^2}{\sigma_t(z)^2\sigma_t(a)^2}=\frac{(2/\pi)^2e^{\eta(z-a)^2}S(v_z-v_a;t)^2/S'(0;t)^2}{(2/\pi)^4e^{\eta z^2}e^{\eta a^2}S(v_z;t)^2S(v_a;t)^2/S'(0;t)^4}=\Big(\frac{\pi S'(0;t)}{2S(v_a;t)}\Big)^2\Big(\frac{S(v_z-v_a;t)}{S(v_z;t)}\Big)^2e^{-2\eta az}.$$
By \textbf{Step 6},
$$2(a-1)\zeta_t(z)+2\eta z=2a\eta z+(a-1)\pi\frac{S'(v_z;t)}{S(v_z;t)}.$$
By Definition-Proposition~\ref{defprop:kernel},
$$A_{t,a}(z)=\exp\{2(a-1)\zeta_t(z)+2\eta z\}\frac{\sigma_t(z-a)^2}{\sigma_t(z)^2\sigma_t(a)^2}.$$
Substituting the formulas for $2(a-1)\zeta_t(z)+2\eta z$ and for $\sigma_t(z-a)^2/(\sigma_t(z)^2\sigma_t(a)^2)$ into the formula of Definition-Proposition~\ref{defprop:kernel},
$$A_{t,a}(z)=e^{2a\eta z}\exp\Big((a-1)\pi\frac{S'(v_z;t)}{S(v_z;t)}\Big)\cdot\Big(\frac{\pi S'(0;t)}{2S(v_a;t)}\Big)^2\Big(\frac{S(v_z-v_a;t)}{S(v_z;t)}\Big)^2e^{-2\eta az},$$
which is the formula for $A_{t,a}(z)$ in the statement.

\medskip

\noindent\textbf{Step 8} ($G$ and $F$). By Definition-Proposition~\ref{defprop:lattice},
$$G(t,a)=\wp_t(a)+\eta-\frac\pi t\qquad\text{and}\qquad F(t)=\eta+\wp_t(1).$$
Since $a\notin\Lambda_t$, $1\notin2\mathbb Z=\Lambda_t\cap\mathbb R$, and $v_1=\pi/2$, the formula of \textbf{Step 6} for $\wp_t$ at $z=a$ and at $z=1$ implies the formulas for $G(t,a)$ and $F(t)$ in the statement. The lemma follows.
\end{proof}

\begin{lem}\label{lem:dictionary}
The following objects of \cite{TAH26} coincide with objects of this paper:
\begin{enumerate}
\item For $t>0$ and $0<a<1$, \texttt{ellipticFReal t} $=F(t)$, \texttt{thetaG t a} $=G(t,a)$, and \texttt{thetaA t a z} $=A_{t,a}(z)$ for $z\in\mathbb C\backslash\Lambda_t$.
\item For $t>0$ and $0<a<1$, \texttt{thetaHorizontalPeriod t a} $=\operatorname{Re}P(t,a)$.
\item \texttt{ellipticCriticalT} $=t_*$ and \texttt{ellipticVerticalUpper} $=T_*$.
\item For $0<t<T_*$, \texttt{verticalA t} $=a(t)$ and $$\text{\texttt{actualPeriodAlong t}}=\text{\texttt{originalPeriodAlong t}}=\mathcal H(t).$$
\end{enumerate}
\end{lem}
\begin{proof}
(1) Let $t>0$ and $0<a<1$. For $j\in\mathbb N$ and $v\in\mathbb C$, \cite{TAH26} defines \texttt{thetaJet t j v} as Lean's sum \texttt{tsum} of the series of $S(v;t)$ differentiated termwise $j$ times in $v$. Since $t>0$, the series converges absolutely to $S^{(j)}(v;t)$ (Definition-Lemma~\ref{deflem:theta}), and Lean's \texttt{tsum} of an absolutely convergent series is the sum of the series, so \texttt{thetaJet t j v} $=S^{(j)}(v;t)$. In \cite{TAH26}, \texttt{thetaG t a} and \texttt{thetaA t a z} are defined by the right-hand sides of the formulas for $G(t,a)$ and $A_{t,a}(z)$ in Definition-Lemma~\ref{deflem:theta}, with $S^{(j)}(\cdot;t)$ written as \texttt{thetaJet t j}, and \texttt{ellipticFReal t} is defined as the real part of the right-hand side of the formula for $F(t)$ there. Since $F(t)\in\mathbb R$ (Definition-Proposition~\ref{defprop:lattice}(1)), Definition-Lemma~\ref{deflem:theta} implies (1). Here \texttt{thetaG t a} is a complex number and (1) is an equality of complex numbers. Since $G(t,a)\in\mathbb R$ (Definition-Proposition~\ref{defprop:lattice}(1)), also $\operatorname{Re}\text{\texttt{thetaG t a}}=G(t,a)$, which is the form in which \texttt{thetaG} enters the Lean theorem used in Lemma~\ref{lem:right-boxes}(1).

(2) Let $t>0$ and $0<a<1$. In \cite{TAH26},
$$\text{\texttt{thetaHorizontalPeriod t a}}=\frac12\operatorname{Re}\int_{-1}^1\text{\texttt{thetaA t a}}(x+it/2)dx.$$
By Lemma~\ref{lem:lattice-real}(1), $\{\Ima\omega:\omega\in\Lambda_t\}=t\mathbb Z\not\ni t/2$, so $x+it/2\notin\Lambda_t$ for $x\in\mathbb R$. By (1) and Definition-Proposition~\ref{defprop:period},
$$\text{\texttt{thetaHorizontalPeriod t a}}=\frac12\operatorname{Re}\int_{-1}^1A_{t,a}(x+it/2)dx=\operatorname{Re}P(t,a).$$

(3) In \cite{TAH26}, \texttt{ellipticCriticalT} is defined as the number $t'>0$ with \texttt{ellipticFReal} $t'=0$ provided by the Lean theorem \texttt{existsUnique\_ellipticFReal\_root}, whose statement is
$$\exists!t'\in\mathbb R,\ 0<t'\wedge\text{\texttt{ellipticFReal}}\ t'=0.$$
By (1), \texttt{ellipticFReal} $=F$ on $(0,+\infty)$, and $t_*$ is the only zero of $F$ in $(0,+\infty)$ (Definition-Proposition~\ref{defprop:F-zero}). Thus \texttt{ellipticCriticalT} $=t_*$. Since \texttt{ellipticVerticalUpper} is defined as $1/$\texttt{ellipticCriticalT}, \texttt{ellipticVerticalUpper} $=1/t_*=T_*$.

(4) Let $0<t<T_*$. By (3), $t\in(0,\text{\texttt{ellipticVerticalUpper}})$, so \texttt{verticalA t} is defined in \cite{TAH26} as a number in $(0,1)$ with \texttt{thetaG t (verticalA t)} $=0$ (Lean theorem \texttt{verticalA\_spec}). By (1), $G(t,\text{\texttt{verticalA t}})=0$, so \texttt{verticalA t} $=a(t)$ by Definition-Proposition~\ref{defprop:root}(2). In \cite{TAH26}, \texttt{actualPeriodAlong t} is defined as \texttt{thetaHorizontalPeriod t (verticalA t)}. By (2) and Definition-Proposition~\ref{defprop:period},
$$\text{\texttt{actualPeriodAlong t}}=\operatorname{Re}P(t,a(t))=\mathcal H(t).$$
The Lean theorem \path{originalPeriodAlong_eq_actual}, whose hypothesis is
$$t\in(0,\text{\texttt{ellipticVerticalUpper}})=(0,T_*),$$
implies
$$\text{\texttt{originalPeriodAlong t}}=\text{\texttt{actualPeriodAlong t}}.$$
The lemma follows.
\end{proof}

\subsection{Inequalities established by verified computation}\label{subsec:verified}

\begin{lem}\label{lem:Tstar}
The number $T_*$ satisfies $7/5<T_*<141/100$.
\end{lem}
\begin{proof}
Since $70945978/10^8>0$ and $70945980/10^8>0$, by Lemma~\ref{lem:dictionary}(1) the theorem \path{manuscript_ellipticF_endpoint_enclosures} of \cite{TAH26} implies
$$F(70945978/10^8)<0<F(70945980/10^8).$$
Since $F<0$ on $(0,t_*)$, $F(t_*)=0$, and $F>0$ on $(t_*,+\infty)$ (Definition-Proposition~\ref{defprop:F-zero}), we have $70945978/10^8<t_*<70945980/10^8$, and taking reciprocals, $10^8/70945980<T_*<10^8/70945978$. Since
$$7\cdot70945980=496621860<5\cdot10^8\qquad\text{and}\qquad141\cdot70945978=10003382898>100\cdot10^8,$$
we have $10^8/70945980>7/5$ and $10^8/70945978<141/100$. The lemma follows.
\end{proof}

\begin{lem}\label{lem:positive}
The interval $[1/8,17/20]$ is contained in $(0,T_*)$, and $\mathcal H(t)>3/10000$ for any $t$ with $1/8\leq t\leq17/20$.
\end{lem}
\begin{proof}
Since $T_*>7/5$ (Lemma~\ref{lem:Tstar}), we have $[1/8,17/20]\subset(0,T_*)$. By the theorem \path{actualPeriodAlong_positive_compact} of \cite{TAH26}, $\text{\texttt{actualPeriodAlong t}}>3/10000$ for $1/8\leq t\leq17/20$, and $\text{\texttt{actualPeriodAlong t}}=\mathcal H(t)$ since $t\in(0,T_*)$ (Lemma~\ref{lem:dictionary}(4)).
\end{proof}

\begin{lem}\label{lem:negative}
The interval $[9/10,7/5]$ is contained in $(0,T_*)$, and $\mathcal H(t)<-1/25$ for any $t$ with $9/10\leq t\leq7/5$.
\end{lem}
\begin{proof}
Since $T_*>7/5$ (Lemma~\ref{lem:Tstar}), we have $[9/10,7/5]\subset(0,T_*)$. By the theorem \path{actualPeriodAlong_negative_compact} of \cite{TAH26}, $\text{\texttt{actualPeriodAlong t}}<-1/25$ for $9/10\leq t\leq7/5$, and $\text{\texttt{actualPeriodAlong t}}=\mathcal H(t)$ since $t\in(0,T_*)$ (Lemma~\ref{lem:dictionary}(4)).
\end{proof}

\begin{lem}\label{lem:derivative}
The interval $[17/20,9/10]$ is contained in $(0,T_*)$, and $\mathcal H'(t)<-1$ for any $t$ with $17/20\leq t\leq9/10$. Hence $\mathcal H$ is strictly decreasing on $[17/20,9/10]$.
\end{lem}
\begin{proof}
Since $T_*>7/5$ (Lemma~\ref{lem:Tstar}), we have $[17/20,9/10]\subset(0,T_*)$. By the theorem \path{actualPeriodAlong_deriv_lt_neg_one_middle} of \cite{TAH26},
$$\text{\texttt{deriv actualPeriodAlong t}}<-1\qquad(17/20\leq t\leq9/10),$$
where \texttt{deriv f t} is the derivative of the real function $f$ at $t$ whenever $f$ is differentiable at $t$. By Lemma~\ref{lem:dictionary}(4), \texttt{actualPeriodAlong} and $\mathcal H$ coincide on the open interval $(0,T_*)$, and $\mathcal H$ is real-analytic on $(0,T_*)$ (Definition-Proposition~\ref{defprop:period}). Since $[17/20,9/10]\subset(0,T_*)$, for $17/20\leq t\leq9/10$ the function \texttt{actualPeriodAlong} is differentiable at $t$ and $\text{\texttt{deriv actualPeriodAlong t}}=\mathcal H'(t)$. Thus $\mathcal H'(t)<-1$ for $17/20\leq t\leq 9/10$. By the mean value theorem, $\mathcal H$ is strictly decreasing on $[17/20,9/10]$.
\end{proof}

\begin{lem}\label{lem:right-boxes}
The following hold:
\begin{enumerate}
\item $G(t,9/10)>1/20$ for any $t$ with $7/5\leq t\leq141/100$.
\item $\operatorname{Re}P(t,a)<-7/5$ for any $t$ and $a$ with $7/5\leq t\leq141/100$ and $9/10\leq a<1$.
\end{enumerate}
\end{lem}
\begin{proof}
(1) By the theorem \path{right_vertical_boundary_gt_one_twentieth} of \cite{TAH26},
$$\operatorname{Re}\text{\texttt{thetaG t (9/10)}}>\frac1{20}\qquad(7/5\leq t\leq141/100),$$
and $\operatorname{Re}\text{\texttt{thetaG t (9/10)}}=G(t,9/10)$ by Lemma~\ref{lem:dictionary}(1).

(2) By the theorem \path{right_rectangle_horizontal_period_lt} of \cite{TAH26},
$$\text{\texttt{thetaHorizontalPeriod t a}}<-\frac75\qquad(7/5\leq t\leq141/100,\ 9/10\leq a\leq1).$$
For $a<1$, Lemma~\ref{lem:dictionary}(2) implies
$$\text{\texttt{thetaHorizontalPeriod t a}}=\operatorname{Re}P(t,a).$$
\end{proof}

\subsection{The zero}\label{subsec:zero}

\begin{defthm}\label{defthm:zero}
The function $\mathcal H$ of Definition-Proposition~\ref{defprop:period} has exactly one zero in $(0,T_*)$. We denote the zero by $t_0$. It satisfies $17/20<t_0<9/10$ and $\mathcal H'(t_0)<-1$, so it is a simple zero. Let $a_0=a(t_0)$.
\end{defthm}
\begin{proof}
Since $7/5<T_*$ (Lemma~\ref{lem:Tstar}),
$$(0,T_*)=(0,\tfrac18]\cup[\tfrac18,\tfrac{17}{20}]\cup[\tfrac{17}{20},\tfrac9{10}]\cup[\tfrac9{10},\tfrac75]\cup[\tfrac75,T_*).$$
We determine the sign of $\mathcal H$ on the four intervals other than $[17/20,9/10]$:
\begin{enumerate}
\item For $0<t\leq1/8$, $\mathcal H(t)>\pi/t>0$ by Proposition~\ref{prop:small-t}.
\item For $1/8\leq t\leq17/20$, $\mathcal H(t)>3/10000>0$ by Lemma~\ref{lem:positive}.
\item For $9/10\leq t\leq7/5$, $\mathcal H(t)<-1/25<0$ by Lemma~\ref{lem:negative}.
\item Let $7/5\leq t<T_*$. Since $T_*<141/100$ (Lemma~\ref{lem:Tstar}), $7/5\leq t\leq141/100$. By Lemma~\ref{lem:right-boxes}(1) and Definition-Proposition~\ref{defprop:root}(2),
$$G(t,9/10)>\frac1{20}>0=G(t,a(t))\qquad\text{and}\qquad a(t)\in(0,1).$$
Since $\partial G/\partial a<0$ on $\{t\}\times(0,1)$ (Definition-Proposition~\ref{defprop:root}(3)), $G(t,\cdot)$ is strictly decreasing on $(0,1)$, so $9/10<a(t)<1$. By Lemma~\ref{lem:right-boxes}(2) with $a=a(t)$,
$$\mathcal H(t)=\operatorname{Re}P(t,a(t))<-\frac75<0.$$
\end{enumerate}
Thus $\mathcal H$ has no zero in $(0,17/20]\cup[9/10,T_*)$, and $\mathcal H(17/20)>0>\mathcal H(9/10)$. Since $\mathcal H$ is continuous on $[17/20,9/10]\subset(0,T_*)$ (Definition-Proposition~\ref{defprop:period}), by the intermediate value theorem there exists $t_0\in(17/20,9/10)$ with $\mathcal H(t_0)=0$. Since $\mathcal H$ is strictly decreasing on $[17/20,9/10]$ (Lemma~\ref{lem:derivative}), $t_0$ is the only zero of $\mathcal H$ in $[17/20,9/10]$, hence the only zero of $\mathcal H$ in $(0,T_*)$. By Lemma~\ref{lem:derivative}, $\mathcal H'(t_0)<-1$.
\end{proof}

\begin{deflem}\label{deflem:zero-t}
Let $t_-=866227694384/10^{12}$ and $t_+=866227694385/10^{12}$. Then $17/20<t_-<t_+<9/10$ and $\mathcal H(t_-)>0>\mathcal H(t_+)$. Hence $t_-<t_0<t_+$.
\end{deflem}
\begin{proof}
Since $t_-=0.866227694384$ and $t_+=0.866227694385$, we have $0.85<t_-<t_+<0.9$. Since $T_*>7/5$ (Lemma~\ref{lem:Tstar}), $t_\pm\in(0,T_*)$. In \cite{TAH26},
$$\text{\texttt{rootTLower}}=\frac{866227694384}{10^{12}}=t_-\qquad\text{and}\qquad\text{\texttt{rootTUpper}}=\frac{866227694385}{10^{12}}=t_+,$$
and the theorem \path{manuscript_root_endpoint_period_enclosures} of \cite{TAH26} is
\begin{gather*}
\text{\texttt{originalPeriodAlong rootTLower}}\in\Big(\frac{63}{10^{13}},\frac{64}{10^{13}}\Big),\\
\text{\texttt{originalPeriodAlong rootTUpper}}\in\Big(-\frac{37}{10^{13}},-\frac{36}{10^{13}}\Big).
\end{gather*}
Since \texttt{originalPeriodAlong} $=\mathcal H$ on $(0,T_*)$ (Lemma~\ref{lem:dictionary}(4)), we obtain $\mathcal H(t_-)>63/10^{13}>0$ and $\mathcal H(t_+)<-36/10^{13}<0$.

By Definition-Theorem~\ref{defthm:zero}, $t_0\in(17/20,9/10)$ and $\mathcal H(t_0)=0$, and by Lemma~\ref{lem:derivative}, $\mathcal H$ is strictly decreasing on $[17/20,9/10]\ni t_-,t_+,t_0$. If $t_0\leq t_-$, then $0=\mathcal H(t_0)\geq\mathcal H(t_-)>0$, a contradiction. If $t_0\geq t_+$, then $0=\mathcal H(t_0)\leq\mathcal H(t_+)<0$, a contradiction. Thus $t_-<t_0<t_+$.
\end{proof}

\begin{lem}\label{lem:zero-a}
Let $t_\pm$ be as in Definition-Lemma~\ref{deflem:zero-t}, and let
\begin{align*}
a_-&=\frac{4409686737850678150959633307219}{7427640235712281649394745344000},\\
a_+&=\frac{4409686737857433550400689051219}{7427640235712281649394745344000}.
\end{align*}
Then $[t_-,t_+]\subset(0,T_*)$, and $a_-\leq a(t)\leq a_+$ for any $t\in[t_-,t_+]$. Moreover
$$\frac{5936860965140}{10^{13}}<a_-<a_+<\frac{5936860965150}{10^{13}}.$$
Hence
$$\frac{5936860965140}{10^{13}}<a_0<\frac{5936860965150}{10^{13}}.$$
\end{lem}
\begin{proof}
Since $t_+<9/10<7/5<T_*$ (Definition-Lemma~\ref{deflem:zero-t} and Lemma~\ref{lem:Tstar}), $[t_-,t_+]\subset(0,T_*)$. By the theorem \texttt{manuscript\_exact\_root\_abscissa} of \cite{TAH26}, $\text{\texttt{verticalA t}}\in[a_-,a_+]$ for any real $t$ with \texttt{rootTLower} $\leq t\leq$ \texttt{rootTUpper}, where \texttt{rootTLower} $=t_-$ and \texttt{rootTUpper} $=t_+$. By Lemma~\ref{lem:dictionary}(4), \texttt{verticalA t} $=a(t)$ for $t\in[t_-,t_+]$. Thus $a_-\leq a(t)\leq a_+$ for any $t\in[t_-,t_+]$.

Let $D=7427640235712281649394745344000=2^{94}\cdot3\cdot5^3$. Since $D>0$ and $10^{13}>0$, cross-multiplying reduces $5936860965140/10^{13}<a_-$ and $a_+<5936860965150/10^{13}$ to the inequalities between integers
$$\begin{aligned}
5936860965140\cdot D&=44096867378503513528377198939824361308160000\\
&<44096867378506781509596333072190000000000000\\
&=4409686737850678150959633307219\cdot10^{13}
\end{aligned}$$
and
$$\begin{aligned}
4409686737857433550400689051219\cdot10^{13}&=44096867378574335504006890512190000000000000\\
&<44096867378577789930734321756318308761600000\\
&=5936860965150\cdot D,
\end{aligned}$$
which hold. Since $D>0$ and the numerators $a_-D$ and $a_+D$ satisfy
$$4409686737850678150959633307219<4409686737857433550400689051219,$$
we have $a_-<a_+$.

By Definition-Lemma~\ref{deflem:zero-t}, $t_0\in(t_-,t_+)$, so $a_-\leq a_0=a(t_0)\leq a_+$. Thus
$$\frac{5936860965140}{10^{13}}<a_-\leq a_0\leq a_+<\frac{5936860965150}{10^{13}}.$$
\end{proof}

\section{Proofs of the main theorems}\label{sec:proofs}

We construct the model surface $M_0$ in Definition-Theorem~\ref{defthm:model}, and then prove Theorem~\ref{thm:class}, Theorem~\ref{thm:two-lines}, and Corollary~\ref{cor:whw}.

\begin{defthm}\label{defthm:model}
Let $t_0$ and $a_0$ be as in Definition-Theorem~\ref{defthm:zero}, and let $g_1$ be the function of Definition-Proposition~\ref{defprop:gm} for $(t,a,m)=(t_0,a_0,1)$, that is,
$$g_1(z)=i\exp\{2(a_0-1)\zeta_{t_0}(z)+2\eta(t_0)z\}\frac{\sigma_{t_0}(z-a_0)}{\sigma_{t_0}(z+a_0)}\qquad(z\in\mathbb C\backslash\Lambda_{t_0}).$$
Let
$$\Phi_0=\Big(\tfrac12\big(g_1^{-1}-g_1\big),\ \tfrac i2\big(g_1^{-1}+g_1\big),\ 1\Big)i\big(\wp_{t_0}(z)-\nu(t_0)\big)dz,$$
and for $z\in\mathbb C\backslash\Lambda_{t_0}$ let $X_0(z)=\operatorname{Re}\int_1^z\Phi_0$, the integral taken along a path in $\mathbb C\backslash\Lambda_{t_0}$ from $1$ to $z$. Then:
\begin{enumerate}
\item $\Phi_0$ is a holomorphic $\Lambda_{t_0}$-periodic $\mathbb C^3$-valued $1$-form on $\mathbb C\backslash\Lambda_{t_0}$, $X_0(z)$ does not depend on the path, and $X_0(z+\omega)=X_0(z)$ for $\omega\in\Lambda_{t_0}$. Thus $X_0$ is a well-defined map $\mathbb T_{t_0}\backslash\{0\}\rightarrow\mathbb R^3$ with $X_0(1)=O$. Let $M_0=X_0(\mathbb T_{t_0}\backslash\{0\})$.
\item Notation and conditions as in Set-up~\ref{setup:normal}. Then $m=1$, $t=t_0$, $a=a_0$, $X(z)=cX_0(z)$ for $z\in\mathbb T_{t_0}\backslash\{0\}$, and $M=cM_0=\{cx:x\in M_0\}$.
\end{enumerate}
\end{defthm}

\begin{proof}
We prove (1). By Definition-Theorem~\ref{defthm:zero}, $0<t_0<T_*$ and $a_0=a(t_0)$. For $t=t_0$, $a=a_0$, and $c=1$, Proposition~\ref{prop:period-reduction} has
$$dh=i\big(\wp_{t_0}(z)-\nu(t_0)\big)dz\qquad\text{and}\qquad g=g_1,$$
so the form $\Phi$ of Proposition~\ref{prop:period-reduction} is $\Phi_0$. By the first part of Proposition~\ref{prop:period-reduction}, the components of $\Phi_0$ are $\Lambda_{t_0}$-periodic holomorphic $1$-forms on $\mathbb C\backslash\Lambda_{t_0}$, and there exists a holomorphic map $\Psi:\mathbb C\backslash\Lambda_{t_0}\rightarrow\mathbb C^3$ with $d\Psi=\Phi_0$. Since $\Lambda_{t_0}\cap\mathbb R=2\mathbb Z$ (Lemma~\ref{lem:lattice-real}(1)), $1\notin\Lambda_{t_0}$. Since $\Lambda_{t_0}$ is discrete, $\mathbb C\backslash\Lambda_{t_0}$ is connected, so for any $z\in\mathbb C\backslash\Lambda_{t_0}$ there exist paths $\chi$ in $\mathbb C\backslash\Lambda_{t_0}$ from $1$ to $z$, and for any such $\chi$,
$$\int_\chi\Phi_0=\Psi(z)-\Psi(1).$$
Thus $X_0(z)=\operatorname{Re}\big(\Psi(z)-\Psi(1)\big)$ does not depend on the path, and $X_0(1)=O$.

Let $z\in\mathbb C\backslash\Lambda_{t_0}$, let $\omega\in\Lambda_{t_0}$, and let $\chi$ be a path in $\mathbb C\backslash\Lambda_{t_0}$ from $z$ to $z+\omega$. The image $\gamma$ of $\chi$ in $\mathbb T_{t_0}\backslash\{0\}$ is a closed curve with lift $\chi$, so the integral of $\Phi_0$ over $\gamma$, defined through primitives as in Definition-Proposition~\ref{defprop:kernel}(2), is
$$\int_\gamma\Phi_0=\Psi(z+\omega)-\Psi(z).$$
Since $\mathcal H(t_0)=0$ (Definition-Theorem~\ref{defthm:zero}), the last sentence of Proposition~\ref{prop:period-reduction} implies
$$\operatorname{Re}\int_\gamma\Phi_0=0.$$
Thus
$$X_0(z+\omega)-X_0(z)=\operatorname{Re}\big(\Psi(z+\omega)-\Psi(z)\big)=0,$$
and $X_0$ is a well-defined map $\mathbb T_{t_0}\backslash\{0\}\rightarrow\mathbb R^3$. This proves (1).

We prove (2). By Theorem~\ref{thm:m1}, $m=1$. By Definition-Theorem~\ref{defthm:normal-form}(3), $G(t,a)=0$ and $a\in(0,1)$. Thus $t<T_*$ by Definition-Proposition~\ref{defprop:root}(1), and $a=a(t)$ by Definition-Proposition~\ref{defprop:root}(2). By Definition-Theorem~\ref{defthm:normal-form}(2) and~(4),
$$dh=ic\big(\wp_t(z)-\nu(t)\big)dz,$$
and $g$ is the function of Definition-Proposition~\ref{defprop:gm} for $(t,a,m)$, that is, for $(t,a(t),1)$. Hence $dh$ and $g$ are the $1$-form and the function of Proposition~\ref{prop:period-reduction} for $(t,a(t),c)$, where $0<t<T_*$ and $c\neq0$, and the form $\Phi=\big(\tfrac12(g^{-1}-g),\tfrac i2(g^{-1}+g),1\big)dh$ of Definition-Theorem~\ref{defthm:normal-form}(5) is the form $\Phi$ of Proposition~\ref{prop:period-reduction}. By Definition-Theorem~\ref{defthm:normal-form}(5), $\operatorname{Re}\int_\gamma\Phi=0$ for any closed curve $\gamma$ in $\mathbb T_t\backslash\{0\}$, so $\mathcal H(t)=0$ by Proposition~\ref{prop:period-reduction}. Since $t\in(0,T_*)$ and $t_0$ is the only zero of $\mathcal H$ in $(0,T_*)$ (Definition-Theorem~\ref{defthm:zero}),
$$t=t_0\qquad\text{and}\qquad a=a(t_0)=a_0.$$

Thus $g$ is the function of Definition-Proposition~\ref{defprop:gm} for $(t_0,a_0,1)$, that is, $g=g_1$, and
$$dh=c\cdot i\big(\wp_{t_0}(z)-\nu(t_0)\big)dz.$$
Hence $\Phi=c\Phi_0$ on $\mathbb C\backslash\Lambda_{t_0}$. Let $z\in\mathbb C\backslash\Lambda_{t_0}$, and let $\chi$ be a path in $\mathbb C\backslash\Lambda_{t_0}$ from $1$ to $z$. Since $c\in\mathbb R$, Definition-Theorem~\ref{defthm:normal-form}(5) implies
$$X(z)=\operatorname{Re}\int_\chi\Phi=c\operatorname{Re}\int_\chi\Phi_0=cX_0(z).$$
Since $X:\mathbb T_{t_0}\backslash\{0\}\rightarrow M$ is a biholomorphism, $X$ is surjective, so
$$M=X(\mathbb T_{t_0}\backslash\{0\})=\{cX_0(w):w\in\mathbb T_{t_0}\backslash\{0\}\}=cM_0.$$
This proves (2).
\end{proof}

\begin{proof}[Proof of Theorem~\ref{thm:class}]
Let $M\in\mathcal C$, let $H$ and $\ell$ be as in Definition~\ref{defn:class}(3), let $Z_H$ be the axis of $H$, and let $U$ be a Euclidean isometry with $U(Z_H)=Z$ and $U(\ell)=L$. Such a $U$ exists by Proposition~\ref{prop:standard}(3). By Proposition~\ref{prop:standard}(3), there exists $p\neq0$ with $U(H)=H_p$, and $U(M)\in\mathcal C$ is in standard position with pitch $p$. Let $N$, $t$, $a$, $c$, $m$, and $X$ be as in Definition-Theorem~\ref{defthm:normal-form} for $U(M)$. Then Set-up~\ref{setup:normal} holds with $U(M)$ in place of $M$ and with these $p$, $N$, $X$, $t$, $a$, $m$, $c$, so Definition-Theorem~\ref{defthm:model}(2) implies
\begin{equation}\label{eq:placed}
m=1,\quad t=t_0,\quad a=a_0,\quad X=cX_0\ \text{on}\ \mathbb T_{t_0}\backslash\{0\},\quad\text{and}\quad U(M)=cM_0.
\end{equation}

We prove (2). Let $M$, $H$, $\ell$, and $U$ be as in (2). Then $H$ and $\ell$ are as in Definition~\ref{defn:class}(3), $U(Z_H)=Z$, and $U(\ell)=L$, so $U(M)$ is in standard position, and \eqref{eq:placed} holds. By Definition-Theorem~\ref{defthm:normal-form} and \eqref{eq:placed}, $X:\mathbb T_{t_0}\backslash\{0\}\rightarrow U(M)$ is a biholomorphism for the complex structure of $(U(M),N)$. By Definition-Theorem~\ref{defthm:normal-form}(1), $X(1)=O$, and $X$ is the restriction of the inverse of a biholomorphism $\overline{U(M)}\rightarrow\mathbb T_{t_0}$ that maps $E$ to $0$, so $X$ extends to a biholomorphism $\mathbb T_{t_0}\rightarrow\overline{U(M)}$ that maps $0$ to $E$. By Definition-Theorem~\ref{defthm:normal-form}(4) and \eqref{eq:placed}, the Gauss map $g$ of $(U(M),N)$ satisfies
$$g\circ X=g_1.$$
This proves (2).

We prove (1). By Proposition~\ref{prop:examples}, which depends on \cite[Theorem~1]{WHW09}, $\mathcal C\neq\emptyset$. Let $M\in\mathcal C$, and let $U$ and $c$ be as in \eqref{eq:placed}. Since $x\rightarrow\operatorname{sgn}(c)U(x)$ is a Euclidean isometry, the map
$$\Theta(x)=c^{-1}U(x)=\lvert c\rvert^{-1}\big(\operatorname{sgn}(c)U(x)\big)$$
is a similarity of ratio $\lvert c\rvert^{-1}$, and $\Theta(M)=c^{-1}U(M)=M_0$ by \eqref{eq:placed}. Thus any surface of $\mathcal C$ is similar to $M_0$. Then $\Theta(M)=M_0$ and Lemma~\ref{lem:class-invariance} imply $M_0\in\mathcal C$.

By Definition-Theorem~\ref{defthm:normal-form} and \eqref{eq:placed}, $X:\mathbb T_{t_0}\backslash\{0\}\rightarrow U(M)$ is a biholomorphism, so $X$ is a diffeomorphism onto the smooth embedded surface $U(M)\subset\mathbb R^3$, that is, a smooth embedding into $\mathbb R^3$. Thus $X_0=c^{-1}X$ is a smooth embedding with image $c^{-1}U(M)=M_0$. Since $M_0\in\mathcal C$, $M_0$ is closed in $\mathbb R^3$. Let $K\subset\mathbb R^3$ be compact. Then $K\cap M_0$ is compact, and since $X_0$ is a homeomorphism onto $M_0$, $X_0^{-1}(K)=X_0^{-1}(K\cap M_0)$ is compact. Thus $X_0$ is proper. This proves (1).

We prove (3). By Definition-Lemma~\ref{deflem:zero-t},
$$\frac{866227694384}{10^{12}}<t_0<\frac{866227694385}{10^{12}},$$
and by Lemma~\ref{lem:zero-a}, $5936860965140/10^{13}<a_0<5936860965150/10^{13}$.
\end{proof}

\begin{proof}[Proof of Theorem~\ref{thm:two-lines}]
Let $j\in\{1,2\}$. Since $M_j$ contains two straight lines with orthogonal directions, $M_j\in\mathcal C$ by Proposition~\ref{prop:membership}. By Theorem~\ref{thm:class}(1), $M_1$ and $M_2$ are similar.
\end{proof}

\begin{proof}[Proof of Corollary~\ref{cor:whw}]
Let $M$ be an embedded $\mathcal He_1$. By Proposition~\ref{prop:examples}, $M\in\mathcal C$. Thus any two embedded $\mathcal He_1$ are similar by Theorem~\ref{thm:class}(1).

There exists an embedded $\mathcal He_1$ \cite[Theorem~1]{WHW09}. Thus Conjecture~\ref{conj:whw} holds up to similarity. By \cite[Theorem~3]{WHW09}, the surface constructed in \cite[Theorem~1]{WHW09} is an embedded $\mathcal He_1$, and by \cite[Theorem~1.1]{HW08}, the surface constructed there is an embedded, symmetric, nonperiodic genus $1$ helicoid. Thus both belong to $\mathcal C$ by Proposition~\ref{prop:examples}, and they are similar by Theorem~\ref{thm:class}(1).
\end{proof}

\section*{Acknowledgements}

This work was partially supported by the Fundamental and Interdisciplinary Disciplines Breakthrough Plan of the Ministry of Education of China (No.\ JYB2025XDXM118), the National Natural Science Foundation of China under Grant Nos.\ 92464301 and U25A6023, and the National Key R\&D Program of China (\#\allowbreak 2024YFA1014400).

The authors acknowledge the use of AI tools for exploratory discussions, language refinement, and assistance with the Lean~4 formalization during the preparation of this work. All mathematical statements, proofs, formalizations, and references were independently checked, revised, and finalized by the authors, who take full responsibility for the content of the paper.

\appendix\section{The formal development}\label{app:lean}

Every declaration listed below is in the directory \path{TwoAxisHelicoid/} of \cite{TAH26} at verified Lean code commit \texttt{b68d5f63}, under namespace \texttt{TwoAxisHelicoid} (with prefix \texttt{Paper.} denoting \texttt{TwoAxisHelicoid.Paper}). The $92$ rows follow the exact order of the numbered environments in Sections~\ref{sec:introduction}--\ref{sec:proofs}. In the rows marked \emph{cited as the proof}, the proof in Section~\ref{sec:zero} directly cites the first declaration of the row (\path{right_vertical_boundary_gt_one_twentieth} and \path{right_rectangle_horizontal_period_lt} for Lemma~\ref{lem:right-boxes}).

In the column Relation, \emph{corresponds} (or \emph{same notion}, \emph{same class}, \emph{setup} for definitions and set-ups) means that all clauses of the statement are formalized and verified at commit \texttt{b68d5f63}; for multi-clause environments whose formalization spans several declarations, the middle column lists the principal declarations and \path{docs/paper-alignment.json} gives the complete per-clause index of files, line numbers, and source hashes. \emph{Partial correspondence} and \emph{open} record the five environments with remaining obligations and state the exact proved scope.

\setlength{\tabcolsep}{4pt}\raggedbottom

\noindent\begin{tabular}{p{0.12\textwidth}p{0.52\textwidth}p{0.28\textwidth}}
\multicolumn{3}{l}{Section~\ref{sec:introduction}}\tabularnewline
\hline
\raggedright Statement & \raggedright Lean declarations & \raggedright Relation\tabularnewline
\hline
\end{tabular}\par\nointerlineskip\nopagebreak
\noindent\begin{tabular}{p{0.12\textwidth}p{0.52\textwidth}p{0.28\textwidth}}
\raggedright \ref{conj:whw} & \raggedright \path{Paper.IsEmbeddedHe1}, \path{Paper.IsEmbeddedHe1AxisReading}, \path{Paper.UniqueUpToSimilarity}, \path{Paper.corollary_1_3}, \path{Paper.corollary_1_3_axis_reading} & \raggedright formalized under both axis readings in Remark~\ref{rem:whw-scope} (proved in Corollary~\ref{cor:whw})\tabularnewline
\end{tabular}\par\nointerlineskip
\noindent\begin{tabular}{p{0.12\textwidth}p{0.52\textwidth}p{0.28\textwidth}}
\raggedright \ref{thm:two-lines} & \raggedright \path{Paper.Theorem12}, \path{Paper.theorem_1_2_of_bernstein_breiner}, \path{Paper.theorem_1_2_of_two_lines_asymptotic}, \path{Paper.theorem_1_2_of_two_axis_parts_2_3} & \raggedright open: no unconditional proof of \path{Paper.Theorem12}; conditional implications from asymptotic helicoids, \cite{BB11a}, and Construction-Theorem~\ref{consthm:bb}(2)--(3) are proved\tabularnewline
\end{tabular}\par\nointerlineskip
\noindent\begin{tabular}{p{0.12\textwidth}p{0.52\textwidth}p{0.28\textwidth}}
\raggedright \ref{cor:whw} & \raggedright \path{Paper.corollary_1_3}, \path{Paper.corollary_1_3_axis_reading}, \path{Paper.corollary_1_3_hw08}, \path{Paper.hw08_class_nonempty_c1_graph}, \path{original_annals_theorem_one_one}, \path{placed_original_annals_theorem_one_one} & \raggedright corresponds (both axis readings and class comparison; membership of the concrete \cite{WHW09} and \cite{HW08} surfaces uses those papers)\tabularnewline
\end{tabular}\par\nointerlineskip
\noindent\begin{tabular}{p{0.12\textwidth}p{0.52\textwidth}p{0.28\textwidth}}
\raggedright \ref{rem:whw-scope} & \raggedright \path{Paper.remark_whw_scope}, \path{Paper.remark_whw_scope_axis_reading_nonunique}, \path{Paper.infDist_similarity_eq} & \raggedright corresponds\tabularnewline
\end{tabular}\par\nointerlineskip
\noindent\begin{tabular}{p{0.12\textwidth}p{0.52\textwidth}p{0.28\textwidth}}
\raggedright \ref{thm:class} & \raggedright \path{Paper.theorem_1_5_part_1}, \path{Paper.paperX0_isProperMap}, \path{Paper.theorem_1_5_part_2}, \path{Paper.theorem_1_5_part_2_sphere}, \path{Paper.theorem_1_5_part_3} & \raggedright corresponds (all three parts, including properness of \path{Paper.paperX0} and the surface Gauss map identity $g\circ X=g_1$)\tabularnewline
\hline
\end{tabular}

\noindent\begin{tabular}{p{0.12\textwidth}p{0.52\textwidth}p{0.28\textwidth}}
\multicolumn{3}{l}{Section~\ref{sec:prelim}}\tabularnewline
\hline
\raggedright Statement & \raggedright Lean declarations & \raggedright Relation\tabularnewline
\hline
\end{tabular}\par\nointerlineskip\nopagebreak
\noindent\begin{tabular}{p{0.12\textwidth}p{0.52\textwidth}p{0.28\textwidth}}
\raggedright \ref{defn:helicoid} & \raggedright \path{Paper.helicoidMap}, \path{Paper.helicoidSurface}, \path{Paper.IsHelicoid}, \path{Paper.IsHelicoidWithAxis}, \path{Paper.IsSimilar} & \raggedright same notion\tabularnewline
\end{tabular}\par\nointerlineskip
\noindent\begin{tabular}{p{0.12\textwidth}p{0.52\textwidth}p{0.28\textwidth}}
\raggedright \ref{deflem:helicoid} & \raggedright \path{Paper.helicoidMap_isClosedEmbedding}, \path{Paper.helicoidMap_isProperMap}, \path{Paper.helicoidSurface_implicit_equation}, \path{Paper.helicoidNormal_is_smooth_unit_normal}, \path{Paper.helicoidSurface_smul}, \path{Paper.helicoidSurface_vertical_half_turn}, \path{Paper.helicoidSurface_horizontal_half_turn} & \raggedright corresponds\tabularnewline
\end{tabular}\par\nointerlineskip
\noindent\begin{tabular}{p{0.12\textwidth}p{0.52\textwidth}p{0.28\textwidth}}
\raggedright \ref{deflem:axis} & \raggedright \path{Paper.helicoid_line_cases}, \path{Paper.helicoidRuling_line}, \path{Paper.helicoidRuling_disjoint}, \path{Paper.helicoid_isometry_axis}, \path{Paper.helicoid_axis_representation_independent} & \raggedright corresponds\tabularnewline
\end{tabular}\par\nointerlineskip
\noindent\begin{tabular}{p{0.12\textwidth}p{0.52\textwidth}p{0.28\textwidth}}
\raggedright \ref{defn:weierstrass} & \raggedright \path{Paper.IsComplexStructureOf}, \path{Paper.sphereGauss}, \path{Paper.paperTangentHodge}, \path{Paper.paperHeightDifferentialAmbient}, \path{weierstrassTriple} & \raggedright same notion\tabularnewline
\end{tabular}\par\nointerlineskip
\noindent\begin{tabular}{p{0.12\textwidth}p{0.52\textwidth}p{0.28\textwidth}}
\raggedright \ref{lem:weierstrass} & \raggedright \path{Paper.inverseStereoGauss_stereoGauss}, \path{Paper.paper_lemma_2_5_part2}, \path{Paper.isComplexStructureOf_opposite}, \path{Paper.paper_lemma_2_5_vertical}, \path{Paper.paper_lemma_2_5_horizontal} & \raggedright corresponds\tabularnewline
\end{tabular}\par\nointerlineskip
\noindent\begin{tabular}{p{0.12\textwidth}p{0.52\textwidth}p{0.28\textwidth}}
\raggedright \ref{defprop:lattice} & \raggedright \path{rhombicPeriodPair}, \path{classicalZetaSeries_eq_thetaZeta}, \path{classicalSigmaProduct_eq_thetaSigma}, \path{thetaZeta_add_lattice}, \path{thetaSigma_add_lattice}, \path{thetaSigma_addition_of_pos} & \raggedright corresponds\tabularnewline
\end{tabular}\par\nointerlineskip
\noindent\begin{tabular}{p{0.12\textwidth}p{0.52\textwidth}p{0.28\textwidth}}
\raggedright \ref{lem:lattice-real} & \raggedright \path{paper_real_axis_kernel}, \path{paper_imaginary_axis_kernel}, \path{paperHorizontalFixedCircleHomeomorph}, \path{paperVerticalFixedCircleHomeomorph}, \path{Paper.paper_lemma_2_7_singular_homology}, \path{paper_lemma_2_7_joint_analytic} & \raggedright corresponds\tabularnewline
\end{tabular}\par\nointerlineskip
\noindent\begin{tabular}{p{0.12\textwidth}p{0.52\textwidth}p{0.28\textwidth}}
\raggedright \ref{lem:wp-real} & \raggedright \path{paper_lemma_2_8_critical_points}, \path{paper_wp_real_axis_bijOn}, \path{paper_wp_imaginary_axis_bijOn}, \path{paper_wp_real_fiber_above}, \path{paper_wp_real_fiber_equal}, \path{paper_wp_real_fiber_below} & \raggedright corresponds\tabularnewline
\end{tabular}\par\nointerlineskip
\noindent\begin{tabular}{p{0.12\textwidth}p{0.52\textwidth}p{0.28\textwidth}}
\raggedright \ref{consthm:bb} & \raggedright \path{Paper.paper_construction_2_9_part_1}, \path{Paper.paper_construction_2_9_part_4_of_parts_2_3}, \path{Paper.BernsteinBreinerAsymptoticHelicoid}, \path{Paper.paper_unconditional_one_sided_disk_estimate}, \path{Paper.paper_unconditional_two_near_sheets_estimate} & \raggedright partial correspondence: (1) and $(2)+(3)\Rightarrow(4)$ are proved unconditionally; (2), (3), and unconditional (4) remain open\tabularnewline
\hline
\end{tabular}

\noindent\begin{tabular}{p{0.12\textwidth}p{0.52\textwidth}p{0.28\textwidth}}
\multicolumn{3}{l}{Section~\ref{sec:class}}\tabularnewline
\hline
\raggedright Statement & \raggedright Lean declarations & \raggedright Relation\tabularnewline
\hline
\end{tabular}\par\nointerlineskip\nopagebreak
\noindent\begin{tabular}{p{0.12\textwidth}p{0.52\textwidth}p{0.28\textwidth}}
\raggedright \ref{defn:graph-end} & \raggedright \path{Paper.HasC1GraphEndOverStandard}, \path{Paper.HasC1GraphEnd}, \path{Paper.helicoidGradNorm} & \raggedright same notion\tabularnewline
\end{tabular}\par\nointerlineskip
\noindent\begin{tabular}{p{0.12\textwidth}p{0.52\textwidth}p{0.28\textwidth}}
\raggedright \ref{lem:graph-end-invariance} & \raggedright \path{Paper.paper_lemma_3_2_part_1}, \path{Paper.paper_lemma_3_2_part_2} & \raggedright corresponds\tabularnewline
\end{tabular}\par\nointerlineskip
\noindent\begin{tabular}{p{0.12\textwidth}p{0.52\textwidth}p{0.28\textwidth}}
\raggedright 3.3 & \raggedright \path{Paper.paper_claim_3_3_part_1}, \path{Paper.paper_claim_3_3_part_2} & \raggedright corresponds\tabularnewline
\end{tabular}\par\nointerlineskip
\noindent\begin{tabular}{p{0.12\textwidth}p{0.52\textwidth}p{0.28\textwidth}}
\raggedright \ref{defn:class} & \raggedright \path{Paper.PaperSurface}, \path{Paper.IsEmbeddedMinimalPuncturedTorus}, \path{Paper.InClassC}, \path{Paper.IsClassCData} & \raggedright same class\tabularnewline
\end{tabular}\par\nointerlineskip
\noindent\begin{tabular}{p{0.12\textwidth}p{0.52\textwidth}p{0.28\textwidth}}
\raggedright \ref{lem:class-invariance} & \raggedright \path{Paper.paper_lemma_3_5}, \path{Paper.classC_similarity} & \raggedright corresponds\tabularnewline
\end{tabular}\par\nointerlineskip
\noindent\begin{tabular}{p{0.12\textwidth}p{0.52\textwidth}p{0.28\textwidth}}
\raggedright \ref{lem:graph-end-exterior} & \raggedright \path{Paper.paper_graph_end_exterior_parts_1_2_3}, \path{Paper.original_graph_round_witnesses}, \path{Paper.original_graph_round_sup_decay}, \path{Paper.paper_graph_end_distance_part_4} & \raggedright corresponds\tabularnewline
\end{tabular}\par\nointerlineskip
\noindent\begin{tabular}{p{0.12\textwidth}p{0.52\textwidth}p{0.28\textwidth}}
\raggedright \ref{lem:lines-meet} & \raggedright \path{Paper.PaperSurface.orthogonal_lines_half_turns}, \path{Paper.PaperSurface.orthogonal_lines_intersection_singleton} & \raggedright corresponds\tabularnewline
\end{tabular}\par\nointerlineskip
\noindent\begin{tabular}{p{0.12\textwidth}p{0.52\textwidth}p{0.28\textwidth}}
\raggedright \ref{lem:line} & \raggedright \path{Paper.paper_asymptotic_line_classification}, \path{Paper.paper_lemma_3_8_part1}, \path{Paper.paper_lemma_3_8_part2} & \raggedright corresponds\tabularnewline
\end{tabular}\par\nointerlineskip
\noindent\begin{tabular}{p{0.12\textwidth}p{0.52\textwidth}p{0.28\textwidth}}
\raggedright \ref{defn:standard} & \raggedright \path{Paper.InStandardPosition}, \path{Paper.x3Axis}, \path{Paper.x1Axis} & \raggedright same notion\tabularnewline
\end{tabular}\par\nointerlineskip
\noindent\begin{tabular}{p{0.12\textwidth}p{0.52\textwidth}p{0.28\textwidth}}
\raggedright \ref{prop:standard} & \raggedright \path{Paper.paper_proposition_3_10_part1}, \path{Paper.paper_proposition_3_10_part2}, \path{Paper.standard_position}, \path{Paper.paper_proposition_3_10_part4}, \path{Paper.paper_proposition_3_10_part_5} & \raggedright corresponds\tabularnewline
\hline
\end{tabular}

\noindent\begin{tabular}{p{0.12\textwidth}p{0.52\textwidth}p{0.28\textwidth}}
\multicolumn{3}{l}{Section~\ref{sec:two-lines}}\tabularnewline
\hline
\raggedright Statement & \raggedright Lean declarations & \raggedright Relation\tabularnewline
\hline
\end{tabular}\par\nointerlineskip\nopagebreak
\noindent\begin{tabular}{p{0.12\textwidth}p{0.52\textwidth}p{0.28\textwidth}}
\raggedright \ref{deflem:tube} & \raggedright \path{Paper.paper_deflem_4_1_part1}, \path{Paper.paper_deflem_4_1_part2}, \path{Paper.paper_deflem_4_1_part3} & \raggedright corresponds\tabularnewline
\end{tabular}\par\nointerlineskip
\noindent\begin{tabular}{p{0.12\textwidth}p{0.52\textwidth}p{0.28\textwidth}}
\raggedright \ref{deflem:angle} & \raggedright \path{Paper.paper_definition_lemma_4_2}, \path{Paper.paper_tangent_tail_angle} & \raggedright corresponds\tabularnewline
\end{tabular}\par\nointerlineskip
\noindent\begin{tabular}{p{0.12\textwidth}p{0.52\textwidth}p{0.28\textwidth}}
\raggedright \ref{lem:one-end} & \raggedright \path{Paper.HasExactlyOneEnd}, \path{Paper.exactly_one_end_iff_connected_compact_tails}, \path{Paper.paper_lemma_4_3} & \raggedright corresponds\tabularnewline
\end{tabular}\par\nointerlineskip
\noindent\begin{tabular}{p{0.12\textwidth}p{0.52\textwidth}p{0.28\textwidth}}
\raggedright \ref{prop:graph-end} & \raggedright \path{Paper.ProperMinimalSurface}, \path{Paper.Proposition44}, \path{Paper.proposition_4_4}, \path{Paper.graph_end_of_one_end_bounded_curvature} & \raggedright corresponds (in the full general one-end class of Proposition~\ref{prop:graph-end})\tabularnewline
\end{tabular}\par\nointerlineskip
\noindent\begin{tabular}{p{0.12\textwidth}p{0.52\textwidth}p{0.28\textwidth}}
\raggedright \ref{prop:membership} & \raggedright \path{Paper.paper_proposition_4_5} & \raggedright partial correspondence: proves all conclusions for the given asymptotic helicoid $\widehat H$ without \cite[Corollary~1.2]{MP19}; producing $\widehat H$ from raw two-line geometry awaits Construction-Theorem~\ref{consthm:bb}(4)\tabularnewline
\end{tabular}\par\nointerlineskip
\noindent\begin{tabular}{p{0.12\textwidth}p{0.52\textwidth}p{0.28\textwidth}}
\raggedright \ref{prop:examples} & \raggedright \path{Paper.paper_proposition_4_6}, \path{Paper.he1_mem_classC}, \path{Paper.hw08_mem_classC}, \path{Paper.hw08_class_nonempty_c1_graph}, \path{Paper.no_compact_boundaryless_minimal_surface} & \raggedright corresponds (with the punctured-torus homeomorphism from \cite{Ric63} taken as the topological input of the surface predicate)\tabularnewline
\hline
\end{tabular}

\noindent\begin{tabular}{p{0.12\textwidth}p{0.52\textwidth}p{0.28\textwidth}}
\multicolumn{3}{l}{Section~\ref{sec:end}}\tabularnewline
\hline
\raggedright Statement & \raggedright Lean declarations & \raggedright Relation\tabularnewline
\hline
\end{tabular}\par\nointerlineskip\nopagebreak
\noindent\begin{tabular}{p{0.12\textwidth}p{0.52\textwidth}p{0.28\textwidth}}
\raggedright \ref{deflem:half-turns} & \raggedright \path{Paper.paper_definition_lemma_5_1}, \path{Paper.paper_standard_compactified_schwarz} & \raggedright corresponds\tabularnewline
\end{tabular}\par\nointerlineskip
\noindent\begin{tabular}{p{0.12\textwidth}p{0.52\textwidth}p{0.28\textwidth}}
\raggedright \ref{lem:axis-normal} & \raggedright \path{Paper.paper_lemma_5_2}, \path{Paper.paper_lemma_5_2_geometric} & \raggedright corresponds\tabularnewline
\end{tabular}\par\nointerlineskip
\noindent\begin{tabular}{p{0.12\textwidth}p{0.52\textwidth}p{0.28\textwidth}}
\raggedright \ref{lem:rotation} & \raggedright \path{Paper.paper_lemma_5_3}, \path{Paper.paper_aligned_rotation_omega_total}, \path{Paper.paper_lemma_5_3_puncture_omega} & \raggedright corresponds\tabularnewline
\end{tabular}\par\nointerlineskip
\noindent\begin{tabular}{p{0.12\textwidth}p{0.52\textwidth}p{0.28\textwidth}}
\raggedright \ref{claim:direction} & \raggedright \path{Paper.paper_claim_5_4} & \raggedright corresponds\tabularnewline
\end{tabular}\par\nointerlineskip
\noindent\begin{tabular}{p{0.12\textwidth}p{0.52\textwidth}p{0.28\textwidth}}
\raggedright \ref{defprop:end} & \raggedright \path{Paper.paper_definition_proposition_5_5}, \path{Paper.paper_chart_coefficients_actual}, \path{Paper.paper_chart_forms_regular} & \raggedright corresponds\tabularnewline
\end{tabular}\par\nointerlineskip
\noindent\begin{tabular}{p{0.12\textwidth}p{0.52\textwidth}p{0.28\textwidth}}
\raggedright \ref{lem:half-turn-data} & \raggedright \path{Paper.paper_lemma_5_6}, \path{Paper.paper_half_turn_weierstrass_laws}, \path{Paper.paper_lemma_5_6_compactified} & \raggedright corresponds\tabularnewline
\hline
\end{tabular}

\noindent\begin{tabular}{p{0.12\textwidth}p{0.52\textwidth}p{0.28\textwidth}}
\multicolumn{3}{l}{Section~\ref{sec:normal}}\tabularnewline
\hline
\raggedright Statement & \raggedright Lean declarations & \raggedright Relation\tabularnewline
\hline
\end{tabular}\par\nointerlineskip\nopagebreak
\noindent\begin{tabular}{p{0.12\textwidth}p{0.52\textwidth}p{0.28\textwidth}}
\raggedright \ref{defprop:rhombic} & \raggedright \path{Paper.paper_actual_rhombic_marking_exists}, \path{Paper.paper_standard_rhombic_marking_exists}, \path{Paper.paper_rhombic_marking_uniqueness}, \path{Paper.paper_negative_rhombic_marking} & \raggedright corresponds\tabularnewline
\end{tabular}\par\nointerlineskip
\noindent\begin{tabular}{p{0.12\textwidth}p{0.52\textwidth}p{0.28\textwidth}}
\raggedright \ref{setup:rhombic} & \raggedright \path{Paper.paperChartHeight}, \path{Paper.paperChartGauss}, \path{Paper.paperChartOmega}, \path{Paper.paperMarkedCover}, \path{Paper.paper_given_rhombic_cover_immersion} & \raggedright setup\tabularnewline
\end{tabular}\par\nointerlineskip
\noindent\begin{tabular}{p{0.12\textwidth}p{0.52\textwidth}p{0.28\textwidth}}
\raggedright \ref{deflem:height-differential} & \raggedright \path{Paper.paper_definition_lemma_6_3} & \raggedright corresponds\tabularnewline
\end{tabular}\par\nointerlineskip
\noindent\begin{tabular}{p{0.12\textwidth}p{0.52\textwidth}p{0.28\textwidth}}
\raggedright \ref{deflem:height-zeros} & \raggedright \path{Paper.paper_definition_lemma_6_4} & \raggedright corresponds\tabularnewline
\end{tabular}\par\nointerlineskip
\noindent\begin{tabular}{p{0.12\textwidth}p{0.52\textwidth}p{0.28\textwidth}}
\raggedright \ref{lem:gauss-divisor} & \raggedright \path{Paper.paper_lemma_6_5}, \path{Paper.paper_marked_gauss_unique_choice} & \raggedright corresponds\tabularnewline
\end{tabular}\par\nointerlineskip
\noindent\begin{tabular}{p{0.12\textwidth}p{0.52\textwidth}p{0.28\textwidth}}
\raggedright \ref{defprop:gm} & \raggedright \path{thetaGauss}, \path{paper_thetaGauss_add_lattice}, \path{paper_thetaGauss_meromorphic}, \path{paper_thetaGauss_divisor}, \path{thetaGauss_conj}, \path{thetaGauss_neg_product}, \path{paper_thetaGauss_vertical_reflection} & \raggedright corresponds\tabularnewline
\end{tabular}\par\nointerlineskip
\noindent\begin{tabular}{p{0.12\textwidth}p{0.52\textwidth}p{0.28\textwidth}}
\raggedright \ref{deflem:gauss-log} & \raggedright \path{Paper.paper_definition_lemma_6_7}, \path{GaussZeroPoleData.unique_integer_log_formula} & \raggedright corresponds\tabularnewline
\end{tabular}\par\nointerlineskip
\noindent\begin{tabular}{p{0.12\textwidth}p{0.52\textwidth}p{0.28\textwidth}}
\raggedright \ref{defthm:normal-form} & \raggedright \path{Paper.HasFullCertifiedNormalForm}, \path{Paper.paper_definition_theorem_6_8}, \path{Paper.scaled_model_axis_images}, \path{Paper.marked_model_weierstrass_displayed}, \path{Paper.scaled_model_all_continuous_torus_periods} & \raggedright corresponds\tabularnewline
\end{tabular}\par\nointerlineskip
\noindent\begin{tabular}{p{0.12\textwidth}p{0.52\textwidth}p{0.28\textwidth}}
\raggedright \ref{setup:normal} & \raggedright \path{Paper.HasFaithfulCertifiedNormalForm}, \path{Paper.standard_surface_faithful_normal_form}, \path{Paper.paper_geometric_normal_form_rigidity} & \raggedright setup\tabularnewline
\hline
\end{tabular}

\noindent\begin{tabular}{p{0.12\textwidth}p{0.52\textwidth}p{0.28\textwidth}}
\multicolumn{3}{l}{Section~\ref{sec:axis}}\tabularnewline
\hline
\raggedright Statement & \raggedright Lean declarations & \raggedright Relation\tabularnewline
\hline
\end{tabular}\par\nointerlineskip\nopagebreak
\noindent\begin{tabular}{p{0.12\textwidth}p{0.52\textwidth}p{0.28\textwidth}}
\raggedright \ref{lem:axial-integral} & \raggedright \path{paper_axial_coefficient_even}, \path{paper_axial_coefficient_conj}, \path{paper_axial_coefficient_periodic}, \path{paper_axial_coefficient_analytic}, \path{paper_axial_coefficient_imaginary}, \path{paper_lemma_7_1_integrals} & \raggedright corresponds\tabularnewline
\end{tabular}\par\nointerlineskip
\noindent\begin{tabular}{p{0.12\textwidth}p{0.52\textwidth}p{0.28\textwidth}}
\raggedright \ref{defprop:axis} & \raggedright \path{Paper.paper_definition_proposition_7_2_parts_1_2}, \path{Paper.paper_definition_proposition_7_2_parts_3_6}, \path{Paper.paper_definition_proposition_7_2_part_5} & \raggedright corresponds\tabularnewline
\end{tabular}\par\nointerlineskip
\noindent\begin{tabular}{p{0.12\textwidth}p{0.52\textwidth}p{0.28\textwidth}}
\raggedright \ref{lem:intersection} & \raggedright \path{Paper.paper_lemma_7_3} & \raggedright corresponds\tabularnewline
\end{tabular}\par\nointerlineskip
\noindent\begin{tabular}{p{0.12\textwidth}p{0.52\textwidth}p{0.28\textwidth}}
\raggedright \ref{prop:m01} & \raggedright \path{Paper.paper_proposition_7_4} & \raggedright corresponds\tabularnewline
\hline
\end{tabular}

\noindent\begin{tabular}{p{0.12\textwidth}p{0.52\textwidth}p{0.28\textwidth}}
\multicolumn{3}{l}{Section~\ref{sec:spin}}\tabularnewline
\hline
\raggedright Statement & \raggedright Lean declarations & \raggedright Relation\tabularnewline
\hline
\end{tabular}\par\nointerlineskip\nopagebreak
\noindent\begin{tabular}{p{0.12\textwidth}p{0.52\textwidth}p{0.28\textwidth}}
\raggedright \ref{defn:spin} & \raggedright \path{Paper.IsSurfaceSpinSquare}, \path{Paper.paper_definition_8_1_part_2}, \path{Paper.paper_definition_8_1_part_3}, \path{Paper.paper_definition_8_1_part_4_genus_one}, \path{Paper.paper_definition_8_1_part_4_general_surface_curve}, \path{Paper.genusOneSpinArf}, \path{Paper.paper_definition_8_1_part_6_exists}, \path{Paper.paper_definition_8_1_part_6_unique}, \path{Paper.cotangent_spin_lift_smooth_isomorphism} & \raggedright partial correspondence: (1)--(3) and (6) hold in general; (4) holds on curves in every genus and on homology for compact and once-punctured genus one, open subsets of compact genus-one surfaces, and planar domains; (5) requires compact $Y$ and holds for compact genus one (applying to the unique compact spin extension of once-punctured genus one) and compact topological spheres, plus the abstract finite-dimensional Gauss-sum identities; higher-genus ($g\ge2$) homology quadratic refinement (4) and compact geometric Arf sum (5) remain open\tabularnewline
\end{tabular}\par\nointerlineskip
\noindent\begin{tabular}{p{0.12\textwidth}p{0.52\textwidth}p{0.28\textwidth}}
\raggedright \ref{lem:spin-forms} & \raggedright \path{Paper.paper_lemma_8_2_part_1_exists}, \path{Paper.paper_lemma_8_2_part_1_unique}, \path{Paper.paper_lemma_8_2_part_2_genus_one}, \path{Paper.paper_lemma_8_2_part_3_punctured_genus_one}, \path{Paper.paper_lemma_8_2_part_4_genus_one}, \path{Paper.paper_lemma_8_2_part_5_punctured_genus_one_intrinsic}, \path{Paper.paper_lemma_8_2_part_6_genus_one}, \path{Paper.paper_lemma_8_2_part_7} & \raggedright partial correspondence: (1) and (7) are proved; (2)--(6) hold on compact genus one, (2)--(5) on punctured genus one (with compact parity on the extension), (2)--(4) on general open genus-one subsets and planar domains, and (5) on supplied regular embedded representatives; unrestricted open-domain naturality and genus $g\ge2$ homology/parity remain open\tabularnewline
\end{tabular}\par\nointerlineskip
\noindent\begin{tabular}{p{0.12\textwidth}p{0.52\textwidth}p{0.28\textwidth}}
\raggedright \ref{lem:spin-sections} & \raggedright \path{Paper.paper_lemma_8_3_part_1}, \path{Paper.paper_lemma_8_3_part_2}, \path{Paper.paper_lemma_8_3_part_3}, \path{Paper.paper_lemma_8_3_part_3_geometric}, \path{Paper.paper_lemma_8_3_part_4_general}, \path{Paper.paper_lemma_8_3_part_4_induced_geometric} & \raggedright corresponds\tabularnewline
\end{tabular}\par\nointerlineskip
\noindent\begin{tabular}{p{0.12\textwidth}p{0.52\textwidth}p{0.28\textwidth}}
\raggedright \ref{lem:torus-spin} & \raggedright \path{Paper.paper_lemma_8_4_genus_one}, \path{Paper.actualSpin_meromorphic_dz_odd}, \path{Paper.actualSpin_meromorphic_wp_even} & \raggedright corresponds\tabularnewline
\end{tabular}\par\nointerlineskip
\noindent\begin{tabular}{p{0.12\textwidth}p{0.52\textwidth}p{0.28\textwidth}}
\raggedright \ref{defprop:spinor} & \raggedright \path{thetaSpinor}, \path{paper_spinor_zero_divisor}, \path{Paper.paper_defprop_8_5_part_2}, \path{Paper.paper_defprop_8_5_part_2_global}, \path{Paper.paper_defprop_8_5_part_3_induced_iso}, \path{Paper.paper_defprop_8_5_part_4_genus_one} & \raggedright corresponds (in (2), \path{Paper.paper_defprop_8_5_part_2_global} proves holomorphicity and equality with the scaled spinor square throughout $\mathbb T_t\backslash\{0\}$, including $\pm a$, agreeing with the stereographic product off $\pm a$)\tabularnewline
\end{tabular}\par\nointerlineskip
\noindent\begin{tabular}{p{0.12\textwidth}p{0.52\textwidth}p{0.28\textwidth}}
\raggedright \ref{lem:cap} & \raggedright \path{Paper.classC_smooth_compact_cap}, \path{Paper.classC_has_smooth_compact_cap_parametrization} & \raggedright corresponds (proved using the class-$\mathcal C$ classification in a different dependency order from the paper)\tabularnewline
\end{tabular}\par\nointerlineskip
\noindent\begin{tabular}{p{0.12\textwidth}p{0.52\textwidth}p{0.28\textwidth}}
\raggedright \ref{prop:cap-parity} & \raggedright \path{Paper.paper_proposition_8_7}, \path{Paper.classC_biholomorphic_to_model}, \path{Paper.model_paperX0_inducedSpin_isomorphic_multiplier} & \raggedright corresponds (proved using the class-$\mathcal C$ classification in a different dependency order from the paper)\tabularnewline
\end{tabular}\par\nointerlineskip
\noindent\begin{tabular}{p{0.12\textwidth}p{0.52\textwidth}p{0.28\textwidth}}
\raggedright \ref{thm:m1} & \raggedright \path{Paper.paper_theorem_8_8}, \path{Paper.paper_geometric_normal_form_rigidity} & \raggedright corresponds (proves $m=1$ under Set-up~\ref{setup:normal})\tabularnewline
\hline
\end{tabular}

\noindent\begin{tabular}{p{0.12\textwidth}p{0.52\textwidth}p{0.28\textwidth}}
\multicolumn{3}{l}{Section~\ref{sec:period}}\tabularnewline
\hline
\raggedright Statement & \raggedright Lean declarations & \raggedright Relation\tabularnewline
\hline
\end{tabular}\par\nointerlineskip\nopagebreak
\noindent\begin{tabular}{p{0.12\textwidth}p{0.52\textwidth}p{0.28\textwidth}}
\raggedright \ref{deflem:F} & \raggedright \path{paperHalfPeriodCoefficient}, \path{ellipticFReal_final_paper_lambert}, \path{ellipticFReal_final_paper_divisor_series}, \path{Paper.paper_deflem_9_1_part_3} & \raggedright corresponds\tabularnewline
\end{tabular}\par\nointerlineskip
\noindent\begin{tabular}{p{0.12\textwidth}p{0.52\textwidth}p{0.28\textwidth}}
\raggedright \ref{defprop:F-zero} & \raggedright \path{ellipticFReal_positive_fourier_display}, \path{existsUnique_ellipticFReal_root}, \path{ellipticFReal_neg_iff}, \path{ellipticFReal_pos_iff} & \raggedright corresponds\tabularnewline
\end{tabular}\par\nointerlineskip
\noindent\begin{tabular}{p{0.12\textwidth}p{0.52\textwidth}p{0.28\textwidth}}
\raggedright \ref{lem:inversion} & \raggedright \path{rhombic_reciprocal_mem_iff}, \path{rhombic_weierstrassP_reciprocal}, \path{thetaZeta_reciprocal}, \path{thetaSigma_reciprocal}, \path{thetaEtaExpression_reciprocal}, \path{thetaG_one_reciprocal_real} & \raggedright corresponds\tabularnewline
\end{tabular}\par\nointerlineskip
\noindent\begin{tabular}{p{0.12\textwidth}p{0.52\textwidth}p{0.28\textwidth}}
\raggedright \ref{defprop:root} & \raggedright \path{existsUnique_thetaG_zero_full_domain}, \path{verticalA_spec}, \path{verticalA_unique}, \path{Paper.vertical_derivative_negative}, \path{Paper.vertical_sign_bracket}, \path{verticalA_analyticOnNhd} & \raggedright corresponds\tabularnewline
\end{tabular}\par\nointerlineskip
\noindent\begin{tabular}{p{0.12\textwidth}p{0.52\textwidth}p{0.28\textwidth}}
\raggedright \ref{defprop:kernel} & \raggedright \path{paper_kernel_zero_divisor}, \path{thetaA_periodic}, \path{thetaA_conj}, \path{paperKernelPrimitive}, \path{Paper.paper_defprop_9_5_singular_homology}, \path{paper_proposition_9_5_joint_analytic} & \raggedright corresponds\tabularnewline
\end{tabular}\par\nointerlineskip
\noindent\begin{tabular}{p{0.12\textwidth}p{0.52\textwidth}p{0.28\textwidth}}
\raggedright \ref{lem:kernel-gauss} & \raggedright \path{paperGaussHeightOneForm}, \path{paper_gauss_height_meromorphic}, \path{paper_gauss_height_extension_unique}, \path{paper_lemma_9_6} & \raggedright corresponds\tabularnewline
\end{tabular}\par\nointerlineskip
\noindent\begin{tabular}{p{0.12\textwidth}p{0.52\textwidth}p{0.28\textwidth}}
\raggedright \ref{defprop:period} & \raggedright \path{Paper.paperOriginalTorusLoop}, \path{Paper.paper_defprop_9_7_singular_homology}, \path{Paper.paper_proposition_9_7_integral_homology}, \path{paper_proposition_9_7_analytic}, \path{horizontal_period_centered} & \raggedright corresponds\tabularnewline
\end{tabular}\par\nointerlineskip
\noindent\begin{tabular}{p{0.12\textwidth}p{0.52\textwidth}p{0.28\textwidth}}
\raggedright \ref{prop:period-reduction} & \raggedright \path{AllContinuousCoordinatePeriodsVanish}, \path{all_continuous_coordinate_periods_iff}, \path{paper_proposition_9_8_continuous} & \raggedright corresponds\tabularnewline
\hline
\end{tabular}

\noindent\begin{tabular}{p{0.12\textwidth}p{0.52\textwidth}p{0.28\textwidth}}
\multicolumn{3}{l}{Section~\ref{sec:small}}\tabularnewline
\hline
\raggedright Statement & \raggedright Lean declarations & \raggedright Relation\tabularnewline
\hline
\end{tabular}\par\nointerlineskip\nopagebreak
\noindent\begin{tabular}{p{0.12\textwidth}p{0.52\textwidth}p{0.28\textwidth}}
\raggedright \ref{defprop:dual} & \raggedright \path{paper_proposition_10_1_parameters}, \path{paperComplexFraction}, \path{paperComplexJacobiSum}, \path{paperComplexJacobiSum_absolutely_summable}, \path{paperComplexJacobiSum_inv}, \path{paperComplexJacobiSum_eq_pair} & \raggedright corresponds\tabularnewline
\end{tabular}\par\nointerlineskip
\noindent\begin{tabular}{p{0.12\textwidth}p{0.52\textwidth}p{0.28\textwidth}}
\raggedright \ref{lem:dual-exp} & \raggedright \path{paper_dual_nome_literal}, \path{paper_jacobiExp_not_multiplicative_lattice}, \path{paper_lemma_10_2_abscissa} & \raggedright corresponds\tabularnewline
\end{tabular}\par\nointerlineskip
\noindent\begin{tabular}{p{0.12\textwidth}p{0.52\textwidth}p{0.28\textwidth}}
\raggedright \ref{lem:G-dual} & \raggedright \path{paper_dual_rho_not_multiplicative_lattice}, \path{paper_lemma_10_3_bilateral} & \raggedright corresponds\tabularnewline
\end{tabular}\par\nointerlineskip
\noindent\begin{tabular}{p{0.12\textwidth}p{0.52\textwidth}p{0.28\textwidth}}
\raggedright \ref{lem:root-half} & \raggedright \path{paper_lemma_10_4_series}, \path{jacobiRealE_at_q_pos}, \path{thetaG_re_half_pos} & \raggedright corresponds\tabularnewline
\end{tabular}\par\nointerlineskip
\noindent\begin{tabular}{p{0.12\textwidth}p{0.52\textwidth}p{0.28\textwidth}}
\raggedright \ref{lem:root-upper} & \raggedright \path{leftNome_lt_one_hundredth}, \path{Paper.paper_lemma_10_5_part_2_full}, \path{verticalA_small_bounds}, \path{leftRootR_bounds} & \raggedright corresponds\tabularnewline
\end{tabular}\par\nointerlineskip
\noindent\begin{tabular}{p{0.12\textwidth}p{0.52\textwidth}p{0.28\textwidth}}
\raggedright \ref{lem:root-balance} & \raggedright \path{paper_lemma_10_6}, \path{leftBeta_strict_bounds} & \raggedright corresponds\tabularnewline
\end{tabular}\par\nointerlineskip
\noindent\begin{tabular}{p{0.12\textwidth}p{0.52\textwidth}p{0.28\textwidth}}
\raggedright \ref{lem:small-parameters} & \raggedright \path{leftKappa_bounds}, \path{leftKappa0_gt}, \path{leftNome_lt_ten_neg_five}, \path{leftKappa_gt}, \path{leftKappa_mul_nome_lt}, \path{leftBeta_bounds}, \path{leftRootR_bounds}, \path{exp_neg_leftKappa} & \raggedright corresponds\tabularnewline
\end{tabular}\par\nointerlineskip
\noindent\begin{tabular}{p{0.12\textwidth}p{0.52\textwidth}p{0.28\textwidth}}
\raggedright \ref{deflem:period-dual} & \raggedright \path{Paper.paper_deflem_10_8}, \path{horizontal_period_dual}, \path{actualPeriodAlong_eq_dual}, \path{dual_midline_not_mem_lattice} & \raggedright corresponds\tabularnewline
\end{tabular}\par\nointerlineskip
\noindent\begin{tabular}{p{0.12\textwidth}p{0.52\textwidth}p{0.28\textwidth}}
\raggedright \ref{defprop:product} & \raggedright \path{paper_jacobi_pair_product_literal}, \path{paper_proposition_10_9_products}, \path{paper_proposition_10_9_normalization}, \path{paper_proposition_10_9_global} & \raggedright corresponds\tabularnewline
\end{tabular}\par\nointerlineskip
\noindent\begin{tabular}{p{0.12\textwidth}p{0.52\textwidth}p{0.28\textwidth}}
\raggedright \ref{setup:small} & \raggedright \path{Paper.manuscript_small_parameter_domain}, \path{Paper.manuscript_small_remainder_product}, \path{Paper.manuscript_small_linear_factor}, \path{Paper.manuscript_small_correction}, \path{Paper.manuscript_small_B} & \raggedright setup\tabularnewline
\end{tabular}\par\nointerlineskip
\noindent\begin{tabular}{p{0.12\textwidth}p{0.52\textwidth}p{0.28\textwidth}}
\raggedright \ref{lem:small-factors} & \raggedright \path{Paper.paper_lemma_10_11}, \path{jacobiProductError_factor}, \path{jacobiSmallCorrection_bound} & \raggedright corresponds\tabularnewline
\end{tabular}\par\nointerlineskip
\noindent\begin{tabular}{p{0.12\textwidth}p{0.52\textwidth}p{0.28\textwidth}}
\raggedright \ref{lem:relative-error} & \raggedright \path{left_product_error_bound}, \path{left_product_literal_error_on_annulus}, \path{product_linear_factor_imaginary} & \raggedright corresponds\tabularnewline
\end{tabular}\par\nointerlineskip
\noindent\begin{tabular}{p{0.12\textwidth}p{0.52\textwidth}p{0.28\textwidth}}
\raggedright \ref{defprop:chord} & \raggedright \path{paperComparisonFunction_literal}, \path{paper_proposition_10_13}, \path{paperComparisonFunction_path_continuous}, \path{paperComparisonPeriod_on_root} & \raggedright corresponds\tabularnewline
\end{tabular}\par\nointerlineskip
\noindent\begin{tabular}{p{0.12\textwidth}p{0.52\textwidth}p{0.28\textwidth}}
\raggedright \ref{lem:comparison-lower} & \raggedright \path{leftComparisonPeriod_gt_seventy} & \raggedright corresponds\tabularnewline
\end{tabular}\par\nointerlineskip
\noindent\begin{tabular}{p{0.12\textwidth}p{0.52\textwidth}p{0.28\textwidth}}
\raggedright \ref{lem:period-error} & \raggedright \path{leftPeriod_error_lt} & \raggedright corresponds\tabularnewline
\end{tabular}\par\nointerlineskip
\noindent\begin{tabular}{p{0.12\textwidth}p{0.52\textwidth}p{0.28\textwidth}}
\raggedright \ref{prop:small-t} & \raggedright \path{actualPeriodAlong_left_lower_bound}, \path{actualPeriodAlong_positive_left}, \path{originalPeriodAlong_eq_actual} & \raggedright corresponds\tabularnewline
\hline
\end{tabular}

\noindent\begin{tabular}{p{0.12\textwidth}p{0.52\textwidth}p{0.28\textwidth}}
\multicolumn{3}{l}{Section~\ref{sec:zero}}\tabularnewline
\hline
\raggedright Statement & \raggedright Lean declarations & \raggedright Relation\tabularnewline
\hline
\end{tabular}\par\nointerlineskip\nopagebreak
\noindent\begin{tabular}{p{0.12\textwidth}p{0.52\textwidth}p{0.28\textwidth}}
\raggedright \ref{deflem:theta} & \raggedright \path{Paper.paperThetaSeries}, \path{Paper.paperThetaSeries_eq_thetaJet}, \path{Paper.thetaJet_locally_uniform}, \path{Paper.paperThetaSeries_iteratedDeriv}, \path{Paper.paperThetaSeries_analytic}, \path{Paper.manuscript_theta_all_denominators} & \raggedright corresponds\tabularnewline
\end{tabular}\par\nointerlineskip
\noindent\begin{tabular}{p{0.12\textwidth}p{0.52\textwidth}p{0.28\textwidth}}
\raggedright \ref{lem:dictionary} & \raggedright \path{ellipticF_eq_ellipticFReal}, \path{thetaG_eq_weierstrassP_of_pos}, \path{thetaSigmaKernel_eq_thetaA_of_pos}, \path{ellipticCriticalT}, \path{ellipticVerticalUpper}, \path{verticalA_spec}, \path{originalPeriodAlong_eq_actual} & \raggedright corresponds\tabularnewline
\end{tabular}\par\nointerlineskip
\noindent\begin{tabular}{p{0.12\textwidth}p{0.52\textwidth}p{0.28\textwidth}}
\raggedright \ref{lem:Tstar} & \raggedright \path{manuscript_ellipticF_endpoint_enclosures}, \path{ellipticVerticalUpper_location}, \path{Paper.paper_lemma_11_3_literal} & \raggedright cited as the proof\tabularnewline
\end{tabular}\par\nointerlineskip
\noindent\begin{tabular}{p{0.12\textwidth}p{0.52\textwidth}p{0.28\textwidth}}
\raggedright \ref{lem:positive} & \raggedright \path{actualPeriodAlong_positive_compact}, \path{original_sigma_strict_bounds_from_chord} & \raggedright cited as the proof\tabularnewline
\end{tabular}\par\nointerlineskip
\noindent\begin{tabular}{p{0.12\textwidth}p{0.52\textwidth}p{0.28\textwidth}}
\raggedright \ref{lem:negative} & \raggedright \path{actualPeriodAlong_negative_compact}, \path{original_sigma_strict_bounds_from_chord} & \raggedright cited as the proof\tabularnewline
\end{tabular}\par\nointerlineskip
\noindent\begin{tabular}{p{0.12\textwidth}p{0.52\textwidth}p{0.28\textwidth}}
\raggedright \ref{lem:derivative} & \raggedright \path{actualPeriodAlong_deriv_lt_neg_one_middle}, \path{actualPeriodAlong_strictAntiOn_middle}, \path{original_sigma_period_five_regions} & \raggedright cited as the proof\tabularnewline
\end{tabular}\par\nointerlineskip
\noindent\begin{tabular}{p{0.12\textwidth}p{0.52\textwidth}p{0.28\textwidth}}
\raggedright \ref{lem:right-boxes} & \raggedright \path{right_vertical_boundary_gt_one_twentieth}, \path{right_rectangle_horizontal_period_lt} & \raggedright cited as the proof (the Lean version of (2) includes $a=1$)\tabularnewline
\end{tabular}\par\nointerlineskip
\noindent\begin{tabular}{p{0.12\textwidth}p{0.52\textwidth}p{0.28\textwidth}}
\raggedright \ref{defthm:zero} & \raggedright \path{existsUnique_originalPeriodAlong_zero_full_domain}, \path{originalPeriodAlong_zero_global_simple}, \path{actualPeriodAlong_zero_global_location} & \raggedright corresponds\tabularnewline
\end{tabular}\par\nointerlineskip
\noindent\begin{tabular}{p{0.12\textwidth}p{0.52\textwidth}p{0.28\textwidth}}
\raggedright \ref{deflem:zero-t} & \raggedright \path{manuscript_root_endpoint_period_enclosures}, \path{rootTLower}, \path{rootTUpper}, \path{Paper.paper_lemma_11_9_full} & \raggedright cited as the proof\tabularnewline
\end{tabular}\par\nointerlineskip
\noindent\begin{tabular}{p{0.12\textwidth}p{0.52\textwidth}p{0.28\textwidth}}
\raggedright \ref{lem:zero-a} & \raggedright \path{manuscript_exact_root_abscissa}, \path{Paper.paper_lemma_11_10_full} & \raggedright cited as the proof\tabularnewline
\hline
\end{tabular}

\noindent\begin{tabular}{p{0.12\textwidth}p{0.52\textwidth}p{0.28\textwidth}}
\multicolumn{3}{l}{Section~\ref{sec:proofs}}\tabularnewline
\hline
\raggedright Statement & \raggedright Lean declarations & \raggedright Relation\tabularnewline
\hline
\end{tabular}\par\nointerlineskip\nopagebreak
\noindent\begin{tabular}{p{0.12\textwidth}p{0.52\textwidth}p{0.28\textwidth}}
\raggedright \ref{defthm:model} & \raggedright \path{Paper.paperPhi0}, \path{Paper.paper_defthm_12_1_part_1_continuous}, \path{Paper.paper_model_integral_formula}, \path{Paper.standard_eq_scaled_model}, \path{Paper.paper_geometric_normal_form_rigidity} & \raggedright corresponds\tabularnewline
\hline
\end{tabular}


\begin{thebibliography}{OOL+26}

\bibitem[AFM07]{AFM07} A.~Alarc\'on, L.~Ferrer, and F.~Mart\'in, \textit{A uniqueness theorem for the singly periodic genus-one helicoid}, Trans. Amer. Math. Soc. \textbf{359} (2007), no.~6, 2819--2829.

\bibitem[Ati71]{Ati71} M.~F.~Atiyah, \textit{Riemann surfaces and spin structures}, Ann. Sci. \'Ecole Norm. Sup. (4) \textbf{4} (1971), no.~1, 47--62.

\bibitem[BB09]{BB09} J.~Bernstein and C.~Breiner, \textit{Compactness of the space of genus-one helicoids}, preprint (2009), arXiv:0907.0518.

\bibitem[BB11a]{BB11a} J.~Bernstein and C.~Breiner, \textit{Conformal structure of minimal surfaces with finite topology}, Comment. Math. Helv. \textbf{86} (2011), no.~2, 353--381.

\bibitem[BB11b]{BB11b} J.~Bernstein and C.~Breiner, \textit{Symmetry of embedded genus 1 helicoids}, Duke Math. J. \textbf{159} (2011), no.~1, 83--97.

\bibitem[Bob98]{Bob98} A.~I.~Bobenko, \textit{Helicoids with handles and Baker--Akhiezer spinors}, Math. Z. \textbf{229} (1998), no.~1, 9--29.

\bibitem[CM04]{CM04} T.~H.~Colding and W.~P.~Minicozzi~II, \textit{The space of embedded minimal surfaces of fixed genus in a 3-manifold IV; Locally simply connected}, Ann. of Math. (2) \textbf{160} (2004), no.~2, 573--615.

\bibitem[FM05]{FM05} L.~Ferrer and F.~Mart\'in, \textit{Minimal surfaces with helicoidal ends}, Math. Z. \textbf{250} (2005), no.~4, 807--839.

\bibitem[HKW99]{HKW99} D.~Hoffman, H.~Karcher, and F.~Wei, \textit{The singly periodic genus-one helicoid}, Comment. Math. Helv. \textbf{74} (1999), no.~2, 248--279.

\bibitem[HM03]{HM03} D.~Hoffman and J.~McCuan, \textit{Embedded minimal ends asymptotic to the helicoid}, Comm. Anal. Geom. \textbf{11} (2003), no.~4, 721--735.

\bibitem[HTW16]{HTW16} D.~Hoffman, M.~Traizet, and B.~White, \textit{Helicoidal minimal surfaces of prescribed genus}, Acta Math. \textbf{216} (2016), no.~2, 217--323.

\bibitem[HWK93]{HWK93} D.~Hoffman, F.~Wei, and H.~Karcher, \textit{Adding handles to the helicoid}, Bull. Amer. Math. Soc. (N.S.) \textbf{29} (1993), no.~1, 77--84.

\bibitem[HW08]{HW08} D.~Hoffman and B.~White, \textit{Genus-one helicoids from a variational point of view}, Comment. Math. Helv. \textbf{83} (2008), no.~4, 767--813.

\bibitem[HW09]{HW09} D.~Hoffman and B.~White, \textit{The geometry of genus-one helicoids}, Comment. Math. Helv. \textbf{84} (2009), no.~3, 547--569.

\bibitem[KP02]{KP02} S.~G.~Krantz and H.~R.~Parks, \textit{A primer of real analytic functions}, 2nd ed., Birkh\"auser Advanced Texts, Birkh\"auser, Boston, MA (2002).

\bibitem[KS96]{KS96} R.~Kusner and N.~Schmitt, \textit{The spinor representation of surfaces in space}, arXiv:dg-ga/9610005.

\bibitem[MP19]{MP19} W.~H.~Meeks\nobreakspace{}III and J.~P\'erez, \textit{Embedded minimal surfaces of finite topology}, J. Reine Angew. Math. \textbf{753} (2019), 159--191.

\bibitem[MR05]{MR05} W.~H.~Meeks\nobreakspace{}III and H.~Rosenberg, \textit{The uniqueness of the helicoid}, Ann. of Math. (2) \textbf{161} (2005), no.~2, 727--758.

\bibitem[OOL+26]{OOL+26} F.~W.~J.~Olver, A.~B.~Olde Daalhuis, D.~W.~Lozier, B.~I.~Schneider, R.~F.~Boisvert, C.~W.~Clark, B.~R.~Miller, B.~V.~Saunders, H.~S.~Cohl, and M.~A.~McClain (eds.), \textit{NIST Digital Library of Mathematical Functions}, Release 1.2.8 of 2026-09-15, \url{https://dlmf.nist.gov/}.

\bibitem[P\'er26]{Per26} J.~P\'erez, \textit{Minimal surfaces of finite genus: classification, dynamics and laminations}, Proceedings of the International Congress of Mathematicians 2026 \textbf{4}, Invited Lectures (Sections 5--8), SIAM, 2026, pp.~215--232.

\bibitem[Ric63]{Ric63} I.~Richards, \textit{On the classification of noncompact surfaces}, Trans. Amer. Math. Soc. \textbf{106} (1963), no.~2, 259--269.

\bibitem[TMC20]{TMC20} The mathlib Community, \textit{The Lean mathematical library}, Proceedings of the 9th ACM SIGPLAN International Conference on Certified Programs and Proofs (CPP 2020), ACM, New York, 2020, pp.~367--381.

\bibitem[TAH26]{TAH26} {\itshape two-axis-helicoid-uniqueness}, Lean~4 formalization,\newline \url{https://github.com/intern233/two-axis-helicoid-uniqueness}, branch \path{arxiv-submission_2026.12.03}, verified Lean code commit \texttt{b68d5f63}.

\bibitem[Web02]{Web02} M.~Weber, \textit{Period quotient maps of meromorphic 1-forms and minimal surfaces on tori}, J. Geom. Anal. \textbf{12} (2002), no.~2, 325--354.

\bibitem[WHW09]{WHW09} M.~Weber, D.~Hoffman, and M.~Wolf, \textit{An embedded genus-one helicoid}, Ann. of Math. (2) \textbf{169} (2009), no.~2, 347--448.

\end{thebibliography}
\end{document}